\documentclass[11pt,reqno]{amsart}
\usepackage[T1]{fontenc}
\usepackage{lmodern}
\usepackage{indentfirst}
\usepackage[a4paper,margin=28mm,includehead,headheight=14pt,headsep=6mm]{geometry}
\PassOptionsToPackage{expansion=false}{microtype}
\usepackage{amsmath,amssymb,mathtools,enumitem,booktabs,array,microtype,needspace,tikz}
\IfFileExists{ulem.sty}{\usepackage[normalem]{ulem}}{}

\usepackage[unicode,bookmarksnumbered,psdextra]{hyperref}
\definecolor{ink}{HTML}{143C52}
\definecolor{wave}{HTML}{146F69}
\definecolor{amber}{HTML}{994319}
\tikzset{diagram/.style={>=stealth,line cap=round,line join=round,
		font=\small,text=ink,draw=ink},guide/.style={draw=ink!32,thin},
	flow/.style={->,draw=ink,line width=.85pt}}
\hypersetup{colorlinks=true,linkcolor=ink,urlcolor=ink,citecolor=ink,
	pdftitle={Smooth Mixing Pseudo-Rotations of the Disc},pdfauthor={Jian Wang, Peizheng Yu, Qinglong Zhou}}
\allowdisplaybreaks[1]
\makeatletter
\renewcommand{\@settitle}{\begin{center}\large\bfseries\@title\end{center}}
\renewcommand{\subsection}{\@startsection{subsection}{2}%
	{\z@}{-.65\linespacing\@plus-.25\linespacing}{.25\linespacing}%
	{\normalfont\bfseries\raggedright}}
\newcommand{\minorheading}[1]{%
	\noindent\emph{#1}\par\nobreak
	\vskip.1\linespacing
	\@afterindentfalse\@afterheading}
\makeatother
\newtheorem{theorem}{Theorem}[section]
\newtheorem{lemma}[theorem]{Lemma}
\newtheorem{prop}[theorem]{Proposition}
\newtheorem{cor}[theorem]{Corollary}
\newtheorem{question}{Question}

\newtheorem{mainthm}{Theorem}

\theoremstyle{remark}
\newtheorem{remark}[theorem]{Remark}
\numberwithin{equation}{section}
\renewcommand{\Re}{\operatorname{Re}}
\renewcommand{\Im}{\operatorname{Im}}
\newcommand{\id}{\mathrm{id}}
\newcommand{\T}{\mathbb T}
\newcommand{\D}{\mathbb D}
\newcommand{\A}{\mathcal A}
\newcommand{\Ie}{\mathcal I}
\newcommand{\ang}[1]{\|#1\|_{\T}}

\newcommand{\Tr}{\mathcal T}
\newcommand{\V}{\mathcal V}
\newcommand{\dist}{\operatorname{dist}}
\newcommand{\supp}{\operatorname{supp}}
\newcommand{\Cov}{\operatorname{Cov}}
\newcommand{\eps}{\varepsilon}
\newcommand{\av}{\mathcal H}
\newcommand{\wt}{\beta}
\newcommand{\bic}{\mathcal R}
\newcommand{\corr}{\mathcal C}
\newcommand{\Var}{\operatorname{Var}}

\title[Smooth mixing pseudo-rotations of the disc]{Smooth Mixing Pseudo-Rotations of the Disc}
\author{Jian Wang}
\thanks{Jian Wang was partially supported by NSFC (No. 12361141812) and the Fundamental Research Funds for the Central University (No. 63213122).}
\address[Jian Wang]{School of Mathematical Sciences and LPMC, Nankai University, Tianjin 300071, P.R. China}
\email{wangjian@nankai.edu.cn}
\author{Peizheng Yu}
\address[Peizheng Yu]{School of Mathematics, Shandong University, Jinan 250100, China}
\email{yupzh@sdu.edu.cn}
\author{Qinglong Zhou}
\thanks{Qinglong Zhou was partially supported by NSFC (No.12171426), the Natural Science Foundation of Zhejiang Province (No. LY19A010020) 
and the Fundamental Research Funds for the Central Universities (No. 2024FZZX02-01-01).}
\address[Qinglong Zhou]{School of Mathematics, Zhejiang University, Hangzhou 310058, China}
\email{zhouqinglong@zju.edu.cn}
\date{}
\begin{document}
	
	\begin{abstract}
We construct smooth, strongly mixing, area-preserving
pseudo-rotations of the closed disc as $C^\infty$
limits of conjugates of a single irrational rotation.
This answers several open questions concerning
pseudo-rotations of the disc. We use the Anosov–Katok method with a fixed irrational rotation. To prove smooth convergence, we replicate shears locally and arrange the conjugacies so that common factors cancel before we estimate derivatives. To prove mixing, we couple the heights of pairs of trajectories to random walks and average over random block offsets. This yields a recurrence relation for correlations across successive stages of the construction, which allows us to prove their decay at all large times, including the closest returns of the underlying rotation.
	\end{abstract}
	
	\maketitle
	
	\tableofcontents
	
	\section{Introduction}
	
	\subsection{The questions about mixing}
	
	\minorheading{Mixing on the disc.}
	
	Let $\D=\{z\in\mathbb C:|z|\le1\}$, $\mu=\pi^{-1}dA$,
	$\T=\mathbb R/\mathbb Z$ and $R_\alpha z=e^{2\pi i\alpha}z$. In this paper, ``smooth'' means $C^\infty$ up to the boundary.	
	A \emph{pseudo-rotation} of $\D$ is an orientation- and
	area-preserving diffeomorphism whose only periodic point is the centre
	and whose boundary rotation number $\alpha\in(0,1)$ is irrational.
	We call a map $F$ preserving $\mu$ \emph{strongly mixing}, or
	\emph{mixing}, if $\mu(A\cap F^{-n}B)\to\mu(A)\mu(B)$ for all
	measurable sets $A,B\subset\D$.
	
	Can a smooth diffeomorphism of the closed disc mix area and have zero
	topological entropy? On every closed orientable surface of positive
	genus, Kochergin \cite[Theorem~4]{Kochergin} constructed a smooth
	mixing flow. Its time-one map has zero topological entropy by
	Young's theorem \cite{Young}. On the disc, however, the Poincar\'e--Bendixson theorem
(see \cite[Theorem~14.1.1, p.~452]{KH}) precludes the existence of a dense orbit for any smooth flow.
	 The question for diffeomorphisms was posed
	by Fayad and Katok \cite[Problem~3.1]{FaKa} and by Avila, Fayad,
	Le Calvez, Xu and Zhang \cite[Question~1]{AFLXZ}. More recently, Cristofaro-Gardiner \cite[\S7]{CG}
	also discussed this longstanding question in his survey on low-dimensional topology and symplectic dynamics.
	
	As follows from Katok's theorem \cite[Corollary~4.4]{Kat80}, smooth pseudo-rotations on the disc form a good class of zero-entropy examples. In 1970 Anosov and
	Katok \cite{AK} obtained ergodic diffeomorphisms as smooth limits
	of conjugates of rotations. Their method produces pseudo-rotations whose maps yield weak mixing on the disc.
	Fayad and Saprykina \cite[Theorem~1.1]{FS} improved their method and obtained weak mixing for every prescribed Liouville boundary rotation number.
	Fayad and Krikorian \cite[Questions~10 and~11]{FKICM} asked whether
	zero metric entropy precludes mixing on the disc and whether a
	smooth pseudo-rotation can mix area.

	We write $q_j$ for the denominators of the continued fraction
	convergents of $\alpha$, omitting any repeated $1$, and set
	$r_j=\log q_{j+1}/\log q_j$ for $q_j>1$. We note that all logarithms in the present paper are natural.
	
	\begin{mainthm}\label{main}
		Let $\alpha\in(0,1)$ be irrational. Suppose there are $B>0$
		and a strictly increasing sequence of indices $(j_k)$ such that
		\begin{equation}\label{arith}
			r_{j_k}\longrightarrow\infty\quad\text{and}\quad
			\frac{\log q_{j_{k+1}}}{\log q_{j_k}}=O(k^B).
		\end{equation}
		Then there is a $C^\infty$ pseudo-rotation $F$ of the closed disc with rotation number $\alpha$, and $F$ is mixing with respect to area.
	\end{mainthm}
	
	By Katok's theorem \cite[Corollary~4.4]{Kat80}, positive topological
	entropy would force infinitely many periodic points
	(see also \cite[pp.~1034--1035]{BramAnn} for the disc).
	Thus $F$ has zero topological entropy. The angles satisfying \eqref{arith} are Liouville. In every nonempty open subinterval of $(0,1)$, they form a set of Hausdorff dimension zero and packing dimension one. Moreover, a compact subset already attains the full packing dimension (see Theorem~\ref{size}).	
	
	Artiles, Best and Bordignon \cite{ABB} proved that the Boca--Cobeli--Zaharescu map on the Farey triangle mixes normalized Lebesgue measure. We note that this return map of the horocycle flow has zero metric entropy, is discontinuous and piecewise linear, and fixes the segment $(t,t)$, $1/2<t\le1$ \cite[Theorems~1.1 and~1.2, (1.4)]{AC}.
	
	\bigskip
	\minorheading{The closure of a single conjugacy class.}
	How much freedom is there if the angle of rotation is fixed
	throughout the approximation? Let $(S_t)_{t\in\T}$ be a smooth
	circle action preserving a smooth volume form $\omega$ on a compact
	manifold $M$. We assume $\alpha\in\T$ and let
	\[
	\mathcal A_\alpha(M,S)=
	\overline{\{H S_\alpha H^{-1}:H\in\operatorname{Diff}^\infty_\omega(M)\}}
	^{\,C^\infty},
	\]
	where the conjugacies preserve $\omega$. For the standard rotations
	of the disc, annulus and sphere we write $\mathcal A_\alpha(M)$,
	using the usual areas and the vertical axis on the sphere.
	
Fayad and Katok \cite[Problem~2.2]{FaKa} asked whether such a closure can contain a mixing map when arbitrary smooth conjugacies are allowed. When area-preserving conjugacies are used, weak mixing is generic in $\mathcal A_\alpha(\D)$ for every Liouville $\alpha$ by \cite[Theorem~1.1]{FS}. Under the arithmetic condition \eqref{arith}, we obtain strong mixing.
	
	\begin{mainthm}\label{jets}
		Under \eqref{arith}, the mixing pseudo-rotation $F$ in
		Theorem~\ref{main} can be chosen in $\mathcal A_\alpha(\D)$.
		More precisely, there exist smooth area-preserving diffeomorphisms
		$H_i$ of $\D$, each equal to the identity on neighbourhoods of the
		centre and the boundary that may depend on $i$, such that
		\[
		H_iR_\alpha H_i^{-1}\longrightarrow F\qquad\text{in}\quad C^\infty(\D).
		\]
		The maps $F$ and $R_\alpha$ have the same infinite jets at the centre
		and along the boundary,
		\[
		D^r F(z)=D^r R_\alpha(z),\quad\text{where}\quad
		z\in\{0\}\cup\partial\D,\ r\ge0.
		\]
		Moreover, for some $C>0$ and every fixed integer $r\ge1$,  we have
		\[
		\log^+\|F^{\pm n}\|_{C^r}
		=O_r\big(\log n\,(\log\log n)^C\big)
		\qquad\text{as}\quad n\to\infty,
		\]
		where $\log^+x=\max\{0,\log x\}$ for $x>0$.
	\end{mainthm}
	
	In \cite[Problem~1]{Kat09}, Katok asked whether every conservative
	system of zero topological entropy in low dimensions is a limit of
	integrable systems. For disc pseudo-rotations, Bramham \cite[Theorem~1]{BramAnn} made a
	 breakthrough: he used pseudoholomorphic curves to obtain $C^0$ approximation by smooth conjugates of rational rotations.
	
	\Needspace{4\baselineskip}
	Bramham and Zhang \cite[Theorem~1.1]{BZ} proved that for a Baire-generic angle $\alpha$, every smooth area-preserving pseudo-rotation of the closed annulus with rotation number $\alpha$ lies in $\mathcal A_\alpha(\T\times[0,1])$. In Theorem~\ref{jets}, we note that each approximant has the smooth first integral $z\mapsto|H_i^{-1}(z)|^2$. Thus we see that even strong mixing is compatible with $C^\infty$ approximation by integrable systems, all of which are conjugate to the same irrational rotation.
	
	Bramham and Zhang \cite[Remark~1.3(2)]{BZ} observe that, for a Baire-generic angle, no smooth area-preserving pseudo-rotation of the closed annulus is topologically mixing. By contrast, our maps already mix area on the annulus before we collapse a boundary circle (see Sections~\ref{assembly} and~\ref{timeinterval}). Since area has full support, these maps are topologically mixing. By Theorem~\ref{size}, the exceptional angles have full packing dimension in every interval.
	
	\bigskip
	\minorheading{Hamiltonian rigidity on the sphere.}
	We say that a map is \emph{$C^r$-rigid} if some sequence of its positive iterates, at times tending to infinity, converges to the identity in $C^r$. For $r=\infty$, we require the same sequence to work in every finite order. It is clear that even $C^0$-rigidity precludes mixing. Indeed, if $F^{n_k}\to\id$ uniformly, then for any nonzero continuous real function $f$ of mean zero, we have that the correlations $\int f(f\circ F^{n_k})\,d\mu$ tend to $\int f^2\,d\mu>0$.
	
	We recall that Joksimovi\'c and Seyfaddini \cite[\S1.3, Definition~5]{JS} call a Hamiltonian diffeomorphism of a closed connected symplectic manifold an \emph{Anosov--Katok pseudo-rotation} if it has only finitely many periodic points and is a $C^\infty$ limit of symplectic conjugates of elements of a Hamiltonian torus action. In \cite[Question~9]{JS}, they ask whether every such map is $C^0$-rigid.
	
Our construction on the cylinder $\A=\T\times[0,1]$ yields the disc when we collapse the circle $y=0$. When we collapse both boundary circles, each to a point, we obtain a negative answer on the sphere. This also answers the first part of \cite[Question~17]{FKICM} concerning topological mixing in the presence of an unstable elliptic fixed point. We call a fixed point \emph{irrational elliptic} if the eigenvalues of its derivative are $e^{\pm 2\pi i\theta}$ with $\theta$ irrational. We say that a fixed point $p$ of $G$ is \emph{Lyapunov unstable} if $p$ has a neighbourhood $U$ such that for every neighbourhood $V$ of $p$ there is an $n>0$ with $G^n(V)\not\subset U$.
	
	\begin{mainthm}\label{sphere}
		For every $\alpha$ satisfying \eqref{arith}, there is a
		mixing map $G\in\mathcal A_\alpha(S^2)$ with zero topological
		entropy. It is a Hamiltonian Anosov--Katok pseudo-rotation.
		Its only periodic points are two irrational elliptic fixed
		points, both Lyapunov unstable. For the spherical distance $d$ on $S^2$, we have
		\[
		\lim_{n\to\infty}\max_{z\in S^2}d(G^nz,z)
		=\operatorname{diam}(S^2,d).
		\]
	\end{mainthm}
	
	For a group norm $\nu$, we call $\varphi$ \emph{$\nu$-rigid} if $\liminf_{n\to\infty}\nu(\varphi^n)=0$. We note that every Hamiltonian Anosov--Katok pseudo-rotation is Hofer rigid \cite[Proposition~19]{JS}. Theorem~\ref{sphere} shows that this rigidity is compatible with strong mixing.
	
	Let $\widehat R_t$ denote rotation of the unit sphere through
	$2\pi t$ about the vertical axis. Since the approximating angle
	is fixed, Joksimovi\'c and Seyfaddini \cite[Lemmas~15 and~16]{JS}
	prove that, for every $n\in\mathbb Z$,
	\[
	\|G^n\|_{\mathrm{Hofer}}
	=\|\widehat R_{n\alpha}\|_{\mathrm{Hofer}}
	=O(\ang{n\alpha}),
	\]
	where $\ang{t}$ denotes the distance to the nearest integer.
	Applying the equality to $m-n$ and using bi-invariance, we have that
	$G^n\mapsto\widehat R_{n\alpha}$ is an isometry of the two cyclic
	subgroups in Hofer's metric. In particular,
	$\|G^{q_j}\|_{\mathrm{Hofer}}=O(1/q_{j+1})$, even though the maximum
	displacement of $G^{q_j}$ tends to $\pi$.
	
	\Needspace{13\baselineskip}
	\bigskip
	\minorheading{The distribution of displacements.}
	
	With respect to normalized area $\omega$ on the unit sphere, we deduce from Theorem~\ref{sphere} that the displacement under $G^n$ converges in distribution to the spherical distance between two independent uniform points.
	\begin{cor} For $0<r<\pi$, we have 
		\[
		\lim_{n\to\infty}\omega\{z:d(G^nz,z)>r\}=\frac{1+\cos r}{2}.
		\]
	\end{cor}
	\begin{proof}
		Let $X=S^2$. We note that mixing implies
\[
(\mathrm{id},G^n)_*\omega \rightharpoonup \omega\otimes\omega\quad\text{as}\quad n\to \infty.
\]
		Indeed, we first test the convergence on functions of the form \(f(x)g(y)\), with \(f,g\in C(X)\). We then pass to all \(h\in C(X\times X)\), using the fact that the linear span of \(\{f(x)g(y): f,g\in C(X)\}\) is uniformly dense in \(C(X\times X)\).
		For each \(x\in X\), we have
		\[
		\omega\{y\in X: d(x,y)=r\}=0
		\quad\text{and}\quad
		\omega\{y\in X: d(x,y)\le r\}=\frac{1-\cos r}{2}.
		\]
		Hence we obtain
		\[
		(\omega\otimes\omega)\bigl(\{(x,y):d(x,y)>r\}\bigr)
		=1-\frac{1-\cos r}{2}
		=\frac{1+\cos r}{2},
		\]
		and we note that \(\{(x,y):d(x,y)>r\}\) is a continuity set for
		\(\omega\otimes\omega\), since its boundary
		\(\{(x,y):d(x,y)=r\}\) has \((\omega\otimes\omega)\)-measure zero.
	\end{proof}
	
	By integrating in $r$ and using dominated convergence, we obtain
	$$\int_{S^2}d(G^nz,z)\,d\omega(z)\to\pi/2\quad \text{as}\quad n\to \infty.$$
We take $r=\pi/2$ in the distribution formula and restrict to $n=q_j$. Doing so, we obtain
\[
\boxed{\begin{aligned}
\|G^{q_j}\|_{\mathrm{Hofer}}\longrightarrow 0 \quad\text{and}\quad
\omega\{z:d(G^{q_j}z,z)>\pi/2\}\longrightarrow \tfrac12 \quad\text{as}\quad j\to \infty.
\end{aligned}}
\]
	
	\bigskip
	By combining Theorem~\ref{sphere} with a theorem of Alizadeh and Shelukhin, we obtain the following characterization. We write $\gamma$ for the spectral norm \cite[\S2.2]{JS}.
	
	\begin{theorem}
		Let $(M,\sigma)$ be a closed connected symplectic
		surface. Then $(M,\sigma)$ admits a strongly mixing,
		Hofer-rigid Hamiltonian diffeomorphism if and only if
		$M$ is diffeomorphic to $S^2$.
		The same holds with $\gamma$-rigidity in place
		of Hofer rigidity.
	\end{theorem}
	
	\begin{proof}
		First, suppose that $M$ is diffeomorphic to $S^2$.
		Let $G$ be the map in Theorem~\ref{sphere} and put
		$c:=\int_M\sigma$.
		Since $\int_{S^2}\omega=1$, by Moser's theorem
		\cite{Moser}, there is a diffeomorphism
		$h:S^2\to M$ such that
		\(
		h^*\sigma=c\omega.
		\)
		Thus, $h_*\omega=\sigma/c$ and
		$\varphi:=hGh^{-1}$ is Hamiltonian and
		strongly mixing with respect to $\sigma/c$.
		
		By the definition of the Hofer norm and
		the above estimate for $G^{q_j}$, we have
		\[
		\gamma(\varphi^{q_j})
		\le\|\varphi^{q_j}\|_{\mathrm{Hofer},\sigma}
		=c\|G^{q_j}\|_{\mathrm{Hofer},\omega}
		\longrightarrow0 \quad\text{as}\quad j\to\infty.
		\]
		
		Conversely, if $M$ has positive genus, by the result of
		Alizadeh and Shelukhin \cite[Theorem~A]{AS},
		for every Hamiltonian diffeomorphism
		$\varphi\ne\id$, we have
		\[
		\inf_{k\ge1}\|\varphi^k\|_{\mathrm{Hofer}}
		\ge\inf_{k\ge1}\gamma(\varphi^k)>0.
		\]
		Since the identity map is not mixing,
		this completes the proof.
	\end{proof}
	
\smallskip
\minorheading{Mixing on tori.}

Let $n \in \mathbb{Z}$ with $n\ge2$ and $\mu_n$ be
the Haar probability measure on $\T^n$.
For $\alpha\in\T$, we define
\[
S_\alpha(x):=x+\alpha e_1,\qquad x\in\T^n,
\]
where $e_1=(1,0,\ldots,0)$.

Fayad and Katok \cite[Problem~6.1]{FaKa} asked
whether there exist a sequence of angles $(\alpha_i)$
and a sequence of smooth volume-preserving
diffeomorphisms $h_i$ of $\T^n$, each homotopic
to the identity, such that
\[
h_iS_{\alpha_i}h_i^{-1}\longrightarrow T
\qquad\text{in}\quad C^\infty(\T^n),
\]
and $T$ is mixing with respect to $\mu_n$.

We give an affirmative answer to this question
for every $n\ge2$. In fact, for every $\alpha$
satisfying \eqref{arith}, we can take
$\alpha_i=\alpha$ for all $i$.
Let $T:\T^n\to\T^n$ be homotopic to the identity
and let $\widetilde T$ be a lift of $T$.
We define the rotation set of $\widetilde T$ by
\[
\rho(\widetilde T):=
\left\{v\in\mathbb R^n:
\exists\,(z_j)\subset\mathbb R^n,\ 
(N_j)\subset\mathbb N,\quad N_j\to\infty,\quad
\frac{\widetilde T^{N_j}z_j-z_j}{N_j}\to v
\right\}.
\]
For $x\in\T^n$, we write $\widetilde x$ for
any lift of $x$ in $\mathbb R^n$ and
$\operatorname{pr}_1$ for the projection onto
the first coordinate.
	
	\begin{mainthm}\label{torus}
		Let $\alpha$ satisfy \eqref{arith}. For every $n\ge2$ there is a smooth
		diffeomorphism $T$ of $\T^n$ that is strongly mixing with respect
		to Haar measure and has zero topological entropy. It is a $C^\infty$
		limit of conjugates of $S_\alpha$ by volume-preserving diffeomorphisms
		homotopic to the identity. Moreover, there is a lift $\widetilde T$ of $T$
		such that
		\(
		\rho(\widetilde T)=\{\alpha e_1\}.
		\) For every $R>0$,
		\[
		\lim_{N\to\infty}\sup_{a\in\mathbb R}
		\mu_n\!\left\{x\in\T^n:
		\left|\operatorname{pr}_1(\widetilde T^N\widetilde x-\widetilde x)
		-N\alpha-a\right|\le R\right\}=0.
		\]
	\end{mainthm}
	
	In the last assertion, the centre $a$ of the
	interval $[a-R,a+R]$ may depend on $N$.

\smallskip
\minorheading{A fixed-angle extension principle.}

For $n\ge2$, we define
\[
\widetilde{\mathcal A}_{n,\alpha}:=
\overline{\left\{
	hS_\alpha h^{-1}:
	h\in\operatorname{Diff}_{\mu_n}^\infty(\T^n),
	\quad h\simeq\id
	\right\}}^{C^\infty}.
\]
Let $\operatorname{Mix}(\T^n)$ be the set of
smooth diffeomorphisms of $\T^n$ which are
mixing with respect to $\mu_n$.
In Section~\ref{sec:torusext}, we will prove
that for every irrational number $\alpha$
and every integer $d\ge2$, we have
\[
\boxed{
	\widetilde{\mathcal A}_{d,\alpha}
	\cap\operatorname{Mix}(\T^d)\ne\varnothing
	\quad\Longrightarrow\quad
	\widetilde{\mathcal A}_{n,\alpha}
	\cap\operatorname{Mix}(\T^n)\ne\varnothing
	\quad\text{for every }n\ge d.
}
\]

More precisely, we explain how to construct a mixing map
on $\T^n$ from a mixing map on $\T^d$
without changing the rotation angle $\alpha$.

Let
\(
T\in\widetilde{\mathcal A}_{d,\alpha}
\cap\operatorname{Mix}(\T^d).
\)
There is a unique lift $\widetilde T$ of $T$
such that
\(
\int_{\T^d}
(\widetilde T\widetilde x-\widetilde x)
\,d\mu_d(x)=\alpha e_1.
\)
Define
\(
\phi(x):=\operatorname{pr}_1
(\widetilde T\widetilde x-\widetilde x)-\alpha.
\)
Fix an integer $n>d$ and let $m:=n-d$.
For $\beta\in\mathbb R^m$, we define
\[
G_\beta(x,z):=(Tx,z+\beta\phi(x))
\quad\text{and}\quad (x,z)\in\T^d\times\T^m.
\]
Then for every $\beta\in\mathbb R^m$, we have
\[
G_\beta\in\widetilde{\mathcal A}_{n,\alpha}
\quad\text{and}\quad
h_{\rm top}(G_\beta)=h_{\rm top}(T).
\]
Moreover, $G_\beta$ is mixing with respect to
$\mu_n$ for Lebesgue almost every
$\beta\in\mathbb R^m$.

For the natural lift $\widetilde G_\beta$, we have
\[
\rho(\widetilde G_\beta)
=\{(v,\beta(v_1-\alpha)):v\in\rho(\widetilde T)\}.
\]
In particular, if $\rho(\widetilde T)=\{\alpha e_1\}$,
then we have $\rho(\widetilde G_\beta)=\{\alpha e_1\}$.

For the base map $T$, we will use
Lemma~\ref{lem:torusexception} and Schmidt's
dispersion criterion to prove the estimate
for moving intervals in
Corollary~\ref{cor:torusescape}.
Then we will apply this corollary and the fixed-angle
extension principle to the map on $\T^2$
constructed in Section~\ref{sec:torusbase}.
This proves Theorem~\ref{torus}.
	
\bigskip
\minorheading{Mixing in the smooth and real analytic cases.}

In 1927, Birkhoff \cite[p.~227]{Birk27} asked
whether every irrational
elliptic fixed point of a real analytic
area-preserving surface diffeomorphism is
Lyapunov stable.
In 1941, Birkhoff \cite{Birk41} conjectured that
every real analytic orientation- and area-preserving
diffeomorphism of $S^2$ with exactly two fixed
points and no other periodic points is topologically
conjugate to an irrational rotation
\cite[Problem~14, p.~5764]{BG}.

At the 1998 ICM, Herman \cite[Question~3.1]{Herman98}
asked whether the closed annulus or the sphere
admits a real analytic area-preserving diffeomorphism
homotopic to the identity with a dense orbit
and only finitely many periodic orbits.

Berger \cite[Corollary~B]{BergerAnn} gave an
affirmative answer to Herman's question on the
annulus by constructing an ergodic example without
periodic points. On the sphere, he constructed
a real analytic pseudo-rotation which is ergodic
on an invariant subcylinder. This disproves
Birkhoff's conjecture.

Later, Berger \cite[Theorems~A--D]{Berger}
introduced a principle for analytic realization
by approximation by conjugation (AbC).
He used this principle to construct transitive
real analytic pseudo-rotations of the sphere
and the disc. His example on the sphere has
two unstable elliptic fixed points. Thus, he
also answered Herman's question on the sphere
and Birkhoff's stability question.

Using Berger's principle, Delaporte
\cite[Theorem~A]{Delaporte} constructed real
analytic pseudo-rotations which are ergodic
with respect to area on the whole disc and
on the whole sphere.\vspace{2mm}

Can a real analytic pseudo-rotation of the
closed disc or the sphere be topologically mixing?\vspace{2mm}

Franks and Handel \cite[Theorems~1.2 and~1.4]{FH}
studied smooth orientation- and area-preserving
diffeomorphisms of $S^2$ of infinite order with
zero topological entropy and at least three
periodic points. They obtained a decomposition
of a dense subset of the complement of the fixed
points into invariant open annuli. On each
annulus, the rotation number is continuous. Le Calvez and Tal \cite[Theorem~M]{LCT18}
extended the annular decomposition to nonwandering
orientation-preserving homeomorphisms of $S^2$
with zero topological entropy.
They also proved that an orientation-preserving
homeomorphism of $S^2$ without a topological
horseshoe is an irrational pseudo-rotation if
some transitive set contains two distinct
periodic orbits \cite[Corollary~J]{LCT22}.

Combining the structure theorem of Franks and
Handel with their local rigidity theorem for
real analytic pseudo-rotations, Avila, Fayad,
Le Calvez, Xu and Zhang \cite[Theorem~C]{AFLXZ}
proved that every topologically mixing real
analytic area-preserving diffeomorphism of the
closed disc or the sphere has positive
topological entropy.

Since every smooth pseudo-rotation of either
surface has zero topological entropy, this gives
a negative answer to the above question.

Together with Theorems~\ref{main} and~\ref{sphere},
this gives the following conclusions for
area-preserving diffeomorphisms of the closed
disc and the sphere.
\[
\boxed{\begin{aligned}
		C^\omega &\quad
		\text{Zero topological entropy rules out topological mixing.}\\
		C^\infty &\quad
		\text{Zero topological entropy allows strong mixing with respect to area.}
\end{aligned}}
\]

\bigskip
\minorheading{Mixing and Berger's AbC schemes.}

In Theorem~\ref{jets}, we obtain a mixing map
by approximation by conjugation.
Now, we explain why we cannot directly use
Berger's AbC principle to obtain a real analytic
mixing map.

In our construction, for a fixed irrational
rotation $R_\alpha$, we only need to find
\emph{one} sequence $(H_i)$ such that
\[
H_iR_\alpha H_i^{-1}\longrightarrow F
\qquad\text{in}\quad C^\infty,
\]
and $F$ is mixing with respect to area.

However, by Berger's definition
\cite[Definitions~2.1 and~2.2]{Berger},
an AbC scheme realizes a property only if
the limit of \emph{every} sequence allowed
by the scheme has this property.

Let $0\le r\le\infty$ and consider any $C^r$
AbC scheme on the closed disc, the closed
annulus or the sphere.
In Section~\ref{angles}, we will show that
we can choose each rational angle sufficiently
close to the previous one so that the limit
map $f$ satisfies
\[
f^{d_j}\longrightarrow\id
\qquad\text{in}\quad C^0
\]
for some sequence of integers $d_j\to\infty$.

Thus, $f$ is $C^0$-rigid and cannot be
topologically mixing. Hence, there is no such AbC
scheme that realizes even topological mixing
in Berger's sense.
	
\subsection{Main ideas of the proof}\label{intro:method}
In this subsection, we explain the main ideas
of the proof of Theorems~\ref{main} and~\ref{jets}.

Fix $\alpha$ satisfying \eqref{arith}. First, we work on
the cylinder $\A=\T\times[0,1]$ with $\mu=dx\,dy$. Let
\[
R(x,y):=(x+\alpha,y)\quad\text{and}\quad
\Phi(x,y):=\sqrt y\,e^{2\pi ix}.
\]
We will choose smooth area-preserving diffeomorphisms $H_i$ of $\A$
such that $F_i:=H_iRH_i^{-1}$ converges smoothly to a mixing
map $F$. Then we pass to the disc by $\Phi$ (Section~\ref{diff}).

\smallskip
\minorheading{The main difficulty.}

Fayad and Saprykina
\cite[Proposition~3.9, Lemmas~5.6 and~5.7]{FS}
use equidistribution along a sequence of times to prove
weak mixing. For mixing, we need to show
\[
\corr(n):=\int_\A f\,(g\circ F^n)\,d\mu\longrightarrow0
\quad\text{as}\quad n\to\infty
\]
for all real $f,g\in L^2(\mu)$ of mean zero.
By density, we may assume that $f$ and $g$ are $1/2$-H\"older.
Since $H_i$ is area-preserving,
\[
\corr_i(n):=\int_\A f\,(g\circ F_i^n)\,d\mu
=\int_\A f(H_i(x,y))\,g(H_i(x+n\alpha,y))\,dx\,dy.
\]
For fixed $n$, $\corr_i(n)\to\corr(n)$ as $i\to\infty$.
For fixed $i$, however, $F_i^{q_j}\to\id$ as $j\to\infty$.

If we take $f(x,y)=g(x,y)=y-1/2$ and write $H_i=(X_i,Y_i)$,
since $\ang{q_j\alpha}<1/q_{j+1}$, we have
\[
\frac16-2\corr_i(q_j)
=\int_\A |Y_i(x+q_j\alpha,y)-Y_i(x,y)|^2\,d\mu
\le\frac{\|\partial_xY_i\|_\infty^2}{q_{j+1}^2}.
\]
Thus, $\corr_i(q_j)\to1/12$ for fixed $i$.
To make $\corr_i(q_j)$ small, we need
$\|\partial_xY_i\|_\infty\ge c q_{j+1}$.
How can we make $H_i$ vary so rapidly and still keep
$F_i$ close to $F_{i-1}$?

\smallskip
\minorheading{From angles to heights.}

We first construct a function to change
the angle according to the height.
Then we make copies of this function on
short intervals (Lemma~\ref{copy}).
A quarter turn as in \cite[Lemma~5.3]{FS}
gives a map of the form
$(x,y)\mapsto(x,y+b_i^*(x))$
on part of a rectangle.
Since $b_i^*$ varies rapidly, a very small
difference in angle can give a much larger
difference in height (Section~\ref{manufacture}).

\smallskip
\minorheading{Random walks in height.}

We combine these changes in height with small random
changes in angle. Under the conditions of Lemma~\ref{paths},
we can approximate the two heights by two random walks.
Given the common initial height $y$, the two
random walks are independent. This also holds
when we apply the same random maps to both points.
This allows us to average in $y$ (Lemma~\ref{walk}).
We use random changes of angle on thin horizontal bands
to average in $x$ (Section~\ref{angular}).
In Section~\ref{contraction}, we combine the two estimates
to show that the vertical averages tend to zero in $L^1(\T)$.

\smallskip
\minorheading{Smooth convergence.}

We first choose pairwise disjoint vertical
strips in $\A$ and call them \emph{columns}.
On each column, we will define a map as a product
of several maps. We use $R$ to identify each column
with the next one. From one column to the next, we add
or remove at most one factor on the left.
Thus, when we compare $F_i$ with $F_{i-1}$,
the common factors cancel before we differentiate
(see \eqref{comparefactor}).
We estimate the effect of the quarter turns
separately in Section~\ref{comparison}.
We use this idea to prove smooth convergence
and to bound the derivatives of $F^n$
(Sections~\ref{assembly} and~\ref{directentropy}).

\smallskip
\minorheading{Decay of correlations.}

Ornstein \cite[\S3, Theorem~3.1]{Ornstein} used random
spacers to obtain mixing. Banerjee, Kunde and Wei
\cite[\S5.1.1, Lemma~5.3]{BKW} used large deviations
in the Anosov--Katok method. In our construction, we also use randomness
to estimate the correlations at all
sufficiently large times.

At step $i$, we take blocks of $U_i$
consecutive columns, where $U_i\to\infty$
as $i\to\infty$. We choose the positions
of these blocks at random as in
Section~\ref{segments}. Within each block, we use the same product
except near the ends. When columns $l$ and $l+n$ use
this product in the same block, a change of variables
removes it from the correlation integral.
For most other pairs, the two random walks allow us to
average the two heights independently.

For $0<n<U_i$, after a shift of $n$ columns, exactly $U_i-n$ positions in a block remain in it. Thus, after
averaging, the coefficient of $\corr_{i-1}(n)$ in
\eqref{rec} is $\max\{1-n/U_i,0\}$.
It vanishes for $U_i\le n<U_{i+1}$.

Fix such an $n$. With the parameters in Proposition~\ref{finite},
we can apply \eqref{rec} at this same time $n$ at every step $j\ge i$.
At step $j$, the integral over the horizontal band is
bounded in absolute value by $A_{f,g}/j$.
Thus, $|\corr_i(n)|\le A_{f,g}/i$ after increasing
$A_{f,g}$ if necessary.
For $j>i$, since the two coefficients in \eqref{rec}
are nonnegative and add up to one, we have
\[
|\corr_j(n)|
\le \max\{|\corr_{j-1}(n)|,A_{f,g}/j\}
+\frac{A_{f,g}}{j^2}.
\]
Since $\sum_{j\ge i}j^{-2}=O(1/i)$, induction gives the
following estimate for all large $i$ (Section~\ref{timeinterval}).
\[
\sup_{j\ge i}\ \sup_{U_i\le n<U_{i+1}}|\corr_j(n)|
\le\frac{C_{f,g}}{i}.
\]
Letting $j\to\infty$, we get the same bound for $\corr(n)$.
Since these intervals cover all sufficiently large integers,
this proves mixing.

We will also estimate how fast the correlations
of Lipschitz functions on $\D$ converge to zero
(Theorem~\ref{sharp}).
	
\subsection{Necessary conditions for mixing}\label{arithmetic-intro}

In Theorem~\ref{main}, we give a sufficient condition
on the rotation number for the existence of a smooth
mixing pseudo-rotation of $\D$.
Now, we consider any smooth mixing pseudo-rotation $F$
of $\D$. We will first study its rotation number $\alpha$
and then give a lower bound for the derivatives of $F^n$.

\bigskip
\minorheading{Necessary conditions on the rotation number.}

Recall that an irrational number $\alpha$ is
\emph{Liouville} if for every integer $m\ge1$ there
are integers $p,q$ with $q\ge2$ such that
\(
|\alpha-p/q|<q^{-m}.
\)
Otherwise, $\alpha$ is \emph{Diophantine}. In this case,
there are $c,\nu>0$ such that
\(
|\alpha-p/q|\ge c q^{-\nu}
\)
for all integers $p,q$ with $q\ge1$.

First, we show that $\alpha$ is Liouville.
Since $F$ fixes $0$ and preserves area, any simple
closed curve surrounding $0$ and its image enclose
the same area. Thus, $F$ has the
intersection property on the punctured disc.%
\footnote{If an essential continuous loop were disjoint from
	its image, we could choose a nearby polygonal loop in the
	interior with the same property and only transverse double
	points. Splitting it at the crossings gives at least one
	simple essential loop, since the winding numbers add.}
If $\alpha$ were Diophantine, the one-sided version
of Herman's last geometric theorem
\cite[Theorem~3 and Remark~3, pp.~197--198]{FK}
would give invariant circles arbitrarily close to
$\partial\D$. Each of these circles bounds an
invariant disc $U$ with $0<\mu(U)<1$. Since $F$
is mixing, we would have
\[
\mu(U)=\mu(U\cap F^{-n}U)\longrightarrow\mu(U)^2,
\]
which leads to a contradiction.

Let $q_j$ be the denominators of the convergents
of $\alpha$ and put $\mathfrak b_j:=(\log q_{j+1})/q_j$.
We say that $\alpha$ is \emph{Brjuno} if
$\sum_j\mathfrak b_j<\infty$.
Avila, Fayad, Le Calvez, Xu and Zhang \cite{AFLXZ}
proved that every smooth pseudo-rotation with a
non-Brjuno rotation number is $C^\infty$-rigid.
Using their derivative estimate, we prove the
following theorem in Section~\ref{angles}.

\begin{theorem}\label{rigid}
	Let $F$ be a $C^\infty$ pseudo-rotation of rotation
	number $\alpha$. If no subsequence of $F^{q_j}$
	converges to the identity in $C^\infty$, then
	\begin{equation}\label{sorted}
		\#\{j:\mathfrak b_j\ge x\}=O\big(\log(1/x)\big)
		\quad\text{as}\quad x\downarrow0.
	\end{equation}
\end{theorem}

Since mixing excludes $C^0$-rigidity, the rotation
number of every smooth mixing pseudo-rotation
satisfies \eqref{sorted}. By Lemma~\ref{lem:rearranged},
\eqref{sorted} holds if and only if the terms
$\mathfrak b_j$, arranged in decreasing order,
decay at least exponentially.

Condition \eqref{sorted} is strictly stronger than
the Brjuno condition. In Section~\ref{angles}, we give
an example of a Liouville number which is Brjuno
but does not satisfy \eqref{sorted}. By Theorem~\ref{rigid},
every smooth pseudo-rotation with this rotation number
is $C^\infty$-rigid.

\bigskip
\minorheading{Rigidity of pseudo-rotations.}

Liu and the first two authors of the present paper \cite[Theorem~1]{LWY} constructed a $C^1$ pseudo-rotation without $C^0$-rigidity for every Brjuno rotation number. For non-Brjuno rotation
numbers, the first two authors \cite[Theorems~A and~B]{WYu} proved $C^0$-rigidity for $C^{1,\beta}$ pseudo-rotations, $0<\beta\le1$, and gave $C^1$ counterexamples when $\limsup_j\mathfrak b_j=0$.

In both constructions, the boundary map is a Denjoy map
with a wandering interval. A similar construction
uses an invariant circle in the interior of $\D$
\cite[Proposition~9.5]{WYu}. By Denjoy's theorem
\cite{Denjoy}, a $C^2$ pseudo-rotation cannot have
a wandering interval on the boundary.

The first two authors \cite[\S1.3, Question~(ii)]{WYu} asked
whether every $C^k$ pseudo-rotation with a Brjuno
rotation number is $C^0$-rigid for $k\ge2$.
Theorem~\ref{main} gives a negative answer.
Indeed, every $\alpha$ satisfying \eqref{arith}
is both Liouville and Brjuno (Section~\ref{angles}).
For each such $\alpha$, the smooth map $F$ in
Theorem~\ref{jets} equals $R_\alpha$ on $\partial\D$.
Since $F$ is mixing, it cannot be $C^0$-rigid.

\bigskip
\minorheading{A lower bound for the derivatives of $F^n$.}

In Section~\ref{intro:method}, we used the height
function to estimate a derivative of the
conjugacy $H_i$.
Now, we give a lower bound for
\(
\int_\D\|DF^n\|\,d\mu
\)
when $n$ is large and $\ang{n\alpha}$ is small.

We use the Euclidean operator norm for matrices.
For a unit vector $e=(a,b)$, define $e^\perp:=(-b,a)$.
We write $\partial_{e^\perp}$ for the derivative in
the direction $e^\perp$. Thus,
\[
\partial_{e^\perp}(e\cdot F^n)(z)
=e\cdot DF^n(z)e^\perp.
\]

\Needspace{12\baselineskip}
\begin{theorem}\label{necessary}
	Let $F$ be a smooth area-mixing pseudo-rotation of
	rotation number $\alpha$. Then $\alpha$ is Liouville
	and satisfies \eqref{sorted}. Along any sequence
	with $n\to\infty$ and $\ang{n\alpha}\to0$, we have
	\begin{equation}\label{stretch}
		\liminf \ang{n\alpha}\min_{|e|=1}
		\int_\D |\partial_{e^\perp}(e\cdot F^n)|\,d\mu\ \ge\ \frac1{2\pi}.
	\end{equation}
	For the denominators $q_j$, we have
	\begin{equation}\label{arithstretch}
		\liminf_{j\to\infty}\frac1{q_{j+1}}
		\int_\D\|DF^{q_j}\|\,d\mu\ \ge\ \frac1\pi .
	\end{equation}
\end{theorem}

In Section~\ref{angles}, we prove \eqref{stretch}
and then average over the directions $e$ to obtain
\eqref{arithstretch} for $n=q_j$.

Since $\mu(\D)=1$, it follows from \eqref{arithstretch}
that for some $c>0$ and all sufficiently large $j$,
\[
\|DF^{q_j}\|_\infty\ge c q_{j+1}\quad\text{and}\quad
\frac{\log\|DF^{q_j}\|_\infty}{\log q_j}
\ge r_j+\frac{\log c}{\log q_j}.
\]
Since $\alpha$ is Liouville, the sequence $(r_j)$
is unbounded. Thus, every smooth mixing pseudo-rotation
satisfies
\[
\limsup_{n\to\infty}
\frac{\log\|DF^n\|_\infty}{\log n}=\infty.
\]

Avila, Fayad, Le Calvez, Xu and Zhang
\cite[Question~4]{AFLXZ} asked whether $\|DF^n\|_\infty$
has a polynomial upper bound for every pseudo-rotation.
They also asked whether every smooth pseudo-rotation
with a Liouville rotation number is $C^0$-rigid
or even $C^\infty$-rigid.
The map $F$ in Theorem~\ref{main} gives a negative
answer to both questions. By Theorem~\ref{necessary},
its rotation number is Liouville and $\|DF^n\|_\infty$
has no polynomial upper bound. Moreover, mixing
excludes $C^0$-rigidity.
	
	\subsection{Further applications}
	
	Our results and techniques have some additional applications. For reasons of space, we list three of them here, and their proofs will appear elsewhere.
	
	\bigskip
	\minorheading{Analytic area-mixing pseudo-rotation on the torus.}
In dimension two, after we glue the boundary circles together as in the proof of Theorem~\ref{torus}, the resulting smooth pseudo-rotation has an invariant essential circle, and therefore the rotation vector of this pseudo-rotation is semi-irrational in the terminology of~\cite{WZ18}. Adapting the methods of
	Section~\ref{intro:method} directly to $\T^2$, we can also
	obtain real analytic area-mixing pseudo-rotations. We can construct examples with both semi-irrational
	and totally irrational rotation vectors (see ~\cite{WZ18} for the definition).
	
	\bigskip
	\minorheading{Symplectic balls.}
	On closed toric symplectic manifolds, Le Roux and Seyfaddini
	\cite[Theorem~1]{LRS} used approximation by conjugation to construct
	Hamiltonian pseudo-rotations whose only ergodic invariant probability
	measures are normalized symplectic volume and the point masses at
	the fixed points. A difficulty in extending our construction to higher-dimensional balls is 
	to redistribute the action variables while preserving the symplectic form, even near the loci where
	angle coordinates degenerate.
	
	On each standard closed symplectic ball $\overline B^{2d}$,
	$d\ge1$, and every $\alpha$ satisfying
\eqref{arith}, we construct a smooth symplectic
pseudo-rotation $F$ of the standard closed ball
$\overline B^{2d}\subset\mathbb C^d$ that is
strongly mixing with respect to symplectic volume.
It has zero topological entropy and the origin is
its only periodic point.
Moreover, $F$ agrees to all orders with the scalar
rotation $R_\alpha(z)=e^{2\pi i\alpha}z$ on
\[
\partial\overline B^{2d}
\cup
\bigl(\overline B^{2d}\cap\{z_1=0\}\bigr).
\]
We combine
	symplectic transfer between action variables, exact cancellation
	of preliminary shears under conjugation and joint randomization
	on complex projective space.
	
	\bigskip
	\minorheading{Reeb flows with two simple closed orbits.}
	On an irrational ellipsoid in $\mathbb R^4$ the Reeb flow has just
	two simple closed orbits and no dense orbit. A construction of
	Herman, reported in \cite[Remark~5.1]{HP}, gives a dense orbit
	while retaining just two simple closed orbits. Katok
	\cite[pp.~566--567]{Kat73} perturbed irreversible Finsler metrics
	on $S^2$ to obtain ergodic geodesic flows with exactly two prime
	closed geodesics. Albers, Geiges and Zehmisch \cite{AGZ} used
	contact cuts to realize
	the disc pseudo-rotations of Fayad and Katok as first return maps
	of dynamically convex Reeb flows on $S^3$.
	
	We construct two families of smooth strictly convex hypersurfaces
	in $\mathbb R^4$. In each pair, both Reeb flows have exactly two
	simple closed orbits with the same periods $T_1,T_2$, hence the
	same contact volume $T_1T_2$ \cite[Theorem~1.5(a)]{CHHL}.
	Both flows have zero topological entropy and are topologically
	mixing. With respect to contact volume, the first is strongly
	mixing and the second is ergodic but fails to be weakly mixing.
	We determine the point spectrum of both flows and show that a
	measurable circle factor accounts for all obstructions to mixing
	in the second.

	\subsection{Open problems}
	
	\minorheading{1. Rigidity in the analytic category.}
	A smooth pseudo-rotation can fail to be $C^0$-rigid by
	Theorem~\ref{main}. For a real analytic pseudo-rotation,
	Avila, Fayad, Le Calvez, Xu and Zhang \cite[Theorem~B]{AFLXZ}
	proved $C^\infty$-rigidity on a neighbourhood of the centre.
	Their exclusion of topological mixing does not settle the global
	rigidity question \cite[Question~3]{AFLXZ}, \cite[Question~13]{FKICM}.
	
	\smallskip
	\begin{question}Does every real analytic area-preserving pseudo-rotation $F$
		of the closed disc admit a sequence $n_k\to\infty$ for which
		$F^{n_k}\to\id$ uniformly on the entire disc?\end{question}
	
	\bigskip
	\minorheading{2. Which rotation numbers allow mixing?}
	Theorem~\ref{main} gives the sufficient condition \eqref{arith}.
	By Theorem~\ref{necessary} the angle must be Liouville and satisfy
	\eqref{sorted}. The Liouville and Brjuno conditions alone do not
	suffice.
	
	\smallskip
	\begin{question}Which irrational numbers occur as boundary rotation
		numbers of smooth area-mixing pseudo-rotations of the closed disc?
	\end{question}
	
	\bigskip
	For the reader's convenience, Table~\ref{questions} summarizes the questions addressed here and the scope of each answer.
	
	\medskip
	\minorheading{Organization of the paper.}
	Sections~\ref{parameters} and~\ref{manufacture} set the scales and
	construct the local shears. Section~\ref{ordinary} couples pairs of
	trajectories to random walks. In Sections~\ref{assembly} and~\ref{directentropy}
	we prove smooth convergence and bound the growth of derivatives.
	The correlation estimates in Section~\ref{averages} cover all
	sufficiently large times and complete the proofs of
	Theorems~\ref{main} and~\ref{jets}. Section~\ref{angles} proves
	Theorems~\ref{rigid} and~\ref{necessary} and determines the size of
	the set of angles satisfying \eqref{arith}. Section~\ref{closed}
	proves Theorem~\ref{sphere} on the sphere and Theorem~\ref{torus}
	on tori of all dimensions $n\ge2$.
	
	\medskip
	\minorheading{Notation.}
	For $x\in\mathbb R$ put $\ang{x}=\min_{m\in\mathbb Z}|x-m|$
	and $x_+=\max\{x,0\}$. We write $\operatorname{nint}(x)$ for a
	nearest integer to $x$.
	
	For positive sequences $X,Y$ we write $X\lesssim Y$ or
	$Y\gtrsim X$ if $X\le CY$ for some constant $C>0$, and
	$X\asymp Y$ if both inequalities $X\lesssim Y$ and $Y\lesssim X$
	hold. We write $X\sim Y$ if $X/Y\to1$, and $X\ll Y$ or
	$Y\gg X$ if $X/Y\to0$.
	
	We use the same notation for an area form and the positive measure it induces. 
	
	The constants in the derivative estimates may depend
	on the order of differentiation. Unless otherwise stated,
	all estimates are uniform in the random parameters.
	
	\medskip
	\noindent\textbf{AI disclosure.}\par
	We have studied rigidity and mixing for pseudo-rotations since 2015.
	In our work on topological mixing we developed the geometric ideas
	behind local replication and cancellation, drawing on earlier
	Anosov--Katok constructions, including that of Fayad and Saprykina
	\cite{FS}. We guided the investigation throughout, and ChatGPT 6.0 Astra
	assisted with technical details. In seeking to establish mixing with
	respect to area, we explored and tested many approaches in extended
	exchanges with ChatGPT 6.2 Astra. These exchanges led to the use of
	randomization in the construction, both to couple two trajectories and
	to derive a recurrence for correlations at every sufficiently large
	time. The resulting map is deterministic. ChatGPT 6.2 Astra also
	assisted with revising the manuscript.
	
	\section*{Acknowledgements}
	
The first author wishes to express his sincere thanks to Bassam Fayad for introducing him to the problems of rigidity and mixing in 2015, to Patrice Le Calvez for drawing his attention to the topological proof of rigidity in \cite{AFLXZ}, and to Zhiyuan Zhang, from whom he learned the Anosov--Katok method.
	
The second author is deeply grateful to Professors Zhihong Xia and Xijun Hu for their continued support and encouragement and for many valuable discussions. Their help with academic visits and exchanges, as well
as their generous financial support, has been invaluable to the second author's research.
	
The third author would like to thank Urs Frauenfelder for inviting him to visit the University of Augsburg and for his warm hospitality during the visit.

	\clearpage
	\begin{table}[!htbp]
		\caption{Questions addressed by the construction}\label{questions}
		\newcommand{\answerlink}[2]{\hyperref[#1]{\textcolor{black}{\textbf{#2}}}}
		\centering
		\small
		\setlength{\tabcolsep}{5pt}
		\renewcommand{\arraystretch}{1.13}
		\begin{tabular*}{\linewidth}{@{\extracolsep{\fill}}l c >{\raggedright\arraybackslash}p{.554\linewidth}@{}}
			\toprule
			\textbf{Source and question} & \textbf{Year} & \textbf{Answer and scope}\\
			\midrule
			Fayad--Katok \cite{FaKa}, P.~2.2 & 2004 &
			\answerlink{jets}{Yes.} The mixing map $F$ is a $C^\infty$ limit of conjugates of the fixed rotation $R_\alpha$ (Theorem~\ref{jets}).\\
			\addlinespace[3pt]
			Fayad--Katok, P.~3.1 & 2004 &
			\answerlink{main}{Yes.} Area mixing with both metric and topological entropy zero.\\
			\addlinespace[3pt]
			Fayad--Katok, P.~6.1 & 2004 &
			\answerlink{torus}{Yes for every $n\ge2$.} The angle is fixed and the volume-preserving conjugacies are homotopic to the identity (Theorem~\ref{torus}).\\
			\addlinespace[3pt]
			Bramham \cite{Bramham}, Q.~2 (p.~565) & 2015 &
			\answerlink{main}{No.} No subsequence of iterates converges uniformly to the identity.\\
			\midrule
			Fayad--Krikorian \cite{FKICM}, Q.~10 & 2018 &
			\answerlink{main}{No.} Zero metric entropy is compatible with area mixing on the disc.\\
			\addlinespace[3pt]
			Fayad--Krikorian, Q.~11 & 2018 &
			\answerlink{main}{No.} A smooth pseudo-rotation can mix area.\\
			\addlinespace[3pt]
			Fayad--Krikorian, Q.~13 & 2018 &
			\answerlink{main}{No} for $1\le k<\infty$ and $k=\infty$, as in AFLXZ, Q.~3. Our argument does not cover $k=\omega$.\\
			\addlinespace[3pt]
			Fayad--Krikorian, Q.~15 & 2018 &
			\answerlink{necessary}{No} to both the polynomial bound and the rigidity assertion, as in AFLXZ, Q.~4.\\
			\addlinespace[3pt]
			Fayad--Krikorian, Q.~17 & 2018 &
			\answerlink{sphere}{Yes} to the first part by Theorem~\ref{sphere}.
			We make no assertion about an orbit converging to the elliptic point.\\
			\midrule
			AFLXZ \cite{AFLXZ}, Q.~1 (p.~679) & 2020 &
			\answerlink{main}{Yes.} The same map mixes area and has zero metric and topological entropy.\\
			\addlinespace[3pt]
			AFLXZ, Q.~3 (p.~680) & 2020 &
			\answerlink{main}{No.} Our smooth example is not $C^0$-rigid.
			This also covers every finite $k\ge1$. We do not treat the analytic case.\\
			\addlinespace[3pt]
			AFLXZ, Q.~4 (p.~680) & 2020 &
			\answerlink{necessary}{No} to both.
			Derivative growth exceeds every polynomial along a subsequence.
			The Liouville example is not even $C^0$-rigid.\\
			\addlinespace[3pt]
			AFLXZ, Q.~6 (p.~681) & 2020 &
			\answerlink{main}{Yes.} The mixing pseudo-rotation is smooth, hence also a homeomorphism.\\
			\addlinespace[3pt]
			AFLXZ, Q.~8 (p.~682) & 2020 &
			\answerlink{rotation}{No.} The map is topologically mixing with a unique rotation number and zero topological entropy.\\
			\addlinespace[3pt]
			AFLXZ, Q.~9 (p.~682) & 2020 &
			\answerlink{main}{No} to both versions. The topologically mixing example preserves a measure of full support.\\
			\midrule
			Joksimovi\'c--Seyfaddini \cite{JS}, Q.~9 & 2024 &
			\answerlink{sphere}{No.} The Hamiltonian Anosov--Katok pseudo-rotation on $S^2$ is mixing and hence is not $C^0$-rigid.\\
			\bottomrule
		\end{tabular*}
		\par\vspace{.55em}
		\begin{minipage}{\linewidth}\footnotesize
			AFLXZ stands for Avila, Fayad, Le Calvez, Xu and Zhang.
			Years refer to the cited publications or preprints. Bramham and AFLXZ first posted their papers on
			arXiv on \href{https://arxiv.org/abs/1205.6243}{29 May 2012} and
			\href{https://arxiv.org/abs/1509.06906}{23 September 2015}, respectively.
			The questions overlap. For instance, Bramham's Question~1 restates Fayad--Katok's Problem~3.1.
		\end{minipage}
	\end{table}
	
	\clearpage

	\section{The first steps of the construction}\label{parameters}
	
	We begin the proof of Theorem~\ref{main}. Fix $\alpha$ satisfying
	\eqref{arith} and work on the cylinder $\A$. Recall that
	$R(x,y)=(x+\alpha,y)$ and $F_i=H_iRH_i^{-1}$.
	As we saw in the introduction, $H_i$ must be able to send
	points with nearly the same angle and the same height to
	points with very different heights. How can we do this and
	still make $F_i$ close to $F_{i-1}$?
	
	\subsection{How to compare two successive maps}\label{compare}
	Let $i_0$ be a sufficiently large integer. We choose
	$H_{i_0-1}$ as in Section~\ref{schedule}.
	For $i\ge i_0$, suppose that we have already
	constructed $H_{i-1}$, and hence $F_{i-1}$. We set
	\begin{equation}\label{order}
		C_i=H_{i-1}D_i,\qquad H_i=C_iK_iW_i,\qquad
		F_i=H_iRH_i^{-1}.
	\end{equation}
	where $D_i$, $K_i$, $W_i$ are area-preserving diffeomorphisms of $\A$. The map $D_i$ has the form $(x,y)\mapsto(x+\psi_i(y),y)$, and $K_i$ and
	$W_i$ will be constructed below.
	
	 We will use $D_i$ to average in the
	angle variable in Section~\ref{averages}. Since $D_iR=RD_i$,
	\[
	C_iRC_i^{-1}=H_{i-1}RH_{i-1}^{-1}=F_{i-1}.
	\]
	
	To construct $K_i$ and $W_i$, we first choose an
	open interval $I\subset\T$ and an integer $Q\ge2$
	such that the rectangles
	\[
	\mathcal Q_0=I\times[0,1],\qquad
	\mathcal Q_l=R^l\mathcal Q_0
	=(I+l\alpha)\times[0,1],\quad 1\le l<Q,
	\]
	are pairwise disjoint. We call these rectangles
	\emph{columns}. We number them in the order in which
	$R$ visits them. 
	
	Both $K_i$ and $W_i$ preserve each column and are
	the identity outside these columns. On each column,
	$K_i$ will be a product of maps and $W_i$ will make
	a quarter turn on a smaller rectangle. We will use
	this turn to convert a small difference in angle into
	a much larger difference in height, as explained in
	Section~\ref{quarter}.
	
	We compare $F_i$ with $F_{i-1}$ in two steps.
	Leave out $W_i$ and put
	\[
	\widehat F_i=C_iK_iRK_i^{-1}C_i^{-1}.
	\]
	First, we compare $\widehat F_i$ with $F_{i-1}$
	and then compare $F_i$ with $\widehat F_i$. Since
	\[
	F_iF_{i-1}^{-1}
	=(F_i\widehat F_i^{-1})
	(\widehat F_iF_{i-1}^{-1}),
	\]
	our goal is to make both
	$\widehat F_iF_{i-1}^{-1}$ and
	$F_i\widehat F_i^{-1}$ sufficiently close to
	the identity in each fixed $C^r$ norm.
	
	We first explain how the choice of $K_i$
	affects the difference between $\widehat F_i$
	and $F_{i-1}$.
	We will compare $F_i$ with $\widehat F_i$ and
	give the derivative estimates for both steps in
	Section~\ref{comparison}.
	
	Note that
	\[
	\widehat F_i F_{i-1}^{-1}
	=C_i(K_iRK_i^{-1}R^{-1})C_i^{-1}.
	\]
	
	For $1\le l<Q$, to compute $K_iRK_i^{-1}R^{-1}$ on $\mathcal Q_l$, we only need to know how to define $K_i$ on $\mathcal Q_{l-1}$ and $\mathcal Q_l$.
	
	The columns depend on $i$. We write $Q_i$ and $\mathcal Q_{i,l}$
	for $Q$ and $\mathcal Q_l$ when we need to indicate the step.
	For each $l$, choose a smooth area-preserving diffeomorphism $K_{i,l}$ of
	$\mathcal Q_0$ equal to the identity near its vertical edges.
	Define $K_i$ by
	\[
	K_i(R^lz)=R^lK_{i,l}z\qquad(z\in\mathcal Q_0),
	\]
	and take $K_i=\id$ outside the columns. So $K_i$ is smooth on $\A$. 
	
	Therefore, for $1\le l<Q$, to compute $K_iRK_i^{-1}R^{-1}$ on $\mathcal Q_l$, we only need compute the following equation for $z\in\mathcal Q_0$,
	\[
	\begin{aligned}
		(K_iRK_i^{-1}R^{-1})(R^lz)= K_iRK_i^{-1}(R^{l-1}z)= K_iR^l(K_{i,l-1}^{-1}z)= R^l(K_{i,l}K_{i,l-1}^{-1}z).
	\end{aligned}
	\]
	
	For $1\le l<Q$, put
	\[
	A_{i,l}:=K_{i,l}K_{i,l-1}^{-1}.
	\]
	Thus, on $C_i(\mathcal Q_l)$, we have
	\begin{equation}\label{comparefactor}
		\widehat F_iF_{i-1}^{-1}
		=(C_iR^l)A_{i,l}(C_iR^l)^{-1}.
	\end{equation}
	
	In Sections~\ref{manufacture} and~\ref{ordinary},
	we will construct the maps used in the products
	$K_{i,l}$. We will choose these products so that
	$A_{i,l}$ is either one of these maps, its inverse,
	or the identity.
	
	Thus, even if $K_{i,l}$ is a long product,
	we only need to estimate the right-hand side
	of \eqref{comparefactor} for one map at a time.
	We will explain how to choose the maps $K_{i,l}$
	in Sections~\ref{targets} and~\ref{segments}.

	\subsection{Choosing the number of columns and their width}\label{the number of columns and their width}
	At step $i$, denote the number of columns
	and  their common width by $Q_i$ and $e_i$ respectively. We want to choose
	$Q_i$ and $e_i$ such that the following two conditions
	are satisfied.
	
	First, we want the total area of the columns to
	tend to one as $i\to\infty$. This will be important
	in the proof of mixing in Section~\ref{averages}.
	
	Second, in order to make $F_i$ sufficiently close
	to $\widehat F_i$, we want $R$ to send the last
	column sufficiently close to the first one. In Section~\ref{comparison}, we will show that
	for every fixed integer $r\ge0$ and all
	sufficiently large $i$,
	\[
	\|F_i\widehat F_i^{-1}-\id\|_{C^r}
	\le Q_i^{C_r}\ang{Q_i\alpha},
	\]
	where $C_r>0$ is independent of $i$.
	For this reason, we want to choose $Q_i$ so that
	for every fixed integer $m\ge1$,
	\[
	Q_i^m\ang{Q_i\alpha}\longrightarrow0.
	\]

	Recall that by \eqref{arith},
	\[
	r_{j_k}=\frac{\log q_{j_k+1}}{\log q_{j_k}}
	\longrightarrow\infty.
	\]
	By the properties of continued fractions, for
	every fixed integer $m\ge1$, we have
	\[
	q_{j_k}^m\ang{q_{j_k}\alpha}
	<\frac{q_{j_k}^m}{q_{j_k+1}}
	=q_{j_k}^{m-r_{j_k}}\longrightarrow0.
	\]
	Therefore, once we choose $(Q_i)$ to be a subsequence
	of $(q_{j_k})$, the second condition is already satisfied.
	Then we will show how to choose $e_i$ so that the
	first condition is also satisfied.
	
	So, we may ask which subsequence of $(q_{j_k})$ should we choose.
	
	For the derivative estimates in
	Sections~\ref{assembly} and~\ref{directentropy},
	we need to control $\log Q_i/\log Q_{i-1}$. We choose $Q_i$ as follows.
	
	Fix $\Lambda>\max(3,2B)$, with $B$ as in
	\eqref{arith}. Set $u_i:=i+10$ and write $u=u_i$
	at step $i$. Put
	\[
	m_i:=\begin{cases}
		84&10\mid i,\\
		9&10\nmid i,
	\end{cases}
	\qquad
	T_i:=\prod_{h=1}^i u_h^{m_h\Lambda}.
	\]
	We define
	\[
	Q_i:=\min\{q_{j_k}:\log q_{j_k}\ge T_i\},
	\qquad t_i:=\log Q_i.
	\]
	
	With this choice of $Q_i$, we have the following
	estimates.
	
	\begin{lemma}\label{lem:denomgrowth}
		For all sufficiently large $i$, we have
		\begin{equation}\label{logden}
			u^{(m_i-1)\Lambda}
			\le \frac{\log Q_i}{\log Q_{i-1}}
			\le u^{(m_i+1)\Lambda}.
		\end{equation}
		Moreover, we have
		\[
		\log t_i\sim s_0 i\log i,
		\qquad s_0=\frac{33}{2}\Lambda.
		\]
	\end{lemma}
	
	\begin{proof}
		Note that
		\[
		\frac{T_i}{T_{i-1}}=u^{m_i\Lambda}.
		\]
		To prove \eqref{logden}, it suffices to show that for all sufficiently large $i$
		\[
		T_i\le t_i\le u^\Lambda T_i.
		\]

		Suppose that $Q_i=q_{j_k}$. By definition
		of $Q_i$, we have
		\[
		\log q_{j_{k-1}}<T_i\le \log q_{j_k}=t_i.
		\]
		By the first condition in \eqref{arith}, for all
		sufficiently large $k$, we have
		\[
		\log q_{j_{k+1}}
		\ge \log q_{j_k+1}
		=r_{j_k}\log q_{j_k}
		\ge 2\log q_{j_k}.
		\]
		Thus, for some constant $c>0$,
		\[
		c2^k\le\log q_{j_{k-1}}<T_i.
		\]
		Since $m_h\le84$, we have
		\[
		k=O(\log T_i)=O(i\log i).
		\]
		By the second condition in \eqref{arith},
		\[
		t_i=\log q_{j_k}
		\le Ck^B\log q_{j_{k-1}}
		\le Ck^B T_i
		\le u^\Lambda T_i.
		\]
		
		It follows that
		\[
		\frac{T_i}{u_{i-1}^\Lambda T_{i-1}}
		\le\frac{t_i}{t_{i-1}}
		\le\frac{u^\Lambda T_i}{T_{i-1}}.
		\]
		Since $u_{i-1}<u$, this proves \eqref{logden}.
		
		Moreover, by the definition of $m_h$, we have
		\[
		\begin{aligned}
			\log T_i
			&=9\Lambda\sum_{h=1}^i\log u_h
			+75\Lambda\sum_{h=1}^{\lfloor i/10\rfloor}
			\log u_{10h}=\left(9+\frac{75}{10}\right)\Lambda i\log i
			+O(i)=s_0 i\log i+O(i).
		\end{aligned}
		\]
		Hence
		\[
		\log t_i=\log T_i+O(\log u)
		\sim s_0 i\log i.
		\]
	\end{proof}

	We have chosen the number $Q_i$ of columns.
	We now choose their common width $e_i$.
	
	Recall that we want the columns to be pairwise
	disjoint and their total area to tend to one.
	We therefore want to take $e_i$ as large as
	possible while keeping the columns pairwise
	disjoint.
	
	Let $\theta_i\in\T$ be an angle to be chosen
	in Section~\ref{targets}. Put
	\[
	x_{i,l}=\theta_i+l\alpha,\qquad 0\le l<Q_i.
	\]
	We take $x_{i,l}$ to be the centre of the interval
	corresponding to column $l$.
	
	The smallest distance between two distinct
	centres is
	\[
	\min_{0\le l<l'<Q_i}\ang{x_{i,l'}-x_{i,l}}
	=\min_{1\le m<Q_i}\ang{m\alpha}.
	\]
	Suppose $Q_i=q_{j_k}$ and define
	\[
	Q_i^-=q_{j_k-1},\qquad P_i=q_{j_k+1}.
	\]
	By the best approximation property of continued
	fractions, we have
	\[
	\min_{1\le m<Q_i}\ang{m\alpha}
	=\ang{Q_i^-\alpha}.
	\]
	Therefore, we define
	\[
	e_i:=\ang{Q_i^-\alpha}, \qquad\text{and}\qquad \mathcal Q_{i,l}
	:=(x_{i,l}-e_i/2,x_{i,l}+e_i/2)\times[0,1],
	\quad 0\le l<Q_i.
	\]
	By construction, these columns are pairwise
	disjoint and their total area tends to one, that is, \(Q_i e_i\longrightarrow1.\) as $i\to\infty$. In particular, $e_i\sim1/Q_i$.
	
	Moreover, $R$ sends the last column to a translate
	of the first column by $Q_i\alpha$ modulo one.
	And we have
	\begin{equation}\label{Pdenom}
		\ang{Q_i\alpha}<\frac1{P_i},
		\qquad
		\frac{\log P_i}{t_i}=r_{j_k}\longrightarrow\infty.
	\end{equation}

	\subsection{The intervals $E_i$ and the maps $D_i$}
	\label{bands}
	We have chosen the number of columns and their
	common width. We now explain how we use different
	intervals of heights in each column.
	
	Recall that
	\[
	H_i=H_{i-1}D_iK_iW_i,
	\qquad D_i(x,y)=(x+\psi_i(y),y).
	\]
	
	In this subsection, we choose the interval $E_i\subset[0,1]$ of length $\lambda_i$ on which $D_i$ may change the angle
	and explain how to construct $D_i$.
	
	We first give a simple example to illustrate the idea why we need to change the angle. Take $f(x,y)=\cos(2\pi x)$. Then
	\[
	\int_\A f\,d\mu=0,
	\qquad
	\int_0^1 f(x,y)\,dy=\cos(2\pi x).
	\]
	If we change the angle by $y$, then
	\[
	\int_0^1 f(x+y,y)\,dy
	=\int_0^1\cos(2\pi(x+y))\,dy=0.
	\]
	In this example, although $f$ has mean zero on $\A$,
	its integral with respect to $y$ need not be zero
	for a fixed $x$. By replacing $x$ with $x+y$, we
	make this integral zero for every $x$.
	
	This is why we introduce the maps $D_i$.
	In the above example, we change the angle over
	the whole interval $[0,1]$ and make the integral
	zero in one step.
	
	In our construction, we only need the averages
	in $y$ that occur in the proof of mixing to tend
	to zero as $i\to\infty$. We can therefore use
	many steps to achieve this.
	
	In fact, as we will see in
	Section~\ref{contraction}, it suffices to let
	$D_i$ change the angle only on a short interval
	$E_i$. We choose the lengths $\lambda_i=|E_i|$
	such that
	\[
	\lambda_i\longrightarrow0,
	\qquad
	\sum_{i=i_0}^\infty\lambda_i=\infty.
	\]
	We will see why we need the first condition in
	Section~\ref{correlations} and the second in
	Section~\ref{contraction}.
	
	Fix a constant $\lambda>20$ and define
	\[
	\lambda_i:=
	\begin{cases}
		\lambda/i&10\mid i,\\
		0&10\nmid i.
	\end{cases}
	\]
	Clearly, both conditions are satisfied.
	
	Choose $i_0$ sufficiently large so that
	$\lambda_i<1/25$ for all $i\ge i_0$.
	We may increase $i_0$ later to satisfy the
	finitely many conditions on lengths and positions
	in our construction. Now, we define
	\[
	E_i:=
	\begin{cases}
		[0,\lambda_i]&\lambda_i>0,\\
		\varnothing&\lambda_i=0,
	\end{cases}
	\qquad
	\Ie_i:=[\lambda_i,1],
	\qquad
	L_i:=1-\lambda_i.
	\]
	For an interval $B\subset[0,1]$, we call
	$\T\times B$ the \emph{band} of heights in $B$.
	We also write $B$ for $\T\times B$ when there
	is no confusion.
	
	Now, we construct $D_i$.
	
	If $E_i=\varnothing$, we take $D_i=\id$.
	Otherwise, divide $E_i$ into $M=u_i^{40}$
	intervals $B_1,\ldots,B_M$ of equal length.
	
	Let $\zeta_1,\ldots,\zeta_M$ be independent
	random variables uniformly distributed on $[0,1]$.
	On each interval $B_j$, We would like to take
	\[
	D_i(x,y)=(x+\zeta_j,y),\qquad y\in B_j.
	\]
	However, this map may be discontinuous at the
	common endpoints of two consecutive intervals.
	To make $D_i$ smooth, we modify it near the
	endpoints of each $B_j$.
	
	For each $j$, take a smooth function
	$\chi_j:[0,1]\to[0,1]$ such that $\chi_j=0$
	outside $B_j$ and, for $y\in B_j$,
	\[
	\chi_j(y)=
	\begin{cases}
		0,& \operatorname{dist}(y,\partial B_j)
		\le \frac14 u^{-20}|B_j|,\\
		1,& \operatorname{dist}(y,\partial B_j)
		\ge u^{-20}|B_j|.
	\end{cases}
	\]
	We define
	\[
	\psi_i(y)=\sum_{j=1}^M\zeta_j\chi_j(y),
	\qquad
	D_i(x,y)=(x+\psi_i(y),y).
	\]
	Then $D_i$ is a smooth area-preserving
	diffeomorphism of $\A$. And we can construct all the $\chi_j$ by rescaling
	a same smooth cutoff, so for every integer $r\ge1$,
	\[
	\|\psi_i^{(r)}\|_\infty
	\le \max_{1\le j\le M}\|\chi_j^{(r)}\|_\infty
	\le C_r(u^{-20}|B_1|)^{-r}
	\le C_r u^{61r}.
	\]
	
	The reason why we choose $\zeta_j$ in this way is as follows. Fix $H_{i-1}$. For each fixed $x\in\T$, the
	random variable $x+\zeta_j$ is uniformly
	distributed on $\T$. Thus, for any continuous
	function $f$ on $\A$ and any $y\in B_j$ with
	$\chi_j(y)=1$, we have
	\[
	\begin{aligned}
		\mathbb E[f(H_{i-1}D_i(x,y))]
		=\mathbb E[f(H_{i-1}(x+\zeta_j,y))]=\int_\T f(H_{i-1}(t,y))\,dt.
	\end{aligned}
	\]
	The fact that the right-hand side is independent
	of $x$ will be important in the proof of
	\eqref{angle} in Section~\ref{angular}.

	\subsection{The time intervals and the groups of columns}
	\label{times}
	
	As explained in the introduction, we want to choose
	a strictly increasing sequence of positive integers
	$U_i$ tending to infinity and estimate $\corr_i(n)$
	for $U_i\le n<U_{i+1}$.
	
	We define
	\[
	U_i:=\lfloor P_{i-1}^{3/2}\rfloor,
	\]
	where $P_{i-1}$ is defined in
	Section~\ref{the number of columns and their width}. And we have the following properties.
	
	\begin{lemma}\label{lem:Ui}
		We have
		\begin{equation}\label{Uisize}
			U_i\ll Q_i\ll U_{i+1}.
		\end{equation}
		Moreover,
		\[
		U_i=Q_i^{o(1)},\qquad
		P_{i-1}\ll U_i\ll P_{i-1}^2.
		\]
	\end{lemma}
	
	\begin{proof}
		Since $U_i\sim P_{i-1}^{3/2}$, we have
		$P_{i-1}\ll U_i\ll P_{i-1}^2$.
		Also, since $Q_i<P_i$ and
		$U_{i+1}\sim P_i^{3/2}$, we have
		$Q_i\ll U_{i+1}$.
		
		To prove that $U_i\ll Q_i$, suppose that
		$Q_{i-1}=q_{j_k}$. Since $j_k+1\le j_{k+1}$,
		by the second condition in \eqref{arith}, we have
		\[
		\log P_{i-1}
		=\log q_{j_k+1}
		\le\log q_{j_{k+1}}
		\le Ck^B\log Q_{i-1}.
		\]
		By the proof of Lemma~\ref{lem:denomgrowth},
		we have $k=O(i\log i)$. Thus, by \eqref{logden},
		\[
		\frac{\log U_i}{\log Q_i}
		\le\frac{3\log P_{i-1}}{2\log Q_i}
		\le\frac{3Ck^B}{2}
		\frac{\log Q_{i-1}}{\log Q_i}
		\le\frac{3Ck^B}{2u^{8\Lambda}}
		\longrightarrow0.
		\]
		Hence $U_i=Q_i^{o(1)}$. In particular,
		$U_i\ll Q_i$.
	\end{proof}
	
	It follows that $(U_i)$ is strictly increasing
	for all sufficiently large $i$ and that the
	intervals $[U_i,U_{i+1})$ cover all sufficiently
	large integers. We will also use \eqref{Uisize}
	in Section~\ref{rate} to choose suitable return times.
	
	For an integer $l_0$ with $0\le l_0\le Q_i-U_i$,
	we call the union of the following $U_i$ columns
	\[
	\mathcal Q_{i,l_0},\quad
	\mathcal Q_{i,l_0+1},\quad\ldots,\quad
	\mathcal Q_{i,l_0+U_i-1}
	\]
	a \emph{block}. Since $U_i\ll Q_i$, we can choose
	a large number of pairwise disjoint blocks.
	
	We will use these blocks to construct $K_i$
	in Section~\ref{segments}. And we will explain in
	Section~\ref{correlations} why we take $U_i$ columns in each
	block to estimate $\corr_i(n)$ for
	$U_i\le n<U_{i+1}$.

	\section{From a change in angle to a change in height}\label{manufacture}
	
	We now return to the two points $(x,y)$ and $(x+n\alpha,y)$ in the correlation integral $\corr_i(n)$. 
	Recall that we want to choose $H_i$ such that even
	when the angles of these two points are very close,
	their images under $H_i$ can have very different heights.
	
	For this purpose, in this section we construct a
	smooth function $b_i^*$ and a map of the form
	\[
	\V_i(x,y)=(x,y+b_i^*(x))
	\]
	on part of a column. In Section~\ref{ordinary}, we will use $\V_{i}$
	to construct $K_{i+1}$ and hence $H_{i+1}$.

	To construct $\V_i$, we first use induction to construct a sequence of maps
	\[
	J_i(x,y)=(x+\Theta_i(y),y),\qquad i\ge i_0,
	\]
	where each $\Theta_i$ is a smooth
	function on $[0,1]$. We will specify the initial
	map $J_{i_0}$ in Section~\ref{grids}.
	
	Suppose that $J_i$ has already been constructed.
	At step $i$, we use $J_i$ to construct two maps
	of the following form,
	\begin{equation}\label{nextmaps}
		J_{i+1}(x,y)=(x+\Theta_{i+1}(y),y),\qquad
		J_i^\star(x,y)=(x+\Theta_i^\star(y),y),
	\end{equation}
	where $\Theta_{i+1}$ and $\Theta_i^\star$ are
	smooth functions on $[0,1]$. We use $J_{i+1}$ to continue the induction
	and $J_i^\star$ to construct $\V_i$.
	
	To obtain $\V_i$ from $J_i^\star$, we use the
	map $W_i$ introduced in Section~\ref{compare} and construct it
	in Section~\ref{quarter}. Moreover, in Section~\ref{turn},
	we show that
	\[
	J_i^\star W_i(z)=W_i\V_i(z)
	\]
	and specify the set of points $z$ for which
	this equality holds.

	\subsection{Choosing the lengths of the intervals}
	\label{cells}
	To construct $\Theta_{i+1}$ and $\Theta_i^\star$,
	we will choose many short intervals of heights. All these intervals lie in $[0.49,0.51]$, away from $E_i$.
	And for each of these two functions, we start with
	a smooth function on $[0,1]$ and rescale it
	to each of these intervals.
	
	\smallskip
	\minorheading{Copies and cells.}
	
	Let $\varphi:[0,1]\to\mathbb R$ be a function
	and let $I=(y_-,y_-+p)\subset[0,1]$, where $p>0$.
	We call the function
	\[
	\varphi_I(y):=\varphi\left(\frac{y-y_-}{p}\right),
	\qquad y\in I,
	\]
	a \emph{copy} of $\varphi$ on $I$.
	We call each such interval $I$ a \emph{cell}.
	
	On each cell $I$, we may take either $\varphi_I$
	or $-\varphi_I$. When we speak of a partition or a covering by
	cells, we include their endpoints. All the
	functions $\varphi$ used below are smooth and
	vanish near $0$ and $1$. Thus, each copy vanishes
	near both endpoints of its cell. 
	
	For each $i\ge i_0$, we will construct a smooth
	function $\Theta_i:[0,1]\to\mathbb R$ as follows.
	We choose a smooth function $\varphi_i$ on $[0,1]$
	and a finite collection of pairwise disjoint open
	subintervals of $[0.49,0.51]$ of the same length
	$p_i$.
	
	On each of these intervals, we take $\Theta_i$
	to be a copy of $\varphi_i$ or $-\varphi_i$.
	On the rest of $[0,1]$, we take $\Theta_i=0$. We call these intervals the cells of $\Theta_i$.
	
	\smallskip
	\minorheading{From one step to the next.}
	
	Suppose that we have already chosen the cells
	of $\Theta_i$, each of length $p_i$.
	In each cell of $\Theta_i$, we choose a smaller
	interval and divide it into a number of new cells
	with equal length $p_{i+1}$.
	And we will use these new cells to construct both
	$\Theta_{i+1}$ and $\Theta_i^\star$.
	
	For $i\ge i_0-1$, let $a_i$ be a nearest multiple of eight to $Q_{i-1}$, that is
	\[
	8\mid a_i,\qquad |a_i-Q_{i-1}|\le4.
	\]
	We will explain in Section~\ref{rep} why we
	choose such $a_i$.
	Put
	\[
	A_i:=a_i^{100},\qquad c_i:=2a_i.
	\]
	
	In each cell $(y_-,y_-+p_i)$, we take a subinterval
	\[
	\left(y_-+\frac{p_i}{4},
	y_-+\frac{p_i}{4}+v_i\right),
	\qquad v_i:=\frac{p_i}{A_i}.
	\]
	And we will divide each such subinterval into $4c_i^{k_i}$
	cells of equal length $p_{i+1}$ to construct
	both $\Theta_{i+1}$ and $\Theta_i^\star$, where $k_i\ge2$
	is an integer to be chosen below. Thus
	\[
	4c_i^{k_i}p_{i+1}=v_i=\frac{p_i}{A_i}.
	\]
	
	\smallskip
	\minorheading{How do we choose $k_i$?}
	
	For each $i\ge i_0$, put
	\[
	S_i:=\min\{q_h:q_h>2P_i^{3/2}\}.
	\]
	
	And we divide $[0.49,0.51]$ into $M_0$ cells
	of equal length, where $M_0$ is the least
	positive even integer such that
	\[
	p_{i_0}:=\frac{0.02}{M_0}
	\le S_{i_0}^{-3u_{i_0}}.
	\]
	
	Suppose that $p_i$ has already been chosen.
	We define
	\begin{equation}\label{mesh}
		\begin{aligned}
			k_i&:=\min\left\{k\in\mathbb Z:k\ge2,\quad
			\frac{p_i}{4A_ic_i^k}
			\le S_{i+1}^{-3u_{i+1}}\right\},\\
			p_{i+1}&:=\frac{p_i}{4A_ic_i^{k_i}}.
		\end{aligned}
	\end{equation}
	Thus, for every $i\ge i_0$, we have
	\[
	p_i\le S_i^{-3u_i}.
	\]
	
	We briefly explain why we make these choices.
	In Section~\ref{correlations}, we will use $S_i$
	to obtain the lower bound
	\[
	\ang{m\alpha}>\frac1{2S_i},
	\qquad 1\le m<U_i+U_{i+1},
	\]
	when we estimate the distance between the angles
	of two points in the same block.
	
	For the construction in Section~\ref{ordinary},
	we define
	\begin{equation}\label{changesizes}
		\delta_i:=S_i^{-u_i},\qquad d_i:=u_i^{-6}.
	\end{equation}
	In the proof of Lemma~\ref{paths}, we will need
	$p_i$ to be sufficiently small compared with
	$\delta_i S_i^{-2}$. And our choice of $p_i$ gives
	\[
	\frac{p_i}{\delta_i S_i^{-2}}
	\le S_i^{-2u_i+2}\longrightarrow0.
	\]

	\smallskip
	\minorheading{Estimates on $p_i$ and $k_i$.}
	
	Put
	\[
	b_i:=\frac{e_i}{A_i^3},\qquad
	h_i:=\frac{b_i}{A_i}.
	\]
	With the above choices of $S_i$, $p_i$ and $k_i$,
	we have the following estimates, which will be
	used in Section~\ref{assembly}.
	
	\begin{lemma}\label{lem:celllengths}
		For the choices in \eqref{mesh}, we have
		\begin{align}
			\log(1/p_i)&=3u\log S_i+O(1+\log c_{i-1})
			=O(u^{\Lambda+1}t_i),\label{meshlog}\\
			k_i&=O\left(u^{\Lambda+1}\frac{t_{i+1}}{t_{i-1}}\right)
			=O\left(u^{(m_i+m_{i+1}+3)\Lambda+1}\right).\label{depth}
		\end{align}
		In particular, for every fixed $C$, we have
		\[
		h_i^{-1}=Q_i^{1+o(1)},\qquad v_i A_i^C=o(1),\qquad
		4^{k_i}A_i^C=P_{i-1}^{o(1)}.
		\]
	\end{lemma}
	
	\begin{proof}
		Write $Q_i=q_{j_k}$. Since
		$r_{j_{k+1}}\to\infty$ and $P_i\le q_{j_{k+1}}$, for large $i$, we have
		\[
		q_{j_{k+2}}\ge q_{j_{k+1}+1}
		\ge q_{j_{k+1}}^2\ge P_i^2>2P_i^{3/2}.
		\]
		Thus $S_i\le q_{j_{k+2}}$. Applying the second condition
		in \eqref{arith} twice, we obtain
		\[
		\frac{\log S_i}{t_i}
		\le \frac{\log q_{j_{k+2}}}{\log q_{j_k}}
		\le C_0 k^B(k+1)^B\le u^\Lambda.
		\]
		The last inequality follows from $k=O(i\log i)$ in the proof
		of Lemma~\ref{lem:denomgrowth} and $\Lambda>2B$.
		By \eqref{logden}, $t_{i+1}\ge u_{i+1}^{8\Lambda}t_i$.
		Together with \eqref{Pdenom}, we have
		\begin{equation}\label{denoms}
			\frac{\log P_i}{t_i}\longrightarrow\infty,\qquad
			\log P_i<\log S_i\le u^\Lambda t_i=o(t_{i+1}).
		\end{equation}
		
		Since $a_i=Q_{i-1}+O(1)$, we have
		$\log c_i\sim t_{i-1}$ and $\log A_i=O(t_{i-1})$.
		Now, we prove by induction that
		\[
		p_i\le S_i^{-3u_i}<c_{i-1}p_i.
		\]
		For $i_0$ sufficiently large, the choice of $M_0$ implies
		\[
		0.02 S_{i_0}^{3u_{i_0}}\le M_0
		<0.02 S_{i_0}^{3u_{i_0}}+2
		<0.02 c_{i_0-1} S_{i_0}^{3u_{i_0}}.
		\]
		This proves the claim for $i=i_0$.
		
		Suppose that the inequalities hold at step $i$.
		By \eqref{denoms} and \eqref{logden},
		\[
		\begin{aligned}
			\log(4A_i c_i^2/p_i)
			<3u_i\log S_i+\log(4A_i c_i^2 c_{i-1})=O(u^{\Lambda+1}t_i)=o(t_{i+1}).
		\end{aligned}
		\]
		Since $\log S_{i+1}>t_{i+1}$, we have
		$p_i/(4A_ic_i^2)>S_{i+1}^{-3u_{i+1}}$
		for $i_0$ sufficiently large. Thus $k_i>2$.
		By the minimality of $k_i$ in \eqref{mesh},
		\[
		p_{i+1}\le S_{i+1}^{-3u_{i+1}}
		<\frac{p_i}{4A_i c_i^{k_i-1}}=c_i p_{i+1}.
		\]
		This completes the induction. Then, by taking logarithms, we have
		\[
		0\le\log(1/p_i)-3u_i\log S_i<\log c_{i-1}.
		\]
		Together with \eqref{denoms}, this proves \eqref{meshlog}.
		
		By \eqref{mesh} and \eqref{meshlog},
		\[
		k_i\log c_i
		=\log(1/p_{i+1})-\log(4A_i/p_i)
		\le \log(1/p_{i+1})=O(u^{\Lambda+1}t_{i+1}).
		\]
		Since $\log c_i\sim t_{i-1}$, this gives the first bound
		in \eqref{depth}. For the second, use \eqref{logden} twice to get
		\[
		\frac{t_{i+1}}{t_{i-1}}
		\le u_{i+1}^{(m_{i+1}+1)\Lambda}u_i^{(m_i+1)\Lambda}
		=O\left(u^{(m_i+m_{i+1}+2)\Lambda}\right).
		\]
		
		Finally, by \eqref{logden}, $\log A_i=O(t_{i-1})=o(t_i)$.
		Since $e_i\sim 1/Q_i$ and $S_i>Q_i$, we have
		\[
		h_i^{-1}=\frac{A_i^4}{e_i}=Q_i^{1+o(1)}\quad\text{and}\quad
		v_i A_i^C=p_i A_i^{C-1}\le Q_i^{-3u}A_i^{C-1}=o(1).
		\]
		By Lemma~\ref{lem:denomgrowth}, $t_{i-1}$ grows faster
		than any polynomial in $i$. Thus \eqref{depth} implies
		$k_i=o(t_{i-1})$. By \eqref{denoms} at step $i-1$, we have
		\[
		\log(4^{k_i}A_i^C)=k_i\log 4+C\log A_i
		=O(t_{i-1})=o(\log P_{i-1}).\qedhere
		\]
	\end{proof}

	\subsection{Two types of maps}\label{twomaps}
	
	In Section~\ref{cells}, we have chosen the cells
	for $\Theta_{i+1}$ and $\Theta_i^\star$.
	Then we want to use $J_i$ to construct the two maps in \eqref{nextmaps}.
	
	Fix $i\ge i_0$. In this subsection, we will first construct two types of smooth
	area-preserving diffeomorphisms of $\A$,
	\[
	V_p\quad\text{and}\quad \widetilde V_p:=J_i^{-1}V_pJ_i,
	\]
	where $p$ is a smooth function of one variable
	to be specified below. Although both maps depend on $i$, we omit this index for convenience since $i$ is fixed.
	
	Both maps will have support in $\mathcal Q_0$, as we will see in Section~\ref{rep}.
	And as in Section~\ref{compare}, we use $R^l$ to
	identify $\mathcal Q_0$ with $\mathcal Q_l$.
	
	In Sections~\ref{grids} and~\ref{turn}, we will
	use products of maps of the form $V_p$ or
	$\widetilde V_p$ to obtain $J_{i+1}$ and
	$J_i^\star$ on vertical strips in two different
	columns.

	Put $\eta_i:=u_i^{-10}$.
	We also omit the subscript $i$ on
	$a,A,c,h,v,\eta$. Write $J=J_i$ and $\Theta=\Theta_i$.

	\smallskip
	\minorheading{Construction of $V_p$ and $\widetilde V_p$}
	
	For now, let $p:\mathbb R\to\mathbb R$ be a smooth function
	with compact support in $(-5A,5A)$ satisfying \(\int_{\mathbb R}p(s)\,ds=0\). We will specify the choice of $p$ for each
	factor in Sections~\ref{fourcopies} and~\ref{rep}.
	Put
	\[
	G(s):=\int_{-\infty}^s p(t)\,dt.
	\]
	Choose a smooth function $\chi:[0,1]\to[0,1]$
	such that
	\[
	\chi=1\quad\text{on }[0.25,0.75]
	\quad\text{and}\quad
	\supp\chi\subset(0.2,0.8).
	\]
	
	We first construct $V_p$ on $\A$.
	Write $e=e_i$. On $\mathcal Q_0$, we use real
	representation for the angle and write
	\[
	\mathcal Q_0
	=(x_{i,0}-e/2,x_{i,0}+e/2)\times[0,1].
	\]
	Choose $x_0$ such that
	\[
	|x_0-x_{i,0}|\le e/4.
	\]
	We will use $x_0$ as the centre of the vertical
	strip
	\[
	(x_0-h,x_0+h)\times[0,1]
	\]
	on which we want to obtain $J_{i+1}$ or
	$J_i^\star$. We will specify the choice of $x_0$
	for each of these two maps in Section~\ref{segments}.
	
	Now, we define a Hamiltonian function
	$\mathcal F:\A\to\mathbb R$ by
	\[
	\mathcal F(x,y):=
	\begin{cases}
		-hvG(s)\chi(y),&(x,y)\in\mathcal Q_0,\\
		0,&(x,y)\notin\mathcal Q_0,
	\end{cases}
	\qquad s:=\frac{x-x_0}{h}.
	\]
	Then we define $V_p$ to be the time-one map of
	the Hamiltonian flow of $\mathcal F$ and
	\(\widetilde V_p:=J^{-1}V_pJ\), where \(J=J_i.\)
	We call $V_p$ a \emph{direct factor} and
	$\widetilde V_p$ a \emph{conjugated factor}.
	
	It is easy to see that both maps are smooth area-preserving diffeomorphisms of $\A$. Replacing $p$ by $-p$ changes $\mathcal F$
	to $-\mathcal F$. Hence
	\[
	V_p^{-1}=V_{-p}\quad\text{and}\quad
	\widetilde V_p^{-1}=\widetilde V_{-p}.
	\]

	For each cell $(y_-,y_-+p_i)$ of $\Theta_i$, put
	\[
	y_0:=y_-+\frac{p_i}{4}.
	\]
	To simplify the computations below, we use
	the coordinates
	\[
	s=\frac{x-x_0}{h}\quad\text{and}\quad
	w=\frac{y-y_0}{v}.
	\]
	Thus, the interval $(y_0,y_0+v)$ chosen in
	Section~\ref{cells} corresponds to $0<w<1$.
	
	After coordinate transformation, the Hamiltonian equations become
	\[
	\dot s=-vG(s)\chi'(y)\quad\text{and}\quad
	\dot w=p(s)\chi(y).
	\]
	If $y(t)\in[0.25,0.75]$ for all $0\le t\le1$,
	then $\chi(y(t))=1$ and $\chi'(y(t))=0$. Thus 
	\[
	\dot s=0\quad\text{and}\quad \dot w=p(s).
	\]
	It follows that
	\[
	V_p(s,w)=(s,w+p(s)).
	\]
	We will verify this condition whenever we use
	the above formula.

	Recall that our goal is to construct $J_{i+1}$
	and $J_i^\star$ in \eqref{nextmaps}.
	
	In the coordinates $(s,w)$, both maps have
	the form
	\[
	H_f(s,w):=(s+f(w),w)
	\quad\text{and}\quad
	f(w)=\frac{\Theta_{\rm new}(y_0+vw)}{h},
	\]
	where $\Theta_{\rm new}=\Theta_{i+1}$ or $\Theta_i^\star$,
	respectively.
	
	And we will construct maps of the form $H_f$
	on $|s|<1$ by taking products of $V_p$ and
	$\widetilde V_p$ with suitable choices of $p$ in Sections~\ref{fourcopies} and~\ref{rep}.

	\subsection{The choice of $\Theta_i$ and the intervals
		for the next step}\label{selection}
	
	Recall that our goal is to use the map $J_i$
	to construct the two maps $J_{i+1}$ and $J_i^\star$
	in \eqref{nextmaps}.
	
	In Section~\ref{cells}, we have chosen the cells
	for $\Theta_{i+1}$ and $\Theta_i^\star$.
	In Section~\ref{twomaps}, we have constructed
	two types of maps $V_p$ and $\widetilde V_p$.
	
	In this subsection, we will show the form
	of $\Theta_i$ that we assume at step $i$, and we will state Lemma~\ref{copy}, which is the main lemma of this section. It tells us how many copies of a given function we can
	obtain by taking products of $V_p$ and
	$\widetilde V_p$ and gives bounds on the
	derivatives of these products.
	We will prove this lemma in
	Sections~\ref{fourcopies}--\ref{jet}.
	
	Recall that in Section~\ref{cells}, we divided
	the interval $(y_0,y_0+v)$ in each cell of
	$\Theta_i$ into the new cells for $\Theta_{i+1}$
	and $\Theta_i^\star$.

	\smallskip
	\minorheading{The function $\Theta_i$}
	First, we specify the function $\varphi_i$ introduced
	in Section~\ref{cells}. We take $\varphi_i=b_i f_0$,
	where $f_0$ is defined as follows.
	
	We let
	\[
	g(t):=\min\{t,1-t\},\qquad t\in[0,1].
	\]
	We define $f_0$ by modifying $g$ near $0$, $1/2$
	and $1$.
	
	Let $\chi_0:\mathbb R\to[0,1]$ be a smooth function
	such that
	\[
	\chi_0(t)=
	\begin{cases}
		0,& |t|\le1/2,\\
		1,& |t|\ge1.
	\end{cases}
	\]
	For each $t_0\in\{0,1/2,1\}$ and $|t-t_0|\le\eta$,
	we put
	\[
	f_0(t):=g(t_0)+
	\chi_0\left(\frac{t-t_0}{\eta}\right)
	\bigl(g(t)-g(t_0)\bigr).
	\]
	On the rest of $[0,1]$, we put $f_0(t)=g(t)$.
	
	This construction shows that $f_0$ is smooth, nonnegative
	and vanishes near $0$ and $1$. Moreover, for every integer $r\ge1$,
	\[
	\|f_0-g\|_\infty\le\eta,\qquad
	\|f_0^{(r)}\|_\infty\le C_r\eta^{1-r}
	\]
	where $C_r$ is independent of $i$.
	
	Then, in each cell $(y_-,y_-+p_i)$ of $\Theta_i$,
	we have
	\[
	\Theta_i(y)=\rho b_i f_0(t),\qquad
	t:=\frac{y-y_-}{p_i},\qquad \rho\in\{-1,1\}.
	\]
	We call $t$ the \emph{fractional height} of $y$
	in this cell. The sign $\rho$ may vary from
	cell to cell.
	
	We assume that $\Theta_i$ has this form at
	step $i$. In Section~\ref{grids}, we will
	verify this assumption for $\Theta_{i_0}$ and
	show that it also holds for $\Theta_{i+1}$.
	
	In Section~\ref{fourcopies}, we will see that this choice of $\Theta_i$ allows us to use products of $V_p$ and $\widetilde V_p$ to
	obtain a map of the form
	\[
	H_f(s,w)=(s+f(w),w)
	\]
	on $|s|<1$. Now, we will see how the choice of $\Theta_i$ affects
	$\widetilde V_p$.
	
	\smallskip
	\minorheading{The map $\widetilde V_p$ in the coordinates $(s,w)$.}
	We first write $J_i$ in the coordinates $(s,w)$.
	Recall that
	\[
	y_0=y_-+\frac{p_i}{4},\qquad
	w=\frac{y-y_0}{v},\qquad p_i=Av.
	\]
	Thus
	\[
	t=\frac14+\frac{w}{A}.
	\]
	We now compute $\widetilde V_p=J_i^{-1}V_pJ_i$
	in the coordinates $(s,w)$.
	
	Put
	\[
	\mathcal J(y):=\frac{\Theta_i(y)}{h}
	=\rho A f_0(t).
	\]
	In the coordinates $(s,w)$, we have
	\[
	J_i(s,w)=(s+\mathcal J(y),w).
	\]
	
	For $|w|\le A/8$, we have
	\[
	\frac18\le t\le\frac38.
	\]
	Since $\eta<1/8$, by the definition of $f_0$,
	we have $f_0(t)=t$. Hence
	\[
	\mathcal J(y)=\rho A\left(\frac14+\frac wA\right)
	=\frac{\rho A}{4}+\rho w.
	\]
	
	Suppose that we can use the formula
	$V_p(s,w)=(s,w+p(s))$ in Section~\ref{twomaps}
	at $J_i(s,w)$. Put
	\[
	d:=p(s+\mathcal J(y)).
	\]
	Then
	\[
	\begin{aligned}
		\widetilde V_p(s,w)
		=J_i^{-1}V_pJ_i(s,w)=J_i^{-1}(s+\mathcal J(y),w+d)=(s+\mathcal J(y)-\mathcal J(y+vd),w+d).
	\end{aligned}
	\]
	In particular, if both $w$ and $w+d$ belong
	to $[-A/8,A/8]$, then
	\[
	\widetilde V_p(s,w)=(s-\rho d,w+d).
	\]
	Thus, $V_p$ changes only $w$, while
	$\widetilde V_p$ changes both $s$ and $w$
	when $d\ne0$.
	
	In Section~\ref{fourcopies}, we will choose
	the functions $p$ such that, in a product of 
	$V_p$ and $\widetilde V_p$, the changes in $w$
	cancel and the total change in $s$ depends
	only on the initial value of $w$.
	In this way, we obtain a map of the form \(H_f(s,w)=(s+f(w),w)\) on $|s|<1$.

	\smallskip
	\minorheading{The product we need.}
	
	The following lemma constructs
	$H_f$ on $|s|<1$ by taking products of $V_p$
	and $\widetilde V_p$. In each cell of $\Theta_i$,
	we have divided the interval $0<w<1$ into
	$4c^{k_i}$ new cells of equal length.
	On each new cell, we take $f$ to be a copy
	of a given function $f_*$ or $-f_*$.
	
	\begin{lemma}\label{copy}
		Let $k=k_i\ge2$ and fix $\rho\in\{-1,1\}$.
		In each cell of $\Theta_i$ with sign $\rho$,
		we call the interval $(y_0,y_0+v)$ a
		\emph{selected interval}.
		In the coordinates $(s,w)$, each selected
		interval corresponds to $0<w<1$.
		
		Let $f_*:\mathbb R\to\mathbb R$ be a smooth
		function with compact support in $(0,1)$
		such that
		\[
		\|f_*\|_\infty<\frac{\eta}{100},\qquad
		\|f_*\|_{C^r}\le A^{C_r}
		\]
		for every fixed integer $r\ge1$, where
		$C_r$ is independent of $i$.
		
		Then there exists a product
		\[
		U=P_m\cdots P_1,\qquad m=O(4^k),
		\]
		where each $P_j$ is of the form $V_p$ or
		$\widetilde V_p$, with the following properties.
		
		\begin{enumerate}[label=\textup{(\roman*)},nosep]
			\item For $|s|<1$, we have
			\[
			U(s,w)=H_f(s,w)=(s+f(w),w).
			\]
			We divide each selected interval into
			$4c^k$ subintervals of equal length.
			On each subinterval, $f$ is a copy of
			$f_*$ or $-f_*$. The sign depends only
			on the position of the subinterval,
			$c$ and $k$.
			Outside the selected intervals, $f=0$.
			
			\item For each selected interval, consider
			the rectangle
			\[
			|s|<1+\eta,\qquad 0<w<1.
			\]
			The support of $U$ is contained in the
			union of these rectangles. Moreover,
			for each $1\le j\le m$, we have
			\[
			\supp P_j\subset\{|s|\le50A\}.
			\]
			
			\item For $1\le j\le m$, let $P$ be either
			of the two products
			\[
			P_j\cdots P_1,\qquad
			P_{m-j+1}^{-1}\cdots P_m^{-1}.
			\]
			For every fixed integer $r\ge1$, in the
			coordinates $(s,w)$, we have
			\[
			\|D^rP\|_\infty+\|D^r(P^{-1})\|_\infty
			\le A^{C'_r(1+k)^2},
			\]
			where $C'_r$ is independent of $i$ and $j$.
		\end{enumerate}
	\end{lemma}
	
	We will prove the lemma in the next three subsections. In
	Section~\ref{grids} we apply it to the two maps described
	at the beginning of this section.

	\subsection{Constructing $H_f$ as a product of six maps}
	\label{fourcopies}
	
	We begin the proof of Lemma~\ref{copy}.
	Fix $\rho\in\{-1,1\}$.
	
	In this subsection, we will first define a function
	$f$ in each selected interval. Then we show how
	to construct $H_f$ on $|s|<1$ as a product of
	six maps of the form $V_p$ or $\widetilde V_p$.
	
	Let $k$ and $f_*$ be as in Lemma~\ref{copy}
	and put
	\[
	g:=c^{-k}f_*.
	\]
	
	We divide each selected interval into four
	subintervals of equal length.
	On the first and fourth subintervals, we take
	$f$ to be a copy of $g$. On the second and
	third subintervals, we take $f$ to be a copy
	of $-g$.
	
	More precisely, in the coordinates $(s,w)$,
	we define
	\[
	f(w)=g(4w)-g(4w-1)-g(4w-2)+g(4w-3).
	\]
	Outside the selected intervals, we take $f=0$.
	
	We now choose six maps $P_1,\ldots,P_6$ so that
	\[
	(P_6\cdots P_1)(s,w)=H_f(s,w)=(s+f(w),w)
	\qquad (|s|<1).
	\]
	
	Put
	\[
	D:=\frac14,\qquad J_*:=\frac{\rho A}{4},\qquad
	\phi(w):=-g(4w-2)+g(4w-3).
	\]
	Then, in each selected interval,
	\[
	f(w)=\phi(w)-\phi(w+2D).
	\]
	
	Choose a smooth cutoff $\chi_1$ equal to one on
	$[-1,1]$ and supported in $(-2,2)$. Put
	\[
	q_0(s):=-\rho s\chi_1(s/a^7),\qquad
	q_1(s):=D\chi_1(s/a^7),\qquad
	p(s):=-\rho\phi\bigl(\rho(s-J_*)\bigr).
	\]
	Since $g(4w-2)$ and $g(4w-3)$ have the same integral,
	both $\phi$ and $p$ have integral zero.
	
	Recall that in Section~\ref{twomaps}, we require
	$\int_{\mathbb R}q(s)\,ds=0$ in the construction
	of $V_q$. Therefore, we modify $q_0$ and $q_1$ outside
	$[-2A,2A]$ to make their integrals zero. Fix a smooth function $\xi$ with compact support
	in $(-1,1)$ and integral one.
	For any smooth function $q$ with compact support
	in $(-2A,2A)$, we let
	\[
	\bar q(s):=q(s)-\xi(s-3\rho A)\int_{\mathbb R}q(t)\,dt.
	\]
	Then $\bar q=q$ on $[-2A,2A]$ and
	$\int_{\mathbb R}\bar q(s)\,ds=0$.
	
	We also let
	\[
	q_2(s):=-p(s+\rho D).
	\]
	Since $\int_{\mathbb R}p(s)\,ds=0$, we have
	$\int_{\mathbb R}q_2(s)\,ds=0$.
	
	We now define the six maps
	\[
	\begin{array}{lll}
		P_1:=V_{\overline{q_0}}, &
		P_2:=V_{\overline{q_1}}, &
		P_3:=\widetilde V_{q_2},\\[3pt]
		P_4:=P_2^{-1}, &
		P_5:=\widetilde V_p, &
		P_6:=P_1^{-1}.
	\end{array}
	\]
	
	Write $D_0:=P_1$ and $T:=P_2$. Then we define
	\begin{equation}\label{pick}
		U:=P_6\cdots P_1
		=D_0^{-1}\widetilde V_p T^{-1}
		\widetilde V_{q_2}T D_0.
	\end{equation}
	We now prove that
	\[
	U(s,w)=H_f(s,w)=(s+f(w),w)
	\qquad\text{for }|s|<1.
	\]
	
	\smallskip
	\minorheading{Computing the product.}
	
	First, we compute $U$ near $t=1/4$ and $t=3/4$
	in a cell of sign $\rho$. Since $t=1/4+w/A$,
	the definition of $f_0$ implies
	\[
	\mathcal J(y_0+vw)=
	\begin{cases}
		J_*+\rho w,& |w|\le A/8,\\
		J_*-\rho(w-A/2),& |w-A/2|\le A/8.
	\end{cases}
	\]
	The slope in $w$ is $\sigma=\rho$ in the first
	interval and $\sigma=-\rho$ in the second.
	
	Let $(s_0,w_0)=(s,w)$ and put
	\[
	(s_j,w_j):=P_j(s_{j-1},w_{j-1}),
	\qquad 1\le j\le6.
	\]
	Then $U(s,w)=(s_6,w_6)$.
	
	We first compute $U(s,w)$ under the following
	three assumptions.
	
	\begin{enumerate}[label=\textup{(\arabic*)},itemsep=2pt]
		\item We have
		\[
		\max_{0\le j\le6}|w_j|\le\frac{A}{8}
		\qquad\text{or}\qquad
		\max_{0\le j\le6}\left|w_j-\frac{A}{2}\right|
		\le\frac{A}{8}.
		\]
		Thus the slope $\sigma$ remains the same
		throughout the calculation.
		
		\item We have
		\[
		\max_{0\le j\le5}|s_j|\le a^7.
		\]
		
		\item The height stays in $[0.25,0.75]$
		during each Hamiltonian flow, so that we
		can use the formula
		\[
		V_q(s,w)=(s,w+q(s))
		\]
		in Section~\ref{twomaps}.
	\end{enumerate}
	
	We will check below when these assumptions hold.
	
	By (2), (3) and the definitions of $P_1$ and
	$P_2$, we have
	\[
	\begin{aligned}
		(s_1,w_1)&=(s,w-\rho s),\\
		(s_2,w_2)&=(s,w-\rho s+D).
	\end{aligned}
	\]
	
	To compute $P_3$ and $P_5$, recall that, as in
	Section~\ref{selection}, we have
	\[
	\widetilde V_q(s,w)=(s-\sigma d,w+d),
	\qquad d=q(s+\mathcal J(y)).
	\]
	In particular, $\widetilde V_q$ preserves
	$s+\mathcal J(y)$, since
	\[
	(s-\sigma d)+\mathcal J(y+vd)
	=s+\mathcal J(y).
	\]
	
	Put
	\[
	z:=s_1+\mathcal J(y_0+vw_1)
	=s+\mathcal J(y-\rho sv).
	\]
	Since $w_2=w_1+D$, we have
	\[
	s_2+\mathcal J(y_0+vw_2)=z+\sigma D.
	\]
	By the definition of $q_2$, we let
	\[
	d_3:=q_2(z+\sigma D)
	=-p(z+(\sigma+\rho)D).
	\]
	Then
	\[
	\begin{aligned}
		(s_3,w_3)
		&=(s-\sigma d_3,w-\rho s+D+d_3),\\
		(s_4,w_4)
		&=(s-\sigma d_3,w-\rho s+d_3),
	\end{aligned}
	\]
	where we have used $P_4=P_2^{-1}$.
	
	Since $P_3$ preserves $s+\mathcal J(y)$, we have
	\[
	\begin{aligned}
		s_4+\mathcal J(y_0+vw_4)
		=s_3+\mathcal J(y_0+vw_3)-\sigma D=z+\sigma D-\sigma D=z.
	\end{aligned}
	\]
	Thus $P_5=\widetilde V_p$ changes $w$ by $p(z)$.
	
	Put
	\[
	b:=d_3+p(z)=p(z)-p(z+(\sigma+\rho)D).
	\]
	Then
	\[
	(s_5,w_5)=(s-\sigma b,w-\rho s+b).
	\]
	Finally, since $P_6=P_1^{-1}$, we obtain
	\[
	\begin{aligned}
		U(s,w)&=(s_6,w_6)=(s_5,w_5+\rho s_5)=(s-\sigma b,w+(1-\rho\sigma)b).
	\end{aligned}
	\]
	
	If $\sigma=-\rho$, then $b=0$. Since
	$|w-A/2|\le A/8$, we have $f(w)=0$.
	Thus
	\[
	U(s,w)=(s,w)=(s+f(w),w)=H_f(s,w).
	\]
	
	If $\sigma=\rho$, then
	\[
	z=s+J_*+\rho(w-\rho s)=J_*+\rho w.
	\]
	By the definition of $p$, we have
	\[
	\begin{aligned}
		-\rho b
		=-\rho\bigl(p(J_*+\rho w)
		-p(J_*+\rho(w+2D))\bigr)=\phi(w)-\phi(w+2D).
	\end{aligned}
	\]
	Since $1-\rho\sigma=0$, we obtain
	\begin{equation}\label{selected}
		U(s,w)=(s+\phi(w)-\phi(w+2D),w).
	\end{equation}
	Since $D=1/4$, it follows that
	\[
	U(s,w)=(s+f(w),w)=H_f(s,w).
	\]

	\smallskip
	\minorheading{Checking the three assumptions.}
	
	Now, we show that for each point with $|s|<1$,
	either the three assumptions (1)--(3) hold or
	both $U$ and $H_f$ fix this point.
	
	For large $i$, the strip $|s|\le 2A$ lies in
	$\mathcal Q_0$, since $2Ah=2b_i<e_i/4$.
	
	We first consider (3). For each function $q$ used in \eqref{pick}, put
	\[
	G(s):=\int_{-\infty}^s q(t)\,dt.
	\]
	By our construction, for every fixed integer
	$r\ge0$, we have
	\[
	\|q\|_{C^r}+\|G\|_{C^r}\le A^{C_r}.
	\]
	Indeed, each $q$ has support in $(-5A,5A)$,
	and $G'=q$ and
	$\|G\|_\infty\le10A\|q\|_\infty$.
	
	By the Hamiltonian equations in
	Section~\ref{twomaps}, for $|\tau|\le1$, we have
	\[
	\begin{aligned}
		|s(\tau)-s(0)|+|y(\tau)-y(0)|
		\le v\bigl(\|G\|_\infty\|\chi'\|_\infty
		+\|q\|_\infty\bigr)\le vA^C.
	\end{aligned}
	\]
	Since $J$ and $J^{-1}$ do not change the height,
	the above estimate for the change in height
	also holds for the conjugated factors.
	
	For $1\le j\le6$, let $Y_j(\tau)$ be the height
	at time $\tau$ during the Hamiltonian flow
	used in $P_j$. Then
	\[
	Y_1(0)=y,\qquad Y_j(0)=Y_{j-1}(1),
	\quad 2\le j\le6.
	\]
	Since
	\[
	|Y_j(\tau)-Y_j(0)|\le vA^C,
	\qquad 0\le\tau\le1,
	\]
	we have
	\[
	\max_{1\le j\le6}\max_{0\le\tau\le1}
	|Y_j(\tau)-y|
	\le 6vA^C=o(1),
	\]
	where the last equality follows from
	Lemma~\ref{lem:celllengths}.
	
	Take $i$ sufficiently large such that
	\[
	6vA^C<0.05.
	\]
	
	For the first case $y\notin[0.30,0.70]$,
	by the above estimate, we have \(Y_j(\tau)\notin[0.49,0.51]\)
	for all $1\le j\le6$ and $0\le\tau\le1$.
	Since $\Theta_i$ vanishes outside $[0.49,0.51]$,
	both $J$ and $J^{-1}$ are the identity at
	all these heights. Thus the above estimate
	for the change in $s$ also holds for $P_3$
	and $P_5$. It follows that
	\[
	\max_{0\le j\le6}|s_j|
	\le |s|+6vA^C<2.
	\]
	Recall that $J_*=\rho A/4$ and $D=1/4$.
	Since $\supp\phi\subset(1/2,1)$, by the
	definitions of $p$ and $q_2$, we have
	\[
	\supp p\cup\supp q_2
	\subset[J_*-1,J_*+1].
	\]
	Since both $p$ and $q_2$ have integral zero,
	their primitives also vanish outside this
	interval.
	
	For all sufficiently large $i$, we have
	\[
	[J_*-1,J_*+1]\cap[-2,2]=\varnothing.
	\]
	Thus, by the definition of $V_q$ in
	Section~\ref{twomaps}, both $V_p$ and $V_{q_2}$
	are the identity on $|s|\le2$.
	
	It follows that $P_3$ and $P_5$ fix the points
	at which we apply them. Since $P_4=P_2^{-1}$
	and $P_6=P_1^{-1}$, we obtain
	\[
	\begin{aligned}
		U(x,y)
		=P_1^{-1}P_2^{-1}P_2P_1(x,y)=(x,y).
	\end{aligned}
	\]
	Moreover, since $y$ lies outside all the
	selected intervals, $H_f$ also fixes $(x,y)$.
	
	For the second case
	$y\in[0.30,0.70]$, by the above estimate,
	we have
	\[
	Y_j(\tau)\in[0.25,0.75]
	\]
	for all $1\le j\le6$ and $0\le\tau\le1$.
	Thus (3) holds.
	
	We now verify (2).
	
	Recall that in each cell of $\Theta_i$, we have
	\[
	\mathcal J(y)=\pm A f_0(t),\qquad
	t=\frac{y-y_-}{p_i},\qquad p_i=Av.
	\]
	Outside these cells, we have $\mathcal J(y)=0$.
	Since $\|f_0\|_\infty\le1$ and
	$\|f_0'\|_\infty\le C$, we have
	\[
	\|\mathcal J\|_\infty\le A,\qquad
	\|\mathcal J'\|_\infty\le\frac{C}{v}.
	\]
	
	By (3), the maps $P_1,P_2,P_4$ and $P_6$
	do not change $s$. Moreover, since
	\[
	\|p\|_\infty=\|q_2\|_\infty
	=\|\phi\|_\infty=\|g\|_\infty<1,
	\]
	we have
	\[
	|Y_j(1)-Y_j(0)|\le v,\qquad j=3,5.
	\]
	
	For $j=3,5$, by Section~\ref{selection}, we have
	\[
	s_j-s_{j-1}
	=\mathcal J(Y_j(0))-\mathcal J(Y_j(1)).
	\]
	By the mean value theorem, we obtain
	\[
	\begin{aligned}
		|s_j-s_{j-1}|
		\le \|\mathcal J'\|_\infty
		|Y_j(1)-Y_j(0)|\le\frac{C}{v}v=C.
	\end{aligned}
	\]
	Since $|s_0|<1$, we obtain
	\[
	\max_{0\le j\le6}|s_j|\le1+2C<a^7
	\]
	for all sufficiently large $i$. This proves (2).
	
	We now verify (1).
	By (3) and the definitions of the six maps,
	we have
	\[
	|Y_j(1)-Y_j(0)|
	\le v
	\begin{cases}
		|s_{j-1}|,&j=1,6,\\
		D,&j=2,4,\\
		1,&j=3,5.
	\end{cases}
	\]
	Since $|s_j|\le1+2C$ and $D=1/4$, we obtain
	\[
	\max_{1\le j\le6}|Y_j(1)-y|
	\le6(1+2C)v=O(v).
	\]
	
	Let $z_0=(x,y)$ be the initial point and put \(z_j:=P_j(z_{j-1})\), \(1\le j\le6.\)
	
	We first show that if
	\[
	U(z_0)\ne z_0\qquad\text{or}\qquad
	H_f(z_0)\ne z_0,
	\]
	then
	\[
	|\mathcal J(y)-J_*|=O(1).
	\]
	
	If $H_f(z_0)\ne z_0$, then $y$ belongs to
	a selected interval. Hence we have $0<w<1$ and
	\(
	|\mathcal J(y)-J_*|=|\rho w|<1.
	\)
	
	If $U(z_0)\ne z_0$, then
	\(z_3\ne z_2\) or \( z_5\ne z_4\).
	Otherwise, since $P_4=P_2^{-1}$ and
	$P_6=P_1^{-1}$, we would have
	\[
	U(z_0)=P_1^{-1}P_2^{-1}P_2P_1(z_0)=z_0.
	\]
	
	Choose $j\in\{3,5\}$ such that $z_j\ne z_{j-1}$.
	By (3) and the definitions of $P_3$ and $P_5$,
	we have
	\[
	s_{j-1}+\mathcal J(Y_j(0))
	\in\supp p\cup\supp q_2
	\subset[J_*-1,J_*+1].
	\]
	Thus
	\[
	|s_{j-1}+\mathcal J(Y_j(0))-J_*|\le1.
	\]
	
	By the above estimates, we have
	\[
	|s_{j-1}|=O(1),\qquad
	|Y_j(0)-y|=O(v).
	\]
	It follows that
	\[
	\begin{aligned}
		|\mathcal J(y)-J_*|
		\le |\mathcal J(y)-\mathcal J(Y_j(0))|
		+|s_{j-1}|+1\le \|\mathcal J'\|_\infty
		|y-Y_j(0)|+|s_{j-1}|+1=O(1).
	\end{aligned}
	\]
	
	Since $J_*=\rho A/4$, by the above estimate,
	we have
	\[
	\rho\mathcal J(y)=\frac{A}{4}+O(1)>0
	\]
	for all sufficiently large $i$.
	Since $f_0$ is nonnegative, $y$ lies in
	a cell of sign $\rho$.
	
	In this cell, we have
	$\mathcal J(y)=\rho A f_0(t)$. Thus
	\[
	\left|f_0(t)-\frac14\right|
	=\frac{|\mathcal J(y)-J_*|}{A}
	=O(1/A).
	\]
	
	Recall that in Section~\ref{selection}, we
	modified $\min\{t,1-t\}$ only near $0$, $1/2$
	and $1$. On these intervals, the value of
	$f_0$ is within $\eta$ of $0$ or $1/2$.
	Since $\eta\to0$, for all sufficiently large
	$i$, we have
	\[
	f_0(t)=\min\{t,1-t\}.
	\]
	It follows that
	\[
	\min\left\{
	\left|t-\frac14\right|,
	\left|t-\frac34\right|
	\right\}
	=\left|f_0(t)-\frac14\right|=O(1/A).
	\]
	Since $t=1/4+w/A$, we obtain
	\[
	\min\{|w|,|w-A/2|\}=O(1).
	\]
	
	Moreover, by the above estimate on $Y_j(1)$,
	we have
	\[
	\max_{0\le j\le6}|w_j-w|
	=\frac{1}{v}\max_{1\le j\le6}|Y_j(1)-y|
	=O(1).
	\]
	Since $A\to\infty$, for all sufficiently
	large $i$, we have
	\[
	\max_{0\le j\le6}|w_j|\le\frac{A}{8}
	\qquad\text{or}\qquad
	\max_{0\le j\le6}|w_j-A/2|
	\le\frac{A}{8}.
	\]
	This proves (1).
	
	In conclusion, we have shown that if $U(z_0)\ne z_0$ or
	$H_f(z_0)\ne z_0$, then (1)--(3) hold.
	Therefore, by the above calculation, we have
	\[
	U(s,w)=H_f(s,w)=(s+f(w),w)
	\qquad\text{for }|s|<1.
	\]

	\subsection{Multiplying the number of copies by
		\texorpdfstring{$c$}{c}}\label{rep}
	
	In Section~\ref{fourcopies}, we have constructed
	a product $U$ of six maps such that
	\[
	U(s,w)=H_f(s,w)=(s+f(w),w)
	\qquad\text{for }|s|<1.
	\]
	In each selected interval, the function $f$
	is given by 4 copies of $g$ or $-g$, where
	$g=c^{-k}f_*$.
	
	Recall that in Lemma~\ref{copy}, we want to
	obtain $4c^k$ copies of $f_*$ or $-f_*$ in
	each selected interval. In this subsection, we show how to multiply
	the number of copies by $c$ at each step.
	
	We start with the product $U$ constructed in
	Section~\ref{fourcopies}. Since the four copies
	have disjoint supports, we have
	\[
	\|f\|_\infty=\|g\|_\infty
	=c^{-k}\|f_*\|_\infty<\frac{\eta}{100c}.
	\]
	
	Then we divide each selected interval into $c$
	subintervals of equal length. On each of these
	subintervals, we take $\widehat f$ to be a copy
	of $cf$ or $-cf$. More precisely,
	\[
	\widehat f(w):=\varepsilon_j c f(cw-j),
	\qquad
	\frac{j}{c}\le w\le\frac{j+1}{c},
	\quad 0\le j<c,
	\]
	where $\varepsilon_j\in\{-1,1\}$ will be
	specified below. Outside the selected intervals,
	we take $\widehat f=0$.
	
	Now, we want to find maps
	$\widehat P_1,\ldots,\widehat P_{\widehat m}$
	of the form $V_p$ or $\widetilde V_p$ such that
	\[
	\widehat U(s,w)
	:=(\widehat P_{\widehat m}\cdots\widehat P_1)(s,w)
	=(s+\widehat f(w),w)
	\qquad\text{for }|s|<1.
	\]
	
	Since $f$ contains four copies of $g$ or $-g$
	in each selected interval, $\widehat f$ contains
	$4c$ copies of $cg$ or $-cg$. Repeating this construction $k$ times, we obtain
	$4c^k$ copies of $c^kg$ or $-c^kg$ in each
	selected interval. Since $c^kg=f_*$, this gives
	the function required in Lemma~\ref{copy}.
	
	\smallskip
	\minorheading{The product $\widehat U$.}
	
	Write $U=P_m\cdots P_1$, where $m=6$ at the first step.
	At each later step we use the product and the function
	obtained at the preceding step.
	
	Recall that $c=2a$. For $0\le l<a$, put
	\[
	s_l:=-\frac12+\frac{2l+1}{c},\qquad
	\sigma_l:=(-1)^{\lfloor l/2\rfloor},\qquad
	\tau_l:=
	\begin{cases}
		2l,&\sigma_l=1,\\
		2l+1,&\sigma_l=-1.
	\end{cases}
	\]
	We use the $a$ vertical strips $|s-s_l|\le 1/c$,
	and treat the even and odd indices separately. Put
	\[
	I_0:=\{0,2,\ldots,a-2\},\qquad
	I_1:=\{1,3,\ldots,a-1\}.
	\]
	
	Choose a smooth function $\chi_*:\mathbb R\to[0,1]$ such that
	\[
	\chi_*(t)=
	\begin{cases}
		1,& |t|\le 1+\eta/4,\\
		0,& |t|\ge 1+\eta/2.
	\end{cases}
	\]
	By rescaling a fixed smooth cutoff, we can take
	$\|\chi_*^{(r)}\|_\infty\le C_r\eta^{-r}$ for each $r\ge1$.
	
	For each $\nu\in\{0,1\}$, put
	\[
	q(s):=\sum_{l\in I_\nu}\sigma_l\chi_*\bigl(c(s-s_l)\bigr),
	\qquad V:=V_q,\qquad B_\nu:=UVU^{-1}V^{-1}.
	\]
	Here, $q$ and $V$ depend on $\nu$. In terms of the maps $P_j$,
	\[
	B_\nu=(P_m\cdots P_1)V(P_1^{-1}\cdots P_m^{-1})V^{-1}.
	\]
	
	For each selected interval and each $l\in I_\nu$,
	consider the rectangle
	\begin{equation}\label{box}
		|s-s_l|\le\frac{1+3\eta/4}{c},\qquad
		w\in
		\begin{cases}
			[0,2],&\sigma_l=1,\\
			[-1,1],&\sigma_l=-1.
		\end{cases}
	\end{equation}
	We use a change of coordinates $\beta_\nu$ on $\A$
	which satisfies the following formula on each rectangle
	\begin{equation}\label{beta}
		\beta_\nu(s,w)=
		\left(c(s-s_l),\frac{w+\tau_l}{c}\right).
	\end{equation}
	Then we define
	\[
	\widehat U:=
	(\beta_1 B_1\beta_1^{-1})(\beta_0 B_0\beta_0^{-1}).
	\]
	We will show that, for $|s|<1$,
	\[
	\widehat U(s,w)=(s+\widehat f(w),w),\qquad
	\varepsilon_{2l}=\sigma_l,\quad
	\varepsilon_{2l+1}=-\sigma_l,\quad 0\le l<a.
	\]
	We first compute this product using \eqref{beta}.
	We then show how to write $\beta_\nu$ as a product
	of maps of the form $V_p$ or $\widetilde V_p$.
	
	\smallskip
	\minorheading{Two copies in each strip.}
	
	Fix $\nu\in\{0,1\}$. First, we check that the properties of $q$
	in the definition of $V_q$ in Section~\ref{twomaps}.
	For distinct $l,l'\in I_\nu$, we have
	\[
	|s_l-s_{l'}|=\frac{2|l-l'|}{c}\ge\frac4c.
	\]
	Thus the terms in the sum defining $q$ have disjoint supports.
	In particular, for each fixed $r\ge1$,
	\[
	\|q\|_\infty\le1,\qquad
	\|q^{(r)}\|_\infty\le C_r(c/\eta)^r\le A^{C_r}.
	\]
	Since $a$ is a multiple of eight
	and $\sigma_{2j+\nu}=(-1)^j$, we have
	\[
	\int_{\mathbb R}q(s)\,ds
	=\frac1c\int_{\mathbb R}\chi_*(t)\,dt
	\sum_{j=0}^{a/2-1}(-1)^j=0.
	\]
	Since $|s_l|\le1/2-1/c$, both $q$ and
	$G(s):=\int_{-\infty}^s q(t)\,dt$ vanish for $|s|\ge3/4$.
	Thus, $\supp V\subset\{|s|\le3/4\}$. 
	
	To compute $B_\nu$, we extend $H_f$ to $\A$ by putting
	\[
	H_f(x,y)=\left(x+h f\left(\frac{y-y_0}{v}\right),y\right)
	\]
	for all $x\in\T$ and $y$ in each selected interval
	$(y_0,y_0+v)$. At all other heights we take $H_f=\id$.
	So it is a smooth map.
	Since $U=H_f$ on $\supp V$ and $V(\supp V)=\supp V$,
	for $z\in\supp V$ we have
	\[
	(UVU^{-1})(H_f z)=U(Vz)=H_f(Vz).
	\]
	Outside $U(\supp V)=H_f(\supp V)$ both conjugates are
	the identity. Thus on the whole cylinder we have
	\[
	UVU^{-1}=H_fVH_f^{-1},\qquad B_\nu=H_fVH_f^{-1}V^{-1}.
	\]
	
	Fix a selected interval and use the coordinate $w$, we can see that for all sufficiently large $i$, $(0,1)$ is the only selected interval
	in $[-3,4]$.
	For $-1\le w\le2$, the two flows defining $V^{-1}$ and $V$
	stay in $-3\le w\le4$, since $|\dot w|\le\|q\|_\infty\le1$.
	Since $0.49\le y_0\le0.51$ and $v\to0$, we have
	$[y_0-3v,y_0+4v]\subset[0.25,0.75]$ for large $i$.
	Thus we can use $V^{\pm1}(s,w)=(s,w\pm q(s))$.
	
	Take $l\in I_\nu$, $|s-s_l|\le1/c$ and $-1\le w\le2$.
	Put $S:=s-f(w-\sigma_l)$. Since
	\[
	|S-s_l|\le\frac1c+\|f\|_\infty
	<\frac{1+\eta/4}{c},
	\]
	we have $q(s)=q(S)=\sigma_l$. Applying the four maps in
	$B_\nu$ from right to left gives
	\[
	\begin{aligned}
		&V^{-1}(s,w)=(s,w-\sigma_l),
		&&H_f^{-1}V^{-1}(s,w)=(S,w-\sigma_l),\\
		&VH_f^{-1}V^{-1}(s,w)=(S,w),
		&&B_\nu(s,w)=\bigl(s+f(w)-f(w-\sigma_l),w\bigr).
	\end{aligned}
	\]
	Therefore, we obtain one copy of $f$ and one copy
	of $-f$ in each strip.
	
	\smallskip
	\minorheading{The support of $B_\nu$.}
	
	We show that $\supp B_\nu$ lies in the interiors of the
	rectangles in \eqref{box}. For any two diffeomorphisms
	$P,Q$ we have
	\[
	\supp(PQ)\subset\supp P\cup\supp Q,\qquad
	\supp(PQP^{-1})=P(\supp Q).
	\]
	Writing $B_\nu$ in two ways gives
	\[
	\begin{aligned}
		B_\nu&=H_f(VH_f^{-1}V^{-1})
		&\Longrightarrow\quad \supp B_\nu&\subset\supp H_f\cup V(\supp H_f),\\
		B_\nu&=(H_fVH_f^{-1})V^{-1}
		&\Longrightarrow\quad \supp B_\nu&\subset H_f(\supp V)\cup\supp V.
	\end{aligned}
	\]
	Since $V$ changes the height by at most $v$, the first
	inclusion gives $-1\le w\le2$ in the coordinates of some
	selected interval. The second gives $|s|\le3/4+\|f\|_\infty<1$.
	At these heights, we have $V(s,w)=(s,w+q(s))$ and
	$H_f^{-1}(s,w)=(s-f(w),w)$. Thus, for
	$(s,w)\in\supp B_\nu$, the two inclusions give
	\[
	\begin{aligned}
		&w\in\supp f \quad\text{or}\quad w-q(s)\in\supp f,\\
		&s\in\supp q \quad\text{or}\quad s-f(w)\in\supp q.
	\end{aligned}
	\]
	The second line shows that for some $l\in I_\nu$,
	\[
	|s-s_l|\le\frac{1+\eta/2}{c}+\|f\|_\infty
	<\frac{1+3\eta/4}{c}.
	\]
	Only the term with index $l$ can be nonzero in $q(s)$.
	Hence $0\le\sigma_l q(s)\le1$. And since $\supp f\subset(0,1)$,
	the first line shows that
	\[
	0<w<2\quad\text{if }\sigma_l=1,\qquad
	-1<w<1\quad\text{if }\sigma_l=-1.
	\]
	
	\smallskip
	\minorheading{Computing $\widehat U$.}
	
	By \eqref{beta}, the image of each rectangle in \eqref{box} is
	\[
	|s|\le1+3\eta/4,\qquad \frac{2l}{c}\le w\le\frac{2l+2}{c}.
	\]
	Since
	\[
	\supp(\beta_\nu B_\nu\beta_\nu^{-1})=\beta_\nu(\supp B_\nu),
	\]
	we have that $\supp\widehat U$ lies in
	the union of the rectangles $|s|<1+\eta$, $0<w<1$ over
	all selected intervals.
	
	Take $|s|<1$ and \(\frac{2l}{c}\le w\le\frac{2l+2}{c}\), \(l\in I_\nu\),
	the above estimate on the supports implies that
	\[
	(\beta_{1-\nu}B_{1-\nu}\beta_{1-\nu}^{-1})(s,w)
	=(s,w).
	\]
	Thus
	\[
	\widehat U(s,w)
	=(\beta_\nu B_\nu\beta_\nu^{-1})(s,w).
	\]
	
	Put
	\[
	(S,W):=\beta_\nu^{-1}(s,w)
	=\left(s_l+\frac{s}{c},cw-\tau_l\right).
	\]
	Since $|S-s_l|<1/c$, we have
	\[
	B_\nu(S,W)=\bigl(S+f(W)-f(W-\sigma_l),W\bigr).
	\]
	This point is still in the same rectangle in \eqref{box}, since
	\[
	|S+f(W)-f(W-\sigma_l)-s_l|
	\le\frac1c+2\|f\|_\infty<\frac{1+3\eta/4}{c}.
	\]
	Therefore, We apply \eqref{beta} again. And this gives
	\[
	\begin{aligned}
		\widehat U(s,w)
		=(\beta_\nu B_\nu\beta_\nu^{-1})(s,w)=\bigl(s+c(f(W)-f(W-\sigma_l)),w\bigr).
	\end{aligned}
	\]
	By the definition of $\tau_l$,
	\[
	(W,W-\sigma_l)=
	\begin{cases}
		(cw-2l,cw-2l-1),&\sigma_l=1,\\
		(cw-2l-1,cw-2l),&\sigma_l=-1.
	\end{cases}
	\]
	Thus the change in $s$ is
	\[
	\sigma_l c\bigl(f(cw-2l)-f(cw-2l-1)\bigr)
	=
	\begin{cases}
		\sigma_l c f(cw-2l),&2l\le cw\le2l+1,\\
		-\sigma_l c f(cw-2l-1),&2l+1\le cw\le2l+2.
	\end{cases}
	\]
	
	Since $c=2a$, we have
	\[
	[0,1]=\bigcup_{l=0}^{a-1}
	\left[\frac{2l}{c},\frac{2l+2}{c}\right].
	\]
	Thus, taking
	\[
	\varepsilon_{2l}=\sigma_l,\qquad
	\varepsilon_{2l+1}=-\sigma_l,
	\qquad 0\le l<a,
	\]
	we obtain
	\[
	\widehat U(s,w)=H_{\widehat f}(s,w)
	=(s+\widehat f(w),w)
	\qquad\text{for }|s|<1.
	\]
	
	It remains to construct $\beta_\nu$ as a
	product of maps of the form $V_p$ or
	$\widetilde V_p$ and to estimate the number
	of factors in $\widehat U$.
	
	\smallskip
	\minorheading{Writing $\beta_\nu$ as a product.}
	We will first change $w$, then change $s$
	and finally rescale both coordinates.
	\[
	(s,w)\longmapsto(s,w+\tau_l)
	\longmapsto(s-s_l,w+\tau_l)
	\longmapsto\left(c(s-s_l),\frac{w+\tau_l}{c}\right).
	\]
	
	Choose a smooth even function $\chi_2:\mathbb R\to[0,1]$
	equal to one on $[-5/4,5/4]$ and supported in $(-3/2,3/2)$.
	Put
	\[
	\gamma(s):=\sum_{l\in I_\nu}\tau_l\chi_2\bigl(c(s-s_l)\bigr),
	\quad
	\psi(w):=-\sum_{l\in I_\nu}s_l\chi_2(w-2l-1),
	\quad
	\omega(t):=t\chi_2(t/a^4).
	\]
	Since $\omega$ is odd, its integral is zero.
	
	Recall $J_*=\rho A/4$ and the notation $\bar q$ in Section~\ref{fourcopies} which is a modified function obtained by modifying a function $q$ outside $[-2A,2A]$ to
	make its integral zero. For each of the
	three functions
	\[
	\phi=\psi,\qquad (1/c-1)\omega,\qquad (c-1)\omega,
	\]
	let $L_\phi$ be the product of six maps in
	\eqref{pick} with
	\[
	D=a^{10},\qquad
	p_0(s):=-\rho\phi\bigl(\rho(s-J_*)\bigr),\qquad
	p:=\overline{p_0},\qquad q_2(s):=-p(s+\rho D).
	\]
	We define
	\[
	\beta_\nu:=
	\bigl(L_{(c-1)\omega} V_\omega
	L_{(1/c-1)\omega} V_{-c\omega}\bigr)
	L_\psi V_{\bar\gamma}.
	\]
	
	First, we give some estimates on $\gamma$, $\psi$
	and $\omega$. For distinct $l,l'\in I_\nu$, we have
	\[
	c|s_l-s_{l'}|=|(2l+1)-(2l'+1)|
	=2|l-l'|\ge4.
	\]
	Since $\supp\chi_2\subset(-3/2,3/2)$,
	the terms in the sum defining $\gamma$ have
	pairwise disjoint supports. The same holds
	for $\psi$.
	
	Thus, for every fixed integer $r\ge0$, we have
	\[
	\|\gamma^{(r)}\|_\infty\le C_r c^{r+1},
	\qquad
	\|\psi^{(r)}\|_\infty\le C_r.
	\]
	Moreover, by the definition of $\omega$, we have
	\[
	\supp\omega\subset(-2a^4,2a^4),\qquad
	\|\omega\|_{C^r}\le C_r a^4.
	\]
	
	Now, we prove that in each cell of sign $\rho$,
	\[
	L_\phi(s,w)=(s+\phi(w),w)
	\qquad\text{for } |s|,|w|\le c+2.
	\]
	To use \eqref{selected}, we need to verify
	the three assumptions in Section~\ref{fourcopies}.
	
	We first verify (3).
	By the above estimates and $c=2a$, for each
	of the three choices of $\phi$, we have
	\[
	\supp\phi\subset(-3a^4,3a^4),\qquad
	\|\phi\|_\infty=O(a^5),\qquad
	\|\phi\|_{C^r}\le A^{C_r}.
	\]
	Since $J_*=\rho A/4$ and $A=a^{100}$, we have
	\[
	\supp p_0\subset(-2A,2A).
	\]
	By the definition of $p=\overline{p_0}$ in
	Section~\ref{fourcopies}, we have
	\[
	\supp(p-p_0)\subset\{s:2A<|s|<4A\}.
	\]
	Since $D=a^{10}<A$, both $p$ and $q_2$ have
	compact support in $(-5A,5A)$ and integral zero.
	
	Moreover, since
	\[
	\left|\int_{\mathbb R}p_0(s)\,ds\right|
	\le4A\|p_0\|_\infty,
	\]
	after increasing $C_r$ if necessary, we have
	\[
	\|p\|_{C^r}+\|q_2\|_{C^r}\le A^{C_r}.
	\]
	The same bound holds for $\overline{q_0}$
	and $\overline{q_1}$ in \eqref{pick}.
	
	As in Section~\ref{fourcopies}, let $Y_j(\tau)$
	be the height at time $\tau$ during the
	Hamiltonian flow used in the $j$th map.
	Since $|w|\le c+2$, by Lemma~\ref{lem:celllengths}, we have
	\[
	\begin{aligned}
		\max_{1\le j\le6}\max_{0\le\tau\le1}
		|Y_j(\tau)-y_0|
		\le |y-y_0|+6vA^C\le v(c+2)+6vA^C=o(1).
	\end{aligned}
	\]
	Since $y_0\in[0.49,0.51]$, all the heights
	stay in $[0.25,0.75]$ for sufficiently large $i$.
	Thus assumption (3) in Section~\ref{fourcopies}
	is satisfied.
	
	We now verify (1) and (2).
	Write $(S_j,W_j)$ for the coordinates after
	applying the first $j$ maps in $L_\phi$, with
	$(S_0,W_0)=(s,w)$.
	
	For $j=3,5$, put
	\[
	z_j:=S_{j-1}+\mathcal J(y_0+vW_{j-1}).
	\]
	If $|S_{j-1}|\le a^7$, then
	\[
	|z_j|+D\le a^7+\|\mathcal J\|_\infty+D
	\le a^7+A+a^{10}<2A.
	\]
	Thus $p=p_0$ at both $z_j$ and $z_j+\rho D$.
	By Section~\ref{selection}, we have
	\[
	\begin{aligned}
		|W_j-W_{j-1}|
		\le\|\phi\|_\infty=O(a^5),\qquad|S_j-S_{j-1}|
		\le v\|\mathcal J'\|_\infty
		|W_j-W_{j-1}|=O(a^5).
	\end{aligned}
	\]
	
	By (3), the other four maps do not change $s$.
	Since $|S_0|\le c+2$, applying the above
	estimates for $j=3$ and  $j=5$
	gives
	\[
	\max_{0\le j\le6}|S_j|
	\le c+2+O(a^5)=O(a^5)<a^7.
	\]
	This proves (2).
	
	By the definitions of the other four maps
	and (2), we have
	\[
	|W_j-W_{j-1}|\le
	\begin{cases}
		a^7,&j=1,6,\\
		a^{10},&j=2,4.
	\end{cases}
	\]
	Since $|W_0|\le c+2$, we obtain
	\[
	\max_{0\le j\le6}|W_j|
	\le c+2+2a^7+2a^{10}+O(a^5)
	=O(a^{10})<A/8.
	\]
	This proves (1).
	
	Since $w+2a^{10}>3a^4$, formula \eqref{selected} gives
	\[
	L_\phi(s,w)=\bigl(s+\phi(w)-\phi(w+2a^{10}),w\bigr)
	=(s+\phi(w),w).
	\]
	
	To verify \eqref{beta}, take $(s,w)$ in \eqref{box}.
	Since $l\in I_\nu$ and $1+3\eta/4<5/4$, we have
	\[
	\bar\gamma(s)=\tau_l,\qquad
	2l\le w+\tau_l\le 2l+2,\qquad
	\psi(w+\tau_l)=-s_l.
	\]
	Thus the first two maps imply
	\[
	(S,W):=(L_\psi V_{\bar\gamma})(s,w)=(s-s_l,w+\tau_l).
	\]
	In particular, $c|S|<2$ and $0\le W\le c$.
	Put $X:=cS+(1/c-1)W$. The other four maps give
	\begin{equation}\label{matrix}
		\begin{aligned}
			&V_{-c\omega}(S,W)=(S,W-cS),
			&&L_{(1/c-1)\omega}(S,W-cS)=(X,W-cS),\\
			&V_\omega(X,W-cS)=(X,W/c),
			&&L_{(c-1)\omega}(X,W/c)=(cS,W/c).
		\end{aligned}
	\end{equation}
	All the coordinates in \eqref{matrix} have absolute value
	at most $c+2$. Thus we can use the formula for $L_\phi$
	and $\omega(t)=t$ at every step. Since $v(c+2)\to0$, we have $\chi=1$ along
	both vertical segments in \eqref{matrix}
	for all sufficiently large $i$. And this proves
	\[
	\beta_\nu(s,w)=(cS,W/c)
	=\left(c(s-s_l),\frac{w+\tau_l}{c}\right).
	\]
	
	\smallskip
	\minorheading{Counting the factors and repeating the construction.}
	
	By the definition of $\beta_\nu$, we use
	three direct factors and three products $L_\phi$.
	Since each $L_\phi$ consists of six factors,
	we can write $\beta_\nu$ as a product of
	$3+3\cdot6=21$ factors of the form $V_p$
	or $\widetilde V_p$.
	We expand the two products $\beta_\nu B_\nu\beta_\nu^{-1}$
	and number the factors of $\widehat U$ from right to left.
	This gives
	\[
	\widehat U=\widehat P_{\widehat m}\cdots\widehat P_1,
	\qquad
	\widehat m\le 2\bigl(21+(2m+2)+21\bigr)=4m+88.
	\]
	
	Let $m_t$ be the number of factors after $t$ steps. Then
	\[
	m_0=6,\qquad m_t\le4m_{t-1}+88,\qquad
	m_k\le6\cdot4^k+88\frac{4^k-1}{3}=O(4^k).
	\]
	Each step replaces $f$ by $c$ copies of $cf$ or $-cf$.
	Starting with four copies of $g$ or $-g$, therefore we
	obtain $4c^t$ copies of $c^tg$ or $-c^tg$ after $t$ steps.
	For $0\le t<k$,
	\[
	\|c^tg\|_\infty=c^{t-k}\|f_*\|_\infty
	<\frac{\eta}{100c}.
	\]
	Thus we can repeat the construction $k$ times.
	Since $c^kg=f_*$, we obtain $4c^k$ copies of $f_*$
	or $-f_*$.
	
	The first four signs are $+,-,-,+$. At each step the signs
	on subinterval $j$ are those of the preceding step multiplied
	by $\varepsilon_j$. Thus each final sign depends only on the
	position of the copy, $c$ and $k$.
	
	Finally, for every $p$ used above, both $p$ and its
	primitive vanish for $|s|\ge5A$. Since
	$\|\mathcal J\|_\infty\le A$, we have
	\[
	\supp V_p\subset\{|s|\le5A\},\qquad
	\supp\widetilde V_p=J^{-1}(\supp V_p)
	\subset\{|s|\le6A\}\subset\{|s|\le50A\}.
	\]
	Together with the support estimate for $\widehat U$,
	this proves parts (i) and (ii) of Lemma~\ref{copy}.

	\subsection{Derivative estimates for the products}\label{jet}
	
	Now, we prove part~(iii) of Lemma~\ref{copy}.
	Let $U=P_m\cdots P_1$ be the product obtained in
	Section~\ref{rep}. For each $1\le j\le m$, we need
	derivative bounds for the following two products and for their inverses
	\[
	P_j\cdots P_1
	\qquad\text{and}\qquad
	P_{m-j+1}^{-1}\cdots P_m^{-1}.
	\]
	
	There are $O(4^k)$ factors. To obtain the bound in the
	lemma, we will use the formula for $B_\nu$ in
	Section~\ref{rep} to estimate the whole product at each
	step. Then we consider what happens if we stop after $j$ maps.
	
	\smallskip
	\minorheading{The definition of $M_r(P)$.}
	
	Fix an integer $r\ge1$. We will use $M_r(P)$ to bound the
	derivatives of $P$ and $P^{-1}$ through order $r$.
	Let $\Omega\subset\mathbb R^2$ be an open set
	and let $\varphi:\Omega\to\mathbb R^2$ be a
	smooth map. For $z\in\Omega$, put
	\[
	|\varphi|_{r,z}:=\max_{1\le d\le r}
	\|D^d\varphi(z)\|.
	\]
	For a diffeomorphism $P$, let $M_r(P)$ be the least $M\ge0$
	such that
	\[
	|\varphi\circ T|_{r,z}\le e^M|\varphi|_{r,Tz},
	\qquad T=P\ \text{or}\ P^{-1},
	\]
	for every such $\varphi$ and every $z$ in
	the domain of $T$ such that $T(z)\in\Omega$.
	
	Applying this inequality twice gives
	\[
	|\varphi\circ P\circ Q|_{r,z}
	\le e^{M_r(Q)}|\varphi\circ P|_{r,Qz}
	\le e^{M_r(P)+M_r(Q)}|\varphi|_{r,PQz}.
	\]
	Applying it also to $(PQ)^{-1}=Q^{-1}P^{-1}$, we have
	\[
	M_r(PQ)\le M_r(P)+M_r(Q),\qquad M_r(P^{-1})=M_r(P).
	\]
	
	Taking $\varphi=\id$ in local coordinates gives
	\[
	\max_{1\le d\le r}
	\max\bigl\{\|D^dP\|_\infty,\|D^d(P^{-1})\|_\infty\bigr\}
	\le e^{M_r(P)}.
	\]
	Conversely, if the left-hand side is at most $B$ for some $B\ge2$,
	the chain rule gives
	$|\varphi\circ T|_{r,z}\le C_r B^r|\varphi|_{r,Tz}$.
	Hence $M_r(P)\le C_r\log B$, after increasing $C_r$.
	
	\smallskip
	\minorheading{A single factor.}
	
	First, we show that in the coordinates $(s,w)$, for all the factors used in Sections~\ref{fourcopies}
	and~\ref{rep},
	\[
	M_r(V_p)\le C_r\log A,\qquad
	M_r(\widetilde V_p)\le C_r\log A.
	\]
	Changing $y_0$ only translates $w$ and
	does not affect these estimates.
	
	For $V_p$, we start with the coordinates $(s,y)$.
	By Section~\ref{twomaps}, the vector field is
	\[
	X(s,y)=\bigl(-vG(s)\chi'(y),vp(s)\chi(y)\bigr),
	\qquad G(s)=\int_{-\infty}^s p(t)\,dt.
	\]
	By Lemma~\ref{lem:celllengths}, the bounds on $p$ in Sections~\ref{fourcopies} and~\ref{rep}
	and $\|G\|_\infty\le10A\|p\|_\infty$ give
	\[
	\|X\|_{C^r}\le vA^{C_r}=o(1).
	\]
	Let $\Phi_\tau$ be the flow of $X$. For $|\tau|\le1$,
	\[
	\Phi_\tau-\id=\int_0^\tau X\circ\Phi_b\,db.
	\]
	Differentiating this equation gives
	$\|\Phi_\tau-\id\|_{C^r}\le C_r vA^{C_r}$.
	Indeed, at order $d$, the only term involving $D^d\Phi_b$
	is $(DX\circ\Phi_b)D^d\Phi_b$. Induction on $d$ and
	Gronwall's inequality give the bound.
	
	When we pass from $y$ to $w=(y-y_0)/v$, we divide the
	change in height by $v$, and each derivative with respect
	to $w$ gives a factor $v$. Thus the derivatives of
	$V_p^{\pm1}=\Phi_{\pm1}$ through order $r$ are bounded by
	$A^{C_r}$ in $(s,w)$.
	
	In each cell of sign $\rho$, the map $J$ adds
	$\rho A f_0(1/4+w/A)$ to $s$. By Section~\ref{selection}, for $1\le j\le r$,
	\[
	\left|\frac{d^j}{dw^j}\mathcal J(y_0+vw)\right|
	\le A^{1-j}\|f_0^{(j)}\|_\infty\le A^{C_r}.
	\]
	Outside the cells, $J=\id$.
	Thus $M_r(J)\le C_r\log A$. Since
	$\widetilde V_p=J^{-1}V_pJ$, the two estimates follow.
	
	\smallskip
	\minorheading{The whole product after $t$ steps.}
	
	At $t=0$ we have only the six factors in Section~\ref{fourcopies},
	so $M_r(U)\le C_r\log A$.
	For $1\le t\le k$, use the notation of Section~\ref{rep}.
	Let $U$ and $f$ be the product and the function after
	$t-1$ steps, and let $\widehat U$ be the product after
	$t$ steps.
	
	In each selected interval, $f$ consists of $4c^{t-1}$
	copies of $c^{t-1-k}f_*$ up to sign. Thus
	\[
	\|f\|_{C^r}
	\le c^{t-1-k}(4c^{t-1})^r\|f_*\|_{C^r}
	\le A^{C_r(t+1)}.
	\]
	Each copy vanishes near both endpoints of its interval. Therefore,
	the same estimate holds when we extend $f$ by
	zero. Since $H_f^{\pm1}(s,w)=(s\pm f(w),w)$, we obtain
	\[
	M_r(H_f)\le C_r(t+1)\log A.
	\]
	
	Write $V^{(\nu)}$ for the map $V$ used to define $B_\nu$
	in Section~\ref{rep}. Recall that on the whole cylinder,
	\[
	B_\nu=UV^{(\nu)}U^{-1}(V^{(\nu)})^{-1}
	=H_fV^{(\nu)}H_f^{-1}(V^{(\nu)})^{-1}.
	\]
	Thus we can estimate $B_\nu$ using $H_f$, even though
	we only know that $U=H_f$ on $|s|<1$. Since
	\[
	\widehat U=(\beta_1 B_1\beta_1^{-1})
	(\beta_0 B_0\beta_0^{-1})
	\]
	and each $\beta_\nu$ is a product of $21$ factors, we have
	\[
	M_r(\widehat U)
	\le 4M_r(H_f)+2\sum_{\nu=0}^1
	\bigl(M_r(V^{(\nu)})+M_r(\beta_\nu)\bigr)
	\le C_r(t+1)\log A.
	\]
	
	\smallskip
	\minorheading{The product of the first $j$ maps.}
	
	After $t$ steps, we have $m_t$ factors.
	Let $M_{r,t}$ be the maximum of $M_r(P)$ over
	all products $P$ of the two forms in part~(iii)
	of Lemma~\ref{copy}, with $m=m_t$ and
	$1\le j\le m_t$.
	
	To see what happens when we stop after $j$ maps, write
	\[
	\widehat U=
	\bigl(\beta_1 U V^{(1)} U^{-1} (V^{(1)})^{-1}\beta_1^{-1}\bigr)
	\bigl(\beta_0 U V^{(0)} U^{-1} (V^{(0)})^{-1}\beta_0^{-1}\bigr).
	\]
	Both $U$ and $U^{-1}$ occur twice. If we apply the maps from right to left and
	stop after $j$ factors, at most one of these
	four products is incomplete. Thus we use
	the bound $M_{r,t-1}$ at most once.
	For the complete products, we have already
	proved that
	\[
	M_r(U)=M_r(U^{-1})\le C_r t\log A.
	\]
	Moreover, for each of the other $88$ factors
	$P$, we have
	\[
	M_r(P)\le C_r\log A.
	\] The same argument applies to $\widehat U^{-1}$.
	
	It follows that
	\[
	M_{r,0}\le C_r\log A,\qquad
	M_{r,t}\le M_{r,t-1}+C_r(t+1)\log A.
	\]
	Summing over $1\le t\le k$ gives $M_{r,k}\le C_r(1+k)^2\log A$.
	Thus, for either product $P$ in part~(iii),
	\[
	\|D^rP\|_\infty+\|D^r(P^{-1})\|_\infty
	\le 2e^{M_{r,k}}\le A^{C'_r(1+k)^2}.
	\]
	This completes the proof of Lemma~\ref{copy}.\hfill$\square$
	
	\subsection{The construction of $J_i$}\label{grids}
	
	Now, we apply Lemma~\ref{copy} to the two maps
	$J_{i+1}$ and $J_i^\star$ in \eqref{nextmaps}.
	We use the same cells of length $p_{i+1}$ for both maps,
	but we choose two different functions $f_*$. In this subsection, we will use the first one to construct $J_{i+1}$ by induction. And after constructing $W_i$ in Section~\ref{quarter},
	we will use the second one to construct
	$J_i^\star$ in Section~\ref{turn}. Then we will
	use $J_i^\star$ and $W_i$ to obtain $\V_i$.
	
	\smallskip
	\minorheading{The initial map.}
	
	For each $i\ge i_0$, let $f_{0,i}$ be the
	function $f_0$ in Section~\ref{selection} with
	$\eta=\eta_i$. We extend $f_{0,i}$ by zero
	outside $[0,1]$.
	
	Recall that in Section~\ref{cells}, we divided
	$[0.49,0.51]$ into $M_0$ cells of equal length
	$p_{i_0}$. We number these cells from $0$ to
	$M_0-1$ in order of increasing height.
	
	In the $j$th cell $(y_-,y_-+p_{i_0})$, put
	\[
	\Theta_{i_0}(y):=(-1)^j b_{i_0}
	f_{0,i_0}\left(\frac{y-y_-}{p_{i_0}}\right).
	\]
	On the rest of $[0,1]$, put $\Theta_{i_0}=0$.
	We define
	\[
	J_{i_0}(x,y):=(x+\Theta_{i_0}(y),y).
	\]
	
	Since $M_0$ is even, we have
	\[
	\int_0^1\Theta_{i_0}(y)\,dy=0.
	\]
	We will use this property in Section~\ref{schedule}.
	
	\smallskip
	\minorheading{The induction step.}
	
	Suppose that we have already constructed
	$J_i(x,y)=(x+\Theta_i(y),y)$.
	
	Recall that in Section~\ref{cells}, in each
	cell $(y_-,y_-+p_i)$ of $\Theta_i$, we divided
	the interval
	\[
	(y_0,y_0+v_i),\qquad y_0=y_-+\frac{p_i}{4},
	\]
	into $4c_i^{k_i}$ new cells of equal length
	$p_{i+1}$.
	
	Let $\varepsilon_{i,j}\in\{-1,1\}$ be the sign
	of the $j$th copy in Lemma~\ref{copy}, where
	$0\le j<4c_i^{k_i}$.
	Recall that these signs depend only on $j$,
	$c_i$ and $k_i$.
	
	In the $j$th new cell
	\[
	(y_0+jp_{i+1},y_0+(j+1)p_{i+1}),
	\]
	we define
	\[
	\Theta_{i+1}(y):=
	\varepsilon_{i,j}b_{i+1}f_{0,i+1}(t'),
	\qquad
	t':=\frac{y-y_0-jp_{i+1}}{p_{i+1}}.
	\]
	On the rest of $[0,1]$, define $\Theta_{i+1}=0$.
	Then we define
	\[
	J_{i+1}(x,y):=(x+\Theta_{i+1}(y),y).
	\]
	
	This completes the construction of $J_i$
	for all $i\ge i_0$.
	And by construction, each $\Theta_i$ is smooth
	and has the form given in Section~\ref{selection}.
	
	\smallskip
	\minorheading{The product for $J_{i+1}$.}
	
	Now, we show that on $|x-x_0|<h_i$, the map
	$J_{i+1}$ can be seen as a product of
	$O(4^{k_i})$ maps of the form $V_p$ or
	$\widetilde V_p$.
	
	In Lemma~\ref{copy}, we take
	\[
	f_*:=\frac{b_{i+1}}{h_i}f_{0,i+1}.
	\]
	
	First, we check the assumptions on $f_*$.
	Since $e_i\sim1/Q_i$ and $\log A_i=O(t_{i-1})$,
	by \eqref{logden}, we have
	\[
	\frac{b_{i+1}}{h_i}
	=\frac{e_{i+1}A_i^4}{e_i A_{i+1}^3}
	=Q_{i+1}^{-1+o(1)}=o(\eta_i).
	\]
	Thus, for all sufficiently large $i$,
	\[
	\|f_*\|_\infty<\frac{\eta_i}{100}.
	\]
	Moreover, $f_*$ has compact support in $(0,1)$
	and, by Section~\ref{selection}, for every
	fixed integer $r\ge1$, we have
	\[
	\|f_*\|_{C^r}
	\le C_r\eta_{i+1}^{1-r}
	=C_r u_{i+1}^{10(r-1)}
	\le A_i^{C_r}.
	\]
	
	We apply Lemma~\ref{copy}  for
	$\rho=1$ and $\rho=-1$ separately and denote the two
	products by $U_+$ and $U_-$, respectively.
	
	Since $4c_i^{k_i}p_{i+1}=v_i$, in the $j$th
	new cell, we have
	\[
	t'=4c_i^{k_i}w-j.
	\]
	Since $U_+$ and $U_-$ have disjoint supports,
	by Lemma~\ref{copy}, for $|s|<1$, we have
	\[
	(U_+U_-)(s,w)
	=(s+\varepsilon_{i,j}f_*(t'),w).
	\]
	
	Since $x=x_0+h_i s$, we have
	\[
	\begin{aligned}
		x_0+h_i(s+\varepsilon_{i,j}f_*(t'))
		=x+\varepsilon_{i,j}b_{i+1}f_{0,i+1}(t')=x+\Theta_{i+1}(y).
	\end{aligned}
	\]
	Outside the new cells, $U_+U_-$ is
	the identity on $|s|<1$.
	
	Thus, for $|x-x_0|<h_i$, we have
	\[
	(U_+U_-)(x,y)
	=(x+\Theta_{i+1}(y),y)
	=J_{i+1}(x,y).
	\]
	
	\smallskip
	\minorheading{The intervals $I_i^0$.}
	
	Define
	\[
	I_{i_0}^0:=[0.49,0.51].
	\]
	Suppose that $I_i^0$ has already been chosen.
	Take any cell $(y_-,y_-+p_i)$ of $\Theta_i$
	contained in $I_i^0$ and define
	\[
	I_{i+1}^0:=[y_0,y_0+v_i],
	\qquad y_0=y_-+\frac{p_i}{4}.
	\]
	
	By construction, $I_{i+1}^0$ is the union of
	$4c_i^{k_i}$ consecutive cells of $\Theta_{i+1}$.
	Moreover, for $i>i_0$, we have
	\[
	|I_i^0|=v_{i-1}.
	\]
	By \eqref{meshlog} and \eqref{logden},
	\[
	\log\frac1{|I_i^0|}
	=\log\frac1{p_{i-1}}+\log A_{i-1}
	=O(u_i^{\Lambda+1}t_{i-1})=o(t_i).
	\]
	
	In conclusion, we construct the
	functions $\Theta_i$ and the maps $J_i$ by
	induction for all $i\ge i_0$.
	And we show that, on $|x-x_0|<h_i$,
	$J_{i+1}$ agrees with a product of $O(4^{k_i})$
	maps of the form $V_p$ or $\widetilde V_p$.
	Finally, we construct the intervals
	$I_i^0$ and estimated their lengths.

	\subsection{The construction of $W_i$}\label{quarter}
	
	In Section~\ref{grids}, we constructed the maps $J_i$.
	In this subsection, we will construct a smooth area-preserving diffeomorphism
	$W_i$ of $\A$ which makes a quarter turn on a smaller
	rectangle in each column.
	
	In Section~\ref{turn}, we will construct $J_i^\star$
	and use $J_i^\star$ and $W_i$ to obtain a map of the form
	\[
	\V_i(x,y)=(x,y+b_i^*(x)).
	\]
	
	\smallskip
	\minorheading{The choice of $w_i$.}
	
	In each column, we take a rectangle of width $w_i$
	and height $L_{i+1}=1-\lambda_{i+1}$.
	Put
	\[
	\Delta_i:=\ang{P_i\alpha},\qquad w_i^*:=h_i u_i^{-10}.
	\]
	We define
	\begin{equation}\label{matched}
		n_i:=\left\lceil\frac{L_{i+1}\Delta_i}{w_i^*p_i}\right\rceil,
		\qquad
		w_i:=\frac{L_{i+1}\Delta_i}{(n_i+1/(2A_i))p_i}.
	\end{equation}
	
	If $P_i=q_j$, then $q_{j+1}\le S_i$.
	By the properties of continued fractions,
	\[
	\frac{1}{2S_i}<\frac{1}{P_i+q_{j+1}}<\Delta_i
	<\frac{1}{q_{j+1}}<\frac{1}{P_i}.
	\]
	Since $L_{i+1}>1/2$, $w_i^*<1$ and $p_i\le S_i^{-3u_i}$,
	by \eqref{matched} we have
	\[
	n_i>\frac{1}{4S_i p_i}\ge\frac14 S_i^{3u_i-1}
	\longrightarrow\infty,\qquad
	\frac{n_i-1}{n_i+1/(2A_i)}
	<\frac{w_i}{w_i^*}\le1.
	\]
	Hence, by Lemma~\ref{lem:celllengths},
	\[
	w_i\sim w_i^*=h_i u_i^{-10}=Q_i^{-1+o(1)}.
	\]
	
	\smallskip
	\minorheading{The rectangles and the map $W_i$.}
	
	Fix $0\le l<Q_i$ and put $x_0:=x_{i,l}+e_i/5$.
	In the column $\mathcal Q_{i,l}$, we take the rectangle
	\[
	\ang{x-x_0}<\frac{w_i}{2},\qquad
	y\in\Ie_{i+1}=[\lambda_{i+1},1].
	\]
	Since $w_i\le h_i=e_i/A_i^4$, this rectangle lies in
	$\mathcal Q_{i,l}$ for all sufficiently large $i$.
	We use real coordinates for the angle in this column and define
	\[
	s:=\frac{x-x_0}{w_i}+\frac12,\qquad
	t:=\frac{y-\lambda_{i+1}}{L_{i+1}},\qquad
	\gamma:=\frac{d_{i+1}}{10}.
	\]
	We call $[\gamma,1-\gamma]^2$ in the coordinates $(s,t)$
	the \emph{inner rectangle}. We want $W_i$ to be the identity
	outside the larger rectangles and near their boundaries,
	and to satisfy \(W_i(s,t)=(t,1-s)\) on the inner rectangle.

	\smallskip
	\minorheading{The definition of $W_i$.}
	
	We use the coordinates $X=2s-1$ and $Y=2t-1$
	on the square $[-1,1]^2$. Define
	\[
	m:=\left\lceil\frac{100}{\gamma}\right\rceil,\qquad
	b:=(X^{2m}+Y^{2m})^{1/(2m)}.
	\]
	For $(X,Y)\ne(0,0)$, let $\varphi$ be the polar angle.
	And define
	\[
	g(\varphi):=\cos^{2m}\varphi+\sin^{2m}\varphi,\qquad
	a(\varphi):=g(\varphi)^{-1/(2m)}.
	\]
	Then $(X,Y)=b\,a(\varphi)(\cos\varphi,\sin\varphi)$.
	And we define
	\[
	Z_m:=\int_0^{2\pi}a(\phi)^2\,d\phi,\qquad
	\vartheta(\varphi):=\frac{1}{Z_m}
	\int_0^\varphi a(\phi)^2\,d\phi.
	\]
	Since $\vartheta'>0$ and
	$\vartheta(\varphi+2\pi)=\vartheta(\varphi)+1$,
	we can use $\vartheta$ as an angle modulo one.
	
	Choose a smooth function $\chi_\gamma:[0,\infty)\to[0,1]$
	such that
	\[
	\chi_\gamma(b)=
	\begin{cases}
		1,& b\le 1-\gamma/2,\\
		0,& b\ge 1-\gamma/8.
	\end{cases}
	\]
	By rescaling a fixed smooth function, we may take
	$\|\chi_\gamma^{(j)}\|_\infty\le C_j\gamma^{-j}$ for $j\ge1$.
	We fix the origin and define $W_i$ at all other points by
	\[
	W_i(b,\vartheta):=
	\left(b,\vartheta-\frac14\chi_\gamma(b)\right).
	\]
	
	Now, we prove the following properties of $W_i$.
	
	\begin{lemma}\label{lem:quarterturn}
		The map $W_i$ is a smooth area-preserving
		diffeomorphism of $\A$ with the following
		properties.
		
		\begin{enumerate}[label=\textup{(\roman*)},itemsep=2pt]
			\item $W_i$ is the identity outside the
			rectangles and near their boundaries.
			More precisely, in each rectangle,
			$W_i(s,t)=(s,t)$ whenever
			\(
			\min\{s,1-s,t,1-t\}\le\frac{\gamma}{16}
			\).
			In particular, $W_i=\id$ on $\T\times E_{i+1}$.
			
			\item For each $0\le l<Q_i$, we have
			\[
			W_i(R^lz)=R^lW_i(z),
			\qquad z\in\mathcal Q_{i,0}.
			\]
			
			\item On each inner rectangle, we have
			\[
			W_i(s,t)=(t,1-s).
			\]
		\end{enumerate}
	\end{lemma}
	
	\begin{proof}
		For each fixed $0<b<1$, since
		\(
		\max\{|X|,|Y|\}\le b<1
		\), the curve
		\[
		X^{2m}+Y^{2m}=b^{2m}
		\]
		lies in $(-1,1)^2$.
		By our construction, $W_i$ preserves each of
		these curves and is the identity for
		$b\ge1-\gamma/8$.
		Moreover, for $b>0$, we have
		\[
		W_i^{-1}(b,\vartheta)
		=\left(b,\vartheta+\frac14\chi_\gamma(b)\right).
		\]
		
		If $\min\{s,1-s,t,1-t\}\le\gamma/16$, then
		\[
		b\ge\max\{|2s-1|,|2t-1|\}
		\ge1-\frac{\gamma}{8}.
		\]
		Thus $\chi_\gamma(b)=0$, which proves (i).
		
		Since we use the same map in the coordinates
		$(s,t)$ in every rectangle, (ii) follows
		directly from the construction.
		
		Now, we prove (iii). Since $a$ has period
		$\pi/2$, we have
		\[
		\begin{aligned}
			\vartheta(\varphi)-\vartheta(\varphi-\pi/2)
			=\frac1{Z_m}
			\int_{\varphi-\pi/2}^{\varphi}a(\phi)^2\,d\phi=\frac14.
		\end{aligned}
		\]
		For $0<b\le1-\gamma/2$, we have
		$\chi_\gamma(b)=1$. Thus
		\[
		W_i(b,\vartheta)
		=\left(b,\vartheta-\frac14\right).
		\]
		In the coordinates $(X,Y)$, this gives
		\[
		W_i(X,Y)=(Y,-X).
		\]
		In particular, $W_i$ and $W_i^{-1}$ are
		smooth at the origin.
		
		On each inner rectangle, we have
		\[
		|X|,|Y|\le1-2\gamma.
		\]
		By the choice of $m$, we obtain
		\[
		b=(X^{2m}+Y^{2m})^{1/(2m)}
		\le2^{1/(2m)}(1-2\gamma)<1-\frac{\gamma}{2}.
		\]
		Hence
		\[
		W_i(s,t)
		=\left(\frac{Y+1}{2},\frac{1-X}{2}\right)
		=(t,1-s).
		\]
		This proves (iii).
		
		Finally, by the definition of $\vartheta$, we have
		\[
		dx\wedge dy
		=\frac{w_iL_{i+1}}4\,dX\wedge dY
		=\frac{w_iL_{i+1}}4 Z_m b\,db\wedge d\vartheta.
		\]
		Since
		\[
		W_i(b,\vartheta)
		=\left(b,\vartheta-\frac14\chi_\gamma(b)\right),
		\]
		it is easy to see that $W_i$ preserves area on $\A$.
	\end{proof}
	
	By Lemma~\ref{lem:quarterturn}~(iii), on each
	inner rectangle, the height of the image of
	$(x,y)$ under $W_i$ is
	\[
	y'(x)=\lambda_{i+1}+L_{i+1}(1-s).
	\]
	
	Suppose that two points in the same inner
	rectangle satisfy $|x_2-x_1|=\Delta_i$.
	By \eqref{matched} and $p_i=A_iv_i$, we have
	\[
	\begin{aligned}
		|y'(x_2)-y'(x_1)|
		=\frac{L_{i+1}\Delta_i}{w_i}=\left(n_i+\frac1{2A_i}\right)p_i=n_ip_i+\frac{v_i}{2}.
	\end{aligned}
	\]
	In particular,
	\[
	2A_i|y'(x_2)-y'(x_1)|=(2A_in_i+1)p_i.
	\]
	We will use these two equalities in
	Section~\ref{undo}.

	\smallskip
	\minorheading{Derivative estimates for $W_i$.}
	
	Fix an integer $r\ge1$. In the square, we only need
	to consider $1-\gamma/2\le b\le1-\gamma/8$.
	Put $M:=\max\{|\cos\varphi|,|\sin\varphi|\}$.
	For
	$1\le j\le r$ and all sufficiently large $i$, we have
	\[
	|g^{(j)}(\varphi)|\le C_j m^j M^{2m-j}
	\le C_j m^j g(\varphi).
	\]
	Since $a=g^{-1/(2m)}$ and $1\le a\le\sqrt2$, we obtain
	\[
	\|a^{(j)}\|_\infty\le C_j m^j,\qquad
	\vartheta'(\varphi)=\frac{a(\varphi)^2}{Z_m}\ge\frac{1}{4\pi}.
	\]
	Thus, the derivatives of $\vartheta$ and its inverse of
	order $r$ are bounded by a power of $m$.
	Since $b\ge1/2$, the same holds for the change of
	coordinates $(X,Y)\mapsto(b,\vartheta)$ and its inverse.
	Using $m=O(1/\gamma)$ and the bounds on $\chi_\gamma^{(j)}$,
	we obtain in the coordinates $(X,Y)$ 
	\[
	\|D^r W_i\|_\infty+\|D^r(W_i^{-1})\|_\infty
	\le C_r\gamma^{-C_r}.
	\]
	
	Finally, we return to the coordinates $(x,y)$ using
	\[
	x=x_0+\frac{w_i}{2}X,\qquad
	y=\lambda_{i+1}+\frac{L_{i+1}}{2}(Y+1).
	\]
	Since $L_{i+1}>1/2$, we have
	\[
	\|D^r W_i\|_\infty+\|D^r(W_i^{-1})\|_\infty
	\le C_r w_i^{-r}\gamma^{-C_r}\le Q_i^{C_r},
	\]
	where the last inequality follows from $w_i=Q_i^{-1+o(1)}$
	and $\gamma^{-1}=10u_{i+1}^6=Q_i^{o(1)}$.
	
	In conclusion, we have constructed $W_i$ and
	proved some properties that will be used below.

	\subsection{The construction of \texorpdfstring{$J_i^\star$ and $\V_i$}{Ji* and Vi}}
	\label{turn}
	
	In this subsection, we will construct
	\[
	J_i^\star(x,y)=(x+\Theta_i^\star(y),y),\qquad
	\V_i(x,y)=(x,y+b_i^*(x)).
	\]
	We use the same cells and signs as for $\Theta_{i+1}$ in
	Section~\ref{grids}, and change only the function that we
	copy on each new cell. Then, we use $W_i$
	from Section~\ref{quarter} to obtain $\V_i$ from $J_i^\star$.
	
	\smallskip
	\minorheading{The function $\omega_{i+1}$.}
	
	Let $\omega$ be the function of period one defined on $[0,1]$ by
	\[
	\omega(t):=
	\begin{cases}
		4t,&0\le t\le 1/4,\\
		2-4t,&1/4\le t\le 3/4,\\
		4t-4,&3/4\le t\le 1.
	\end{cases}
	\]
	We smooth $\omega$ and make it zero near $0$ and $1$. Define $\eps_j:=u_j^{-60}$ for $j\ge i_0$.
	
	Let $\zeta$ be a smooth even function with compact support
	in $(-1,1)$ such that $\zeta\ge0$ and $\int_{\mathbb R}\zeta=1$.
	Choose a smooth function $\chi:\mathbb R\to[0,1]$ such that
	\[
	\chi(t)=
	\begin{cases}
		1,&\eps_{i+1}\le t\le1-\eps_{i+1},\\
		0,&t\le\eps_{i+1}/4\ \text{or}\ t\ge1-\eps_{i+1}/4.
	\end{cases}
	\]
	By rescaling a fixed smooth function, we may take
	$\|\chi^{(r)}\|_\infty\le C_r\eps_{i+1}^{-r}$ for $r\ge1$.
	Then we define
	\[
	\omega_{i+1}(t):=\chi(t)\int_{-1}^1
	\omega\left(t-\frac{\eps_{i+1}}{10}z\right)\zeta(z)\,dz.
	\]
	
	\smallskip
	\minorheading{The construction of $J_i^\star$.}
	
	In each cell $(y_-,y_-+p_i)$ of $\Theta_i$, put
	$y_0:=y_-+p_i/4$. As in Section~\ref{grids}, the $j$th new cell is
	\[
	(y_0+jp_{i+1},y_0+(j+1)p_{i+1}),\qquad 0\le j<4c_i^{k_i}.
	\]
	Let $\varepsilon_{i,j}$ be the sign of the $j$th copy
	in $\Theta_{i+1}$. On this new cell, we put
	\[
	\Theta_i^\star(y):=\varepsilon_{i,j}
	\frac{w_i d_{i+1}}{L_{i+1}}\,\omega_{i+1}(t'),
	\qquad
	t':=\frac{y-y_0-jp_{i+1}}{p_{i+1}}.
	\]
	On the rest of $[0,1]$, put $\Theta_i^\star=0$. We define
	\[
	J_i^\star(x,y):=(x+\Theta_i^\star(y),y).
	\]
	
	\smallskip
	\minorheading{The construction of $\V_i$.}
	
	Fix a column $\mathcal Q_{i,l}$. As in Section~\ref{quarter}, define
	\[
	x_0:=x_{i,l}+\frac{e_i}{5},\qquad
	s:=\frac{x-x_0}{w_i}+\frac12,\qquad
	y'(x):=\lambda_{i+1}+L_{i+1}(1-s).
	\]
	On the inner rectangle, $y'(x)$ is the height of $W_i(x,y)$.
	
	For $|s-1/2|\le1/20$, we define
	\[
	b_i^*(x):=\frac{L_{i+1}}{w_i}\Theta_i^\star(y'(x)).
	\]
	For these angles and all $y\in\mathbb R$, define
	\[
	\V_i(x,y):=(x,y+b_i^*(x)),\qquad
	\V_i^{-1}(x,y)=(x,y-b_i^*(x)).
	\]
	
	Since $\lambda_{i+1}<1/25$, we have
	\[
	y'(x)\in[0.49,0.51]
	\quad\Longrightarrow\quad
	|s-1/2|<1/20.
	\]
	
	Since $y'(x)$ has slope $-L_{i+1}/w_i$, we can see that
	the intervals of angles corresponding to
	an old cell and a new cell have lengths
	\[
	\Pi_i:=\frac{w_i p_i}{L_{i+1}},\qquad
	\tau_i:=\frac{w_i p_{i+1}}{L_{i+1}},
	\]
	respectively.
	
	This completes the construction of $J_i^\star$
	and $\V_i$. Now, we prove some properties of
	these two maps.
	
	\smallskip
	\minorheading{The product for $J_i^\star$.}
	
	First, we work in $\mathcal Q_{i,0}$ with $x_0=x_{i,0}+e_i/5$.
	In Lemma~\ref{copy}, we take
	\begin{equation}\label{wave}
		f_*:=\frac{w_i d_{i+1}}{h_i L_{i+1}}\,\omega_{i+1}.
	\end{equation}
	By construction, $\omega_{i+1}$ is smooth and has compact
	support in $(0,1)$. Since $|\omega|\le1$ and $\int\zeta=1$,
	we have $\|\omega_{i+1}\|_\infty\le1$.
	By \eqref{matched}, $w_i\le h_i u_i^{-10}=h_i\eta_i$. Hence, for all sufficiently large $i$,
	\[
	\|f_*\|_\infty\le\frac{\eta_i d_{i+1}}{L_{i+1}}
	<\frac{\eta_i}{100}.
	\]
	After a change of variables in the integral defining
	$\omega_{i+1}$, we can differentiate $\zeta$ instead of $\omega$.
	Thus, for every fixed integer $r\ge1$,
	\[
	\|f_*\|_{C^r}\le\|\omega_{i+1}\|_{C^r}
	\le C_r\eps_{i+1}^{-r}
	=C_r u_{i+1}^{60r}\le A_i^{C_r}.
	\]
	
	We apply Lemma~\ref{copy} for $\rho=1$ and
	$\rho=-1$ separately and denote the two products by $U_+^\star$ and
	$U_-^\star$. Their supports are disjoint.
	As in Section~\ref{grids}, for $|x-x_0|<h_i$, the change in
	$x$ in the $j$th new cell is
	\[
	\varepsilon_{i,j}h_i f_*(t')
	=\varepsilon_{i,j}\frac{w_i d_{i+1}}{L_{i+1}}\,\omega_{i+1}(t')
	=\Theta_i^\star(y).
	\]
	Outside the new cells, both products are the identity on
	this strip. Thus
	\[
	(U_+^\star U_-^\star)(x,y)=J_i^\star(x,y)
	\qquad\text{for }|x-x_0|<h_i.
	\]
	Together they use $O(4^{k_i})$ factors. Since $w_i\le h_i$,
	this strip contains the whole rectangle for $W_i$.
	Since $J_i^\star$ commutes with $R$, in $\mathcal Q_{i,l}$ we have
	\[
	(R^l U_+^\star U_-^\star R^{-l})(x,y)=J_i^\star(x,y)
	\qquad\text{for }\ang{x-x_{i,l}-e_i/5}<h_i.
	\]
	
	\smallskip
	\minorheading{Properties of $b_i^*$ and $\V_i$.}
	
	\begin{lemma}\label{lem:heightchange}
		Fix a column $\mathcal Q_{i,l}$. We have $|b_i^*(x)|\le d_{i+1}$
		for $|s-1/2|\le1/20$. The following properties also hold.
		\begin{enumerate}[label=\textup{(\roman*)},itemsep=2pt]
			\item If $|s-1/2|\le1/20$ and both $z=(x,y)$ and $\V_i(z)$
			lie in the same inner rectangle, then
			\begin{equation}\label{rotate}
				J_i^\star W_i(z)=W_i\V_i(z).
			\end{equation}
			
			\item If $y'(x),y'(x+\Pi_i)\in I_i^0$, then
			\[
			b_i^*(x+\Pi_i)=b_i^*(x).
			\]
			
			\item Fix a new cell $I$ and let $X$ be uniformly
			distributed on the interval
			\[
			\{x:y'(x)\in I\},
			\]
			whose length is $\tau_i$. There is a random variable $Z$ on the same probability
			space, uniformly distributed on $[-d_{i+1},d_{i+1}]$,
			such that
			\[
			\mathbb P\bigl(b_i^*(X)\ne Z\bigr)\le 6\eps_{i+1}.
			\]
		\end{enumerate}
	\end{lemma}
	
	\begin{proof}
		Since $\omega_{i+1}$ vanishes near $0$ and $1$, both
		$\Theta_i^\star$ and $b_i^*$ are smooth.
		If $y'(x)$ lies in the $j$th new cell, then
		\[
		b_i^*(x)=\varepsilon_{i,j}d_{i+1}\omega_{i+1}(t'(x)),
		\qquad t'(x):=\frac{y'(x)-y_0-jp_{i+1}}{p_{i+1}}.
		\]
		If $y'(x)$ lies outside the new cells, then $b_i^*(x)=0$.
		Thus $|b_i^*(x)|\le d_{i+1}$.
		
		\needspace{8\baselineskip}
		To prove (i), put
		\[
		x'(y):=x_0-\frac{w_i}{2}
		+\frac{w_i}{L_{i+1}}(y-\lambda_{i+1}).
		\]
		By the formula for $W_i$ in Section~\ref{quarter},
		$W_i(x,y)=(x'(y),y'(x))$ on the inner rectangle.
		Hence
		\[
		\begin{aligned}
			W_i\V_i(x,y)
			&=\bigl(x'(y+b_i^*(x)),y'(x)\bigr)=\left(x'(y)+\frac{w_i}{L_{i+1}}b_i^*(x),y'(x)\right)\\
			&=\bigl(x'(y)+\Theta_i^\star(y'(x)),y'(x)\bigr)
			=J_i^\star W_i(x,y).
		\end{aligned}
		\]
		
		To prove (ii), recall that $I_i^0$ is a union of
		consecutive cells of $\Theta_i$. By Lemma~\ref{copy},
		$\varepsilon_{i,j}$ depends only on $j$, $c_i$ and $k_i$.
		Thus $\Theta_i^\star$ has the same signed copies in every
		old cell and is zero outside the new cells. Hence, we have
		\[
		\Theta_i^\star(y+p_i)=\Theta_i^\star(y)
		\qquad\text{if }y,y+p_i\in I_i^0.
		\]
		Since $y'(x+\Pi_i)=y'(x)-p_i$, this proves (ii).
		
		To prove (iii), fix the $j$th new cell. As $x$ runs over the
		corresponding interval of length $\tau_i$, $t'(x)$ decreases
		linearly from $1$ to $0$. Thus $t'(X)$ is uniform on $[0,1]$.
		Define
		\[
		Z:=\varepsilon_{i,j}d_{i+1}\omega(t'(X)).
		\]
		Almost every value in $(-1,1)$ has two preimages under
		$\omega$ in $[0,1]$. At both preimages, $|\omega'|=4$.
		Hence, for any interval $B\subset[-1,1]$,
		\[
		\mathbb P\bigl(\omega(t'(X))\in B\bigr)
		=\frac{|B|}{4}+\frac{|B|}{4}=\frac{|B|}{2}.
		\]
		Thus $Z$ is uniform on $[-d_{i+1},d_{i+1}]$ for either sign.
		
		Put
		\[
		E:=\left\{t\in[0,1]:
		\dist\bigl(t,\{0,1/4,3/4,1\}\bigr)<\eps_{i+1}\right\}.
		\]
		For $t\in[0,1]\setminus E$, we have $\chi(t)=1$ and
		$\omega$ is affine on $[t-\eps_{i+1}/10,t+\eps_{i+1}/10]$.
		Since $\zeta$ is even, $\int_{-1}^1 z\zeta(z)\,dz=0$.
		Thus $\omega_{i+1}(t)=\omega(t)$ for every such $t$.
		It follows that
		\[
		\mathbb P\bigl(b_i^*(X)\ne Z\bigr)
		\le\mathbb P\bigl(t'(X)\in E\bigr)=|E|
		\le 6\eps_{i+1}.\qedhere
		\]
	\end{proof}
	
	In this subsection, we have constructed $J_i^\star$
	and $\V_i$ and proved the relation \eqref{rotate}
	between these two maps.
	
	We will use the periodicity in part~(ii) of
	Lemma~\ref{lem:heightchange} in Section~\ref{undo}
	and the distribution estimate in part~(iii)
	in the proof of Lemma~\ref{paths}.
	
	\subsection{Choosing two columns at step
		\texorpdfstring{$i+1$}{i+1}}\label{undo}
	
	In Section~\ref{turn}, we have completed the
	construction of $\V_i$. Recall that in Section~\ref{ordinary}, we will
	use $\V_i$ to construct $K_{i+1}$.
	To do that,
	we need one more property of the function
	$b_i^*$.
	
	In this subsection, we will show that in each
	block at step $i+1$, we can choose two columns
	such that $b_i^*$ is the same on these two
	columns after translating one column onto
	the other.
	Fix a column at step $i$. Let $y'(x)$ and
	$b_i^*(x)$ be as in Section~\ref{turn} for
	this column.
	
	The following lemma gives the properties that
	we need these two columns to satisfy.
	\begin{lemma}\label{lem:twocolumns}
		Let $i$ be sufficiently large. In any block at step $i+1$,
		let $G_1$ and $G_2$ be two sets of consecutive column
		indices such that
		\[
		|G_1|=|G_2|=2A_iP_i+1,\qquad \max G_1<\min G_2.
		\]
		Then we can choose $l\in G_1$ and $l'\in G_2$ with
		the following properties.
		\begin{enumerate}[label=\textup{(\roman*)},itemsep=2pt]
			\item For each $r\in\{l,l'\}$, there is a selected interval
			$I_r\subset I_i^0$ such that
			\[
			y'(x_{i+1,r}+\xi)\in I_r
			\qquad\text{for all }|\xi|\le\frac{3e_{i+1}}{2}.
			\]
			\item We have $l'\equiv l\pmod{2A_iP_i}$ and
			\[
			b_i^*(x_{i+1,l}+\xi)=b_i^*(x_{i+1,l'}+\xi)
			\qquad\text{for all }|\xi|\le\frac{3e_{i+1}}{2}.
			\]
		\end{enumerate}
	\end{lemma}
	
	\begin{proof}
		\minorheading{Some preliminary estimates.}
		
		Recall from Section~\ref{times} that
		$U_{i+1}=\lfloor P_i^{3/2}\rfloor$. By \eqref{logden},
		$\log A_i=O(t_{i-1})=o(t_i)$. Since $Q_i<P_i$ and
		$\Delta_i=\ang{P_i\alpha}<1/P_i$, we have
		\[
		\frac{2A_iP_i+1}{U_{i+1}}=P_i^{-1/2+o(1)}\longrightarrow0,
		\qquad
		\frac{U_{i+1}}{P_i}\Delta_i<P_i^{-1/2}.
		\]
		
		We also have
		\begin{equation}\label{drift}
			\frac{2}{P_i}+\frac{U_{i+1}}{P_i}\Delta_i
			=o(w_i|I_i^0|),\qquad e_{i+1}=o(w_i v_i).
		\end{equation}
		Indeed, by Sections~\ref{grids} and~\ref{quarter},
		$w_i|I_i^0|=Q_i^{-1+o(1)}$. Thus, the first relation in \eqref{drift}
		follows from \eqref{Pdenom}, since $\log P_i/t_i\to\infty$.
		By \eqref{meshlog} and \eqref{logden},
		\[
		\log\frac1{w_i v_i}
		=\log\frac1{w_i}+\log\frac1{p_i}+\log A_i
		=O(u_i^{\Lambda+1}t_i)=o(t_{i+1}).
		\]
		Since $e_{i+1}\sim1/Q_{i+1}$, this proves the second relation in \eqref{drift}.
		
		\smallskip
		\minorheading{The choice of the first column.}
		
		Let $\bar x$ be the midpoint of the interval of angles
		corresponding to $I_i^0$. Since $y'(x)$ has slope
		$-L_{i+1}/w_i$, we have
		\[
		\{x:y'(x)\in I_i^0\}
		=\left[\bar x-\frac{w_i|I_i^0|}{2L_{i+1}},
		\bar x+\frac{w_i|I_i^0|}{2L_{i+1}}\right].
		\]
		
		Among the first $P_i$ indices in $G_1$, let $l_0$ be
		the least index such that
		\[
		\ang{x_{i+1,l_0}-\bar x}<\frac{2}{P_i}.
		\]
		To see that $l_0$ exists, put $x_*:=x_{i+1,\min G_1}$
		and let $p/P_i$ be the convergent of $\alpha$ with denominator $P_i$.
		Since $p$ and $P_i$ are relatively prime,
		the $P_i$ points
		\(
		x_*+\frac{rp}{P_i}\), \(0\le r<P_i,
		\)
		divide $\T$ into $P_i$ intervals of equal
		length $1/P_i$. Since
		\[
		\ang{(x_*+r\alpha)-(x_*+rp/P_i)}
		\le r\left|\alpha-\frac{p}{P_i}\right|\le\Delta_i,
		\]
		one of the first $P_i$ centres is at distance at most
		$1/(2P_i)+\Delta_i<2/P_i$ from $\bar x$.
		
		For any index $r$ in the block with $r\equiv l_0\pmod{P_i}$
		and any $|\xi|\le3e_{i+1}/2$, by \eqref{drift} and $v_i\le p_i\le |I_i^0|$, we have
		\[
		\ang{x_{i+1,r}+\xi-\bar x}
		\le\frac{2}{P_i}+\frac{U_{i+1}}{P_i}\Delta_i
		+\frac{3e_{i+1}}2=o(w_i|I_i^0|).
		\]
		Thus $y'(x_{i+1,r}+\xi)\in I_i^0$ for all these $r$ and $\xi$.
		We use real coordinates for the angle near $\bar x$.
		
		Consider the $2A_i$ centres
		\[
		X_j:=x_{i+1,l_0+jP_i},\qquad 0\le j<2A_i.
		\]
		All these indices belong to $G_1$, since
		\[
		l_0+(2A_i-1)P_i\le\min G_1+2A_iP_i-1<\max G_1.
		\]
		Write $P_i\alpha-p=\sigma\Delta_i$, where $\sigma\in\{-1,1\}$.
		Then $X_j=X_0+\sigma j\Delta_i$.
		Since $\Pi_i=w_i p_i/L_{i+1}$ and $p_i=A_i v_i$,
		\eqref{matched} gives
		\[
		\Delta_i=\left(n_i+\frac{1}{2A_i}\right)\Pi_i,\qquad
		\frac{L_{i+1}}{w_i}\Delta_i=n_i p_i+\frac{v_i}{2}.
		\]
		Hence, we have
		\[
		y'(X_j)=y'(X_0)-\sigma j\left(n_i p_i+\frac{v_i}{2}\right)
		\equiv y'(X_0)-\sigma j\frac{v_i}{2}\pmod{p_i}.
		\]
		Since $2A_i(v_i/2)=p_i$, the $2A_i$ points
		\(
		y'(X_j)\), \(0\le j<2A_i,
		\)
		divide the circle $\mathbb R/p_i\mathbb Z$
		into $2A_i$ intervals of equal length $v_i/2$.
		
		In each cell in $I_i^0$, the middle half of the selected
		interval is
		\[
		\left[y_0+\frac{v_i}{4},y_0+\frac{3v_i}{4}\right].
		\]
		Since $I_i^0$ is a union of consecutive cells of length
		$p_i$, these intervals coincide modulo $p_i$. Each has
		length $v_i/2$, so at least one of the heights $y'(X_j)$
		lies in one of them. Take the least such $j$ and put
		$l:=l_0+jP_i$. For $|\xi|\le3e_{i+1}/2$, by \eqref{drift},
		\[
		|y'(X_j+\xi)-y'(X_j)|
		=\frac{L_{i+1}}{w_i}|\xi|
		\le\frac{3L_{i+1}e_{i+1}}{2w_i}
		=o(v_i)<\frac{v_i}{4}.
		\]
		This proves (i) for $l$.
		
		\smallskip
		\minorheading{The choice of the second column.}
		
		Take the least $l'\in G_2$ such that $l'\equiv l\pmod{2A_iP_i}$.
		Such an index exists since $G_2$ contains $2A_iP_i+1$
		consecutive indices. Write $l'-l=2A_iP_i m$ with $m\ge1$.
		Then we have
		\[
		x_{i+1,l'}-x_{i+1,l}
		=\sigma 2A_i m\Delta_i
		=\sigma m(2A_i n_i+1)\Pi_i.
		\]
		Since $l'\equiv l\equiv l_0\pmod{P_i}$, by the
		above calculation, we have
		$y'(x_{i+1,l}+\xi),\,y'(x_{i+1,l'}+\xi)\in I_i^0$
		for all $|\xi|\le 3e_{i+1}/2$.
		Their difference is
		\[
		y'(x_{i+1,l'}+\xi)-y'(x_{i+1,l}+\xi)
		=-\sigma m(2A_i n_i+1)p_i.
		\]
		Since the two heights differ by an integer
		multiple of $p_i$, they have the same fractional
		height (as defined in Section~\ref{selection}) in their respective cells.
		Thus (i) also holds for $l'$.
		
		Put $x:=x_{i+1,l}+\xi$ and $N:=m(2A_i n_i+1)$.
		Then
		\[
		x_{i+1,l'}+\xi=x+\sigma N\Pi_i.
		\]
		Since $y'$ is affine and
		$y'(x),\,y'(x+\sigma N\Pi_i)\in I_i^0$,
		for $0\le j\le N$, we have
		\[
		y'(x+\sigma j\Pi_i)
		=y'(x)-\sigma jp_i\in I_i^0.
		\]
		Thus, applying Lemma~\ref{lem:heightchange}~(ii)
		repeatedly, we obtain
		\[
		\begin{aligned}
			b_i^*(x_{i+1,l}+\xi)
			=b_i^*(x)=b_i^*(x+\sigma\Pi_i)
			=\cdots=b_i^*(x+\sigma N\Pi_i)=b_i^*(x_{i+1,l'}+\xi).
		\end{aligned}
		\]
		This proves (ii).
	\end{proof}
	
	By part~(i), the intervals of angles of length
	$\tau_i$ corresponding to the new cells cover
	the angular projection of each chosen column.
	We will use this fact in the proof of
	Lemma~\ref{paths}. And we will use part~(ii) in Section~\ref{targets}.
	
	\section{A random walk in height}\label{ordinary}
	
	Fix $i>i_0$. Recall from Section~\ref{times} that each block
	consists of $U_i$ consecutive columns.
	We will choose the blocks for the random walks
	in Section~\ref{segments}. In this section, for each such block,
	we will use the map
	$\V_{i-1}$ constructed in Section~\ref{turn}
	to construct random products of the form
	\[
	\mathcal K=B_{N_i-1}^{(i)}\cdots B_1^{(i)}B_0^{(i)},
	\]
	where $N_i$ is a positive integer to be chosen
	in Section~\ref{chain}. And in Section~\ref{segments}, we will use these
	products to define $K_i$ on most of the columns.
	
	For clarity, starting from a point $(x_0,y_0)$, in this section, we say
	each \emph{step} by
	\[
	(x_{j+1},y_{j+1}):=B_j^{(i)}(x_j,y_j),
	\qquad 0\le j<N_i.
	\]

	Recall Lemma~\ref{lem:heightchange}~(iii), let $X$ be uniformly distributed on the interval of angles corresponding to one new cell, then the change in height $b_{i-1}^*(X)$ under $\V_{i-1}$
	is nearly uniformly distributed on $[-d_i,d_i]$.
	
	To study how these products change the height
	of a point, we will introduce a random walk on $\Ie_i$.
	And we will start the random walk at the initial height
	of the point and use the above property to
	compare their final heights.
	
	\subsection{The maps for one step}\label{stepmaps}
	
	Write $u=u_i$, $e=e_i$ and $L=L_i$. Recall \eqref{changesizes} and put
	\[
	d=d_i=u^{-6},\qquad \delta=\delta_i=S_i^{-u},\qquad
	J:=[\lambda_i+3d,1-3d],\qquad \xi_i:=u^{-20}.
	\]
	In a column with left edge $x_{\rm left}$, use real coordinates
	for the angle and call $s=(x-x_{\rm left})/e$ the
	\emph{relative angle}.
	
	In this subsection, we will construct the map
	$B_j^{(i)}$ for each $0\le j<N_i$ and compute the
	change in height of a point under $B_j^{(i)}$.
	
	\smallskip
	\minorheading{The maps $S$ and $T$.}
	
	Fix $0\le j<N_i$. To construct $B_j^{(i)}$, we will first construct
	two random area-preserving diffeomorphisms
	$S$ and $T$ of $\A$. To do this, we choose three smooth functions
	$\zeta$, $\chi_S$ and $\chi_T$ which we will
	use to define $S$ and $T$.
	
	Choose a smooth function $\zeta:\mathbb R\to[0,1]$
	such that
	\[
	\zeta=1\quad\text{on }[\xi_i,1-\xi_i],\qquad
	\supp\zeta\subset[\xi_i/2,1-\xi_i/2].
	\]
	
	For $S$, choose a smooth function
	$\chi_S:\mathbb R\to[0,1]$ such that
	\[
	\chi_S=1\quad\text{on }[\lambda_i+d/2,1-d/2],
	\qquad
	\supp\chi_S\subset[\lambda_i+d/4,1-d/4].
	\]
	
	For $T$, choose a smooth function
	$\chi_T:\mathbb R\to[0,1]$ such that
	\[
	\chi_T=1\quad\text{on }J,\qquad
	\supp\chi_T\subset
	[\lambda_i+3d-\eps_i,1-3d+\eps_i].
	\]
	
	We may construct $\zeta$, $\chi_S$ and $\chi_T$
	by rescaling fixed smooth functions to control their derivatives. Now, we define the maps $S$ and $T$.
	
	For each block used for the random walk and
	each $0\le j<N_i$, we choose two triples of
	random variables, one for $S$ and the other
	for $T$. All these random variables are
	independent and uniformly distributed on $[-1,1]$.
	
	As in Section~\ref{compare}, we identify
	$\mathcal Q_{i,0}$ with $\mathcal Q_{i,l}$
	by $R^l$. And we construct $S$ and $T$
	on $\mathcal Q_{i,0}$.
	
	For $P=S$ or $T$, let $(A,B,C)$ be
	the triple chosen for $P$ and put $\chi=\chi_P$. Let $x_{\rm left}:=x_{i,0}-e/2$ be the left
	edge of $\mathcal Q_{i,0}$ and 
	\(
	s:=\frac{x-x_{\rm left}}{e}
	\) be the relative angle.
	Define
	\[
	\mathcal F(x,Y):=xY+\delta\zeta(s)\chi(Y)
	\left((A+Bs)Y+
	\frac12\left(1+\frac{\delta B}{e}\right)CY^2\right).
	\]
	
	For each $(x,y)\in\mathcal Q_{i,0}$, we define
	\[
	P(x,y):=(X,Y),
	\]
	where $X$ and $Y$ are determined by
	\[
	y=\frac{\partial\mathcal F}{\partial x}(x,Y),
	\qquad
	X=\frac{\partial\mathcal F}{\partial Y}(x,Y).
	\]
	Outside $\mathcal Q_{i,0}$, we take $P=\id$.

	\smallskip
	\minorheading{Properties of $S$ and $T$.}
	
	Now, we prove the following properties of $S$ and $T$.
	
	\begin{lemma}\label{lem:stepmaps}
		For all sufficiently large $i$, the maps $S$
		and $T$ are smooth area-preserving
		diffeomorphisms of $\A$.
		
		Let $P=S$ or $T$ and write $(X,Y)=P(x,y)$.
		Then the following properties hold.
		
		\begin{enumerate}[label=\textup{(\roman*)},itemsep=2pt]
			\item We have
			\[
			\supp P\subset
			\{(x,y)\in\mathcal Q_{i,0}:
			s\in\supp\zeta,\ y\in\supp\chi_P\}.
			\]
			In particular, $P$ is the identity near
			both vertical edges of $\mathcal Q_{i,0}$.
			
			\item For every fixed integer $r\ge1$, we have
			\[
			\|P-\id\|_{C^r}+\|P^{-1}-\id\|_{C^r}
			\le\delta Q_i^{C_r}.
			\]
			Moreover, the change in angle under $P$
			and $P^{-1}$ is $O(\delta u^{60})$.
			
			\item If $\zeta(s)=\chi_P(Y)=1$, then
			\begin{equation}\label{affinerandom}
				Y=\frac{y}{1+\delta B/e},\qquad
				X=x+\delta(A+Bs+Cy).
			\end{equation}
			In particular,
			\[
			|X-x|\le3\delta,\qquad
			|Y-y|\le\frac{2\delta}{e}.
			\]
		\end{enumerate}
	\end{lemma}
	
	\begin{proof}
		Write $\chi=\chi_P$. By the construction of
		$\zeta$ and $\chi$, for every fixed integer
		$r\ge1$, we have
		\[
		\|\zeta^{(r)}\|_\infty\le C_r u^{20r},
		\qquad
		\|\chi^{(r)}\|_\infty\le C_r u^{60r}.
		\]
		Since $e\sim1/Q_i$, $\delta=S_i^{-u}$
		and $S_i>Q_i$, we can see that for all sufficiently large $i$
		\[
		\mathcal F_{xY}
		=1+O(\delta Q_i u^{80})>\frac12.
		\]
		
		For each fixed $x$, the function
		$Y\mapsto\mathcal F_x(x,Y)$ is strictly
		increasing and is equal to $Y$ near $0$
		and $1$. Thus, for each $(x,y)\in\mathcal Q_{i,0}$,
		the equation
		\[
		y=\mathcal F_x(x,Y)
		\]
		determines a unique $Y\in[0,1]$.
		Then $X=\mathcal F_Y(x,Y)$.
		
		Similarly, for each fixed $Y$, the function
		$x\mapsto\mathcal F_Y(x,Y)$ is strictly
		increasing and is equal to $x$ near both
		vertical edges of $\mathcal Q_{i,0}$.
		Thus, given $(X,Y)$, we can determine $x$
		and $y$ uniquely.
		
		By the implicit function theorem, both $P$
		and $P^{-1}$ are smooth.
		Moreover, it is easy to see that $P(x,y)=(x,y)$
		if $s\notin\supp\zeta$ or $y\notin\supp\chi$.
		This proves (i).
		
		Since
		\[
		dx\wedge dy
		=\mathcal F_{xY}\,dx\wedge dY
		=dX\wedge dY,
		\]
		$P$ preserves area.
		
		To prove (ii), put
		\[
		G(x,Y):=\mathcal F(x,Y)-xY.
		\]
		By the above bounds on the derivatives of
		$\zeta$ and $\chi$, we have
		\[
		\|G\|_{C^{r+1}}\le\delta Q_i^{C_r}=o(1),
		\qquad
		\|G_Y\|_\infty=O(\delta u^{60}).
		\]
		Recall that
		\[
		Y-y=-G_x(x,Y),\qquad X-x=G_Y(x,Y).
		\]
		Since $\mathcal F_{xY}>1/2$, by implicit
		differentiation and induction on $r$, we obtain
		\[
		\|P-\id\|_{C^r}+\|P^{-1}-\id\|_{C^r}
		\le\delta Q_i^{C_r}.
		\]
		The estimate on the change in angle follows
		from $X-x=G_Y(x,Y)$. This proves (ii).
		
		Finally, if $\zeta(s)=\chi(Y)=1$, then
		$\zeta'(s)=\chi'(Y)=0$. By the definition
		of $\mathcal F$, we have
		\[
		y=\left(1+\frac{\delta B}{e}\right)Y,
		\qquad
		X=x+\delta\left(A+Bs+
		\left(1+\frac{\delta B}{e}\right)CY\right).
		\]
		This gives \eqref{affinerandom}.
		Since $|A|,|B|,|C|\le1$ and $\delta/e=o(1)$,
		we obtain
		\[
		|X-x|\le3\delta,\qquad
		|Y-y|\le\frac{2\delta}{e}.
		\]
		This proves (iii).
	\end{proof}
	
	\smallskip
	\minorheading{The construction of $B_j^{(i)}$.}
	
	Now, we construct $B_j^{(i)}$.
	Fix a block used for the random walk and let
	$0\le j<N_i$.
	In this block, we choose two columns
	$\mathcal Q_{i,\ell_j}$ and $\mathcal Q_{i,\ell'_j}$
	as in Lemma~\ref{lem:twocolumns} with $i-1$
	in place of $i$. We will specify the choice
	of $\ell_j=l_{2j+2}^+$ and $\ell'_j=l_{2j+2}^-$ in Section~\ref{targets}.
	We choose these two columns before choosing
	the random coefficients of $S$ and $T$.
	
	Write $\mathcal Q_{i,0}=I\times[0,1]$.
	Recall that in Section~\ref{turn}, we constructed
	the map
	\[
	\V_{i-1}(x,y)=(x,y+b_{i-1}^*(x)).
	\]
	
	Since $R^{\ell_j}\mathcal Q_{i,0}=\mathcal Q_{i,\ell_j}$,
	we define
	\[
	\V:=R^{-\ell_j}\V_{i-1}R^{\ell_j}.
	\]
	Thus, for $(x,y)\in I\times\mathbb R$, we have
	\[
	\V(x,y)=(x,y+b(x)),\qquad
	\V^{-1}(x,y)=(x,y-b(x)),
	\]
	where
	\(
	b(x):=b_{i-1}^*(x+\ell_j\alpha).
	\)
	
	We extend $T$ by the identity to all real
	heights. On $\mathcal Q_{i,0}$, we define
	\[
	B_j^{(i)}:=(\V^{-1}T\V)S.
	\]
	Outside $\mathcal Q_{i,0}$, we take both
	$\V^{-1}T\V$ and $B_j^{(i)}$ to be the identity.
	
	Now, we prove some properties of these maps.
	
	By Lemma~\ref{lem:twocolumns}~(ii), for each
	$x\in I$, we have
	\[
	b(x)=b_{i-1}^*(x+\ell_j\alpha)
	=b_{i-1}^*(x+\ell'_j\alpha).
	\]
	Thus, on $I\times\mathbb R$, we have
	\[
	\V=R^{-\ell_j}\V_{i-1}R^{\ell_j}
	=R^{-\ell'_j}\V_{i-1}R^{\ell'_j}.
	\]
	
	By Section~\ref{turn} and
	Lemma~\ref{lem:heightchange}, the function $b$
	is smooth and satisfies
	\(
	|b(x)|\le d.
	\)
	It is easy to see that $\V$ is a smooth
	area-preserving diffeomorphism of
	$I\times\mathbb R$.
	
	Since $\V$ does not change the angle, by
	Lemma~\ref{lem:stepmaps}~(i), $\V^{-1}T\V$
	is the identity near both vertical edges
	of $\mathcal Q_{i,0}$.
	
	Moreover, by the choice of $\chi_T$, we have
	\(
	\supp T\subset
	I\times[\lambda_i+3d-\eps_i,1-3d+\eps_i].
	\)
	Since $|b(x)|\le d$, we obtain
	\[
	\begin{aligned}
		\supp(\V^{-1}T\V)
		=\V^{-1}(\supp T)\subset I\times
		[\lambda_i+2d-\eps_i,1-2d+\eps_i].
	\end{aligned}
	\]
	We will use this property in
	Section~\ref{comparison}.
	
	Thus, both $\V^{-1}T\V$ and $B_j^{(i)}$ are smooth
	area-preserving diffeomorphisms of $\A$.
	Moreover, by Lemma~\ref{lem:stepmaps}~(ii),
	the change in angle under each of these
	two maps is $O(\delta u^{60})$.
	
	\smallskip
	\minorheading{The change in height under $B_j^{(i)}$.}
	
	To compare the final heights of a point under
	$\mathcal K$ and the random walk, we first
	estimate the change in height under each $B_j^{(i)}$.
	
	Recall that we write
	\(
	(x_{j+1},y_{j+1}):=B_j^{(i)}(x_j,y_j).
	\)
	Put
	\[
	(X_1,Y_1):=S(x_j,y_j),\qquad
	(X_2,Y_2):=T(X_1,Y_1+b(X_1)).
	\]
	Write $z_j:=(x_j,y_j)$. Since $B_j^{(i)}=(\V^{-1}T\V)S$,
	we have
	\[
	\V S(z_j)=(X_1,Y_1+b(X_1)),\quad
	T\V S(z_j)=(X_2,Y_2),\quad
	B_j^{(i)}(z_j)=(X_2,Y_2-b(X_2)).
	\]
	Thus
	\[
	y_{j+1}-y_j
	=b(X_1)-b(X_2)+(Y_1-y_j)+(Y_2-Y_1-b(X_1)).
	\]

	If $Y_1+b(X_1)\notin\supp\chi_T$, then
	$T$ fixes $(X_1,Y_1+b(X_1))$. Hence
	\[
	B_j^{(i)}(x_j,y_j)=S(x_j,y_j)=(X_1,Y_1).
	\]
	
	If \eqref{affinerandom} applies to both $S$
	and $T$, then by Lemma~\ref{lem:stepmaps}~(iii),
	we have
	\[
	|Y_1-y_j|\le\frac{2\delta}{e},\qquad
	|Y_2-Y_1-b(X_1)|\le\frac{2\delta}{e}.
	\]
	It follows that
	\[
	y_{j+1}-y_j
	=b(X_1)-b(X_2)+O(\delta/e).
	\]
	
	\subsection{A walk on the interval of heights}\label{chain}
	
	In Section~\ref{stepmaps}, we have constructed
	the maps $B_j^{(i)}$ and estimated the change in
	height under each $B_j^{(i)}$.
	Now, we want to study the distribution of
	the height of a point under the product
	\[
	\mathcal K=B_{N_i-1}^{(i)}\cdots B_0^{(i)}.
	\]
	
	To do this, in this subsection, we will
	define a random walk on $\Ie_i=[\lambda_i,1]$
	and study the distribution of the height
	after $N_i$ steps.
	
	\smallskip
	\minorheading{The random walk.}
	
	Let $\widehat y_0\in\Ie_i$ be the initial height.
	For each integer $j\ge0$, we choose two
	independent random variables $U_j^S$ and $U_j^T$,
	each uniformly distributed on $[-d,d]$.
	We make these choices independently at
	different steps.
	If $\widehat y_0$ is random, we also require
	these random variables to be independent of
	$\widehat y_0$.
	
	In Section~\ref{couple}, we will explain how
	to choose $U_j^S$ and $U_j^T$ together with the
	random map $B_j^{(i)}$ for $0\le j<N_i$.
	
	Recall that $J=[\lambda_i+3d,1-3d]$.
	Then we define the random walk by
	\[
	\widehat y_{j+1}:=
	\begin{cases}
		\widehat y_j+U_j^S-U_j^T,
		&\widehat y_j+U_j^S\in J,\\
		\widehat y_j,
		&\widehat y_j+U_j^S\notin J.
	\end{cases}
	\]
	We say that the $j$th step is \emph{accepted}
	in the first case and \emph{rejected} in the
	second case.
	
	Since $|U_j^S|,|U_j^T|\le d$, it is easy to see
	that
	\[
	\widehat y_j+U_j^S\in J
	\quad\Longrightarrow\quad
	\lambda_i+2d\le\widehat y_{j+1}\le1-2d.
	\]
	Moreover, if the initial height is at distance
	less than $2d$ from either endpoint of $\Ie_i$,
	then
	\[
	\widehat y_j=\widehat y_0\qquad\text{for all }j\ge0.
	\]
	
	\smallskip
	\minorheading{The operator $P$.}
	
	For a bounded measurable function $g$ on $\Ie_i$,
	we define an operator $P$ by
	\[
	Pg(y):=\mathbb E_y[g(\widehat y_1)],
	\qquad
	\bar g:=\frac1L\int_{\Ie_i}g(y)\,dy,
	\]
	where $\mathbb E_y$ denotes the expectation
	for the random walk starting at $\widehat y_0=y$.
	
	Since at each step we choose $U_j^S$ and $U_j^T$
	independently of all previous choices, we have
	\[
	P^Ng(y)=\mathbb E_y[g(\widehat y_N)].
	\]
	
	We take $N=N_i:=u^{14}$.
	Since $d_i=u^{-6}$ and $\eps_i=u^{-60}$,
	we have
	\begin{equation}\label{walkscales}
		N_i=u^{14},\qquad
		N_i d_i^2=u^2,\qquad
		\frac{N_i\eps_i}{d_i}=u^{-40}.
	\end{equation}
	
	\smallskip
	\minorheading{Properties of the random walk.}
	
	Now, we prove that the random walk preserves
	the uniform distribution on $\Ie_i$ and that
	$P^Ng$ is close to $\bar g$ in $L^2(\Ie_i)$.
	
	\begin{lemma}\label{walk}
		For all sufficiently large $i$, the following
		properties hold.
		\begin{enumerate}[label=\textup{(\roman*)},itemsep=2pt]
			\item If $\widehat y_0$ is uniformly distributed
			on $\Ie_i$, then $\widehat y_j$ is uniformly
			distributed on $\Ie_i$ for every $j\ge1$.
			
			\item For every bounded measurable function
			$g$ on $\Ie_i$, we have
			\[
			\|P^Ng-\bar g\|_2^2
			\le C\bigl(d+\exp(-cNd^2)\bigr)\|g\|_\infty^2
			\le 2Cu^{-6}\|g\|_\infty^2,
			\]
			where $c,C>0$ are independent of $i$ and $g$.
			Here the $L^2$ norm is taken with respect
			to Lebesgue measure on $\Ie_i$.
		\end{enumerate}
	\end{lemma}
	
	\begin{proof}
		\minorheading{Some properties of $P$.}
		
		For $t\in J$ and $y\in\Ie_i$, define
		\[
		mg(t):=\frac1{2d}\int_{t-d}^{t+d}g(z)\,dz,
		\qquad
		r(y):=1-\frac{|J\cap[y-d,y+d]|}{2d}.
		\]
		Here $r(y)$ is the probability that a step
		starting at $y$ is rejected.
		
		By the definition of the random walk,
		conditioning on $t=y+U_0^S$, we have
		\[
		Pg(y)=r(y)g(y)
		+\frac1{2d}\int_{J\cap[y-d,y+d]}mg(t)\,dt.
		\]
		
		By Fubini's theorem, we obtain
		\[
		\begin{aligned}
			\int_{\Ie_i}Pg(y)\,dy
			&=\int_{\Ie_i}r(y)g(y)\,dy
			+\int_J mg(t)\,dt\\
			&=\int_{\Ie_i}r(y)g(y)\,dy
			+\int_{\Ie_i}(1-r(y))g(y)\,dy=\int_{\Ie_i}g(y)\,dy.
		\end{aligned}
		\]
		Thus, $P$ preserves the integral of $g$.
		In particular, if $\widehat y_0$ is uniformly
		distributed on $\Ie_i$, then
		\[
		\mathbb E[g(\widehat y_j)]
		=\frac1L\int_{\Ie_i}P^jg(y)\,dy
		=\frac1L\int_{\Ie_i}g(y)\,dy.
		\]
		This proves (i).
		
		To prove (ii), define
		\[
		\mathcal E(g):=
		\int_J\bigl(m(|g|^2)(t)-|mg(t)|^2\bigr)\,dt.
		\]
		First, we show that
		\[
		\|g\|_2^2-\|Pg\|_2^2\ge\mathcal E(g).
		\]
		
		Indeed, by Jensen's inequality,
		\[
		|Pg(y)|^2
		\le r(y)|g(y)|^2
		+\frac1{2d}\int_{J\cap[y-d,y+d]}|mg(t)|^2\,dt.
		\]
		Integrating over $\Ie_i$, we obtain
		\[
		\|Pg\|_2^2
		\le\int_{\Ie_i}r(y)|g(y)|^2\,dy
		+\int_J|mg(t)|^2\,dt.
		\]
		On the other hand, since $P$ preserves the
		integral, we have
		\[
		\begin{aligned}
			\|g\|_2^2
			=\int_{\Ie_i}P(|g|^2)(y)\,dy=\int_{\Ie_i}r(y)|g(y)|^2\,dy
			+\int_J m(|g|^2)(t)\,dt.
		\end{aligned}
		\]
		This gives the desired inequality.
		
		\smallskip
		\minorheading{An estimate for $\|g-\bar g\|_2^2$.}
		
		Now, we show that
		\[
		\|g-\bar g\|_2^2
		\le Cd^{-2}\mathcal E(g)+Cd\|g\|_\infty^2.
		\]
		
		By the definition of $mg$, we have
		\[
		m(|g|^2)(t)-|mg(t)|^2
		=\frac1{8d^2}
		\int_{t-d}^{t+d}\int_{t-d}^{t+d}
		|g(y)-g(z)|^2\,dy\,dz.
		\]
		Thus
		\[
		\mathcal E(g)
		=\frac1{8d^2}\int_J
		\int_{t-d}^{t+d}\int_{t-d}^{t+d}
		|g(y)-g(z)|^2\,dy\,dz\,dt.
		\]
		
		For $y,z\in J$ with $|y-z|\le d/2$, it is
		easy to see that
		\[
		|J\cap[y-d,y+d]\cap[z-d,z+d]|\ge\frac d2.
		\]
		Hence, by Fubini's theorem,
		\[
		\mathcal E(g)\ge\frac1{16d}
		\iint_{\substack{y,z\in J\\|y-z|\le d/2}}
		|g(y)-g(z)|^2\,dy\,dz.
		\]
		
		We divide $J$ into $M$ subintervals
		$I_1,\ldots,I_M$ of equal length $\ell$,
		where
		\[
		M:=\left\lceil\frac{4|J|}{d}\right\rceil,
		\qquad
		\ell:=\frac{|J|}{M}\asymp d.
		\]
		Define
		\[
		m_l:=\frac1\ell\int_{I_l}g(y)\,dy,
		\qquad
		m_J:=\frac1{|J|}\int_Jg(y)\,dy
		=\frac1M\sum_{l=1}^M m_l.
		\]
		
		Since $2\ell\le d/2$, any two points in
		the same subinterval or in two consecutive
		subintervals are at distance at most $d/2$.
		
		For each $1\le l\le M$, we have
		\[
		\int_{I_l}\int_{I_l}|g(y)-g(z)|^2\,dy\,dz
		=2\ell\int_{I_l}|g(y)-m_l|^2\,dy.
		\]
		Moreover, by Jensen's inequality, we have that for
		$1\le l<M$,
		\[
		\int_{I_l}\int_{I_{l+1}}
		|g(y)-g(z)|^2\,dy\,dz
		\ge\ell^2|m_{l+1}-m_l|^2.
		\]
		Since $\ell\asymp d$, it follows that
		\[
		\sum_{l=1}^M\int_{I_l}|g(y)-m_l|^2\,dy
		+d\sum_{l=1}^{M-1}|m_{l+1}-m_l|^2
		\le C\mathcal E(g).
		\]
		
		For $1\le j<k\le M$, by the Cauchy--Schwarz
		inequality, we obtain
		\[
		\begin{aligned}
			|m_k-m_j|^2
			=\left|\sum_{l=j}^{k-1}(m_{l+1}-m_l)\right|^2\le M\sum_{l=1}^{M-1}|m_{l+1}-m_l|^2
			\le Cd^{-2}\mathcal E(g),
		\end{aligned}
		\]
		where we have used $M=O(1/d)$.
		Hence
		\[
		\max_{1\le l\le M}|m_l-m_J|^2
		\le Cd^{-2}\mathcal E(g).
		\]
		Therefore,
		\[
		\begin{aligned}
			\int_J|g(y)-m_J|^2\,dy
			=\sum_{l=1}^M\int_{I_l}|g(y)-m_l|^2\,dy
			+\ell\sum_{l=1}^M|m_l-m_J|^2\le Cd^{-2}\mathcal E(g).
		\end{aligned}
		\]
		
		Finally, since $|\Ie_i\setminus J|=6d$ and
		$|g(y)-m_J|\le2\|g\|_\infty$, we have
		\[
		\begin{aligned}
			\|g-\bar g\|_2^2
			\le\int_{\Ie_i}|g(y)-m_J|^2\,dy\le\int_J|g(y)-m_J|^2\,dy
			+24d\|g\|_\infty^2\le Cd^{-2}\mathcal E(g)
			+Cd\|g\|_\infty^2.
		\end{aligned}
		\]
		
		\smallskip
		\minorheading{An estimate for $\|P^Ng-\bar g\|_2^2$.}
		
		For each $j\ge0$, let
		\(
		V_j:=\|P^jg-\bar g\|_2^2.
		\)
		Since $P$ preserves the integral, we have
		\[
		\overline{P^jg}=\bar g.
		\]
		Moreover, by the definition of $P$,
		\[
		\|P^jg\|_\infty\le\|g\|_\infty.
		\]
		
		By the first estimate on $\mathcal E(g)$,
		we obtain
		\[
		\begin{aligned}
			V_j-V_{j+1}
			=\|P^jg\|_2^2-\|P^{j+1}g\|_2^2\ge\mathcal E(P^jg).
		\end{aligned}
		\]
		Applying the estimate for $\|g-\bar g\|_2^2$
		to $P^jg$, we have
		\[
		\begin{aligned}
			V_j
			\le Cd^{-2}\mathcal E(P^jg)
			+Cd\|P^jg\|_\infty^2\le Cd^{-2}(V_j-V_{j+1})
			+Cd\|g\|_\infty^2.
		\end{aligned}
		\]
		We may assume that $C\ge1$. Set $c=1/C$.
		It follows that
		\[
		V_{j+1}\le(1-cd^2)V_j+d^3\|g\|_\infty^2.
		\]
		Since $0<cd^2<1$ and
		$V_0\le\|g\|_2^2\le\|g\|_\infty^2$, we obtain
		\[
		\begin{aligned}
			V_N
			\le (1-cd^2)^N V_0
			+d^3\sum_{j=0}^{N-1}(1-cd^2)^j
			\|g\|_\infty^2\le C\bigl(d+\exp(-cNd^2)\bigr)\|g\|_\infty^2.
		\end{aligned}
		\]
		By \eqref{walkscales}, $d=u^{-6}$ and $Nd^2=u^2$.
		For all sufficiently large $i$, we have
		$\exp(-cu^2)\le u^{-6}$. Hence
		\[
		\|P^Ng-\bar g\|_2^2
		\le 2Cu^{-6}\|g\|_\infty^2.
		\]
		This proves (ii).
	\end{proof}
	
	Now, we can see how the height is distributed
	after $N_i$ steps of the random walk.
	For any interval $B\subset\Ie_i$, take
	$g=\mathbf 1_B$ in Lemma~\ref{walk}~(ii).
	Since
	\[
	P^Ng(y)=\mathbb P_y(\widehat y_N\in B),
	\qquad
	\bar g=\frac{|B|}{L},
	\]
	we obtain
	\[
	\int_{\Ie_i}
	\left|\mathbb P_y(\widehat y_N\in B)
	-\frac{|B|}{L}\right|^2\,dy
	\le 2Cu^{-6},
	\]
	where $\mathbb P_y$ denotes the probability
	for the random walk starting at
	$\widehat y_0=y$.
	
	In Section~\ref{couple}, we will take
	$\widehat y_0=y_0$ and estimate the difference
	\(
	|y_{N_i}-\widehat y_{N_i}|,
	\)
	where $(x_{N_i},y_{N_i})=\mathcal K(x_0,y_0)$.
	
	\subsection{The random product \texorpdfstring{$\mathcal K$}{K}
		and the random walk}\label{couple}
	
	In this subsection, we will use the maps $B_j^{(i)}$ in
	Section~\ref{stepmaps} to construct the random product
	$\mathcal K$. Then we will show how to choose $U_j^S$ and
	$U_j^T$ for the random walk in Section~\ref{chain} such that
	$|y_N-\widehat y_N|$ is small with high probability.
	
	\smallskip
	\minorheading{The random product $\mathcal K$.}
	
	Fix all the choices made before stage $i$
	and the blocks used for the random walks
	at stage $i$.
	Recall from Section~\ref{times} that each
	block consists of $U_i$ consecutive columns
	\(
	\mathcal Q_{i,l_0},\mathcal Q_{i,l_0+1},\ldots,
	\mathcal Q_{i,l_0+U_i-1}.
	\)
	In Section~\ref{segments}, we will explain
	how to choose these blocks.
	
	Recall that $N=N_i=u^{14}$.
	In each such block, for $0\le j<N$, let
	$S^{(j)}$, $T^{(j)}$ and $\V^{(j)}$ be the
	maps constructed in Section~\ref{stepmaps}
	for the $j$th step.
	
	Then we define
	\[
	\mathcal K:=B_{N-1}^{(i)}\cdots B_1^{(i)}B_0^{(i)},
	\qquad
	B_j^{(i)}=(\V^{(j)})^{-1}T^{(j)}\V^{(j)}S^{(j)}.
	\]

	\smallskip
	\minorheading{Comparing $\mathcal K$ with the random walk.}
	
	For each point $(x_0,y_0)$, we start the
	random walk at $\widehat y_0=y_0$.
	We construct the random walk and the maps
	$B_j^{(i)}$ on the same probability space.
	We call this joint construction a
	\emph{coupling}.
	Define $D:=S_i^{-2}$. And we have the following lemma.
	
	\begin{lemma}\label{paths}
		Let $i$ be sufficiently large and let
		$m\in\{1,2\}$.
		
		For $a=1,\ldots,m$, let $\mathcal B_a$ be
		a block used for the random walk and let
		$\mathcal K_a$ be the random product in
		this block. If $m=2$ and $\mathcal B_1=\mathcal B_2$,
		then $\mathcal K_1=\mathcal K_2$.
		
		For $a=1,\ldots,m$, fix $x_{0,a}$ such that
		\[
		s_{0,a}:=\frac{x_{0,a}-x_{\rm left}}{e}
		\in[2\xi_i,1-2\xi_i].
		\]
		Let $y_{0,a}$ be uniformly distributed on
		$\Ie_i$. We choose the initial heights
		independently of all the random coefficients
		used to define $S^{(j)}$ and $T^{(j)}$,
		$0\le j<N$. And define
		\[
		(x_{N,a},y_{N,a})
		:=\mathcal K_a(x_{0,a},y_{0,a}),
		\qquad 1\le a\le m.
		\]
		
		Suppose that one of the following
		conditions holds.
		
		\begin{enumerate}[label=\textup{(\alph*)},itemsep=2pt]
			\item $m=1$.
			
			\item $m=2$ and $y_{0,1}=y_{0,2}$.
			If $\mathcal B_1=\mathcal B_2$, we also
			assume that
			\(
			|s_{0,1}-s_{0,2}|\ge4D.
			\)
			
			\item $m=2$ and $\mathcal B_1=\mathcal B_2$.
			We assume
			\(
			s_{0,1}=s_{0,2}
			\)
			and that $y_{0,1}$
			and $y_{0,2}$ are independent.
		\end{enumerate}
		
		Then we can construct $m$ random walks
		as in Section~\ref{chain} on the same
		probability space, with
		\[
		\widehat y_{0,a}=y_{0,a},
		\qquad 1\le a\le m.
		\]
		
		Given the initial heights, all the random
		variables
		\[
		U_{j,a}^S,\quad U_{j,a}^T,
		\qquad 0\le j<N,\quad 1\le a\le m,
		\]
		are mutually independent and uniformly
		distributed on $[-d,d]$.
		
		Moreover, we have
		\[
		\mathbb P\left(
		\max_{1\le a\le m}|y_{N,a}-\widehat y_{N,a}|
		\le\frac{CN\delta}{e},\quad
		\max_{1\le a\le m}|x_{N,a}-x_{0,a}|
		\le CN\delta
		\right)
		\ge1-Cu^{-6}.
		\]
		Here, the probability also includes the
		choice of the initial heights.
		In~\textup{(b)}, we average over the common initial height.
	\end{lemma}
	
	\begin{proof}
		First, we explain how to choose $U_j^S$ and
		$U_j^T$ such that the changes in height under
		$B_j^{(i)}$ and in the random walk are close to
		each other.
		
		Fix $0\le j<N$. For simplicity, we omit
		the subscript $a$ when we consider only
		one point.
		
		For each point, write $S=S^{(j)}$,
		$T=T^{(j)}$ and $\V^{(j)}(x,y)=(x,y+b(x))$.
		The function $b$ may depend on $j$ and the block. Define
		\[
		(X_1,Y_1):=S(x_j,y_j),\qquad
		y_T:=Y_1+b(X_1),\qquad (X_2,Y_2):=T(X_1,y_T).
		\]
		Recall from Section~\ref{stepmaps} that
		\[
		y_{j+1}-y_j
		=b(X_1)-b(X_2)+(Y_1-y_j)+(Y_2-y_T).
		\]
		If the walk accepts this step, we want
		$U_j^S=b(X_1)$ and $U_j^T=b(X_2)$.
		If it rejects this step, we want $T(X_1,y_T)=(X_1,y_T)$.
		
		We will use the random coefficients of $S$
		and $T$ to construct $U_j^S$ and $U_j^T$,
		respectively.
		
		\smallskip
		\minorheading{The candidate angles.}
		
		We apply $S$ to $(x_j,y_j)$ and $T$ to
		$(X_1,y_T)$.
		For $P=S$ or $T$, let $(A,B,C)$ be the
		random coefficients of $P$.
		For a point $(x,y)$ with relative angle $s$,
		define
		\[
		X:=x+\delta(A+Bs+Cy).
		\]
		We call $X$ the \emph{candidate angle}.
		
		By Lemma~\ref{lem:stepmaps}~(iii), if
		\eqref{affinerandom} applies, then $X$ is
		the first coordinate of $P(x,y)$.
		
		For every fixed $C_0>0$, since $S_i>Q_i$, $e\sim1/Q_i$
		and $\delta=S_i^{-u}$, we have
		\begin{equation}\label{angletotal}
			Q_i^{C_0} N_i\delta_i/e_i
			=O(u^{14}Q_i^{C_0+1}S_i^{-u})=o(S_i^{-2}).
		\end{equation}
		In particular,
		\[
		N\delta/e=o\bigl(\min\{D,\eps_i,d,\xi_i\}\bigr).
		\]
		
		We will use the candidate angles
		under the following conditions.
		
		\begin{subequations}\label{walkconditions}
			For each point $(x,y)$, we require
			\begin{equation}\label{walkpoint}
				\xi_i\le s\le1-\xi_i,\qquad y\in\Ie_i.
			\end{equation}
			
			If $m=2$ and $\mathcal B_1=\mathcal B_2$,
			we also require
			\begin{equation}\label{walksep}
				\max\{|s-s'|,|y-y'|\}\ge D,
			\end{equation}
			where $(x',y')$ is the second point and $s'$
			is its relative angle.
		\end{subequations}
		
		Fix the points and suppose that the conditions
		in \eqref{walkconditions} hold.
		
		If $m=1$, we fix $B$ and $C$. Since $A$ is
		uniformly distributed on $[-1,1]$ and is
		independent of $B$ and $C$, we have that $X$
		is uniformly distributed on
		\(
		[x+\delta(Bs+Cy)-\delta,\ x+\delta(Bs+Cy)+\delta].
		\)
		
		If $m=2$, let $X'$ be the candidate angle
		of the second point $(x',y')$.
		
		If $\mathcal B_1\ne\mathcal B_2$, we fix
		$B$ and $C$ in each block. Since the random
		coefficients in the two blocks are independent,
		$(X,X')$ is uniformly distributed on a square
		of side length $2\delta$.
		
		For two points in the same block, we have
		\[
		\begin{pmatrix}X\\X'\end{pmatrix}
		=\begin{pmatrix}x\\x'\end{pmatrix}
		+\delta\begin{pmatrix}1&s&y\\1&s'&y'\end{pmatrix}
		\begin{pmatrix}A\\B\\C\end{pmatrix}.
		\]
		We fix $C$ if $|s-s'|\ge |y-y'|$ and fix $B$ otherwise.
		The matrix for the two remaining coefficients is
		\[
		M=
		\begin{cases}
			\displaystyle\delta\begin{pmatrix}1&s\\1&s'\end{pmatrix},
			& |s-s'|\ge |y-y'|,\\[6pt]
			\displaystyle\delta\begin{pmatrix}1&y\\1&y'\end{pmatrix},
			& |s-s'|<|y-y'|.
		\end{cases}
		\]
		Thus, $|\det M|=\delta^2\max\{|s-s'|,|y-y'|\}\ge\delta^2D$.
		Since the two remaining coefficients are independent
		and uniform on $[-1,1]$, the pair $(X,X')$ is uniform
		on a parallelogram of area $4|\det M|$ and perimeter
		$O(\delta)$.
		
		\smallskip
		\minorheading{The choice of $U_j^S$ and $U_j^T$.}
		
		First, we consider $P=S$ and suppose that
		the conditions in \eqref{walkconditions} hold
		for $S$.
		
		To construct $U_j^S$, we first write $b(X)$
		in terms of the function $\omega_i$ constructed
		in Section~\ref{turn}. Then we will use $\omega$
		instead of $\omega_i$ to construct $U_j^S$.
		
		Recall from Section~\ref{turn} that for each
		new cell $I$ of length $p_i$, the interval
		$\{x:y'(x)\in I\}$ has length
		\[
		\tau:=\tau_{i-1}=\frac{w_{i-1}p_i}{L_i}.
		\]
		By Lemma~\ref{lem:twocolumns}~(i), we have
		\[
		(x_{\rm left},x_{\rm left}+e)
		\subset\bigcup_I
		\{x:y'(x+\ell_j\alpha)\in\overline I\},
		\]
		where $I$ runs over all the new cells in
		the selected interval for $\mathcal Q_{i,\ell_j}$.
		
		Since $|X-x|\le3\delta$, by \eqref{walkpoint}
		and \eqref{angletotal}, we have
		\[
		0<\xi_i-\frac{3\delta}{e}
		\le\frac{X-x_{\rm left}}{e}
		\le1-\xi_i+\frac{3\delta}{e}<1.
		\]
		Thus $X\in(x_{\rm left},x_{\rm left}+e)$.
		
		On each such interval $I_r=[r,r+\tau]$, by
		Section~\ref{turn}, we have
		\[
		b(X)=\sigma d\,\omega_i(t),\qquad
		t=\frac{r+\tau-X}{\tau},\qquad
		\sigma\in\{-1,1\}.
		\]
		We use the function $\omega$ before smoothing
		and define
		\[
		Z(X):=\sigma d\,\omega(t).
		\]
		
		If $m=1$, let $\Omega$ be the interval on
		which $X$ is uniformly distributed after
		fixing $B$ and $C$. Define
		\[
		\Omega_0:=\bigcup_{I_r\subset\Omega}I_r.
		\]
		If $X\in\Omega_0$, we define
		\[
		U_{j,1}^S:=Z(X).
		\]
		
		If $m=2$, let $\Omega$ be the square or
		parallelogram on which $(X,X')$ is uniformly
		distributed after fixing the coefficients
		as above. Define
		\[
		\Omega_0:=
		\bigcup_{I_r\times I_{r'}\subset\Omega}
		I_r\times I_{r'}.
		\]
		Here $I_r$ and $I_{r'}$ correspond to the
		first and second points, respectively.
		
		Write $Z_1$ and $Z_2$ for the functions $Z$
		corresponding to the two points.
		If $(X,X')\in\Omega_0$, we define
		\[
		(U_{j,1}^S,U_{j,2}^S):=(Z_1(X),Z_2(X')).
		\]
		
		If the above construction does not define
		$U_j^S$, we choose $U_{j,1}^S,\ldots,U_{j,m}^S$
		independently and uniformly on $[-d,d]$.
		
		For $P=T$, we define $U_{j,a}^T$, $1\le a\le m$,
		in the same way, using the candidate angles
		of $T$.
		
		All these additional random choices are
		mutually independent and are independent
		of the initial heights and all the random
		coefficients.

		\smallskip
		\minorheading{The distribution of $U_j^S$ and $U_j^T$.}
		
		Now, we prove that, given the initial heights,
		all the random variables
		\[
		U_{j,a}^S,\quad U_{j,a}^T,
		\qquad 0\le j<N,\quad 1\le a\le m,
		\]
		are mutually independent and uniformly
		distributed on $[-d,d]$.
		
		Let $\nu$ be the uniform probability measure
		on $[-d,d]$, and write $\nu^{\otimes m}$ for
		the product of $m$ copies of $\nu$. Define
		\[
		\mathsf U_j^S:=(U_{j,1}^S,\ldots,U_{j,m}^S),\qquad
		\mathsf U_j^T:=(U_{j,1}^T,\ldots,U_{j,m}^T).
		\]
		We denote the distribution
		of a random variable or vector $W$ by $\mathcal L(W)$.
		
		Recall the proof of
		Lemma~\ref{lem:heightchange}~(iii), we have that if
		$X$ is uniformly distributed on
		$I_r=[r,r+\tau]$, then
		\[
		\mathcal L(Z(X))=\nu,\qquad
		\mathbb P(Z(X)\ne b(X))\le6\eps_i.
		\]
		
		Let $\mathcal F_j$ be the $\sigma$-field
		generated by the initial heights and all the
		random choices made before step $j$.
		Let $\mathcal G_j$ be the $\sigma$-field
		generated by $\mathcal F_j$, the random
		coefficients of $S^{(j)}$ and $\mathsf U_j^S$.
		
		First, we consider $\mathsf U_j^S$.
		Given $\mathcal F_j$, the points $(x_j,y_j)$
		are fixed and the random coefficients of $S$
		are independent of $\mathcal F_j$.
		
		If any of the conditions in \eqref{walkconditions}
		fails for $S$, by the definition of $\mathsf U_j^S$,
		we have
		\[
		\mathcal L(\mathsf U_j^S\mid\mathcal F_j)
		=\nu^{\otimes m}.
		\]
		
		Now, suppose that the conditions in
		\eqref{walkconditions} hold for $S$.
		As above, we fix the coefficients that
		determine $\Omega$.
		
		If $m=1$, then $X$ is uniformly distributed
		on $\Omega$. For each $I_r\subset\Omega$,
		given that $X\in I_r$, we have
		\(
		U_{j,1}^S=Z(X).
		\)
		Since $X$ is uniformly distributed on $I_r$
		under this condition, we obtain
		\[
		\mathcal L(U_{j,1}^S\mid X\in I_r)=\nu.
		\]
		
		If $m=2$, then $(X,X')$ is uniformly
		distributed on $\Omega$. For each square
		$I_r\times I_{r'}\subset\Omega$, given that
		$(X,X')\in I_r\times I_{r'}$, we have
		\(
		(U_{j,1}^S,U_{j,2}^S)=(Z_1(X),Z_2(X')).
		\)
		Under this condition, $X$ and $X'$ are
		independent and uniformly distributed on
		$I_r$ and $I_{r'}$, respectively. Hence, we have
		\[
		\mathcal L\bigl(\mathsf U_j^S\mid
		(X,X')\in I_r\times I_{r'}\bigr)
		=\nu^{\otimes2}.
		\]
		
		On $\Omega\setminus\Omega_0$, we choose
		$U_{j,1}^S,\ldots,U_{j,m}^S$ independently and
		uniformly on $[-d,d]$. Thus, in both cases,
		$\mathsf U_j^S$ has distribution $\nu^{\otimes m}$.
		
		Since this distribution does not depend on
		the coefficients used to determine $\Omega$,
		we obtain
		\[
		\mathcal L(\mathsf U_j^S\mid\mathcal F_j)
		=\nu^{\otimes m}.
		\]
		
		For $\mathsf U_j^T$, given $\mathcal G_j$,
		the points $(X_1,y_T)$ are fixed and the
		random coefficients of $T$ are independent
		of $\mathcal G_j$. Thus, the same argument
		applies to $\mathsf U_j^T$.
		
		In conclusion, we have
		\begin{equation}\label{walklaws}
			\mathcal L(\mathsf U_j^S\mid\mathcal F_j)
			=\nu^{\otimes m},\qquad
			\mathcal L(\mathsf U_j^T\mid\mathcal G_j)
			=\nu^{\otimes m}.
		\end{equation}
		
		Since $\mathcal F_j\subset\mathcal G_j$
		and $\mathsf U_j^S$ is $\mathcal G_j$-measurable,
		we have
		\[
		\mathcal L((\mathsf U_j^S,\mathsf U_j^T)
		\mid\mathcal F_j)
		=\nu^{\otimes 2m}.
		\]
		
		By induction on $j$, we have
		\[
		\mathcal L\bigl(
		(\mathsf U_j^S,\mathsf U_j^T)_{0\le j<N}
		\mid y_{0,1},\ldots,y_{0,m}
		\bigr)
		=\nu^{\otimes 2mN}.
		\]
		This proves the required independence and
		uniform distribution.
		
		\smallskip
		\minorheading{Estimates on the height and angle.}
		
		We will define an event $\mathcal E$ below. Then we will show that
		if $\mathcal E$ does not occur, then for $a=1,\ldots,m$ and $0\le j\le N$,
		\begin{equation}\label{walkpathbounds}
			|y_{j,a}-\widehat y_{j,a}|
			\le\frac{4j\delta}{e},
			\qquad
			|x_{j,a}-x_{0,a}|\le6j\delta.
		\end{equation}
		
		At step $j$, let $X_S$ and $X_T$ be the
		candidate angles of $S$ and $T$ at $(x_j,y_j)$
		and $(X_1,y_T)$, respectively.
		For $a=1,\ldots,m$, we write $b_a$, $X_{S,a}$
		and $X_{T,a}$ for the corresponding function
		and candidate angles for the $a$th point.
		Recall that $y_T=Y_1+b(X_1)$ and define
		\[
		\widehat y_T:=\widehat y_j+U_j^S,\qquad
		\widehat y_{T,a}:=\widehat y_{j,a}+U_{j,a}^S,
		\quad a=1,\ldots,m.
		\]
		
		Let $\mathcal E$ be the union of the following
		four events.
		
		\begin{enumerate}[label=\textup{(\arabic*)},itemsep=2pt]
			\item For some $a=1,\ldots,m$, we have
			\[
			\dist(\widehat y_{0,a},\partial\Ie_i)<2d.
			\]
			
			\item For some $0\le j<N$, at least one of
			the following holds.
			\begin{enumerate}[label=\textup{(\roman*)},nosep]
				\item The conditions in \eqref{walkconditions}
				hold for $S$ and
				\(
				U_{j,a}^S\ne b_a(X_{S,a})\)
				for some \(a\in\{1,\ldots,m\}\).

				\item The conditions in \eqref{walkconditions}
				hold for $T$ and
				\(
				U_{j,a}^T\ne b_a(X_{T,a})\)
				for some \(a\in\{1,\ldots,m\}\).
				
			\end{enumerate}
			
			\item For some $0\le j<N$ and
			$a=1,\ldots,m$, we have
			\[
			\dist(\widehat y_{T,a},\partial J)\le3\eps_i.
			\]
			
			\item In case (c) of Lemma~\ref{paths}, for some $0\le j<N$,
			we have
			\[
			\min\left\{
			|\widehat y_{j,1}-\widehat y_{j,2}|,
			|\widehat y_{T,1}-\widehat y_{T,2}|
			\right\}<4D.
			\]
		\end{enumerate}
		
		We will estimate $\mathbb P(\mathcal E)$ and show at the end of the proof that
		\[
		\mathbb P(\mathcal E)\le Cu^{-6}.
		\]
		
		Suppose that none of the events (1)--(4)
		occurs. First, we prove \eqref{walkpathbounds}
		by induction on $j$.
		
		Since $\widehat y_0=y_0$, the estimates hold
		for $j=0$. Suppose that they hold for some
		$0\le j<N$.
		
		Recall from \eqref{angletotal} that
		\[
		N\delta/e=o\bigl(\min\{D,\eps_i,d,\xi_i\}\bigr).
		\]
		Moreover, by Lemma~\ref{lem:stepmaps}~(ii),
		for $P=S$ or $T$, we have
		\[
		\|P-\id\|_\infty
		\le\delta Q_i^{C_1}
		\le S_i^{C_1-u}=o(\eps_i).
		\]
		
		\smallskip
		\minorheading{Estimates for $S$.}
		
		Since (1) does not occur, by the definition
		of the random walk in Section~\ref{chain},
		we have
		\(
		\lambda_i+2d\le\widehat y_j\le1-2d.
		\)
		Let
		\[
		s_j:=\frac{x_j-x_{\rm left}}{e}.
		\]
		By the induction hypothesis, we have
		\[
		|s_j-s_0|\le\frac{6j\delta}{e}<\xi_i,
		\qquad
		|y_j-\widehat y_j|\le\frac{4j\delta}{e}<d.
		\]
		Since $s_0\in[2\xi_i,1-2\xi_i]$, we obtain
		\[
		\xi_i\le s_j\le1-\xi_i,\qquad y_j\in\Ie_i.
		\]
		Thus \eqref{walkpoint} holds for $S$.
		
		If $m=2$ and $\mathcal B_1=\mathcal B_2$,
		we also need to check \eqref{walksep}.
		In case (b), the assumption on the
		initial relative angles implies that
		\[
		\begin{aligned}
			|s_{j,1}-s_{j,2}|
			\ge |s_{0,1}-s_{0,2}|-\frac{12j\delta}{e}\ge4D-\frac{12j\delta}{e}>D.
		\end{aligned}
		\]
		In case (c), since (4) does not occur, we have
		\[
		\begin{aligned}
			|y_{j,1}-y_{j,2}|
			\ge|\widehat y_{j,1}-\widehat y_{j,2}|
			-\frac{8j\delta}{e}\ge4D-\frac{8j\delta}{e}>D.
		\end{aligned}
		\]
		Thus \eqref{walksep} also holds.
		
		Recall that $(X_1,Y_1)=S(x_j,y_j)$.
		Since $\|S-\id\|_\infty=o(\eps_i)$, we have
		\[
		|Y_1-\widehat y_j|
		\le |Y_1-y_j|+|y_j-\widehat y_j|
		\le o(\eps_i)+\frac{4j\delta}{e}<d.
		\]
		Hence,
		\(
		Y_1\in[\lambda_i+d,1-d].
		\)
		By the choice of $\zeta$ and $\chi_S$,
		we have
		\(
		\zeta(s_j)=\chi_S(Y_1)=1.
		\)
		
		Thus, by Lemma~\ref{lem:stepmaps}~(iii), we have
		\[
		X_1=X_S,\qquad
		|X_1-x_j|\le3\delta,\qquad
		|Y_1-y_j|\le\frac{2\delta}{e}.
		\]
		Since (2) does not occur, we obtain
		\[
		U_j^S=b(X_1).
		\]
		
		\smallskip
		\minorheading{Estimates for $T$.}
		
		Recall that
		\( y_T=Y_1+b(X_1)\), \(\widehat y_T=\widehat y_j+U_j^S\).
		Since $U_j^S=b(X_1)$, we have
		\[
		|X_1-x_0|\le |X_1-x_j|+|x_j-x_0|
		\le(6j+3)\delta,\quad
		|y_T-\widehat y_T|=|Y_1-\widehat y_j|
		\le\frac{(4j+2)\delta}{e}.
		\]
		
		Let
		\(
		s_T:=\frac{X_1-x_{\rm left}}{e}.
		\)
		Since $|U_j^S|\le d$, we have
		\(
		\lambda_i+d\le\widehat y_T\le1-d.
		\)
		Moreover,
		\[
		|s_T-s_0|\le\frac{(6j+3)\delta}{e}<\xi_i,
		\qquad
		|y_T-\widehat y_T|<\eps_i.
		\]
		Thus, we have
		\[
		\xi_i\le s_T\le1-\xi_i,\qquad y_T\in\Ie_i.
		\]
		This proves \eqref{walkpoint} for $T$.
		
		If $m=2$ and $\mathcal B_1=\mathcal B_2$,
		as above, we have
		\[
		\begin{aligned}
			|s_{T,1}-s_{T,2}|
			&\ge4D-\frac{(12j+6)\delta}{e}>D
			&&\text{in case (b)},\\
			|y_{T,1}-y_{T,2}|
			&\ge4D-\frac{(8j+4)\delta}{e}>D
			&&\text{in case (c)}.
		\end{aligned}
		\]
		Here, in case (c), we have used
		$|\widehat y_{T,1}-\widehat y_{T,2}|\ge4D$
		since (4) does not occur.
		This proves \eqref{walksep} for $T$.
		
		\smallskip
		\minorheading{The height and angle after step $j$.}
		
		Now, we consider the two cases in the
		definition of the random walk.
		
		\smallskip
		\noindent
		\emph{Case 1. $\widehat y_T\in J$.}
		
		In this case, the $j$th step is accepted and
		\(
		\widehat y_{j+1}=\widehat y_T-U_j^T.
		\)
		Since $(X_2,Y_2)=T(X_1,y_T)$ and
		$\|T-\id\|_\infty=o(\eps_i)$, we have
		\[
		|Y_2-\widehat y_T|
		\le |Y_2-y_T|+|y_T-\widehat y_T|
		<2\eps_i.
		\]
		Since (3) does not occur, we have
		\(
		\dist(\widehat y_T,\partial J)>3\eps_i.
		\)
		Thus $Y_2\in J$ and
		\(
		\zeta(s_T)=\chi_T(Y_2)=1.
		\)
		
		By Lemma~\ref{lem:stepmaps}~(iii), we obtain
		\[
		X_2=X_T,\qquad
		|X_2-X_1|\le3\delta,\qquad
		|Y_2-y_T|\le\frac{2\delta}{e}.
		\]
		Since (2) does not occur, we have
		\(
		U_j^T=b(X_2).
		\)
		
		Recall that
		\(
		(x_{j+1},y_{j+1})=(X_2,Y_2-b(X_2)).
		\)
		It follows that
		\[
		\begin{aligned}
			y_{j+1}-\widehat y_{j+1}
			=Y_2-b(X_2)-(\widehat y_T-U_j^T)=Y_2-\widehat y_T=(Y_2-y_T)+(Y_1-y_j)
			+(y_j-\widehat y_j).
		\end{aligned}
		\]
		
		\smallskip
		\noindent
		\emph{Case 2. $\widehat y_T\notin J$.}
		
		In this case, the $j$th step is rejected and
		\(
		\widehat y_{j+1}=\widehat y_j.
		\)
		Since (3) does not occur, we have
		\(
		\dist(\widehat y_T,J)>3\eps_i.
		\)
		Thus
		\[
		\dist(y_T,J)
		\ge\dist(\widehat y_T,J)-|y_T-\widehat y_T|
		>2\eps_i.
		\]
		By the choice of $\chi_T$, we have
		$y_T\notin\supp\chi_T$. Hence,
		\(
		T(X_1,y_T)=(X_1,y_T).
		\)
		By Section~\ref{stepmaps}, we obtain
		\(
		(x_{j+1},y_{j+1})=(X_1,Y_1).
		\)
		
		In both cases, we have
		\[
		\begin{aligned}
			&|y_{j+1}-\widehat y_{j+1}|
			\le |y_j-\widehat y_j|+\frac{4\delta}{e}
			\le\frac{4(j+1)\delta}{e},\\
			&|x_{j+1}-x_0|
			\le |x_j-x_0|+6\delta
			\le6(j+1)\delta.
		\end{aligned}
		\]
		This completes the induction and proves
		\eqref{walkpathbounds} on $\mathcal E^c$.
		
		\smallskip
		\minorheading{An estimate for $\mathbb P(\mathcal E)$.}
		
		Now, we prove that
		\(
		\mathbb P(\mathcal E)\le Cu^{-6}.
		\)
		
		Let $\mathcal E_1,\ldots,\mathcal E_4$ denote
		the events (1)--(4), respectively. Since
		\(
		\mathcal E=\bigcup_{r=1}^4\mathcal E_r,
		\)
		it suffices to estimate the probability of
		each of these four events.
		
		First, we estimate $\mathbb P(\mathcal E_1)$.
		Since each $\widehat y_{0,a}$ is uniformly
		distributed on $\Ie_i$ and $|\Ie_i|=L$, we have
		\[
		\mathbb P(\mathcal E_1)
		\le\sum_{a=1}^m
		\mathbb P\bigl(\dist(\widehat y_{0,a},
		\partial\Ie_i)<2d\bigr)
		=\frac{4md}{L}\le Cd.
		\]
		
		Second, we estimate $\mathbb P(\mathcal E_2)$. Fix $0\le j<N$. We first consider (2)(i).
		
		Given $\mathcal F_j$, the points $(x_j,y_j)$
		are fixed. If any of the conditions in
		\eqref{walkconditions} fails for $S$, then
		(2)(i) cannot occur at this step.
		
		Suppose that the conditions in
		\eqref{walkconditions} hold for $S$.
		As above, we also fix the coefficients that
		determine $\Omega$.
		
		Recall that $\delta=S_i^{-u}$ and $D=S_i^{-2}$.
		By Sections~\ref{cells} and~\ref{quarter},
		we have
		\[
		\tau=\frac{w_{i-1}p_i}{L_i}
		\le2S_i^{-3u}<\delta,\qquad
		\frac{\tau}{\delta D}\le2S_i^{-2u+2}.
		\]
		
		If $m=1$, recall that
		\(
		\Omega_0=\bigcup_{I_r\subset\Omega}I_r.
		\)
		Since each interval $I_r$ has length $\tau$,
		we have
		\(
		\Omega\setminus\Omega_0
		\subset\{x\in\Omega:
		\dist(x,\partial\Omega)\le\tau\}.
		\)
		Thus,
		\(
		|\Omega|=2\delta\),
		\(|\Omega\setminus\Omega_0|\le2\tau\).

		If $m=2$, recall that
		\(
		\Omega_0=
		\bigcup_{I_r\times I_{r'}\subset\Omega}
		I_r\times I_{r'}.
		\)
		Each point in $\Omega\setminus\Omega_0$
		belongs to a square $I_r\times I_{r'}$
		which meets $\partial\Omega$.
		Since each square has diameter $\sqrt2\,\tau$,
		we have
		\(
		\Omega\setminus\Omega_0
		\subset\{z\in\Omega:
		\dist(z,\partial\Omega)\le\sqrt2\,\tau\}.
		\)
		
		Recall that $\Omega$ is a square or a
		parallelogram with area at least $4\delta^2D$
		and perimeter $O(\delta)$. Hence,
		\(
		|\Omega\setminus\Omega_0|
		\le C(\delta\tau+\tau^2)\le C\delta\tau.
		\)
		
		Thus, in both cases, we obtain
		\[
		\frac{|\Omega\setminus\Omega_0|}{|\Omega|}
		\le C\frac{\tau}{\delta D}.
		\]
		
		On the other hand, recall that if $X$ is
		uniformly distributed on $I_r$, then
		\(
		\mathbb P(Z(X)\ne b(X))\le6\eps_i.
		\)
		Thus, on each interval or square in $\Omega_0$,
		the conditional probability that (2)(i)
		occurs at this step is at most $6m\eps_i$.
		
		It follows that the conditional probability
		of (2)(i) at step $j$ is at most
		\[
		6m\eps_i+
		\frac{|\Omega\setminus\Omega_0|}{|\Omega|}
		\le C\left(\eps_i+\frac{\tau}{\delta D}\right).
		\]
		
		For (2)(ii), we use $\mathcal G_j$ in place
		of $\mathcal F_j$ and apply the same argument
		to $T$.
		
		Taking expectations and summing over $0\le j<N$, we obtain
		\[
		\mathbb P(\mathcal E_2)
		\le CN\left(\eps_i+\frac{\tau}{\delta D}\right).
		\]

		Third, we estimate $\mathbb P(\mathcal E_3)$.
		By \eqref{walklaws}, given $\mathcal F_j$,
		for each $a=1,\ldots,m$, the random variable
		\(
		\widehat y_{T,a}=\widehat y_{j,a}+U_{j,a}^S
		\)
		is uniformly distributed on
		$[\widehat y_{j,a}-d,\widehat y_{j,a}+d]$.
		
		Since $\partial J=\{\lambda_i+3d,1-3d\}$,
		we have
		\[
		\mathbb P\bigl(
		\dist(\widehat y_{T,a},\partial J)
		\le3\eps_i\mid\mathcal F_j
		\bigr)
		\le\frac{12\eps_i}{2d}
		=\frac{6\eps_i}{d}.
		\]
		Thus,
		\[
		\mathbb P(\mathcal E_3)
		\le\frac{6mN\eps_i}{d}.
		\]

		Finally, we estimate $\mathbb P(\mathcal E_4)$.
		We only need to consider case~(c) of
		Lemma~\ref{paths}.
		
		Since $\widehat y_{0,1}$ and $\widehat y_{0,2}$
		are independent, by \eqref{walklaws}, the two
		random walks are independent.
		Moreover, by Lemma~\ref{walk}~(i),
		$\widehat y_{j,1}$ and $\widehat y_{j,2}$
		are uniformly distributed on $\Ie_i$.
		
		Recall that
		\(
		\widehat y_{T,1}=\widehat y_{j,1}+U_{j,1}^S\),
		\(
		\widehat y_{T,2}=\widehat y_{j,2}+U_{j,2}^S\).
		These two random variables are also independent
		and have the same density
		\[
		\rho(t)=\frac{|\Ie_i\cap[t-d,t+d]|}{2dL}
		\le\frac1L.
		\]
		
		Thus, for each $0\le j<N$, we have
		\[
		\mathbb P\bigl(
		|\widehat y_{j,1}-\widehat y_{j,2}|<4D
		\bigr)\le\frac{8D}{L},
		\qquad
		\mathbb P\bigl(
		|\widehat y_{T,1}-\widehat y_{T,2}|<4D
		\bigr)\le\frac{8D}{L}.
		\]
		It follows that
		\[
		\mathbb P(\mathcal E_4)\le\frac{16ND}{L}.
		\]
		
		\smallskip
		Since $m\le2$
		and $L>1/2$, combining the above estimates, we have
		\[
		\mathbb P(\mathcal E)
		\le\sum_{r=1}^4\mathbb P(\mathcal E_r)
		\le C\left(d+N\left(
		\frac{\eps_i}{d}+D+\frac{\tau}{\delta D}
		\right)\right).
		\]
		
		By \eqref{walkscales}, we have
		\(
		d=u^{-6},\)
		\(\frac{N\eps_i}{d}=u^{-40}\).
		Moreover, since $S_i>Q_i$, we have
		\[
		N\left(D+\frac{\tau}{\delta D}\right)
		\le u^{14}(S_i^{-2}+2S_i^{-2u+2})
		\le3u^{14}Q_i^{-2}=o(u^{-6}),
		\]
		where the last equality follows from
		Lemma~\ref{lem:denomgrowth}.
		
		Therefore,
		\[
		\mathbb P(\mathcal E)\le Cu^{-6}.
		\]
		
		Taking $j=N$ in \eqref{walkpathbounds},
		we obtain
		\[
		\mathbb P\left(
		\max_{1\le a\le m}|y_{N,a}-\widehat y_{N,a}|
		\le\frac{4N\delta}{e},\quad
		\max_{1\le a\le m}|x_{N,a}-x_{0,a}|
		\le6N\delta
		\right)
		\ge1-Cu^{-6}.
		\]
		This completes the proof of Lemma~\ref{paths}.
	\end{proof}
	
	In this section, we have used $\V_{i-1}$ to
	construct the random products $\mathcal K$.
	In Lemma~\ref{walk}, we have studied the
	distribution of the height after $N_i$ steps
	of the random walk. In Lemma~\ref{paths}, we
	have shown that, with high probability,
	$y_{N_i}$ is close to $\widehat y_{N_i}$
	and $x_{N_i}$ is close to $x_0$.
	
	In Section~\ref{segments}, we will use these
	random products to define $K_i$ on most of
	the columns.

	\section{Choosing the columns and proving smooth convergence}\label{assembly}
	
	Recall from Section~\ref{compare} that for
	each $i\ge i_0$, we set
	\[
	C_i=H_{i-1}D_i,\qquad
	H_i=C_iK_iW_i,\qquad
	F_i=H_iRH_i^{-1}.
	\]
	And we have already constructed $D_i$ and $W_i$
	in Sections~\ref{bands} and~\ref{quarter},
	respectively.
	
	In this section, we will define $K_i$ on each
	column $\mathcal Q_{i,l}$, $0\le l<Q_i$.
	
	To do this, we will use the products
	$U_+U_-$ for $J_{i+1}$ and
	$U_+^\star U_-^\star$ for $J_i^\star$
	constructed in Sections~\ref{grids}
	and~\ref{turn}, respectively.
	For $i>i_0$, we will also use the random
	products $\mathcal K$ constructed in
	Section~\ref{ordinary}.
	
	This will complete the construction of
	$H_i$ and $F_i$.
	
	Then we will prove that, on both the cylinder
	$\A$ and the closed disc $\D$, for every
	fixed integer $r\ge0$, 
	\[
	\sum_{i\ge i_0}
	\|F_i-F_{i-1}\|_{C^r}<\infty.
	\]
	
	Finally, we will show that the limit
	\[
	F:=\lim_{i\to\infty}F_i
	\]
	is a smooth area-preserving pseudo-rotation
	of $\D$ with rotation number $\alpha$.
	
	These results hold for every admissible
	choice of the parameters. In
	Section~\ref{averages}, we will choose the
	parameters such that $F$ is mixing.
	
	\subsection{The three intervals and the initial map}
	\label{schedule}
	
	Recall from Section~\ref{compare} that we will
	construct $H_i$ by induction.
	
	Suppose that we have already constructed
	$H_{i-1}$. Since $D_i$ and $W_i$ have
	already been constructed, it remains to
	construct $K_i$ to obtain
	\[
	H_i=H_{i-1}D_iK_iW_i.
	\]
	
	To construct $K_i$, we also need $H_{i-1}$
	to satisfy three properties on three
	intervals of angles chosen at step $i-1$.
	
	After constructing $K_i$, we will choose
	three new intervals of angles at step $i$
	and show that $H_i$ satisfies the same
	three properties on these intervals.
	
	In this subsection, we first give these
	three properties. Then we construct the
	initial map $H_{i_0-1}$ to start the induction.
	
	We will construct $K_i$ and complete the
	induction in Sections~\ref{targets}
	and~\ref{segments}.
	
	\smallskip
	\minorheading{The three intervals.}
	
	Fix $i\ge i_0$. Consider three different columns
	\(
	\mathcal Q_{i,l_1}\),
	\(\mathcal Q_{i,l_2}\),
	\(\mathcal Q_{i,l_3}.
	\)
	Recall that the centre of $\mathcal Q_{i,l}$
	is $x_{i,l}$ and its width is $e_i$.
	
	We define three intervals of angles
	\[
	\begin{aligned}
		I_{i,1}&:=\left\{x\in\T:
		\ang{x-x_{i,l_1}}<\frac{e_i}{20}\right\},\\
		I_{i,2}&:=\left\{x\in\T:
		\ang{x-x_{i,l_2}}<h_i\right\},\\
		I_{i,3}&:=\left\{x\in\T:
		\ang{x-x_{i,l_3}-e_i/5}<\frac{w_i}{2}\right\}.
	\end{aligned}
	\]
	
	For $a=1,2,3$, let $\Tr_{i,a}$ be the
	restriction of $C_i$ to
	\[
	\left\{(x,y)\in\A:
	\ang{x-x_{i,l_a}}<\frac{7e_i}{2}\right\}.
	\]
	
	In Section~\ref{segments}, we will choose
	$l_1,l_2,l_3$ such that
	\begin{equation}\label{threeforms}
		\begin{aligned}
			H_i(z)&=\Tr_{i,1}(z),
			&&z\in I_{i,1}\times[0,1],\\
			H_i(z)&=\Tr_{i,2}J_{i+1}(z),
			&&z\in I_{i,2}\times[0,1],\\
			H_i(z)&=\Tr_{i,3}J_i^\star W_i(z),
			&&z\in I_{i,3}\times\Ie_{i+1}.
		\end{aligned}
	\end{equation}
	
	At step $i+1$, we will use $I_{i,1}$ for
	$V_p$ and $S$, $I_{i,2}$ for
	$\widetilde V_p=J_{i+1}^{-1}V_pJ_{i+1}$
	and $I_{i,3}$ for $\V_i^{-1}T\V_i$.
	We will explain how to choose the corresponding
	columns in Section~\ref{targets}.

	\smallskip
	\minorheading{The construction of $H_{i_0-1}$.}
	
	To construct $K_{i_0}$, we only need
	maps of the form
	\(
	V_p\),
	\(\widetilde V_p=J_{i_0}^{-1}V_pJ_{i_0}\).
	Hence, we only need the first two intervals
	at step $i_0-1$.
	
	For simplicity, write
	\[
	e:=e_{i_0-1},\qquad p:=p_{i_0},\qquad
	b:=b_{i_0},\qquad u:=u_{i_0}.
	\]
	
	Take two disjoint columns of width $e$ with
	centres $\bar x_1$ and $\bar x_2$. Define
	\[
	I_{i_0-1,a}:=\left\{x\in\T:
	\ang{x-\bar x_a}<\frac e{20}\right\},
	\qquad a=1,2.
	\]
	We take
	\[
	\Tr_{i_0-1,1}=\Tr_{i_0-1,2}=\id.
	\]
	
	We want to construct $H_{i_0-1}$ such that
	\[
	H_{i_0-1}(z)=z,\quad z\in I_{i_0-1,1}\times[0,1],
	\qquad
	H_{i_0-1}(z)=J_{i_0}(z),\quad z\in I_{i_0-1,2}\times[0,1].
	\]
	
	Choose a smooth function $\chi:\T\to[0,1]$
	such that
	\[
	\chi(x)=1\quad\text{if }
	\ang{x-\bar x_2}\le\frac e6,
	\qquad
	\supp\chi\subset
	\left\{x\in\T:\ang{x-\bar x_2}<\frac e4\right\}.
	\]
	By rescaling a fixed smooth function, $\|\chi^{(r)}\|_\infty\le C_r e^{-r}$
	for every fixed integer $r\ge1$.
	
	Recall that in Section~\ref{grids}, we constructed
	\(
	J_{i_0}(x,y)=(x+\Theta_{i_0}(y),y).
	\)
	Define
	\[
	P(y):=\int_0^y\Theta_{i_0}(t)\,dt,\qquad
	\mathcal H(x,y):=\chi(x)P(y).
	\]
	
	Then we define $H_{i_0-1}$ to be the time-one
	map of the Hamiltonian flow of $\mathcal H$.
	
	\smallskip
	\minorheading{Properties of $H_{i_0-1}$.}
	
	First, recall from Section~\ref{grids} that
	\(
	\supp\Theta_{i_0}\subset[0.49,0.51]\),
	\(\int_0^1\Theta_{i_0}(y)\,dy=0\).
	Thus, $P$ vanishes outside $[0.49,0.51]$.
	Moreover, since the signs of the copies in
	$\Theta_{i_0}$ alternate, the integral of
	$\Theta_{i_0}$ over any two consecutive
	cells is zero. Hence,
	\[
	\|P\|_\infty
	\le2p\|\Theta_{i_0}\|_\infty
	=O(bp).
	\]
	
	The Hamiltonian equations are
	\[
	\dot x=\chi(x)\Theta_{i_0}(y),\qquad
	\dot y=-\chi'(x)P(y).
	\]
	Thus, $H_{i_0-1}$ is a smooth area-preserving
	diffeomorphism of $\A$ which is the identity
	on the first column and on $\T\times E_{i_0}$.

	Now, suppose that $x\in I_{i_0-1,2}$.
	Since $b=o(e)$, for $0\le\tau\le1$, we have that for all sufficiently large $i_0$,
	\[
	\ang{x+\tau\Theta_{i_0}(y)-\bar x_2}
	\le\frac e{20}+\|\Theta_{i_0}\|_\infty
	<\frac e6.
	\]

	Thus, along the curve
	\(
	(x(\tau),y(\tau))
	=(x+\tau\Theta_{i_0}(y),y)\),
	\( 0\le\tau\le1,
	\)
	we have
	\(
	\chi(x(\tau))=1\), \( \chi'(x(\tau))=0.
	\)
	It follows that this curve satisfies the
	Hamiltonian equations. Hence,
	\[
	H_{i_0-1}(x,y)
	=(x+\Theta_{i_0}(y),y)
	=J_{i_0}(x,y).
	\]
	
	Finally, we estimate the derivatives of
	$H_{i_0-1}$ and its inverse.
	
	Fix an integer $r\ge1$. In the second column,
	we use the coordinates
	\(
	s:=\frac{x-\bar x_2}{e}\),
	\(w:=\frac yp\).
	Then the Hamiltonian equations become
	\[
	\dot s=\frac1e\chi(x)\Theta_{i_0}(y),
	\qquad
	\dot w=-\frac1p\chi'(x)P(y).
	\]
	
	By Sections~\ref{selection} and~\ref{grids},
	for $0\le j\le r$, we have
	\[
	\|\Theta_{i_0}^{(j)}\|_\infty
	\le C_j bp^{-j}u^{C_j}.
	\]
	Since $P'=\Theta_{i_0}$ and
	$\|P\|_\infty=O(bp)$, the vector field $X$
	in the coordinates $(s,w)$ satisfies
	\[
	\|X\|_{C^r}
	\le C_r\frac be u^{C_r}=o(1).
	\]
	
	As in Section~\ref{jet}, the derivatives of
	$H_{i_0-1}$ and its inverse of order $r$
	are bounded by $C_r$ in the coordinates $(s,w)$.
	
	Returning to the coordinates $(x,y)$, by
	\eqref{meshlog} and \eqref{logden}, we obtain
	\[
	\begin{aligned}
		M_r(H_{i_0-1})
		\le C_r\left(\log\frac1e+\log\frac1p\right)=O_r(u_{i_0}^{\Lambda+1}t_{i_0})
		=o(t_{i_0+1}).
	\end{aligned}
	\]
	
	In conclusion, this completes the construction of the initial
	map $H_{i_0-1}$.
	
	\subsection{Choosing a column for each factor}\label{targets}
	
	Fix $i\ge i_0$. Suppose that we have constructed
	$H_{i-1}$ and chosen the intervals $I_{i-1,1}$
	and $I_{i-1,2}$ as in Section~\ref{schedule}.
	For $i>i_0$, suppose that we also have $I_{i-1,3}$.
	
	Now, we begin the construction of $K_i$.
	
	\smallskip
	\minorheading{The choice of $\theta_i$.}
	
	For $a=1,2$, let $\bar x_a$ be the midpoint of
	$I_{i-1,a}$. We take $\theta_i:=\bar x_1$.
	Recall that in Section~\ref{the number of columns and their width}, for $0\le l<Q_i$, we have
	\[
	x_{i,l}=\theta_i+l\alpha,\qquad
	\mathcal Q_{i,l}
	=\left\{(x,y)\in\A:\ang{x-x_{i,l}}<\frac{e_i}{2}\right\}
	=R^l\mathcal Q_{i,0}.
	\]
	Since $e_i=o(e_{i-1})$ and $|I_{i-1,1}|=e_{i-1}/10$,
	we have
	\[
	\left\{x\in\T:\ang{x-\theta_i}<\frac{7e_i}{2}\right\}
	\subset I_{i-1,1}.
	\]
	
	\smallskip
	\minorheading{The order of the factors.}
	
	Recall from Section~\ref{compare} that
	\[
	K_i(R^lz)=R^lK_{i,l}(z),
	\qquad z\in\mathcal Q_{i,0},\quad 0\le l<Q_i.
	\]
	We write $A_{i,l}$ for the map
	$K_{i,l}K_{i,l-1}^{-1}$ in \eqref{comparefactor}.
	Once we have chosen the maps $A_{i,l}$, we define
	$K_{i,l}$ on $\mathcal Q_{i,0}$ by
	\[
	K_{i,0}:=\id,\qquad K_{i,l}:=A_{i,l}K_{i,l-1},
	\qquad 1\le l<Q_i.
	\]
	
	Recall that in Sections~\ref{grids},
	\ref{turn} and~\ref{couple}, we have constructed
	the three products
	\(
	U_+U_-\), \(U_+^\star U_-^\star\)
	and \(\mathcal K\), respectively.
	In each block, we will use one of these
	products. We write this product as
	\(G_m\cdots G_1\).
	If
	\[
	G_m\cdots G_1=U_+U_-
	\qquad\text{or}\qquad
	G_m\cdots G_1=U_+^\star U_-^\star,
	\]
	then by Lemma~\ref{copy}, each $G_j$ is
	of the form $V_p$ or $\widetilde V_p$.
	
	If \(G_m\cdots G_1=\mathcal K\), which
	we only use for $i>i_0$, we take $m=2N_i$ and
	\[
	G_{2j+1}:=S^{(j)},\qquad
	G_{2j+2}:=(\V^{(j)})^{-1}T^{(j)}\V^{(j)},
	\qquad 0\le j<N_i.
	\]
	Thus, $G_{2j+2}G_{2j+1}=B_j^{(i)}$.
	
	To choose the columns for the maps
	\(
	G_1,\ldots,G_m, G_m^{-1},\ldots,G_1^{-1},
	\)
	we first take $2m$ groups of consecutive
	column indices in this block. And we denote
	them by
	\(
	\mathcal G_1^+,\ldots,\mathcal G_m^+,
	\mathcal G_m^-,\ldots,\mathcal G_1^-,
	\)
	respectively.
	
	These groups are pairwise disjoint and
	are arranged in the above order.
	For each $1\le j\le m$, we take
	\[
	|\mathcal G_j^+|=|\mathcal G_j^-|
	=R_i^*:=2A_{i-1}P_{i-1}+1.
	\]
	
	For each $1\le j\le m$, we choose
	\(l_j^+\in\mathcal G_j^+\) and
	\(l_j^-\in\mathcal G_j^-\) as described below.
	Thus,
	\[
	1\le l_1^+<\cdots<l_m^+<l_m^-<\cdots<l_1^-<Q_i.
	\]
	
	Then we define
	\[
	A_{i,l_j^+}:=G_j,\qquad
	A_{i,l_j^-}:=G_j^{-1},
	\qquad 1\le j\le m.
	\]
	For all other indices $1\le l<Q_i$, we define
	$A_{i,l}:=\id$.
	
	\smallskip
	\minorheading{The choice of $l_j^+$ and $l_j^-$.}
	
	Fix $1\le j\le m$.
	First, suppose that $G_j$ is of the form
	$V_p$, $\widetilde V_p$ or $S$. Define
	\[
	a:=
	\begin{cases}
		1,&\text{if }G_j=V_p\text{ or }S,\\
		2,&\text{if }G_j=\widetilde V_p.
	\end{cases}
	\]
	Recall that $\bar x_a$ is the midpoint of
	$I_{i-1,a}$. We choose
	\[
	l_j^\pm:=\min\left\{r\in\mathcal G_j^\pm:
	\ang{x_{i,r}-\bar x_a}<\frac{2}{P_{i-1}}\right\}.
	\]
	
	Now, suppose that $i>i_0$ and
	$G_j=\V^{-1}T\V$.
	We use the column at step $i-1$ containing
	$I_{i-1,3}\times[0,1]$.
	
	We apply Lemma~\ref{lem:twocolumns} to
	$\mathcal G_j^+$ and $\mathcal G_j^-$,
	with $i-1$ in place of $i$. And
	we choose $l_j^+\in\mathcal G_j^+$ and
	$l_j^-\in\mathcal G_j^-$ as in the proof
	of the lemma. In particular, we have
	\[
	l_j^-=\min\left\{r\in\mathcal G_j^-:
	r\equiv l_j^+\pmod{2A_{i-1}P_{i-1}}\right\}.
	\]
	
	As in Section~\ref{stepmaps}, we define
	\[
	\V:=R^{-l_j^+}\V_{i-1}R^{l_j^+}.
	\]
	
	\smallskip
	\minorheading{Properties of the chosen columns.}
	
	First, we show that $l_j^+$ and $l_j^-$ are
	well defined for $G_j$ of the form $V_p$,
	$\widetilde V_p$ or $S$.
	
	Since
	\(
	|\mathcal G_j^+|=|\mathcal G_j^-|
	=2A_{i-1}P_{i-1}+1>P_{i-1},
	\)
	as in the proof of Lemma~\ref{lem:twocolumns},
	among the first $P_{i-1}$ indices in each
	of the two groups, there exists an index
	$r$ such that
	\[
	\ang{x_{i,r}-\bar x_a}
	\le\frac{1}{2P_{i-1}}+\ang{P_{i-1}\alpha}
	<\frac{2}{P_{i-1}}.
	\]
	Thus, both $l_j^+$ and $l_j^-$ are well defined.
	
	For $i>i_0$, by \eqref{Pdenom} and \eqref{logden},
	we have
	\(
	\frac{2}{P_{i-1}}+e_i=o(h_{i-1}).
	\)
	For $i=i_0$, both intervals have length
	$e_{i_0-1}/10$ and
	$2/P_{i_0-1}+e_{i_0}=o(e_{i_0-1})$.
	Thus, for $l\in\{l_j^+,l_j^-\}$ and
	$(x,y)\in\mathcal Q_{i,l}$, we have
	\[
	\ang{x-\bar x_a}
	\le\ang{x-x_{i,l}}+\ang{x_{i,l}-\bar x_a}
	<\frac{e_i}{2}+\frac{2}{P_{i-1}}
	<\frac{|I_{i-1,a}|}{2}.
	\]
	Hence, we have
	\[
	\mathcal Q_{i,l_j^+}\cup\mathcal Q_{i,l_j^-}
	\subset I_{i-1,a}\times[0,1].
	\]
	
	Next, suppose that $i>i_0$ and
	$G_j=\V^{-1}T\V$.
	By Lemma~\ref{lem:twocolumns}~(i) and
	Section~\ref{turn}, we have
	\(
	\mathcal Q_{i,l_j^+}\cup\mathcal Q_{i,l_j^-}
	\subset I_{i-1,3}\times[0,1].
	\)
	Moreover, by Lemma~\ref{lem:twocolumns}~(ii),
	we have
	\[
	b_{i-1}^*(x_{i,l_j^+}+\xi)
	=b_{i-1}^*(x_{i,l_j^-}+\xi),
	\qquad |\xi|\le\frac{3e_i}{2}.
	\]
	
	Since $x_{i,l}=x_{i,0}+l\alpha$, we obtain
	\(
	R^{-l_j^+}\V_{i-1}R^{l_j^+}
	=R^{-l_j^-}\V_{i-1}R^{l_j^-}
	=\V
	\)
	on $\mathcal Q_{i,0}$.
	Thus, taking $T^{-1}$ in the second column,
	we have
	\[
	A_{i,l_j^-}
	=\V^{-1}T^{-1}\V
	=(\V^{-1}T\V)^{-1}
	=A_{i,l_j^+}^{-1}.
	\]
	
	\smallskip
	\minorheading{Properties of the maps $A_{i,l}$ and $K_{i,l}$.}
	
	Recall that
	\(
	K_{i,l}=A_{i,l}K_{i,l-1}\),
	\(A_{i,l_j^+}=G_j\),
	\(A_{i,l_j^-}=G_j^{-1}\).
	If $A_{i,l}=\id$, then $K_{i,l}=K_{i,l-1}$.
	Thus, if $K_{i,l_1^+-1}=\id$, then for
	$1\le j\le m$, we have
	\[
	K_{i,l_j^+}=G_j\cdots G_1,\qquad
	K_{i,l_j^-}=G_{j-1}\cdots G_1,
	\]
	where the empty product is the identity.
	In particular,
	\[
	K_{i,l}=G_m\cdots G_1
	\quad\text{for }l_m^+\le l<l_m^-,
	\qquad K_{i,l_1^-}=\id.
	\]
	
	Since $K_{i,0}=\id$, these formulas hold in every
	block by induction.
	
	By Sections~\ref{twomaps} and~\ref{stepmaps},
	each factor fixes $\T\times E_i$ pointwise. Thus,
	\[
	K_{i,l}(x,y)=(x,y)
	\qquad\text{for }(x,y)\in\mathcal Q_{i,0},\quad y\in E_i.
	\]
	
	The indices chosen in each block depend only
	on the preceding steps and the first column of
	the block.
	For $i>i_0$, we choose the indices
	$l_j^+$ and $l_j^-$ before choosing the
	random coefficients of $S^{(k)}$ and
	$T^{(k)}$, $0\le k<N_i$.
	Thus, given the positions of the blocks, these
	coefficients are still independent and uniformly
	distributed on $[-1,1]$.
	
	Finally, for any set $\mathcal L$ of $P_{i-1}$
	consecutive indices in $\{1,\ldots,Q_i-1\}$,
	we have
	\[
	\#\{l\in\mathcal L:A_{i,l}\ne\id\}\le2.
	\]
	
	Indeed, suppose that there exist three indices
	$r_1<r_2<r_3$ in $\mathcal L$ such that
	\(
	A_{i,r_k}\ne\id\), \( k=1,2,3.
	\)
	Write $r_2=l_j^\sigma$ for some $j$ and
	$\sigma\in\{+,-\}$.
	By the choice of the groups, we have
	\(
	\mathcal G_j^\sigma
	\subset\{r_1+1,\ldots,r_3-1\}
	\subset\mathcal L.
	\)
	Thus,
	\(
	P_{i-1}=|\mathcal L|
	\ge|\mathcal G_j^\sigma|
	=R_i^*>P_{i-1},
	\)
	which is a contradiction.
	
	We will use this property in
	Section~\ref{directentropy}.

	\subsection{The construction of \texorpdfstring{$K_i$}{Ki}}\label{segments}
	
	Fix $i\ge i_0$ and write $u=u_i$.
	In Section~\ref{targets}, we have shown how to choose
	$l_j^+\in\mathcal G_j^+$ and $l_j^-\in\mathcal G_j^-$
	once the groups are given.
	
	In this subsection, we will complete the construction
	of $K_i$ by choosing the blocks and the positions
	of these groups in each block. Then we will show
	that $H_i=C_iK_iW_i$ satisfies \eqref{threeforms}.
	
	\smallskip
	\minorheading{The positions of the groups in each block.}
	
	Let $l_0$ be the first index of a block. We say that
	$\mathcal Q_{i,l_0+r}$ is at position $r$ in the block,
	where $0\le r<U_i$. Define
	\[
	Z_i:=\lfloor u^{-20}U_i\rfloor.
	\]
	
	Let $G_m\cdots G_1$ be the product for this block.
	We place $\mathcal G_1^+,\ldots,\mathcal G_m^+$ in
	the first $Z_i$ columns and
	$\mathcal G_m^-,\ldots,\mathcal G_1^-$ in the last
	$Z_i$ columns. We leave the first and last columns
	of the block free.
	
	Each group consists of $R_i^*$ consecutive indices.
	For $1\le j\le m$, we take
	\[
	\min\mathcal G_j^+=l_0+1+(j-1)R_i^*,\qquad
	\min\mathcal G_j^-=l_0+U_i-Z_i+(m-j)R_i^*.
	\]
	
	\smallskip
	\minorheading{The two blocks for $J_{i+1}$ and $J_i^\star$.}
	
	We leave column $0$ outside all the blocks.
	Recall that in Section~\ref{targets}, we define
	all the maps $K_{i,l}$ on $\mathcal Q_{i,0}$.
	For the first block, we take the columns
	\[
	\mathcal Q_{i,1},\ldots,\mathcal Q_{i,U_i}.
	\]
	We use the product constructed in
	Section~\ref{grids} for $J_{i+1}$ and take
	\[
	G_m\cdots G_1=U_+U_-,
	\qquad x_0:=x_{i,0}.
	\]
	
	For the second block, we take the columns
	\[
	\mathcal Q_{i,U_i+1},\ldots,\mathcal Q_{i,2U_i}.
	\]
	We use the product constructed in
	Section~\ref{turn} for $J_i^\star$ and take
	\[
	G_m\cdots G_1=U_+^\star U_-^\star,
	\qquad x_0:=x_{i,0}+\frac{e_i}{5}.
	\]
	
	\smallskip
	\minorheading{The blocks for the random walks.}
	
	For $i=i_0$, we use only the two blocks above.
	Now, suppose that $i>i_0$.
	
	Define
	\(
	B_i:=u^{20}U_i.
	\)
	For each
	\(
	0\le q<\lfloor Q_i/B_i\rfloor,
	\)
	we call the following $B_i$ consecutive
	columns a \emph{segment}
	\[
	\mathcal Q_{i,qB_i},
	\mathcal Q_{i,qB_i+1},\ldots,
	\mathcal Q_{i,(q+1)B_i-1}.
	\]
	
	The first segment contains the two blocks
	for $J_{i+1}$ and $J_i^\star$.
	For the random walks, we only use the
	segments with
	\[
	1\le q\le\left\lfloor\frac{Q_i}{B_i}\right\rfloor-2.
	\]
	
	In each of these segments, we number the
	columns from $0$ to $B_i-1$ and choose an
	integer $a$ uniformly from $\{0,\ldots,U_i-1\}$.
	We choose $a$ independently in different
	segments.
	
	We leave the first $a$ columns unused and
	start the first block at position $a$.
	We call $a$ the \emph{offset} of the segment.
	
	Then we take as many consecutive blocks of $U_i$
	columns as possible. If fewer than $U_i$
	columns remain at the end of the segment,
	we leave them unused.
	
	More precisely, in segment $q$, we take
	the blocks
	\[
	\mathcal Q_{i,l_0},\ldots,
	\mathcal Q_{i,l_0+U_i-1},
	\]
	where
	\(
	l_0=qB_i+a+jU_i\),
	\(j\ge0\), \(a+(j+1)U_i\le B_i\).
	
	In each such block, we will use the random
	product $\mathcal K$ constructed in
	Section~\ref{couple}.
	
	\smallskip
	\minorheading{The definition of $K_i$.}
	
	In each block, we choose $l_j^+$ and $l_j^-$
	as in Section~\ref{targets}. For the random walks,
	we choose the coefficients of $S^{(k)}$ and
	$T^{(k)}$, $0\le k<N_i$, as in Section~\ref{stepmaps}.
	Given the offsets, all these coefficients in all the
	blocks are independent and uniformly distributed on $[-1,1]$.
	
	Recall from Section~\ref{targets} that in
	each block used for a random walk, we take
	\(
	m=2N_i\), \(G_m\cdots G_1=\mathcal K\).
	This determines $A_{i,l}$ for $1\le l<Q_i$.
	Recall that $A_{i,l}=\id$ if $l$ is not chosen
	in any block. We define
	\[
	K_{i,0}:=\id,\qquad K_{i,l}:=A_{i,l}K_{i,l-1},
	\qquad 1\le l<Q_i.
	\]
	And we define
	\[
	K_i(R^lz):=R^lK_{i,l}(z),
	\qquad z\in\mathcal Q_{i,0},\quad 0\le l<Q_i,
	\]
	and take $K_i=\id$ outside the columns.
	This gives the maps in \eqref{order},
	\[
	H_i=C_iK_iW_i,\qquad F_i=H_iRH_i^{-1}.
	\]
	
	\smallskip
	\minorheading{Properties of $K_i$.}
	
	First, we show that in each block, we have
	\(
	mR_i^*\le Z_i-1.
	\)
	By Lemmas~\ref{lem:Ui} and~\ref{lem:denomgrowth},
	\begin{equation}\label{blockbounds}
		B_i=Q_i^{o(1)},\qquad
		\frac{Z_i}{U_i}\le u^{-20},\qquad
		\frac{U_i}{B_i}=u^{-20},\qquad
		\frac{U_i}{U_{i+1}}=o(i^{-2}).
	\end{equation}
	Indeed, $U_i=Q_i^{o(1)}$, $u=i+10$ and
	$U_{i+1}\sim P_i^{3/2}$ with $P_i>Q_i$.
	In particular, $2U_i+1<B_i$ and $3B_i<Q_i$
	for all sufficiently large $i$.
	
	By Lemma~\ref{copy}, for both products
	$U_+U_-$ and $U_+^\star U_-^\star$, we have
	$m=O(4^{k_i})$.
	For the random product $\mathcal K$, by
	Section~\ref{targets} and \eqref{walkscales},
	we have $m=2N_i=2u^{14}$.
	By Lemma~\ref{lem:celllengths} and \eqref{logden},
	\[
	4^{k_i}+u^{14}=P_{i-1}^{o(1)},\qquad
	R_i^*=2A_{i-1}P_{i-1}+1=P_{i-1}^{1+o(1)}.
	\]
	Since $U_i=\lfloor P_{i-1}^{3/2}\rfloor$, we have
	\[
	Z_i=P_{i-1}^{3/2+o(1)},\qquad
	mR_i^*\le C(4^{k_i}+u^{14})R_i^*=o(Z_i).
	\]
	Thus $mR_i^*\le Z_i-1$ for all sufficiently large $i$.
	
	\begin{lemma}\label{lem:Ki}
		For all sufficiently large $i$, the following
		properties hold.
		\begin{enumerate}[label=\textup{(\roman*)},itemsep=2pt]
			\item Let $l_0$ be the first index of a block
			and let $G_m\cdots G_1$ be the product
			for this block. Then we have, 
			\[
			K_{i,l_0}=K_{i,l_0+U_i-1}=\id,\qquad
			K_{i,l_0+r}=G_m\cdots G_1
			\quad\text{for }Z_i\le r<U_i-Z_i.
			\]
			\item The map $K_i$ is a smooth area-preserving
			diffeomorphism of $\A$. It preserves each column and is the identity on $\T\times E_i$. Moreover,
			$K_{i,0}=K_{i,Q_i-1}=\id$.
			\item We can choose three distinct indices
			$l_1,l_2,l_3$ such that
			\[
			\left\{x\in\T:\ang{x-x_{i,l_a}}<\frac{7e_i}{2}\right\}
			\subset I_{i-1,1},\qquad a=1,2,3,
			\]
			and $H_i$ satisfies \eqref{threeforms} on the
			intervals $I_{i,1},I_{i,2},I_{i,3}$ defined
			in Section~\ref{schedule}.
		\end{enumerate}
	\end{lemma}
	
	\begin{proof}
		By the definition of $\mathcal G_j^\pm$
		and the choice of $l_j^\pm$, we have
		\[
		l_0<l_1^+\le l_m^+<l_0+Z_i
		\le l_0+U_i-Z_i\le l_m^-\le l_1^-<l_0+U_i-1.
		\]
		By Section~\ref{targets}, we have
		$K_{i,l}=G_m\cdots G_1$ for $l_m^+\le l<l_m^-$
		and $K_{i,l_1^-}=\id$.
		Since $K_{i,0}=\id$ and $K_{i,l}=K_{i,l-1}$
		whenever $A_{i,l}=\id$, this proves (i).
		It also implies $K_{i,l}=\id$ in every column
		outside the blocks.
		
		In the middle $U_i-2Z_i$ columns of each block,
		we have $A_{i,l}=\id$. Hence, by \eqref{comparefactor},
		\[
		\widehat F_iF_{i-1}^{-1}=\id
		\qquad\text{on }C_i(\mathcal Q_{i,l}).
		\]
		
		Each factor is a smooth area-preserving diffeomorphism
		of $\mathcal Q_{i,0}$ and is the identity near its
		vertical edges. The same holds for $K_{i,l}$.
		Thus $K_i$ is smooth on $\A$, preserves area and
		maps each column onto itself. By Section~\ref{targets},
		$K_i=\id$ on $\T\times E_i$. Since columns $0$ and
		$Q_i-1$ lie outside the blocks, this proves (ii).
		
		Let $l_1:=0$. We choose $l_2$ and $l_3$ in the
		middle $U_i-2Z_i$ columns of the first and second
		blocks, respectively. In each case, we take the
		least index $l$ in this range such that
		\(
		\ang{x_{i,l}-\theta_i}<\frac{2}{P_{i-1}}.
		\)
		As in Section~\ref{targets}, such an index exists
		since $U_i-2Z_i\sim P_{i-1}^{3/2}>P_{i-1}$.
		
		Recall that $\theta_i$ is the midpoint of $I_{i-1,1}$.
		For $a=1,2,3$, if $\ang{x-x_{i,l_a}}<7e_i/2$, then
		\[
		\ang{x-\theta_i}
		<\frac{7e_i}{2}+\frac{2}{P_{i-1}}
		<\frac{e_{i-1}}{20}=\frac{|I_{i-1,1}|}{2}.
		\]
		This proves the inclusion in (iii).
		
		By (i) and the choice of the first two blocks,
		\[
		K_{i,l_1}=\id,\qquad
		K_{i,l_2}=U_+U_-,\qquad
		K_{i,l_3}=U_+^\star U_-^\star.
		\]
		Since $J_{i+1}$ and $J_i^\star$ commute with $R$,
		Sections~\ref{grids} and~\ref{turn} give
		\[
		\begin{aligned}
			K_i(x,y)&=J_{i+1}(x,y)
			&&\text{if }\ang{x-x_{i,l_2}}<h_i,\\
			K_i(x,y)&=J_i^\star(x,y)
			&&\text{if }\ang{x-x_{i,l_3}-e_i/5}<h_i.
		\end{aligned}
		\]
		Also, by (i), the first equality holds for
		$Z_i+1\le l_2\le U_i-Z_i$, and the second
		equality holds for
		$U_i+Z_i+1\le l_3\le 2U_i-Z_i$.
		
		By Section~\ref{quarter}, since $w_i\le h_i=o(e_i)$, $W_i$ is the identity on $I_{i,1}\times[0,1]$ and $I_{i,2}\times[0,1]$.
		Also, $W_i$ maps $I_{i,3}\times\Ie_{i+1}$ onto
		itself. On this rectangle,
		$\ang{x-x_{i,l_3}-e_i/5}<w_i/2<h_i$.
		
		Since $K_i$ and $W_i$ preserve each column,
		on $\mathcal Q_{i,l_a}$ we can replace $C_i$ by
		its restriction $\Tr_{i,a}$. Thus
		\[
		\begin{aligned}
			H_i(z)&=\Tr_{i,1}(z),
			&&z\in I_{i,1}\times[0,1],\\
			H_i(z)&=\Tr_{i,2}J_{i+1}(z),
			&&z\in I_{i,2}\times[0,1],\\
			H_i(z)&=\Tr_{i,3}J_i^\star W_i(z),
			&&z\in I_{i,3}\times\Ie_{i+1}.
		\end{aligned}
		\]
		This proves (iii).
	\end{proof}
	
	\smallskip
	\minorheading{The probability that two columns lie in the same block.}
	
	Suppose that $i>i_0$. Fix a segment used
	for the random walks.
	Consider two columns at positions $k$ and
	$k+n$ in this segment such that
	\[
	0<n<U_i,\qquad U_i\le k<k+n<B_i-U_i.
	\]
	
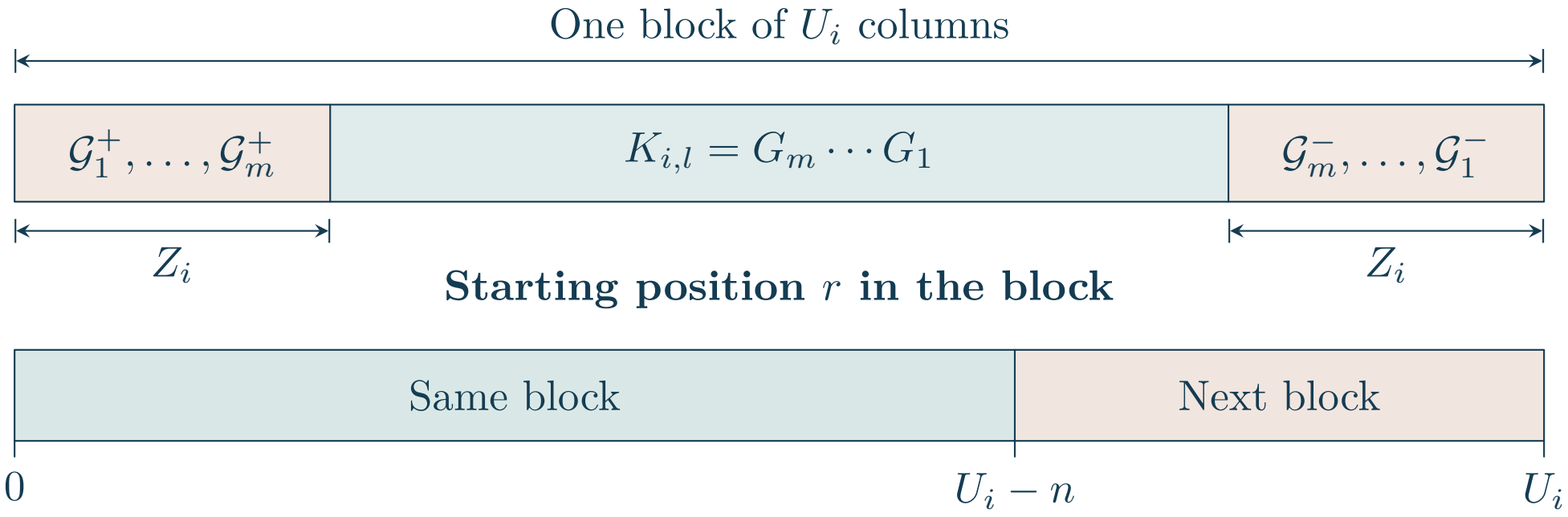
\begin{figure}[!htbp]
		\centering
		\begin{tikzpicture}[diagram,x=1cm,y=1cm]
			\draw[|<->|] (0,3.49)--(12.6,3.49)
			node[midway,above] {One block of $U_i$ columns};
			\fill[amber!13] (0,2.33) rectangle (2.6,3.13);
			\fill[wave!13] (2.6,2.33) rectangle (10,3.13);
			\fill[amber!13] (10,2.33) rectangle (12.6,3.13);
			\draw (0,2.33) rectangle (12.6,3.13);
			\draw (2.6,2.33)--(2.6,3.13) (10,2.33)--(10,3.13);
			\node at (1.3,2.73) {$\mathcal G_1^+,\ldots,\mathcal G_m^+$};
			\node at (6.3,2.73) {$K_{i,l}=G_m\cdots G_1$};
			\node at (11.3,2.73) {$\mathcal G_m^-,\ldots,\mathcal G_1^-$};
			\draw[|<->|] (0,2.09)--(2.6,2.09) node[midway,below] {$Z_i$};
			\draw[|<->|] (10,2.09)--(12.6,2.09) node[midway,below] {$Z_i$};
			\node at (6.3,1.61) {\textbf{Starting position $r$ in the block}};
			\fill[wave!16] (0,.36) rectangle (8.24,1.11);
			\fill[amber!14] (8.24,.36) rectangle (12.6,1.11);
			\draw (0,.36) rectangle (12.6,1.11) (8.24,.36)--(8.24,1.11);
			\node at (4.12,.735) {Same block};
			\node at (10.42,.735) {Next block};
			\foreach \x/\t in {0/0,8.24/{U_i-n},12.6/U_i}{
				\draw (\x,.36)--(\x,.23) node[below] {$\t$};
			}
		\end{tikzpicture}
		\caption{\label{blocks}
			The top row shows the positions of the groups
			in one block. The two ends of the block are
			enlarged for clarity.
			The bottom row shows the possible values of $r$.
			If $0\le r<U_i-n$, the two columns lie in the
			same block. If $U_i-n\le r<U_i$, the second
			column lies in the next block.}
	\end{figure}

	For every offset $a$, the position of the first column in its block is
	\[
	r:=(k-a)\bmod U_i\in\{0,\ldots,U_i-1\}.
	\]
	The two columns lie in the same block if and only if
	$r+n<U_i$ (Figure~\ref{blocks}).
	Since $a$ is uniformly distributed on $\{0,\ldots,U_i-1\}$,
	so is $r$. Hence, we have
	\[
	\mathbb P(k\text{ and }k+n\text{ lie in the same block})
	=\mathbb P(r<U_i-n)=\frac{U_i-n}{U_i}.
	\]
	
	\smallskip
	\minorheading{The area where we use the full product.}
	
	Suppose that $i>i_0$ and fix the offsets.
	In each block used for a random walk, we
	take the middle $U_i-2Z_i$ columns.
	By Lemma~\ref{lem:Ki}~(i), in each of
	these columns, we have
	\(
	K_{i,l}=\mathcal K.
	\)
	Let $\mathcal X_i\subset\T$ be the set of
	angles in these columns whose relative
	angles $s$ satisfy
	\(
	2\xi_i\le s\le1-2\xi_i.
	\)
	
	For $x\in\mathcal X_i$ in column $l$, we have
	\[
	K_i(x,y)=R^l\mathcal K R^{-l}(x,y),\qquad 0\le y\le1.
	\]
	Thus, if $Y$ is uniformly distributed on $\Ie_i$ and is
	independent of the random coefficients, we can apply
	Lemma~\ref{paths}~(a) to $R^{-l}(x,Y)$.
	
	Now, we estimate the area of
	$(\T\setminus\mathcal X_i)\times[0,1]$.
	Recall that $e_i=\ang{Q_i^-\alpha}$ and
	$Q_i^-$ and $Q_i$ are the denominators of
	two consecutive convergents of $\alpha$.
	By the properties of continued fractions,
	we have
	\(
	Q_i\ang{Q_i^-\alpha}
	+Q_i^-\ang{Q_i\alpha}=1.
	\)
	Since the $Q_i$ columns are pairwise disjoint
	and each has area $e_i$, by \eqref{Pdenom},
	the area outside the columns is
	\[
	1-Q_i e_i=Q_i^-\ang{Q_i\alpha}
	<\frac{Q_i^-}{P_i}.
	\]
	
	Recall that for the random walks, we use
	the segments with
	\(
	1\le q\le\left\lfloor\frac{Q_i}{B_i}\right\rfloor-2.
	\)
	Thus, the number of columns outside these
	segments is
	\(
	Q_i-\left(\left\lfloor\frac{Q_i}{B_i}\right\rfloor-2\right)B_i
	<3B_i.
	\)
	
	In each such segment with offset $a$, the
	number of blocks is
	\(
	\left\lfloor(B_i-a)/U_i\right\rfloor.
	\)
	Since $0\le a<U_i$, the number of columns
	in this segment outside the blocks is
	\[
	B_i-U_i\left\lfloor\frac{B_i-a}{U_i}\right\rfloor
	<a+U_i<2U_i.
	\]
	
	There are at most $Q_i/B_i$ segments and
	at most $Q_i/U_i$ blocks.
	In each block used for a random walk, we
	exclude $2Z_i$ columns. In each of the
	remaining $U_i-2Z_i$ columns, we exclude
	angles of total length $4\xi_i e_i$.
	Since $Q_i e_i\le1$, we obtain
	\begin{equation}\label{bad}
		\begin{aligned}
			1-|\mathcal X_i|
			&\le 1-Q_i e_i+
			\left(3B_i+\frac{2U_i Q_i}{B_i}
			+\frac{2Z_i Q_i}{U_i}\right)e_i+4\xi_i Q_i e_i\\
			&\le C\left(\frac{Q_i^-}{P_i}+\frac{B_i}{Q_i}
			+\frac{U_i}{B_i}+\frac{Z_i}{U_i}+\xi_i\right)
			=O(u^{-20}).
		\end{aligned}
	\end{equation}
	Here, we used \eqref{Pdenom}, \eqref{blockbounds} and
	$\xi_i=u^{-20}$. This bound holds for every choice
	of the offsets.
	
	Finally, the area of the two blocks for $J_{i+1}$
	and $J_i^\star$ is $2U_i e_i$.
	By \eqref{matched} and $h_i=e_i/A_i^4$, we have
	\[
	\mu(\supp W_i)\le Q_i w_i\le\frac{u^{-10}}{A_i^4},
	\qquad
	2U_i e_i\le\frac{2U_i}{Q_i}.
	\]
	Since $A_i\sim Q_{i-1}^{100}$ and $U_i=Q_i^{o(1)}$,
	both areas are $o(u^{-R_0})$ for every fixed $R_0>0$.
	
	\smallskip
	In conclusion, we complete the construction of $K_i$.
	By Lemma~\ref{lem:Ki}~(iii), the map
	$H_i=C_iK_iW_i$ satisfies \eqref{threeforms}.
	Thus, we can proceed to the construction
	of $K_{i+1}$.
	
	Moreover, for $i>i_0$, we have
	\[
	K_i(x,y)=R^l\mathcal K R^{-l}(x,y)
	\qquad\text{for }x\in\mathcal X_i
	\text{ in column }l,\quad 0\le y\le1,
	\]
	where, by \eqref{bad},
	\(
	1-|\mathcal X_i|=O(u^{-20}).
	\)
	We will use this property in
	Section~\ref{averages}.

	\subsection{Global and local derivative bounds}\label{localbounds}
	
	In Section~\ref{segments}, we have constructed $K_i$. Recall from \eqref{order} that
	\[
	C_i=H_{i-1}D_i,\qquad H_i=H_{i-1}D_iK_iW_i.
	\]
	In this subsection, we will first estimate the derivatives
	of $D_iK_iW_i$ and its inverse. Then we prove two
	properties of $C_i$ in Lemma~\ref{charts}.
	We will use part~(i) to compare $F_i$ with $F_{i-1}$
	in Section~\ref{comparison} and part~(ii) to estimate
	the integrals in Section~\ref{averages}.
	
	\smallskip
	\minorheading{The two parts of $K_i$.}
	
	We define $K_i^{\rm prep}$ to be $K_i$ on
	the two blocks for $J_{i+1}$ and $J_i^\star$,
	and define $K_i^{\rm ord}$ to be $K_i$ on
	the blocks for the random walks.
	We also let each map be the identity elsewhere.
	In particular, $K_{i_0}^{\rm ord}=\id$.
	
	By Section~\ref{segments}, $K_i$ is the identity
	near the vertical edges of each column and outside
	the blocks. Thus both maps are smooth area-preserving
	diffeomorphisms of $\A$ and
	\[
	\supp K_i^{\rm prep}\cap\supp K_i^{\rm ord}=\varnothing,
	\qquad
	K_i=K_i^{\rm ord}K_i^{\rm prep}.
	\]
	
	Let $G_m\cdots G_1$ be the product for a block.
	By Section~\ref{targets}, for each column
	$\mathcal Q_{i,l}$ in this block, we have
	\[
	K_{i,l}=G_j\cdots G_1
	\qquad\text{for some }0\le j\le m,
	\]
	where the empty product is the identity.
	Indeed, at $l_j^+$ we add $G_j$ on the left,
	and at $l_j^-$ we have
	\(
	G_j^{-1}(G_j\cdots G_1)=G_{j-1}\cdots G_1.
	\)
	
	Now, we estimate the derivatives of
	$K_i^{\rm prep}$ and $K_i^{\rm ord}$.
	Fix an integer $r\ge1$ and write $u=u_i$.
	We use $M_r$ as defined in Section~\ref{jet}.
	Since $K_i=R^lK_{i,l}R^{-l}$ on $\mathcal Q_{i,l}$
	and $R^l$ is a translation, we have
	\[
	M_r(K_i|_{\mathcal Q_{i,l}})=M_r(K_{i,l}).
	\]
	Thus, it suffices to estimate $M_r(K_{i,l})$
	in each column.
	
	\smallskip
	\minorheading{Derivative estimates for $K_i^{\rm prep}$.}
	
	Recall from Section~\ref{grids} that the product
	for $J_{i+1}$ is $U_+U_-$.
	For each sign, let $U_{\pm,q}$ be the product of
	the first $q$ maps we apply in $U_\pm$, with
	$U_{\pm,0}=\id$. If $U_-$ has $m_-$ factors, then
	\[
	K_{i,l}=G_j\cdots G_1=
	\begin{cases}
		U_{-,j},&0\le j\le m_-,\\
		U_{+,j-m_-}U_-,&m_-<j\le m.
	\end{cases}
	\]
	By Lemma~\ref{copy}~(iii) and Section~\ref{jet},
	in the coordinates $(s,w)$, we have
	$M_r(U_{\pm,q})\le C_r(1+k_i)^2\log A_i$.
	Thus, we have
	\[
	M_r(K_{i,l})\le C_r(1+k_i)^2\log A_i.
	\]
	The same proof applies to the product $U_+^\star U_-^\star$
	for $J_i^\star$ in Section~\ref{turn}.
	
	Since we have already estimated the whole
	product $K_{i,l}$ in the coordinates $(s,w)$,
	we only need to change coordinates at the
	beginning and the end of the product. Since
	\(
	x=x_0+h_i s\), \(y=y_0+v_i w,
	\)
	the change of coordinates and its inverse have
	derivative matrices
	\[
	\begin{pmatrix}h_i&0\\0&v_i\end{pmatrix},
	\qquad
	\begin{pmatrix}1/h_i&0\\0&1/v_i\end{pmatrix}.
	\]
	Thus, in the coordinates $(x,y)$, we have
	\begin{equation}\label{prep}
		M_r(K_i^{\rm prep})\le
		C_r\left((1+k_i)^2\log A_i
		+\log\frac1{v_i}+\log\frac1{h_i}\right).
	\end{equation}
	
	\smallskip
	\minorheading{Derivative estimates for $K_i^{\rm ord}$.}
	
	Suppose that $i>i_0$. Recall from Section~\ref{targets}
	that in each block for a random walk, we have
	\[
	G_{2k+1}=S^{(k)},\qquad
	G_{2k+2}=(\V^{(k)})^{-1}T^{(k)}\V^{(k)},
	\qquad 0\le k<N_i.
	\]
	Fix $k$ and write $S=S^{(k)}$, $T=T^{(k)}$
	and $\V=\V^{(k)}$. By Lemma~\ref{lem:stepmaps}~(ii), we have
	\[
	M_r(S)+M_r(T)\le C_r t_i.
	\]
	
	As in Section~\ref{stepmaps}, write
	$\mathcal Q_{i,0}=I\times[0,1]$. On $I\times\mathbb R$,
	we have
	\(
	\V^{\pm1}(x,y)=(x,y\pm b(x)),
	\)
	where $b$ is a translate of $b_{i-1}^*$.
	By Section~\ref{turn}, on the interval of angles
	corresponding to each new cell, we have
	\[
	b(x)=\pm d_i\omega_i\left(
	\frac{x_{\rm right}-x}{\tau_{i-1}}\right),
	\qquad
	\tau_{i-1}=\frac{w_{i-1}p_i}{L_i},
	\]
	where $x_{\rm right}$ is the right endpoint
	of this interval.
	Since $\omega_i$ vanishes near $0$ and $1$ and
	$\eps_i=u^{-60}$, for $1\le q\le r$, we have
	\[
	\|b^{(q)}\|_\infty
	\le d_i\tau_{i-1}^{-q}\|\omega_i^{(q)}\|_\infty
	\le C_q d_i\tau_{i-1}^{-q}u^{60q}.
	\]
	By Section~\ref{quarter} and \eqref{logden},
	\[
	\log\frac1{w_{i-1}}=(1+o(1))t_{i-1}=o(t_i),
	\qquad
	\log\frac1{\tau_{i-1}}\le t_i+\log\frac1{p_i}.
	\]
	Thus, by Section~\ref{jet}, we have
	\[
	M_r(\V)\le C_r\left(t_i+\log\frac1{p_i}\right).
	\]
	We extend $T$ by the identity to all real heights
	as in Section~\ref{stepmaps}. Then
	\[
	M_r(\V^{-1}T\V)
	\le 2M_r(\V)+M_r(T)
	\le C_r\left(t_i+\log\frac1{p_i}\right).
	\]
	
	Since $m=2N_i$, each $K_{i,l}$ in this block is
	a product of at most $2N_i$ factors. By
	\eqref{walkscales} and \eqref{meshlog}, we obtain
	\[
	M_r(K_i^{\rm ord})
	\le C_r N_i\left(t_i+\log\frac1{p_i}\right)
	\le C_r u^{\Lambda+15}t_i.
	\]
	
	\smallskip
	\minorheading{A derivative bound for $D_iK_iW_i$.}
	
	First, we estimate the three terms in \eqref{prep}.
	Since $\log A_i=O(t_{i-1})$, by \eqref{depth} we have
	\[
	(1+k_i)\log A_i=O(u^{\Lambda+1}t_{i+1}),
	\qquad
	1+k_i=O\left(u^{(m_i+m_{i+1}+3)\Lambda+1}\right).
	\]
	Multiplying these two bounds, we obtain
	\[
	(1+k_i)^2\log A_i
	=O\left(u^{(m_i+m_{i+1}+4)\Lambda+2}t_{i+1}\right).
	\]
	Since $v_i=p_i/A_i$, by Lemma~\ref{lem:celllengths}, we have
	\[
	\log\frac1{v_i}+\log\frac1{h_i}
	=\log\frac1{p_i}+\log A_i+\log\frac1{h_i}
	=O(u^{\Lambda+1}t_i).
	\]
	
	By Section~\ref{bands}, for $1\le q\le r$, we have
	$\|\psi_i^{(q)}\|_\infty\le C_q u^{61q}$.
	Since $D_i^{\pm1}(x,y)=(x\pm\psi_i(y),y)$,
	this gives $M_r(D_i)\le C_r\log u$.
	By Section~\ref{quarter}, we also have
	$M_r(W_i)\le C_r t_i$.
	
	Since $K_i=K_i^{\rm ord}K_i^{\rm prep}$, we have
	\[
	M_r(D_iK_iW_i)
	\le M_r(D_i)+M_r(K_i^{\rm ord})
	+M_r(K_i^{\rm prep})+M_r(W_i).
	\]
	Combining the above estimates and using $\Lambda>3$,
	we obtain
	\begin{equation}\label{coarse}
		M_r(D_iK_iW_i)
		\le C_r u^{(m_i+m_{i+1}+5)\Lambda}t_{i+1}
		\le C_r u^{98\Lambda}t_{i+1}.
	\end{equation}
	By the definition of $m_i$,
	\[
	m_i+m_{i+1}+5=
	\begin{cases}
		23,&10\nmid i\ \text{and}\ 10\nmid(i+1),\\
		98,&10\mid i\ \text{or}\ 10\mid(i+1).
	\end{cases}
	\]
	
	To prove Lemma~\ref{charts}, we also need a bound for $H_n$.
	By \eqref{logden}, for all sufficiently large $j$,
	\[
	\frac{t_j}{t_{j-1}}\ge u_j^{(m_j-1)\Lambda}
	\ge u_j^{8\Lambda}>2.
	\]
	Thus, $\sum_{j=i_0}^n t_{j+1}\le C t_{n+1}$.
	Since $H_j=H_{j-1}D_jK_jW_j$, by \eqref{coarse}, we have
	\[
	M_r(H_n)
	\le M_r(H_{i_0-1})+\sum_{j=i_0}^n M_r(D_jK_jW_j)
	\le C_r u_n^{98\Lambda}t_{n+1}.
	\]
	Here we include the bounds for the finitely many
	initial maps in $C_r$.
	
	\smallskip
	\minorheading{Derivative estimates for $C_i$.}
	
	Let $l_1,l_2,l_3$ be the indices chosen in the
	proof of Lemma~\ref{lem:Ki}~(iii). For $a=1,2,3$, put
	\[
	\Omega_{i,a}:=\left\{(x,y)\in\A:
	\ang{x-x_{i,l_a}}<\frac{7e_i}{2}\right\}.
	\]
	Recall in Section~\ref{schedule}, we let $\Tr_{i,a}$ be the restriction of $C_i$ to $\Omega_{i,a}$.
	
	\begin{lemma}\label{charts}
		For every fixed $r\ge1$ and all
		sufficiently large $i$, the following
		properties hold.
		\begin{enumerate}[label=\textup{(\roman*)},itemsep=2pt]
			\item For $a=1,2,3$, we have
			\[
			\max_{1\le q\le r}
			\max\left\{\|D^q\Tr_{i,a}\|_\infty,
			\|D^q(\Tr_{i,a}^{-1})\|_\infty\right\}
			\le Q_i^{C_r}.
			\]
			Here, the two norms are taken on $\Omega_{i,a}$
			and $C_i(\Omega_{i,a})$, respectively.
			
			\item There is a smooth area-preserving
			diffeomorphism $\widetilde C_i$ of $\A$ such that
			for every fixed $R_0>0$,
			\begin{equation}\label{cheap}
				\mu\{\widetilde C_i\ne C_i\}=o(u^{-R_0}),
				\qquad
				\|D\widetilde C_i\|_\infty\le Q_i^{o(1)}.
			\end{equation}
		\end{enumerate}
	\end{lemma}
	
	\begin{proof}
		To prove (i), it suffices to show that
		\(
		M_r(\Tr_{i,a})\le C_r t_i\), \(a=1,2,3.
		\)
		By Section~\ref{jet}, this bounds the
		derivatives in (i) by $e^{C_r t_i}=Q_i^{C_r}$.
		
		We prove this estimate by induction on $i$.
		By Lemma~\ref{lem:Ki}~(iii), we have
		\(
		\Omega_{i,a}\subset I_{i-1,1}\times[0,1].
		\)
		Recall that $C_i=H_{i-1}D_i$ and that $D_i$
		only changes the angle at heights in $E_i$.
		
		First, let $i=i_0$. By Section~\ref{schedule},
		$H_{i_0-1}$ is the identity on both
		$I_{i_0-1,1}\times[0,1]$ and $\T\times E_{i_0}$.
		Since $D_{i_0}$ preserves $\T\times E_{i_0}$,
		we have
		\(
		C_{i_0}=D_{i_0}\) on \(\Omega_{i_0,a}.
		\)
		Thus, $M_r(\Tr_{i_0,a})\le M_r(D_{i_0})\le C_r t_{i_0}$.
		
		Now, let $i>i_0$ and suppose that
		$M_r(\Tr_{i-1,a})\le C_r t_{i-1}$ for $a=1,2,3$.
		For $(x,y)\in\Omega_{i,a}$ with $y\notin E_i$,
		by \eqref{threeforms} we have
		\(
		C_i(x,y)=H_{i-1}(x,y)=\Tr_{i-1,1}(x,y).
		\)
		Since $I_{i-1,1}\times[0,1]\subset\Omega_{i-1,1}$,
		we can use the induction hypothesis on this set.
		If $10\nmid i$, then $E_i=\varnothing$ and this
		proves the claim at step $i$.
		
		Suppose that $10\mid i$. It remains to consider
		$y\in E_i=[0,\lambda_i]$. In this case, we may have
		\(
		x+\psi_i(y)\notin I_{i-1,1}.
		\)
		By Lemma~\ref{lem:quarterturn}~(i),
		$W_{i-1}=\id$ on $\T\times E_i$.
		Also, by Section~\ref{twomaps},
		\(
		\supp K_{i-1}^{\rm prep}\subset\T\times(0.2,0.8).
		\)
		Since $\lambda_i<1/25$ and $D_i$ preserves
		$\T\times E_i$, on this band, we have
		\[
		\begin{aligned}
			C_i
			=H_{i-2}D_{i-1}K_{i-1}^{\rm ord}
			K_{i-1}^{\rm prep}W_{i-1}D_i=H_{i-2}D_{i-1}K_{i-1}^{\rm ord}D_i.
		\end{aligned}
		\]
		The map $K_{i-1}^{\rm ord}$ may change the height
		to a value outside $E_i$. Thus, we estimate
		$M_r(H_{i-2})$ on all of $\A$.
		
		For $i-9\le j\le i-2$, we have $m_j=m_{j+1}=9$.
		By \eqref{coarse} and the bound for $H_{i-10}$,
		for all sufficiently large multiples $i$ of 10,
		\[
		\begin{aligned}
			M_r(H_{i-2})
			\le M_r(H_{i-10})+
			\sum_{j=i-9}^{i-2}M_r(D_jK_jW_j)\le C_r\left(u^{98\Lambda}t_{i-9}
			+u^{23\Lambda}t_{i-1}\right).
		\end{aligned}
		\]
		Since $m_i=84$, by \eqref{logden}, we have
		\[
		\frac{t_i}{t_{i-1}}\ge u^{83\Lambda},\qquad
		\frac{t_i}{t_{i-9}}
		=\frac{t_i}{t_{i-1}}
		\prod_{j=i-8}^{i-1}\frac{t_j}{t_{j-1}}
		\ge c u^{(83+8\cdot8)\Lambda}.
		\]
		Here we used $u_j\sim u$ for $i-8\le j\le i-1$.
		It follows that
		\[
		M_r(H_{i-2})=o(t_i),\qquad
		M_r(K_{i-1}^{\rm ord})\le C_r u^{\Lambda+15}t_{i-1}
		=o(t_i).
		\]
		Since $D_{i-1}=\id$ and $M_r(D_i)\le C_r\log u$,
		we obtain
		\[
		M_r(H_{i-2}D_{i-1}K_{i-1}^{\rm ord}D_i)=o(t_i).
		\]
		
		If $C_i=P$ on an open set $B$, then
		$C_i^{-1}=P^{-1}$ on $C_i(B)$. Thus, we can use
		the definition of $M_r$ on each of the two sets
		$y<\lambda_i$ and $y>\lambda_i$ in $\Omega_{i,a}$.
		At $y=\lambda_i$, the same bounds follow by continuity.
		Hence, for all sufficiently large $i$,
		\[
		M_r(\Tr_{i,a})
		\le\max\{M_r(\Tr_{i-1,1}),t_i\}\le C_r t_i.
		\]
		Here, we take $C_r\ge1$ large enough to include the
		finitely many initial steps. This proves (i).
		
		\smallskip
		To prove (ii), suppose that $i\ge i_0+13$.
		By \eqref{order}, we have
		\[
		C_i=H_{i-14}(D_{i-13}K_{i-13}W_{i-13})
		\cdots(D_{i-1}K_{i-1}W_{i-1})D_i.
		\]
		For $i-13\le j\le i-1$, we replace $W_j$ by
		$\id$ and replace $K_j$ by $K_j^{\rm ord}$. Thus, we define
		\[
		\widetilde C_i:=
		H_{i-14}(D_{i-13}K_{i-13}^{\rm ord})
		\cdots(D_{i-1}K_{i-1}^{\rm ord})D_i.
		\]
		Each factor is a smooth area-preserving
		diffeomorphism of $\A$, and so is $\widetilde C_i$.
		
		Now, we first estimate the area of the set where
		$C_i$ and $\widetilde C_i$ differ. If we replace
		one factor $P$ in a product $P_1PP_2$ by $\id$, then we have
		\[
		\{z:P_1PP_2(z)\ne P_1P_2(z)\}\subset P_2^{-1}(\supp P).
		\]
		Since $P_2$ preserves area, this set has area at most
		$\mu(\supp P)$. Applying this to $W_j$ and
		$K_j^{\rm prep}$ for $i-13\le j\le i-1$, we have that for every fixed $R_0>0$,
		\[
		\begin{aligned}
			\mu\{\widetilde C_i\ne C_i\}
			\le\sum_{j=i-13}^{i-1}
			\bigl(\mu(\supp W_j)+\mu(\supp K_j^{\rm prep})\bigr)\le\sum_{j=i-13}^{i-1}(Q_jw_j+2U_je_j)
			=o(u^{-R_0}).
		\end{aligned}
		\]
		The last equality follows
		from Section~\ref{segments} and $u_j\sim u$ for
		$i-13\le j\le i-1$.
		
		Finally, we estimate $M_1(\widetilde C_i)$.
		By \eqref{logden}, we have
		\[
		\frac{t_i}{t_{i-13}}
		=\prod_{j=i-12}^i\frac{t_j}{t_{j-1}}
		\ge\prod_{j=i-12}^i u_j^{8\Lambda}
		\ge c u^{104\Lambda}.
		\]
		Since $13\cdot8=104>98$, the bound for $H_n$
		with $n=i-14$ gives
		\[
		M_1(H_{i-14})\le C u^{98\Lambda}t_{i-13}=o(t_i).
		\]
		For the other factors, since $t_i/t_{i-1}\ge u^{8\Lambda}$ and
		$\Lambda+15<8\Lambda$, we have
		\[
		\sum_{j=i-13}^i M_1(D_j)
		+\sum_{j=i-13}^{i-1}M_1(K_j^{\rm ord})
		\le C\left(\log u+u^{\Lambda+15}t_{i-1}\right)
		=o(t_i).
		\]
		Thus, $M_1(\widetilde C_i)=o(t_i)$
		and
		\(
		\|D\widetilde C_i\|_\infty
		\le e^{M_1(\widetilde C_i)}=Q_i^{o(1)}.
		\)
		This proves (ii).
	\end{proof}
	
	In conclusion, we obtain a global
	derivative bound for $D_iK_iW_i$ and local
	derivative bounds for $C_i$ and its inverse.

	\subsection{Derivative estimates after cancellation}\label{comparison}
	
	In this subsection, we will use the derivative estimates
	in Section~\ref{localbounds} to compare $F_i$ with
	$F_{i-1}$ on $\A$.
	
	Recall from Section~\ref{compare} that
	\[
	F_{i-1}=C_iRC_i^{-1},\qquad
	\widehat F_i=(C_iK_i)R(C_iK_i)^{-1},\qquad
	F_i=(C_iK_iW_i)R(C_iK_iW_i)^{-1}.
	\]
	Since
	\[
	F_iF_{i-1}^{-1}
	=(F_i\widehat F_i^{-1})(\widehat F_iF_{i-1}^{-1}),
	\]
	we will first compare $\widehat F_i$ with $F_{i-1}$
	and then compare $F_i$ with $\widehat F_i$.

	\begin{lemma}\label{lem:comparison}
		For every fixed integer $r\ge0$ and all sufficiently
		large $i$, we have the following estimates.
		\begin{enumerate}[label=\textup{(\roman*)},itemsep=2pt]
			\item
			\(
			\displaystyle
			\max_\pm
			\|(\widehat F_iF_{i-1}^{-1})^{\pm1}-\id\|_{C^r}
			\le C_r Q_i^{C_r}(v_i+\delta_i).
			\)
			
			\item
			\(
			\displaystyle
			\max_\pm
			\|(F_i\widehat F_i^{-1})^{\pm1}-\id\|_{C^r}
			\le Q_i^{C_r}\ang{Q_i\alpha}
			<\frac{Q_i^{C_r}}{P_i}.
			\)
		\end{enumerate}
		Here, $C_r$ is independent of $i$ and of the
		choices of the parameters at each step.
	\end{lemma}
	
	\begin{proof}
		It suffices to consider $r\ge1$.
		
		\smallskip
		\minorheading{A derivative estimate for a conjugate.}
		
		Let $A$ be a smooth diffeomorphism of $\A$
		sufficiently close to $\id$ in the $C^0$ norm.
		Let $E:=\supp A$.
		Fix either sign and define
		\(
		d(z):=A^{\pm1}z-z,
		\)
		where we take the change in angle in
		$(-1/2,1/2)$.
		For each $z\in E$, consider the line segment
		\[
		[z,A^{\pm1}z]
		=\{z+td(z):0\le t\le1\}.
		\]
		
		Let $\Psi$ be a smooth diffeomorphism from
		a neighbourhood of these line segments in
		$\A$ onto its image.
		We extend $\Psi A^{\pm1}\Psi^{-1}$ by the
		identity outside $\Psi(E)$.
		
		For $z\in E$, we lift the curve
		\(
		t\mapsto\Psi(z+td(z))\), \(0\le t\le1,
		\)
		to $\mathbb R\times[0,1]$.
		Using this lift to compute the change in
		angle, we have
		\[
		\begin{aligned}
			(\Psi A^{\pm1}\Psi^{-1}-\id)(\Psi z)
			=\Psi(z+d(z))-\Psi(z)=\int_0^1 D\Psi(z+t d(z))\,d(z)\,dt.
		\end{aligned}
		\]
		Suppose that, for some $B\ge1$,
		\[
		\max_{1\le q\le r+1}\|D^q\Psi\|\le B
		\quad\text{on these segments},\qquad
		\max_{1\le q\le r}\|D^q(\Psi^{-1})\|\le B
		\quad\text{on }\Psi(E).
		\]
		Since
		\[
		\left\|\int_0^1 D\Psi(z+td(z))\,d(z)\,dt\right\|
		\le B\|d\|_{C^0},
		\]
		if $B\|d\|_{C^0}<1/2$, the change in angle lies in $(-1/2,1/2)$.
		And in all our cases below, we have
		$B\|d\|_{C^0}=o(1)$ as $i\to\infty$.
		We differentiate the integral with respect to $z$
		and then compose with $\Psi^{-1}$. Each term contains
		$d$ or one of its derivatives. Thus, we have
		\begin{equation}\label{conjbound}
			\|\Psi A^{\pm1}\Psi^{-1}-\id\|_{C^r}
			\le C_r B^{C_r}(1+\|d\|_{C^r})^{C_r}\|d\|_{C^r}.
		\end{equation}
		
		\smallskip
		\minorheading{The maps $A_{i,l}$ and $A_{i,l}'$.}
		
		Now, we prove (i). Recall from Section~\ref{targets}
		that for $1\le l<Q_i$, the map
		$A_{i,l}=K_{i,l}K_{i,l-1}^{-1}$ is defined on
		$\mathcal Q_{i,0}$. On $\mathcal Q_{i,l}$, define
		\(
		A_{i,l}':=R^l A_{i,l}R^{-l}.
		\)
		We take $A_{i,l}'=\id$ outside $\mathcal Q_{i,l}$.
		By \eqref{comparefactor}, we have
		\[
		\widehat F_iF_{i-1}^{-1}
		=C_i(K_iRK_i^{-1}R^{-1})C_i^{-1}
		=C_iA_{i,l}'C_i^{-1}
		\quad\text{on }C_i(\mathcal Q_{i,l}).
		\]
		
		If $z\notin\bigcup_{l=1}^{Q_i-1}\mathcal Q_{i,l}$,
		then $R^{-1}z\notin\bigcup_{l=0}^{Q_i-2}\mathcal Q_{i,l}$.
		Since 
		Lemma~\ref{lem:Ki}~(ii) implies $K_{i,0}=K_{i,Q_i-1}=\id$, we have
		\[
		K_i z=z,\qquad K_i^{-1}R^{-1}z=R^{-1}z.
		\]
		Thus, $\widehat F_iF_{i-1}^{-1}$ is the identity
		outside $\bigcup_{l=1}^{Q_i-1}C_i(\mathcal Q_{i,l})$.
		
		Thus, to prove (i), it suffices to estimate
		\(
		\max_\pm
		\|C_i(A_{i,l}')^{\pm1}C_i^{-1}-\id\|_{C^r}
		\)
		for each $1\le l<Q_i$ with $A_{i,l}\ne\id$. Fix such an index $l$. We translate each
		factor from $\mathcal Q_{i,0}$ to $\mathcal Q_{i,l}$
		by $R^l$ and use the same notation for the translated
		maps $V_p$, $\widetilde V_p$, $S$ and $T$.
		
		Let $z=(x,y)$ with $y>\lambda_i$. Since $D_i z=z$,
		by \eqref{threeforms} at step $i-1$, we have
		\[
		C_i(z)=H_{i-1}(z)=
		\begin{cases}
			\Tr_{i-1,1}(z),& x\in I_{i-1,1},\\
			\Tr_{i-1,2}J_i(z),& x\in I_{i-1,2},\\
			\Tr_{i-1,3}J_{i-1}^\star W_{i-1}(z),& x\in I_{i-1,3},
		\end{cases}
		\]
		At $i=i_0$, we use only the first two formulas,
		with $\Tr_{i_0-1,1}=\Tr_{i_0-1,2}=\id$.
		For $i>i_0$, recall that $\Tr_{i-1,a}$ is the
		restriction of $C_{i-1}$ to $\Omega_{i-1,a}$ and
		$I_{i-1,a}\times[0,1]\subset\Omega_{i-1,a}$.
		
		\smallskip
		\minorheading{The factors $V_p$ and $\widetilde V_p$.}
		
		First, we estimate $V_p^{\pm1}-\id$. Let $x_0$ be
		the centre of the strip in $\mathcal Q_{i,l}$.
		By Section~\ref{segments}, $x_0=x_{i,l}$ or
		$x_{i,l}+e_i/5$. In the coordinates
		$(s,y)$, where $s=(x-x_0)/h_i$, Section~\ref{jet}
		gives
		\[
		\|V_p^{\pm1}-\id\|_{C^r}\le C_r v_i A_i^{C_r}.
		\]
		Since $\partial_x=h_i^{-1}\partial_s$,
		$h_i^{-1}=Q_i^{1+o(1)}$ and $A_i=Q_i^{o(1)}$,
		in the coordinates $(x,y)$, we have
		\[
		\|V_p^{\pm1}-\id\|_{C^r}
		\le C_r h_i^{-r}v_i A_i^{C_r}
		\le v_i Q_i^{C_r}=o(1).
		\]
		Here, we used $v_i\le S_i^{-3u_i}$ and $S_i>Q_i$.
		
		By Section~\ref{twomaps}, both $V_p$ and
		$\widetilde V_p$ are supported in $0.2<y<0.8$.
		In particular, $D_i$ is the identity on their
		supports.
		
		If $A_{i,l}'=V_p$ or $V_p^{-1}$, then by
		Section~\ref{targets},
		$\mathcal Q_{i,l}\subset I_{i-1,1}\times[0,1]$.
		Thus, $C_i=\Tr_{i-1,1}$ on $\supp V_p$. Since
		$V_p^{\pm1}(\supp V_p)=\supp V_p$, we have
		\[
		C_iV_p^{\pm1}C_i^{-1}
		=\Tr_{i-1,1}V_p^{\pm1}\Tr_{i-1,1}^{-1}.
		\]
		
		Now, suppose that $A_{i,l}'=\widetilde V_p$ or
		$\widetilde V_p^{-1}$. We first cancel $J_i$.
		By Section~\ref{targets},
		\(
		\mathcal Q_{i,l}\subset I_{i-1,2}\times[0,1].
		\)
		Since $J_i$ commutes with $R$, after translation,
		we still have
		\[
		\widetilde V_p=J_i^{-1}V_pJ_i,\qquad
		\supp\widetilde V_p=J_i^{-1}(\supp V_p).
		\]
		We check that both supports lie in $\mathcal Q_{i,l}$.
		By Lemma~\ref{copy}~(ii), on $\supp\widetilde V_p$,
		we have $\ang{x-x_0}\le50A_i h_i=50b_i$.
		Since $J_i$ changes the angle by at most $b_i$,
		on $\supp\widetilde V_p\cup\supp V_p$, we have
		\[
		\ang{x-x_{i,l}}\le\frac{e_i}{5}+51b_i
		<\frac{e_i}{2}.
		\]
		Here, we used $b_i=e_i/A_i^3=o(e_i)$.
		
		For $z\in\supp V_p$, we have
		$J_i^{-1}z\in\supp\widetilde V_p$. Hence,
		\[
		C_iJ_i^{-1}z
		=H_{i-1}J_i^{-1}z
		=\Tr_{i-1,2}J_iJ_i^{-1}z
		=\Tr_{i-1,2}z.
		\]
		Since $V_p^{\pm1}z\in\supp V_p$, the same equality
		holds with $z$ replaced by $V_p^{\pm1}z$. Thus
		\[
		\begin{aligned}
			(C_i\widetilde V_p^{\,\pm1}C_i^{-1})(\Tr_{i-1,2}z)
			=C_i\widetilde V_p^{\,\pm1}J_i^{-1}z=C_iJ_i^{-1}V_p^{\pm1}J_iJ_i^{-1}z=C_iJ_i^{-1}V_p^{\pm1}z
			=\Tr_{i-1,2}V_p^{\pm1}z.
		\end{aligned}
		\]
		Since $C_i(\supp\widetilde V_p)=\Tr_{i-1,2}(\supp V_p)$,
		we have
		\[
		C_i\widetilde V_p^{\,\pm1}C_i^{-1}
		=\Tr_{i-1,2}V_p^{\pm1}\Tr_{i-1,2}^{-1},
		\]
		and  both sides are the identity outside this set.
		
		In both cases, the line segments $[z,V_p^{\pm1}z]$,
		$z\in\supp V_p$, lie in $\mathcal Q_{i,l}$.
		By Lemma~\ref{charts}~(i) at step $i-1$,
		for $a=1,2$, we have
		\[
		\max_{1\le q\le r+1}
		\max\left\{
		\|D^q\Tr_{i-1,a}\|_\infty,
		\|D^q(\Tr_{i-1,a}^{-1})\|_\infty
		\right\}
		\le Q_{i-1}^{C_r}.
		\]
		Thus, by \eqref{conjbound} and the above
		estimate for $V_p^{\pm1}-\id$, we have
		\[
		\max_\pm\|C_i(A_{i,l}')^{\pm1}C_i^{-1}-\id\|_{C^r}
		\le v_i Q_i^{C_r}.
		\]
		
		\smallskip
		\minorheading{The factors $S$ and $\V^{-1}T\V$.}

		Now, suppose that $i>i_0$.
		Recall from Sections~\ref{stepmaps}
		and~\ref{targets} that for $0\le k<N_i$,
		we have
		\(
		B_k^{(i)}=G_{2k+2}G_{2k+1}
		=(\V^{-1}T\V)S.
		\)
		By Lemma~\ref{lem:stepmaps}~(ii), for $P=S$ or $T$,
		we have
		
		\[
		\|P-\id\|_{C^r}+\|P^{-1}-\id\|_{C^r}
		\le\delta_i Q_i^{C_r}=o(1).
		\]
		
		For $S$ and its inverse, we choose the columns in
		$I_{i-1,1}\times[0,1]$. By Lemma~\ref{lem:stepmaps}~(i), we have
		\[
		\supp S\subset\T\times[\lambda_i+d_i/4,1-d_i/4].
		\]
		Thus, $C_i=\Tr_{i-1,1}$ on $\supp S$. As for $V_p$,
		we have
		\[
		C_i S^{\pm1}C_i^{-1}
		=\Tr_{i-1,1}S^{\pm1}\Tr_{i-1,1}^{-1}.
		\]
		By Lemma~\ref{charts}~(i) and \eqref{conjbound}, we obtain
		\[
		\max_\pm\|C_i S^{\pm1}C_i^{-1}-\id\|_{C^r}
		\le\delta_i Q_i^{C_r}.
		\]

		Now, suppose that  $l=l_j^+$ or $l_j^-$,
		where $j=2k+2$ for some $0\le k<N_i$.
		Then $G_j=\V^{-1}T\V$.
		By Section~\ref{targets}, we have
		$\mathcal Q_{i,l}\subset I_{i-1,3}\times[0,1]$
		and, on $\mathcal Q_{i,0}$,
		\[
		\V=R^{-l_j^+}\V_{i-1}R^{l_j^+}
		=R^{-l_j^-}\V_{i-1}R^{l_j^-}.
		\]
		As in Section~\ref{stepmaps}, we extend $T$ by the
		identity to all real heights. In $\mathcal Q_{i,l}$,
		$A_{i,l}'$ is $\V_{i-1}^{-1}T\V_{i-1}$ or its inverse.
		We take this product to be the identity outside
		$\mathcal Q_{i,l}$. Thus, we need to estimate
		\[
		C_i(\V_{i-1}^{-1}T^{\pm1}\V_{i-1})C_i^{-1}.
		\]
		We will use \eqref{rotate} at step $i-1$ to
		cancel $\V_{i-1}$.
		
		First, we show that for each $z\in\supp T$,
		both $z$ and $\V_{i-1}^{-1}z$ lie in the same
		inner rectangle for $W_{i-1}$.
		Let $x_0$ be the centre of the interval $I_{i-1,3}$
		and define $s:=(x-x_0)/w_{i-1}+1/2$ as in
		Section~\ref{quarter}.
		By Lemma~\ref{lem:twocolumns}~(i) and Section~\ref{turn},
		for every $(x,y)\in\mathcal Q_{i,l}$ we have
		\[
		y'(x)\in I_{i-1}^0\subset[0.49,0.51],
		\qquad \left|s-\frac12\right|<\frac1{20}.
		\]
		
		By Section~\ref{stepmaps}, for $z=(x,y)\in\supp T$,
		\(
		\lambda_i+3d_i-\eps_i\le y\le1-3d_i+\eps_i.
		\)
		Since $\V_{i-1}^{-1}z=(x,y-b_{i-1}^*(x))$ and
		$|b_{i-1}^*(x)|\le d_i$, we have
		\[
		\lambda_i+2d_i-\eps_i
		\le y-b_{i-1}^*(x)\le1-2d_i+\eps_i.
		\]
		Recall that $\gamma=d_i/10$ for $W_{i-1}$.
		Since $|s-1/2|<1/20$ and $2d_i-\eps_i>\gamma L_i$,
		we have
		\[
		\gamma<s<1-\gamma,\qquad
		y,\ y-b_{i-1}^*(x)\in[\lambda_i+\gamma L_i,1-\gamma L_i].
		\]
		And this proves the claim.
		
		Applying \eqref{rotate} to $\V_{i-1}^{-1}z$, we have
		\(
		J_{i-1}^\star W_{i-1}\V_{i-1}^{-1}z=W_{i-1}z.
		\)
		Moreover, $D_i$ fixes $\V_{i-1}^{-1}z$ and
		$\V_{i-1}^{-1}z\in I_{i-1,3}\times\Ie_i$.
		Thus, by \eqref{threeforms}, we have
		\[
		\begin{aligned}
			C_i\V_{i-1}^{-1}z
			=H_{i-1}D_i\V_{i-1}^{-1}z=\Tr_{i-1,3}J_{i-1}^\star W_{i-1}\V_{i-1}^{-1}z
			=\Tr_{i-1,3}W_{i-1}z.
		\end{aligned}
		\]
		
		Let $\Psi:=\Tr_{i-1,3}W_{i-1}$.
		Since $T^{\pm1}z\in\supp T$, the same formula
		holds with $z$ replaced by $T^{\pm1}z$. Hence, we have
		\[
		C_i^{-1}\Psi z=\V_{i-1}^{-1}z,\qquad
		C_i\V_{i-1}^{-1}T^{\pm1}z=\Psi T^{\pm1}z.
		\]
		It follows that
		\[
		\begin{aligned}
			\bigl(C_i\V_{i-1}^{-1}T^{\pm1}\V_{i-1}C_i^{-1}\bigr)(\Psi z)
			=C_i\V_{i-1}^{-1}T^{\pm1}\V_{i-1}\V_{i-1}^{-1}z=C_i\V_{i-1}^{-1}T^{\pm1}z
			=\Psi T^{\pm1}z.
		\end{aligned}
		\]
		By Section~\ref{stepmaps}, we obtain
		\[
		C_i\bigl(\supp(\V_{i-1}^{-1}T\V_{i-1})\bigr)
		=C_i\V_{i-1}^{-1}(\supp T)=\Psi(\supp T).
		\]
		Hence, extending the right-hand side by the identity
		outside this set, we have
		\[
		C_i(\V_{i-1}^{-1}T^{\pm1}\V_{i-1})C_i^{-1}
		=(\Tr_{i-1,3}W_{i-1})T^{\pm1}
		(\Tr_{i-1,3}W_{i-1})^{-1}.
		\]
		Thus, we do not need to estimate any derivative
		of $b_{i-1}^*$.
		
		The line segments $[z,T^{\pm1}z]$, $z\in\supp T$,
		lie in the inner rectangle.
		By Lemma~\ref{lem:quarterturn}~(iii),
		$W_{i-1}$ maps this rectangle onto itself.
		Thus, by Section~\ref{quarter} and
		Lemma~\ref{charts}~(i) at step $i-1$, we have
		\[
		\max_{1\le q\le r+1}
		\max\left\{
		\|D^q\Psi\|_\infty,
		\|D^q(\Psi^{-1})\|_\infty
		\right\}
		\le Q_{i-1}^{C_r}.
		\]
		Here, the two norms are taken on the inner
		rectangle and its image under $\Psi$, respectively.
		
		Thus, by \eqref{conjbound} and the above
		estimate for $T^{\pm1}-\id$, we obtain
		\[
		\max_\pm
		\|C_i(\V_{i-1}^{-1}T^{\pm1}\V_{i-1})C_i^{-1}
		-\id\|_{C^r}\le\delta_i Q_i^{C_r}.
		\]
		
		Since the sets $C_i(\mathcal Q_{i,l})$ are
		pairwise disjoint, combining the above
		estimates, we obtain
		\[
		\max_\pm
		\|(\widehat F_iF_{i-1}^{-1})^{\pm1}-\id\|_{C^r}
		\le C_r Q_i^{C_r}(v_i+\delta_i).
		\]
		This proves (i).
		
		\smallskip
		\minorheading{The estimate for $F_i\widehat F_i^{-1}$.}
		
		Now, we prove (ii). By the definitions of $F_i$
		and $\widehat F_i$,
		\[
		F_i\widehat F_i^{-1}
		=(C_iK_i)(W_iRW_i^{-1}R^{-1})(C_iK_i)^{-1}.
		\]
		
		Define $W_{i,0}$ to be $W_i$ on $\mathcal Q_{i,0}$
		and $\id$ elsewhere. For $1\le l\le Q_i$, define
		\(
		W_{i,l}:=R^lW_{i,0}R^{-l}.
		\)
		By Lemma~\ref{lem:quarterturn}~(ii), we have
		\[
		W_i=W_{i,0}W_{i,1}\cdots W_{i,Q_i-1},\qquad
		RW_iR^{-1}=W_{i,1}\cdots W_{i,Q_i-1}W_{i,Q_i}.
		\]
		The factors in each product have pairwise disjoint
		supports. Thus $W_{i,Q_i}$ commutes with $W_{i,l}$
		for $1\le l<Q_i$. It follows that
		\[
		\begin{aligned}
			W_iRW_i^{-1}R^{-1}
			&=W_{i,0}(W_{i,1}\cdots W_{i,Q_i-1})
			(W_{i,1}\cdots W_{i,Q_i-1})^{-1}W_{i,Q_i}^{-1}\\
			&=W_{i,0}W_{i,Q_i}^{-1}
			=W_{i,0}R^{Q_i}W_{i,0}^{-1}R^{-Q_i}.
		\end{aligned}
		\]
		
		Let $\sigma\in(-1/2,1/2)$ satisfy
		$\sigma\equiv Q_i\alpha\pmod1$. For $s\in\mathbb R$, define
		\[
		T_s(x,y):=(x+s,y),\qquad
		\mathcal W_s:=W_{i,0}T_sW_{i,0}^{-1}T_{-s}.
		\]
		Then we have
		\(
		\mathcal W_0=\id\), and
		\(\mathcal W_\sigma=W_iRW_i^{-1}R^{-1}\).

		Let $\mathcal R$ be the rectangle for $W_{i,0}$
		in $\mathcal Q_{i,0}$. For $|s|\le|\sigma|$, we have
		\[
		\supp\mathcal W_s^{\pm1}
		\subset\mathcal R\cup T_s(\mathcal R)
		\subset\mathcal Q_{i,0}.
		\]
		Indeed, by \eqref{Pdenom} and Section~\ref{quarter},
		\[
		|\sigma|=\ang{Q_i\alpha}<\frac1{P_i}=o(e_i),
		\qquad
		\frac{e_i}{5}+\frac{w_i}{2}+|\sigma|<\frac{e_i}{2}.
		\]
		
		Since $K_{i,0}=\id$, we have
		$K_i\mathcal W_s K_i^{-1}=\mathcal W_s$.
		Thus, if we let $\Psi_s:=C_i\mathcal W_s C_i^{-1}$,
		then
		\(
		\Psi_0=\id\), \( \Psi_\sigma=F_i\widehat F_i^{-1}\).
		
		Now, we estimate the derivative of $\Psi_s^{\pm1}$
		with respect to $s$. Recall that
		\[
		\mathcal W_s=W_{i,0}T_sW_{i,0}^{-1}T_{-s},\qquad
		\mathcal W_s^{-1}=T_sW_{i,0}T_{-s}W_{i,0}^{-1}.
		\]
		Since $\partial_s T_s=(1,0)$, by Section~\ref{quarter}
		and the chain rule, for $|s|\le|\sigma|$, we have
		\[
		\max_\pm\left(
		\max_{1\le q\le r}\|D^q(\mathcal W_s^{\pm1})\|_\infty
		+\|\partial_s(\mathcal W_s^{\pm1})\|_{C^r}
		\right)\le Q_i^{C_r}.
		\]
		Here, we use the bounds on $D^q(W_{i,0}^{\pm1})$
		for $1\le q\le r+1$.
		
		For $z\in\mathcal Q_{i,0}$, we have
		\[
		(\partial_s\Psi_s^{\pm1})(C_i z)
		=DC_i(\mathcal W_s^{\pm1}z)\,
		\partial_s\mathcal W_s^{\pm1}(z).
		\]
		By the choice $l_1=0$ in Section~\ref{segments},
		$C_i=\Tr_{i,1}$ on $\mathcal Q_{i,0}$.
		Since $\mathcal W_s^{\pm1}$ preserves this column,
		we can apply Lemma~\ref{charts}~(i) with $r+1$
		in place of $r$. Outside $C_i(\mathcal Q_{i,0})$,
		$\Psi_s^{\pm1}=\id$. Hence,
		\[
		\max_\pm\|\partial_s\Psi_s^{\pm1}\|_{C^r}
		\le Q_i^{C_r}.
		\]
		Integrating from $0$ to $\sigma$, we obtain
		\[
		\begin{aligned}
			\|(F_i\widehat F_i^{-1})^{\pm1}-\id\|_{C^r}
			=\left\|\int_0^\sigma\partial_s\Psi_s^{\pm1}\,ds
			\right\|_{C^r}\le |\sigma|Q_i^{C_r}
			=Q_i^{C_r}\ang{Q_i\alpha}
			<\frac{Q_i^{C_r}}{P_i}.
		\end{aligned}
		\]
		This proves (ii).
	\end{proof}
	
	\smallskip
	\minorheading{The estimate for $F_iF_{i-1}^{-1}$.}
	
	Recall that $v_i\le S_i^{-3u_i}$ and
	$\delta_i=S_i^{-u_i}$. By \eqref{denoms}, we have that for
	every fixed $c>0$,
	\[
	Q_i^c(v_i+\delta_i+P_i^{-1})=o(1).
	\]
	Thus, both bounds in Lemma~\ref{lem:comparison}
	tend to zero. For two maps $P$ and $Q$ close to $\id$,
	we have
	\(
	PQ-\id=(P-\id)\circ Q+(Q-\id).
	\)
	If $\|Q-\id\|_{C^r}\le1$, the chain rule gives
	\(
	\|PQ-\id\|_{C^r}
	\le C_r\|P-\id\|_{C^r}+\|Q-\id\|_{C^r}.
	\)
	Applying this estimate to
	\(
	F_iF_{i-1}^{-1}
	=(F_i\widehat F_i^{-1})(\widehat F_iF_{i-1}^{-1})
	\)
	and to its inverse, we obtain
	\begin{equation}\label{increments}
		\max_\pm\|(F_iF_{i-1}^{-1})^{\pm1}-\id\|_{C^r}
		\le C_r Q_i^{C_r}(v_i+\delta_i+P_i^{-1}).
	\end{equation}
	
	\smallskip
	\minorheading{The lifts of the maps.}
	
	Now, we explain how to choose the lifts to
	$\mathbb R\times[0,1]$ used in \eqref{increments}.
	For $H_{i_0-1}$, we lift the Hamiltonian flow
	starting at the identity. We define
	\[
	\widetilde D_i(x,y):=(x+\psi_i(y),y),\qquad
	\widetilde R(x,y):=(x+\alpha,y).
	\]
	On each lift of a column, we choose the lifts of
	$K_i$ and $W_i$ that map it onto itself. We take
	the identity elsewhere. Then we define
	\[
	\widetilde H_i:=
	\widetilde H_{i-1}\widetilde D_i\widetilde K_i\widetilde W_i,
	\qquad
	\widetilde F_i:=
	\widetilde H_i\widetilde R\widetilde H_i^{-1}.
	\]
	
	Since $\widetilde H_i$ and $\widetilde H_{i-1}$
	fix both boundary lines pointwise, $(\widetilde F_i\widetilde F_{i-1}^{-1})^{\pm1}$
	is the identity on both boundary lines.
	For all sufficiently large $i$, the bound
	in \eqref{increments} is less than $1/2$.
	Since the change in angle under
	$(\widetilde F_i\widetilde F_{i-1}^{-1})^{\pm1}$
	is continuous and vanishes on the boundary,
	it lies in $(-1/2,1/2)$ everywhere.
	Thus, \eqref{increments} also holds for
	the lifts chosen above.
	
	In Section~\ref{diff}, we will use \eqref{increments}
	to prove smooth convergence on $\A$ and $\D$.

	\subsection{Smooth convergence on the cylinder and the closed disc}\label{diff}
	
	In this subsection, we will first show that
	\eqref{increments} also holds on the closed disc $\D$.
	Then we will show that on both $\A$ and $\D$, for every
	fixed integer $r\ge0$, we have
	\[
	\sum_{i\ge i_0}\|F_i-F_{i-1}\|_{C^r}<\infty.
	\]
	We will also prove that $F_i^{-1}$ converges smoothly
	and study the limit $F$ of $F_i$.
	
	\smallskip
	\minorheading{The maps near the boundary circles.}
	
	Recall that
	\begin{equation}\label{Phi}
		\Phi:\A\longrightarrow\D,\qquad
		\Phi(x,y)=\sqrt y\,e^{2\pi ix}.
	\end{equation}
	We have $\Phi R=R_\alpha\Phi$ and $\Phi_*(dx\,dy)=\mu$.
	The map $\Phi$ sends the circle $y=0$ to the centre
	of $\D$, and $|\partial_y\Phi(x,y)|=1/(2\sqrt y)$
	for $y>0$. Since $|\partial_y\Phi(x,y)|$
	is unbounded as $y\to0$, we will first show that
	$F_iF_{i-1}^{-1}=\id$ near $y=0$.
	
	In fact, we will show that $F_i=F_{i-1}=R$
	near both boundary circles of $\A$.
	We use the lifts chosen in Section~\ref{comparison}.
	
	\begin{lemma}\label{lem:boundary}
		There is a constant $c>0$ such that for every
		$i\ge i_0$, the following properties hold with
		$\rho_i:=cu_i^{-6}$.
		\begin{enumerate}[label=\textup{(\roman*)},itemsep=2pt]
			\item For $i_0\le j\le i$, we have
			\[
			K_j(x,y)=W_j(x,y)=(x,y)
			\qquad\text{if }\min\{y,1-y\}\le\rho_i.
			\]
			
			\item If $\min\{y,1-y\}\le\rho_i$, then
			\[
			\widetilde F_i(x,y)=\widetilde F_{i-1}(x,y)
			=\widetilde R(x,y)=(x+\alpha,y).
			\]
			
			\item For each fixed $i$, there is a number
			$0<\rho_i'\le\rho_i$ such that
			\[
			\widetilde H_i(x,y)=(x,y)
			\qquad\text{if }\min\{y,1-y\}\le\rho_i'.
			\]
		\end{enumerate}
	\end{lemma}
	
	\begin{proof}
		Fix $i_0\le j\le i$. Recall that
		$d_j=u_j^{-6}$ and $\eps_j=u_j^{-60}$.
		By Section~\ref{twomaps}, the maps $V_p$ and
		$\widetilde V_p$ used at step $j$ are supported in
		$\T\times(0.2,0.8)$.
		For $j>i_0$, by Section~\ref{stepmaps}, we also have
		\[
		\supp S\subset\T\times[\lambda_j+d_j/4,1-d_j/4],
		\quad
		\supp(\V^{-1}T\V)\subset
		\T\times[\lambda_j+2d_j-\eps_j,1-2d_j+\eps_j].
		\]
		The same bounds hold for the inverses.
		Since $R$ does not change the height, the construction
		of $K_j$ in Section~\ref{segments} gives
		\[
		K_j(x,y)=(x,y)
		\qquad\text{if }\min\{y,1-y\}\le d_j/8.
		\]
		
		Now, we consider $W_j$. In each rectangle for $W_j$,
		we have
		\[
		t=\frac{y-\lambda_{j+1}}{L_{j+1}},\qquad
		1-t=\frac{1-y}{L_{j+1}},\qquad
		\gamma=\frac{d_{j+1}}{10}.
		\]
		By Lemma~\ref{lem:quarterturn}~(i), $W_j$ is the
		identity outside the rectangles and at all points
		in the rectangles with
		$\min\{t,1-t\}\le\gamma/16$.
		Thus, we have
		\[
		W_j(x,y)=(x,y)
		\qquad\text{if }\min\{y,1-y\}
		\le\frac{L_{j+1}d_{j+1}}{160}.
		\]
		Since $L_{j+1}>1/2$ and $u_{j+1}\le u_i+1\le2u_i$,
		we have
		\[
		d_j\ge u_i^{-6},\qquad
		\frac{L_{j+1}d_{j+1}}{160}
		\ge\frac{u_i^{-6}}{320\cdot2^6}.
		\]
		This proves (i) for a sufficiently small constant $c>0$.
		
		Suppose that $\min\{y,1-y\}\le\rho_i$.
		By Section~\ref{schedule}, the Hamiltonian defining
		$H_{i_0-1}$ vanishes near both boundary circles.
		Thus, for $c$ sufficiently small,
		$\widetilde H_{i_0-1}(x,y)=(x,y)$.
		By (i) and the choice of the lifts, we also have
		$\widetilde K_j(x,y)=\widetilde W_j(x,y)=(x,y)$
		for $i_0\le j\le i$.
		
		Since $\widetilde D_j(x,y)=(x+\psi_j(y),y)$,
		by \eqref{order}, we have
		\[
		\widetilde H_k(x,y)
		=\left(x+\sum_{j=i_0}^k\psi_j(y),y\right),
		\qquad k=i-1,i.
		\]
		Thus, both maps preserve these two regions and
		commute with $\widetilde R$ there. Hence, we have
		\[
		\widetilde F_k(x,y)
		=\widetilde H_k\widetilde R\widetilde H_k^{-1}(x,y)
		=\widetilde R(x,y),\qquad k=i-1,i.
		\]
		This proves (ii).
		
		Finally, by Section~\ref{bands}, each $\psi_j$
		vanishes near $0$ and $1$. For fixed $i$, there
		are only finitely many $j$ with $i_0\le j\le i$.
		Thus, we can choose $0<\rho_i'\le\rho_i$ such that
		\[
		\psi_j(y)=0\quad\text{for all }i_0\le j\le i
		\qquad\text{if }\min\{y,1-y\}\le\rho_i'.
		\]
		By the formula for $\widetilde H_i$, this proves (iii).
	\end{proof}
	
	\smallskip
	\minorheading{The maps on the closed disc.}
	
	The restriction of $\Phi$ to $\T\times(0,1]$ is a
	smooth diffeomorphism onto $\D\setminus\{0\}$.
	For $i\ge i_0-1$ and $z\in\D\setminus\{0\}$, define
	\[
	H_i^{\D}(z):=\Phi H_i\Phi^{-1}(z),\qquad
	F_i^{\D}(z):=\Phi F_i\Phi^{-1}(z).
	\]
	And we define $H_i^{\D}(0)=F_i^{\D}(0)=0$.
	
	Since $|\Phi(x,y)|^2=y$, by
	Lemma~\ref{lem:boundary}~(iii), for $i\ge i_0$ we have
	\[
	H_i^{\D}(z)=z
	\qquad\text{if } |z|\le\sqrt{\rho_i'}
	\quad\text{or}\quad |z|\ge\sqrt{1-\rho_i'}.
	\]
	For $i=i_0-1$, the same conclusion holds near $0$
	and $\partial\D$ by Section~\ref{schedule}.
	And since $\Phi_*(dx\,dy)=\mu$, $H_i^{\D}$ is a smooth
	area-preserving diffeomorphism of $\D$.
	
	By $\Phi R=R_\alpha\Phi$, we have
	\(
	F_i^{\D}=H_i^{\D}R_\alpha(H_i^{\D})^{-1}
	\) on \(\D\).
	Moreover, by Lemma~\ref{lem:boundary}~(ii), for $i\ge i_0$, we have
	\[
	F_i^{\D}(z)=F_{i-1}^{\D}(z)=R_\alpha(z)
	\qquad\text{if }\min\{|z|^2,1-|z|^2\}\le\rho_i.
	\]
	
	\smallskip
	\minorheading{The estimate on the closed disc.}
	
	From now on, we write $H_i$ and $F_i$ for the maps
	on both $\A$ and $\D$. On $\A$, we use the lifts in
	Section~\ref{comparison} when taking differences of maps.
	Define
	\[
	L_i':=F_iF_{i-1}^{-1}.
	\]
	We will use \eqref{conjbound} with $\Psi=\Phi$ to
	estimate $(L_i')^{\pm1}-\id$ on $\D$.
	
	By Lemma~\ref{lem:boundary}~(ii), we have
	\(
	\supp L_i'\subset\T\times[\rho_i,1-\rho_i]
	\) on $\A$.
	Fix either sign. In the lifted coordinates, write
	\[
	z=(x,y),\qquad
	(x',y')=(\widetilde F_i\widetilde F_{i-1}^{-1})^{\pm1}(z),
	\qquad d(z):=(x'-x,y'-y).
	\]
	Since $(L_i')^{\pm1}$ preserves
	its support, if $z$ projects to a point in $\supp L_i'$,
	so does $(x',y')$. Thus, for $0\le t\le1$, we have
	\[
	\rho_i\le (1-t)y+ty'\le1-\rho_i.
	\]
	In particular, the height on the whole line segment
	from $z$ to $z+d(z)$ is at least $\rho_i$. By \eqref{Phi},
	\[
	\bigl((L_i')^{\pm1}-\id\bigr)(\Phi z)
	=\Phi(z+d(z))-\Phi(z)
	=\int_0^1 D\Phi(z+t d(z))\,d(z)\,dt.
	\]
	
	Fix an integer $r\ge1$. Also by \eqref{Phi}, for
	$1\le a+b\le r+1$ and $y\ge\rho_i$, we have
	\[
	|\partial_x^a\partial_y^b\Phi(x,y)|
	\le C_r y^{1/2-b}\le C_r\rho_i^{-(r+1)}.
	\]
	For $w=w_1+\mathrm i w_2\ne0$, in local coordinates,
	we have
	\[
	\Phi^{-1}(w)=\left(\frac{\arg w}{2\pi},|w|^2\right),
	\qquad
	D\arg w=\frac{1}{|w|^2}(-w_2,w_1).
	\]
	Differentiating this formula, for $1\le q\le r$ and
	$\sqrt{\rho_i}\le |w|\le1$, we obtain
	\[
	\|D^q\Phi^{-1}(w)\|
	\le C_q |w|^{-q}\le C_q\rho_i^{-q/2}.
	\]
	Since $\rho_i=cu_i^{-6}$, we can take $B=C_r u_i^{6(r+1)}$
	in \eqref{conjbound}.
	
	By \eqref{increments} on $\A$, we have
	$\|d\|_{C^r}\le1$ for all sufficiently large $i$.
	Thus, by \eqref{conjbound},
	\[
	\begin{aligned}
		\max_\pm\|(L_i')^{\pm1}-\id\|_{C^r(\D)}
		\le C_r u_i^{C_r}
		\max_\pm\|(L_i')^{\pm1}-\id\|_{C^r(\A)}\le C_r Q_i^{C_r}(v_i+\delta_i+P_i^{-1}).
	\end{aligned}
	\]
	Here, we use $u_i^{C_r}=Q_i^{o(1)}$ by
	Lemma~\ref{lem:denomgrowth}. This proves
	\eqref{increments} on $\D$.
	
	\smallskip
	\minorheading{An estimate for a product of maps.}
	
	On either $\A$ or $\D$, define
	\[
	\eta_{j,r}:=\max_\pm\|(L_j')^{\pm1}-\id\|_{C^r}.
	\]
	Recall that $S_j>P_j$, $v_j\le p_j\le S_j^{-3u_j}$
	and $\delta_j=S_j^{-u_j}$. Since $t_j=\log Q_j$ and
	$\log P_j/t_j\to\infty$ by \eqref{denoms}, for each
	fixed $r\ge1$ and all sufficiently large $j$, we have
	\[
	\eta_{j,r}\le C_r Q_j^{C_r}(v_j+\delta_j+P_j^{-1})
	\le\frac{3C_r Q_j^{C_r}}{P_j}
	\le P_j^{-1/2}\le e^{-2t_j}.
	\]
	By \eqref{logden}, $t_{j+1}\ge2t_j$ for all sufficiently
	large $j$. Thus, for all sufficiently large $i$, we have
	\[
	\sum_{j\ge i}\eta_{j,r}
	\le\sum_{j\ge i}e^{-2t_j}
	\le e^{-2t_i}\sum_{k\ge0}e^{-2k}
	=O(e^{-2t_i}).
	\]
	
	Since $F_mF_{i-1}^{-1}=L_m'\cdots L_i'$, we need
	an estimate for this product and its inverse.
	We will also use the following lemma in
	Section~\ref{directentropy}.
	
	\begin{lemma}\label{lem:smallproducts}
		Let $r\ge1$ be an integer and let $L_i',\ldots,L_m'$
		be smooth diffeomorphisms of $\A$ or $\D$.
		On $\A$, we use fixed lifts and their inverses.
		Define $\eta_{j,r}$ as above. If
		\(
		\sum_{j=i}^m\eta_{j,r}\le1,
		\)
		then
		\[
		\max_\pm\|(L_m'\cdots L_i')^{\pm1}-\id\|_{C^r}
		\le C_r\sum_{j=i}^m\eta_{j,r},
		\]
		where $C_r$ depends only on $r$.
	\end{lemma}
	
	\begin{proof}
		Define
		\[
		\mathcal G_{i-1}:=\id,\qquad
		\mathcal G_j:=L_j'\mathcal G_{j-1}=L_j'\cdots L_i',
		\qquad i\le j\le m.
		\]
		First, we prove that
		\[
		\max_{i-1\le j\le m}\|D^k\mathcal G_j\|_\infty
		\le C_r,\qquad 1\le k\le r.
		\]
		For $k=1$, since $\|DL_j'\|_\infty\le1+\eta_{j,r}$,
		we have
		\[
		\|D\mathcal G_j\|_\infty
		\le\prod_{h=i}^j(1+\eta_{h,r})
		\le\exp\left(\sum_{h=i}^j\eta_{h,r}\right)\le e.
		\]
		
		Let $2\le k\le r$ and suppose that the estimate holds
		for all orders from $1$ to $k-1$. By the chain rule, we have
		\[
		D^k\mathcal G_j
		=(DL_j'\circ\mathcal G_{j-1})D^k\mathcal G_{j-1}
		+R_{j,k}.
		\]
		Each term in $R_{j,k}$ contains a derivative of $L_j'$
		of order $p\ge2$ and $p$ derivatives of
		$\mathcal G_{j-1}$ of orders $q_1,\ldots,q_p$, where
		\(
		q_1+\cdots+q_p=k\), \(1\le q_1,\ldots,q_p\le k-1\).
		Since $\|D^p L_j'\|_\infty\le\eta_{j,r}$ for
		$2\le p\le k$, the induction hypothesis gives
		$\|R_{j,k}\|_\infty\le C_r\eta_{j,r}$. Hence,
		\[
		\|D^k\mathcal G_j\|_\infty
		\le(1+\eta_{j,r})\|D^k\mathcal G_{j-1}\|_\infty
		+C_r\eta_{j,r}.
		\]
		Since $D^k\mathcal G_{i-1}=0$, by iteration we obtain
		\[
		\|D^k\mathcal G_j\|_\infty
		\le C_r\sum_{h=i}^j\eta_{h,r}
		\prod_{\ell=h+1}^j(1+\eta_{\ell,r})
		\le C_r e\sum_{h=i}^j\eta_{h,r}\le C_r e.
		\]
		This completes the induction.
		
		Now, we have
		\(
		\mathcal G_j-\mathcal G_{j-1}
		=(L_j'-\id)\circ\mathcal G_{j-1}.
		\)
		By the above derivative bounds, we have
		\[
		\|\mathcal G_m-\id\|_{C^r}
		\le\sum_{j=i}^m\|\mathcal G_j-\mathcal G_{j-1}\|_{C^r}
		\le C_r\sum_{j=i}^m\eta_{j,r}.
		\]
		For the inverse, we apply the same argument to
		\(
		\mathcal G_m^{-1}=(L_i')^{-1}\cdots(L_m')^{-1}.
		\)
		The sum of the $\eta_{j,r}$ is unchanged.
	\end{proof}
	
	\smallskip
	\minorheading{Smooth convergence of $F_i$ and $F_i^{-1}$.}
	
	Now, we prove that $F_i$ and $F_i^{-1}$
	converge in $C^\infty$ on both $\A$ and $\D$.
	
	Fix an integer $r\ge1$. To estimate
	\(
	\|F_j^{-1}-F_{j-1}^{-1}\|_{C^r},
	\)
	we will need a uniform bound on the derivatives
	of $F_{j-1}^{-1}$ up to order $r+1$.
	Choose $n\ge i_0$ so large that
	\[
	\sum_{j\ge n}\eta_{j,r+1}\le1.
	\]
	By Lemma~\ref{lem:smallproducts}, for every $m\ge n$, we have
	\[
	\max_\pm\|(L_m'\cdots L_n')^{\pm1}-\id\|_{C^{r+1}}
	\le C_{r+1}\sum_{j=n}^m\eta_{j,r+1}\le C_{r+1}.
	\]
	Since
	\(
	F_m=(L_m'\cdots L_n')F_{n-1}\),
	\(F_m^{-1}=F_{n-1}^{-1}(L_m'\cdots L_n')^{-1}\),
	the chain rule gives
	\[
	\sup_{m\ge n-1}\max_\pm\max_{1\le q\le r+1}
	\|D^q(F_m^{\pm1})\|_\infty\le C_{r,n}.
	\]
	Here, the constant may depend on the fixed maps
	$F_{n-1}$ and $F_{n-1}^{-1}$.
	
	For $j\ge n$, we have
	\(
	F_j-F_{j-1}=(L_j'-\id)\circ F_{j-1}.
	\)
	Thus, the above bounds on the derivatives of $F_{j-1}$ imply
	\[
	\|F_j-F_{j-1}\|_{C^r}
	\le C_{r,n}\|L_j'-\id\|_{C^r}
	\le C_{r,n}\eta_{j,r}.
	\]
	
	For the inverses, fix $j\ge n$ and define $d:=(L_j')^{-1}-\id$.
	Since $F_j^{-1}=F_{j-1}^{-1}(L_j')^{-1}$, we have
	\[
	\begin{aligned}
		F_j^{-1}(z)-F_{j-1}^{-1}(z)
		=F_{j-1}^{-1}(z+d(z))-F_{j-1}^{-1}(z)=\int_0^1 DF_{j-1}^{-1}(z+t d(z))\,d(z)\,dt.
	\end{aligned}
	\]
	
	Since $\|d\|_{C^r}\le\eta_{j,r}\le1$, the bounds on
	the derivatives of $F_{j-1}^{-1}$ up to order $r+1$ give
	\[
	\sup_{0\le t\le1}
	\|DF_{j-1}^{-1}\circ(\id+t d)\|_{C^r}\le C_{r,n}.
	\]
	Hence, by the product rule, we have
	\[
	\|F_j^{-1}-F_{j-1}^{-1}\|_{C^r}
	\le C_{r,n}\|d\|_{C^r}
	\le C_{r,n}\eta_{j,r}.
	\]
	
	Summing over $j\ge n$ and adding the finitely many
	terms with $i_0\le j<n$, we obtain
	\[
	\sum_{j\ge i_0}
	\left(\|F_j-F_{j-1}\|_{C^r}
	+\|F_j^{-1}-F_{j-1}^{-1}\|_{C^r}\right)<\infty.
	\]
	Thus, on both $\A$ and $\D$, there are smooth maps
	$F$ and $G$ such that
	\[
	F_i\longrightarrow F,\qquad F_i^{-1}\longrightarrow G
	\qquad\text{in }C^\infty.
	\]
	Passing to the limit in $F_iF_i^{-1}=F_i^{-1}F_i=\id$, we have
	$FG=GF=\id$. Moreover, since $F_i\to F$ in $C^1$,
	we have $\det DF=\lim_{i\to\infty}\det DF_i=1$.
	Thus, $F$ is a smooth area-preserving diffeomorphism
	and $G=F^{-1}$.
	
	\smallskip
	\minorheading{Properties of the limit $F$.}
	
	\begin{lemma}\label{lem:limitproperties}
		The following properties hold.
		\begin{enumerate}[label=\textup{(\roman*)},itemsep=2pt]
			\item Let $F$ and $F^{\D}$ be the limits on
			$\A$ and $\D$, respectively. Then
			\(
			\Phi F=F^{\D}\Phi.
			\)
			
			\item On $\D$, we have
			\(
			F^{\D}\in\mathcal A_\alpha(\D).
			\)
			
			\item For every integer $r\ge0$, we have
			\(
			D^rF^{\D}(z)=D^rR_\alpha(z)\),
			\(z\in\{0\}\cup\partial\D\).
			
			\item Let
			\(
			\widetilde F:=\lim_{i\to\infty}\widetilde F_i.
			\)
			For every integer $r\ge0$, we have
			\[
			D^r\widetilde F(x,y)=D^r\widetilde R(x,y),
			\qquad x\in\mathbb R,\quad y=0,1.
			\]
			In particular,
			\(
			\widetilde F(x,y)=(x+\alpha,y)\),
			\(x\in\mathbb R\), \(y=0,1\).
			
		\end{enumerate}
	\end{lemma}
	
	\begin{proof}
		Recall that
		\(
		\Phi F_i=F_i^{\D}\Phi.
		\)
		Letting $i\to\infty$, this implies (i).
		
		To prove (ii), recall that each $H_i^{\D}$ is
		a smooth area-preserving diffeomorphism of
		$\D$ and is the identity near $0$ and
		$\partial\D$. Since
		\(
		H_i^{\D}R_\alpha(H_i^{\D})^{-1}=F_i^{\D}\longrightarrow F^{\D}\)
		in \(C^\infty(\D)\),
		by the definition of $\mathcal A_\alpha(\D)$,
		we have $F^{\D}\in\mathcal A_\alpha(\D)$.
		This proves (ii).
		
		By Lemma~\ref{lem:boundary}~(ii), for each
		$i\ge i_0$, we have that
		\(
		F_i^{\D}(z)=R_\alpha(z)\) for 
		\(\min\{|z|^2,1-|z|^2\}\le\rho_i\).
		Thus, for every integer $r\ge0$ and every
		$z\in\{0\}\cup\partial\D$, we have
		\(
		D^rF_i^{\D}(z)=D^rR_\alpha(z).
		\)
		Since $F_i^{\D}\to F^{\D}$ in $C^\infty(\D)$, we obtain
		\(
		D^rF^{\D}(z)=\lim_{i\to\infty}D^rF_i^{\D}(z)
		=D^rR_\alpha(z).
		\)
		This proves (iii).
		
		Similarly, by Lemma~\ref{lem:boundary}~(ii),
		we have that
		\(
		\widetilde F_i(x,y)=\widetilde R(x,y)\)
		for \(\min\{y,1-y\}\le\rho_i\).
		Thus, for $x\in\mathbb R$, $y=0,1$ and
		every integer $r\ge0$, we obtain
		\(
		D^r\widetilde F(x,y)
		=\lim_{i\to\infty}D^r\widetilde F_i(x,y)
		=D^r\widetilde R(x,y).
		\)
		Taking $r=0$ gives
		$\widetilde F(x,y)=(x+\alpha,y)$.
		This proves (iv).
	\end{proof}
	
	Finally, fix an integer $r\ge1$ and take $i$ so large
	that $\sum_{j\ge i}\eta_{j,r}\le1$ and
	$\eta_{j,r}\le e^{-2t_j}$ for all $j\ge i$.
	By Lemma~\ref{lem:smallproducts}, for every $m\ge i$,
	we have
	\[
	\max_\pm\|(F_mF_{i-1}^{-1})^{\pm1}-\id\|_{C^r}
	\le C_r\sum_{j=i}^m\eta_{j,r}
	\le C_r\sum_{j=i}^m e^{-2t_j}.
	\]
	Letting $m\to\infty$, we obtain on both $\A$ and $\D$
	\begin{equation}\label{limitdifference}
		\max_\pm\|(FF_{i-1}^{-1})^{\pm1}-\id\|_{C^r}
		\le C_r\sum_{j\ge i}e^{-2t_j}=O_r(e^{-2t_i}).
	\end{equation}
	This estimate also holds for $r=0$. We will use it in
	Sections~\ref{rotation} and~\ref{directentropy}.

	\subsection{The rotation number of the limit}\label{rotation}
	
	In Section~\ref{diff}, we proved that $F^{\D}$ is a smooth
	diffeomorphism of $\D$ with $\det DF^{\D}=1$. Moreover, by
	Lemma~\ref{lem:limitproperties}~(iii), we have
	\(
	F^{\D}(0)=0\), \(F^{\D}(z)=R_\alpha(z)\) for \(z\in\partial\D\).
	
	To prove that $F^{\D}$ is a pseudo-rotation with rotation
	number $\alpha$, it remains to show that $F^{\D}$ has no
	periodic points in $\D\setminus\{0\}$.
	
	To do this, we will calculate the rotation number. So we first study the change in angle under
	$F^n$ on the cylinder $\A$. Let $\widetilde F$ be the
	lift in Lemma~\ref{lem:limitproperties}~(iv).
	Recall that $\operatorname{pr}_1(x,y)=x$.
	
	\begin{lemma}\label{lem:uniformrotation}
		The average change in angle under $\widetilde F$
		converges uniformly to $\alpha$. More precisely,
		\begin{equation}\label{eq:uniformrotation}
			\lim_{n\to\infty}
			\sup_{\substack{x\in\mathbb R\\0\le y\le1}}
			\left|
			\frac{\operatorname{pr}_1\widetilde F^n(x,y)-x}{n}
			-\alpha\right|=0.
		\end{equation}
	\end{lemma}
	
	\begin{proof}
		We use the lifts chosen in Section~\ref{comparison}.
		In this proof, $z=(x,y)$ varies in $\mathbb R\times[0,1]$.
		
		\smallskip
		\minorheading{The change in angle under
			$\widetilde H_p^{-1}\widetilde F\widetilde H_p$.}
		
		Let $p\ge i_0$ be a multiple of $10$. Define
		\[
		\Psi_p:=\widetilde H_p^{-1}\widetilde F\widetilde H_p,
		\qquad
		\rho(p):=\sup_z
		\left|\operatorname{pr}_1\Psi_p(z)-\operatorname{pr}_1 z-\alpha\right|.
		\]
		We will show that $\rho(p)\to0$ as $p\to\infty$
		through multiples of $10$.
		To do this, we will compare
		$\widetilde H_p^{-1}\widetilde F\widetilde H_p$
		with
		$\widetilde H_p^{-1}\widetilde F_{p+9}\widetilde H_p$.
		
		First, since $10\nmid j$ for $p+1\le j\le p+9$,
		by Section~\ref{bands}, we have
		\(
		\widetilde D_{p+1}=\cdots=\widetilde D_{p+9}=\id.
		\)
		Thus, by \eqref{order}, we have
		\[
		G_p:=\widetilde H_p^{-1}\widetilde H_{p+9}
		=(\widetilde K_{p+1}\widetilde W_{p+1})\cdots
		(\widetilde K_{p+9}\widetilde W_{p+9}).
		\]
		Since $\widetilde F_{p+9}=
		\widetilde H_{p+9}\widetilde R\widetilde H_{p+9}^{-1}$,
		we obtain
		\(
		\widetilde H_p^{-1}\widetilde F_{p+9}\widetilde H_p
		=G_p\widetilde R G_p^{-1}.
		\)
		
		Recall that in Section~\ref{comparison},
		$\widetilde K_j$ and $\widetilde W_j$ map each lift of
		a column at step $j$ onto itself. Since each column has width $e_j$,
		for $P=\widetilde K_j$ or $\widetilde W_j$ we have
		\[
		\max_\pm\sup_z
		|\operatorname{pr}_1 P^{\pm1}(z)-\operatorname{pr}_1 z|
		\le e_j.
		\]
		Since each $G_p$ and $G_p^{-1}$ have two factors
		for every $p+1\le j\le p+9$, we obtain
		\[
		\max_\pm\sup_z
		|\operatorname{pr}_1 G_p^{\pm1}(z)-\operatorname{pr}_1 z|
		\le2\sum_{j=p+1}^{p+9}e_j.
		\]
		
		For each $z$, define $w:=G_p^{-1}z$.
		Since $\operatorname{pr}_1\widetilde R w
		=\operatorname{pr}_1 w+\alpha$, we have
		\[
		\begin{aligned}
			\left|\operatorname{pr}_1(G_p\widetilde R G_p^{-1}z)
			-\operatorname{pr}_1 z-\alpha\right|\le
			|\operatorname{pr}_1(G_p\widetilde R w)
			-\operatorname{pr}_1(\widetilde R w)|
			+|\operatorname{pr}_1 w-\operatorname{pr}_1 z|
			\le4\sum_{j=p+1}^{p+9}e_j.
		\end{aligned}
		\]
		
		Second, by \eqref{limitdifference} with
		$i=p+10$ and $r=0$, we have
		\(
		\|\widetilde F-\widetilde F_{p+9}\|_{C^0}
		=\|\widetilde F\widetilde F_{p+9}^{-1}-\id\|_{C^0}
		\le C e^{-2t_{p+10}}.
		\)
		Recall that $m_j=9$ for $p+2\le j\le p+9$
		and $m_{p+10}=84$. Since $u_j\ge u_p$ for $j\ge p$,
		by \eqref{logden} we have
		\[
		\frac{t_{p+10}}{t_{p+1}}
		=\left(\prod_{j=p+2}^{p+9}\frac{t_j}{t_{j-1}}\right)
		\frac{t_{p+10}}{t_{p+9}}
		\ge (u_p^{8\Lambda})^8 u_p^{83\Lambda}
		=u_p^{147\Lambda}.
		\]
		Thus, by the estimate for $M_r(H_n)$ in
		Section~\ref{localbounds} with $r=1$ and
		$n=p$, we have
		\[
		\log\|D\widetilde H_p^{-1}\|_\infty
		\le M_1(H_p)
		\le C u_p^{98\Lambda}t_{p+1}
		=o(t_{p+10}).
		\]
		It follows that
		\[
		\begin{aligned}
			\|\Psi_p-G_p\widetilde R G_p^{-1}\|_{C^0}
			&=\|\widetilde H_p^{-1}\widetilde F\widetilde H_p
			-\widetilde H_p^{-1}\widetilde F_{p+9}\widetilde H_p\|_{C^0}\le\|D\widetilde H_p^{-1}\|_\infty
			\|\widetilde F-\widetilde F_{p+9}\|_{C^0}\\
			&\le C\exp\bigl(o(t_{p+10})-2t_{p+10}\bigr)=o(1).
		\end{aligned}
		\]
		Combining the two estimates and using $e_j\to0$, we have
		\[
		\rho(p)\le
		\|\Psi_p-G_p\widetilde R G_p^{-1}\|_{C^0}
		+4\sum_{j=p+1}^{p+9}e_j=o(1).
		\]
		
		\smallskip
		\minorheading{The change in angle under $\widetilde F^n$.}
		
		Fix $p$ as above. By the definition of $\rho(p)$,
		for every $n\ge1$ we have
		\[
		\begin{aligned}
			\left|\operatorname{pr}_1\Psi_p^n(z)
			-\operatorname{pr}_1 z-n\alpha\right|=\left|\sum_{j=0}^{n-1}
			\bigl(\operatorname{pr}_1\Psi_p^{j+1}(z)
			-\operatorname{pr}_1\Psi_p^j(z)-\alpha\bigr)\right|
			\le n\rho(p).
		\end{aligned}
		\]
		
		To return to $\widetilde F^n$, we need a bound on the
		change in angle under $\widetilde H_p$.
		For $P=\widetilde H_p$ or $\widetilde F$ and $k\in\mathbb Z$,
		we have
		\(
		P(x+k,y)=P(x,y)+(k,0).
		\)
		Thus, the function $\operatorname{pr}_1\widetilde H_p(x,y)-x$
		is $1$-periodic in $x$. In particular,
		\[
		B(p):=\sup_z
		|\operatorname{pr}_1\widetilde H_p(z)-\operatorname{pr}_1 z|
		=\max_{(x,y)\in[0,1]^2}
		|\operatorname{pr}_1\widetilde H_p(x,y)-x|<\infty.
		\]
		
		Define $w:=\Psi_p^n(z)$. Then
		\(
		\widetilde F^n(\widetilde H_p z)
		=\widetilde H_p\Psi_p^n(z)=\widetilde H_p w.
		\)
		Hence,
		\[
		\begin{aligned}
			\left|\operatorname{pr}_1\widetilde F^n(\widetilde H_p z)
			-\operatorname{pr}_1(\widetilde H_p z)-n\alpha\right|
			&\le
			|\operatorname{pr}_1\widetilde H_p(w)-\operatorname{pr}_1 w|
			+|\operatorname{pr}_1 w-\operatorname{pr}_1 z-n\alpha|
			+|\operatorname{pr}_1 z-\operatorname{pr}_1\widetilde H_p(z)|\\
			&\quad\le B(p)+n\rho(p)+B(p).
		\end{aligned}
		\]
		Since $\widetilde H_p$ is onto, divide by $n$
		and take the supremum over $z$, we have
		\[
		\sup_z\left|
		\frac{\operatorname{pr}_1\widetilde F^n(z)-\operatorname{pr}_1 z}{n}
		-\alpha\right|
		\le\rho(p)+\frac{2B(p)}{n}.
		\]
		For fixed $p$, we have $2B(p)/n\to0$ as $n\to\infty$.
		Thus,
		\[
		\limsup_{n\to\infty}\sup_z\left|
		\frac{\operatorname{pr}_1\widetilde F^n(z)-\operatorname{pr}_1 z}{n}
		-\alpha\right|\le\rho(p).
		\]
		Letting $p\to\infty$ through multiples of $10$,
		we obtain \eqref{eq:uniformrotation}.
	\end{proof}
	
	\smallskip
	\minorheading{Periodic points of $F$.}
	
	By \eqref{eq:uniformrotation}, every point of $\A$
	has rotation number $\alpha$. Since $\alpha$ is
	irrational, $F$ has no periodic points on $\A$.
	Since $\Phi$ is one-to-one on $\T\times(0,1]$,
	by Lemma~\ref{lem:limitproperties}~(i), we have
	that $F^{\D}$ has no periodic points in
	$\D\setminus\{0\}$.
	
	Thus, $F^{\D}$ is a smooth area-preserving
	pseudo-rotation of $\D$ with rotation number $\alpha$.
	
	\smallskip
	In conclusion, in this section, we have constructed $K_i$ and proved
	that $F_i$ converges in $C^\infty$ on both $\A$ and $\D$.
	For every admissible choice of the parameters, the limit
	$F^{\D}$ on $\D$ is a smooth area-preserving pseudo-rotation
	with rotation number $\alpha$.
	In Section~\ref{directentropy}, we will estimate the
	derivatives of $F^n$ and prove that $F$ has zero
	topological entropy. In Section~\ref{averages}, we will
	choose the parameters such that $F$ is mixing with
	respect to area.

	\section{Derivative growth and zero entropy}\label{directentropy}
	
	In Section~\ref{assembly}, we proved that $F_i$ converges
	in $C^\infty$ to $F$ on both $\A$ and $\D$.
	In this section, we will prove the derivative estimate
	in Theorem~\ref{jets}. More precisely, we will show that
	there is a constant $C>0$ such that for every fixed
	integer $r\ge1$, on both $\A$ and $\D$, we have
	\begin{equation}\label{uppergrowth}
		\log^+\|F^{\pm n}\|_{C^r}
		=O_r\bigl(\log n\,(\log\log n)^C\bigr)
		\qquad(n\to\infty).
	\end{equation}

	First, we will estimate the derivatives of $F_i^m$
	for $1\le m\le P_{i-1}$. Then we will compare $F^m$
	with $F_i^m$ and choose $i$ for each large $n$ to
	obtain \eqref{uppergrowth}.
	
	We will also prove that $F$ has zero topological entropy.
	Both conclusions hold for every admissible choice of
	the parameters. Finally, we will state our estimates
	for the correlations when the parameters are chosen
	as in Section~\ref{averages}.
	
	\subsection{Derivatives of the iterates of \texorpdfstring{$F_i$}{Fi}}
	
	Fix an integer $r\ge1$ and write $u=u_i$.
	Recall that in Section~\ref{jet}, we have
	\[
	M_r(PQ)\le M_r(P)+M_r(Q),\qquad
	M_r(P^{-1})=M_r(P),\qquad
	\max_\pm\max_{1\le q\le r}
	\|D^q(P^{\pm1})\|_\infty\le e^{M_r(P)}.
	\]
	
	By Section~\ref{targets}, for
	any set $\mathcal L$ of $P_{i-1}$ consecutive
	indices in $\{1,\ldots,Q_i-1\}$, we have
	\(
	\#\{l\in\mathcal L:A_{i,l}\ne\id\}\le2.
	\)
	We will use this property to estimate $M_r(F_i^m)$
	for $1\le m\le P_{i-1}$.
	
	We take $i\equiv9\pmod{10}$. Then $m_{i+1}=84$ and
	by \eqref{logden}, $t_{i+1}\ge u^{83\Lambda}t_i$.
	This choice of $i$ will give the following estimation that we need to compare
	$F^m$ with $F_i^m$.
	
	\begin{lemma}\label{lem:short}
		For every fixed integer $r\ge1$ and all sufficiently
		large $i\equiv9\pmod{10}$, on both $\A$ and $\D$,
		we have
		\begin{equation}\label{shortgrowth}
			\max_{1\le m\le P_{i-1}} M_r(F_i^m)
			\le C_r\bigl(u^{23\Lambda}t_i+u^{98\Lambda}t_{i-2}\bigr)
			=O_r(u^{82\Lambda}t_i)=o(t_{i+1}).
		\end{equation}
	\end{lemma}
	
	\begin{proof}
		First, we prove \eqref{shortgrowth} on $\A$.
		Fix $1\le m\le P_{i-1}$. By \eqref{denoms},
		$\log P_{i-1}=o(t_i)$, so $P_{i-1}<Q_i$ for
		all sufficiently large $i$.
		
		Recall that $H_i=C_iK_iW_i$ and $F_i=H_iRH_i^{-1}$.
		Thus,
		\[
		\Psi:=C_i^{-1}F_i^mC_i=K_iW_iR^mW_i^{-1}K_i^{-1}.
		\]
		We will first estimate $M_r(\Psi)$.
		
		\smallskip
		\minorheading{An estimate for $A_{i,l}$.}
		
		Recall in Section~\ref{targets},
		\(
		K_{i,0}=\id\), \(K_{i,l}=A_{i,l}K_{i,l-1}\),
		\(1\le l<Q_i\).
		In the two blocks for $J_{i+1}$ and $J_i^\star$,
		if $A_{i,l}\ne\id$, then $A_{i,l}$ is $V_p$,
		$\widetilde V_p$ or the inverse of one of these maps.
		By Section~\ref{jet}, in the coordinates $(s,w)$,
		we have $M_r(A_{i,l})\le C_r\log A_i$.
		As in Section~\ref{localbounds}, we use coordinates
		$x=x_0+h_i s$ and $y=y_0+v_i w$. Thus,
		\[
		M_r(A_{i,l})\le C_r\left(\log A_i+
		\log\frac1{h_i}+\log\frac1{v_i}\right).
		\]
		
		In each block for a random walk, the factors are
		$S$, $\V^{-1}T\V$ and their inverses.
		By Section~\ref{localbounds}, we have
		\[
		M_r(A_{i,l})\le C_r\left(t_i+\log\frac1{p_i}\right).
		\]
		Since $h_i=e_i/A_i^4$, $v_i=p_i/A_i$,
		$e_i\sim1/Q_i$ and $\log A_i=O(t_{i-1})$,
		by \eqref{meshlog}, we have
		\[
		\max_{1\le l<Q_i}M_r(A_{i,l})
		\le C_r u^{\Lambda+1}t_i.
		\]
		
		Let $1\le a\le b<Q_i$ with $b-a+1\le P_{i-1}$.
		By Section~\ref{targets}, we have
		\(
		\#\{l:a\le l\le b,\ A_{i,l}\ne\id\}\le2.
		\)
		Hence,
		\[
		M_r(A_{i,b}\cdots A_{i,a})
		\le 2\max_{1\le l<Q_i}M_r(A_{i,l})
		\le C_r u^{\Lambda+1}t_i.
		\]
		
		\smallskip
		\minorheading{The columns with $l+m<Q_i$.}
		
		As in Section~\ref{comparison}, let $W_{i,0}$ be
		$W_i$ on $\mathcal Q_{i,0}$ and the identity elsewhere.
		By the definition of $K_i$ and
		Lemma~\ref{lem:quarterturn}~(ii), for
		$z\in\mathcal Q_{i,0}$ and $0\le l<Q_i$, we have
		\[
		K_i^{\pm1}R^lz=R^lK_{i,l}^{\pm1}z,\qquad
		W_i^{\pm1}R^lz=R^lW_{i,0}^{\pm1}z.
		\]
		
		Suppose that $0\le l<Q_i-m$.
		Since $R^m\mathcal Q_{i,l}=\mathcal Q_{i,l+m}$,
		we have
		\[
		\begin{aligned}
			\Psi R^lz
			&=K_iW_iR^mW_i^{-1}K_i^{-1}R^lz=K_iW_iR^{l+m}W_{i,0}^{-1}K_{i,l}^{-1}z\\
			&=R^{l+m}K_{i,l+m}W_{i,0}W_{i,0}^{-1}K_{i,l}^{-1}z=R^{l+m}K_{i,l+m}K_{i,l}^{-1}z.
		\end{aligned}
		\]
		Moreover, $K_{i,l+m}=A_{i,l+m}\cdots A_{i,l+1}K_{i,l}$.
		Thus,
		\[
		R^{-(l+m)}\Psi R^lz=A_{i,l+m}\cdots A_{i,l+1}z.
		\]
		Since $R$ is a translation and $m\le P_{i-1}$,
		the estimate above gives
		\[
		M_r(\Psi|_{\mathcal Q_{i,l}})
		=M_r(A_{i,l+m}\cdots A_{i,l+1})
		\le C_r u^{\Lambda+1}t_i.
		\]
		
		\smallskip
		\minorheading{The remaining points of $\A$.}
		
		Define
		\[
		\mathcal U:=\A\setminus\bigcup_{l=0}^{Q_i-m-1}\mathcal Q_{i,l},
		\qquad
		\mathcal U':=\A\setminus\bigcup_{l=m}^{Q_i-1}\mathcal Q_{i,l}.
		\]
		Since $K_i$ and $W_i$ preserve each column,
		they preserve both $\mathcal U$ and $\mathcal U'$.
		Also, $R^m\mathcal U=\mathcal U'$. Thus,
		\[
		W_i^{-1}K_i^{-1}(\mathcal U)=\mathcal U,\qquad
		K_iW_i(\mathcal U')=\mathcal U',\qquad
		\Psi(\mathcal U)=\mathcal U'.
		\]
		Now, we estimate $K_i^{-1}$ on $\mathcal U$
		and $K_i$ on $\mathcal U'$.
		
		Outside the columns, $K_i^{\pm1}=\id$.
		The columns in $\mathcal U$ have indices
		$Q_i-m\le l<Q_i$. By Lemma~\ref{lem:Ki}~(ii),
		\[
		\id=K_{i,Q_i-1}=A_{i,Q_i-1}\cdots A_{i,l+1}K_{i,l}.
		\]
		Similarly, the columns in $\mathcal U'$ have indices
		$0\le l<m$, and $K_{i,0}=\id$. Hence,
		\[
		K_{i,l}^{-1}=A_{i,Q_i-1}\cdots A_{i,l+1}
		\quad(Q_i-m\le l<Q_i),\qquad
		K_{i,l}=A_{i,l}\cdots A_{i,1}
		\quad(0\le l<m).
		\]
		Each of the above products has at most
		$m-1$ factors. Since $m\le P_{i-1}$, by
		Section~\ref{targets}, in each product, we have
		$A_{i,k}\ne\id$ for at most two indices $k$.
		Thus, for $K_i^{-1}$ and $K_i$, we only need
		to estimate at most four maps $A_{i,k}$.
		For $W_i$ and $W_i^{-1}$, we use
		$M_r(W_i)\le C_r t_i$ from Section~\ref{quarter}.
		
		The same estimates hold for $\Psi^{-1}$. Combining the estimates
		on the two parts of $\A$, we obtain
		\[
		M_r(\Psi)\le 4\max_{1\le l<Q_i}M_r(A_{i,l})
		+2M_r(W_i)\le C_r u^{\Lambda+1}t_i.
		\]
		
		\smallskip
		\minorheading{An estimate for $M_r(F_i^m)$ on $\A$.}
		
		Since $10\nmid i$, by
		Section~\ref{bands}, we have $D_i=\id$. Thus $C_i=H_{i-1}$.
		Since $m_{i-2}=m_{i-1}=m_i=9$, for $j=i-2,i-1$,
		the exponent in \eqref{coarse} is $23\Lambda$.
		By \eqref{coarse} and the estimate for $H_{i-3}$
		in Section~\ref{localbounds}, we have
		\[
		\begin{aligned}
			M_r(C_i)
			\le M_r(H_{i-3})+\sum_{j=i-2}^{i-1}M_r(D_jK_jW_j)\le C_r u^{98\Lambda}t_{i-2}
			+C_r u^{23\Lambda}(t_{i-1}+t_i).
		\end{aligned}
		\]
		Since $F_i^m=C_i\Psi C_i^{-1}$, it follows that
		\[
		M_r(F_i^m)\le 2M_r(C_i)+M_r(\Psi)
		\le C_r\bigl(u^{23\Lambda}t_i+u^{98\Lambda}t_{i-2}\bigr).
		\]
		By \eqref{logden}, we have
		\[
		\frac{t_i}{t_{i-2}}
		=\frac{t_i}{t_{i-1}}\frac{t_{i-1}}{t_{i-2}}
		\ge u^{8\Lambda}u_{i-1}^{8\Lambda}
		\ge c u^{16\Lambda},\qquad
		\frac{t_{i+1}}{t_i}\ge u^{83\Lambda}.
		\]
		Thus,
		\[
		u^{98\Lambda}t_{i-2}\le C u^{82\Lambda}t_i,\qquad
		\frac{u^{82\Lambda}t_i}{t_{i+1}}\le u^{-\Lambda}=o(1).
		\]
		This proves \eqref{shortgrowth} on $\A$.
		
		\smallskip
		\minorheading{An estimate for $M_r(F_i^m)$ on $\D$.}
		
		Recall from Lemma~\ref{lem:boundary}~(ii) that
		$F_i=R$ for $\min\{y,1-y\}\le\rho_i$, where
		$\rho_i=cu^{-6}$. 
		On the corresponding sets in $\D$, we have
		$(F_i^{\D})^{\pm m}=R_\alpha^{\pm m}$.
		
		The set $\T\times(\rho_i,1-\rho_i)$ is invariant
		under $F_i^{\pm m}$. On its image under $\Phi$,
		we have
		\(
		(F_i^{\D})^{\pm m}=\Phi F_i^{\pm m}\Phi^{-1}.
		\)
		By Section~\ref{diff}, the derivatives of $\Phi$
		and $\Phi^{-1}$ up to order $r$ on these two sets
		are bounded by $C_r u^{C_r}$. Thus, by
		Section~\ref{jet}, we have
		\[
		M_r\bigl((F_i^{\D})^m\bigr)
		\le M_r(F_i^m)+C_r\log u.
		\]
		This proves \eqref{shortgrowth} on $\D$.
	\end{proof}
	
	\subsection{Passing to the iterates of the limit}
	
	Now, we first compare $F^m$ with $F_i^m$ for the same
	$i$ and $m$ as in Lemma~\ref{lem:short}.
	Then we will use this comparison to prove
	\eqref{uppergrowth} for all sufficiently large $n$.
	
	Fix an integer $r\ge1$. The following estimates hold
	on both $\A$ and $\D$. On $\A$, we use the lifts in
	Section~\ref{comparison} when taking differences of maps.
	
	\smallskip
	\minorheading{An estimate for $F^mF_i^{-m}$.}
	
	Let $i\equiv9\pmod{10}$ and write $u=u_i$.
	We will show that
	\[
	\max_{1\le m\le P_{i-1}}\max_\pm
	\|(F^mF_i^{-m})^{\pm1}-\id\|_{C^r}=o(1)
	\qquad(i\to\infty).
	\]
	
	Define
	\(
	E:=FF_i^{-1}\), \(\Psi_h:=F_i^h E F_i^{-h}\),
	\(0\le h<P_{i-1}\).
	Since $\Psi_0=E$ and
	\(
	F^{m+1}F_i^{-(m+1)}
	=F^m E F_i^{-m}
	=(F^mF_i^{-m})(F_i^m E F_i^{-m}),
	\)
	by induction we have
	\[
	F^mF_i^{-m}=\Psi_0\Psi_1\cdots\Psi_{m-1},
	\qquad 1\le m\le P_{i-1}.
	\]
	
	First, we estimate each $\Psi_h$ and its inverse.
	By \eqref{limitdifference} with $i+1$ in place of $i$,
	we have
	\(
	\max_\pm\|E^{\pm1}-\id\|_{C^r}
	\le C_r e^{-2t_{i+1}}.
	\)
	To apply \eqref{conjbound} to
	$\Psi_h^{\pm1}=F_i^h E^{\pm1}F_i^{-h}$, define
	\[
	B_{i,r}:=\max_{0\le h<P_{i-1}}\max_\pm
	\max_{1\le q\le r+1}\|D^q(F_i^{\pm h})\|_\infty.
	\]
	Since $F_i^0=\id$, we have $B_{i,r}\ge1$.
	By Section~\ref{jet} and Lemma~\ref{lem:short}
	with $r+1$ in place of $r$, we have
	\[
	\log B_{i,r}\le\max_{0\le h<P_{i-1}}M_{r+1}(F_i^h)
	=O_r(u^{82\Lambda}t_i)=o(t_{i+1}).
	\]
	
	The line segments from $z$ to $E^{\pm1}z$ lie in
	$\mathbb R\times[0,1]$ for the lifts on $\A$ and
	in $\D$ for the maps on the disc.
	Thus, by \eqref{conjbound} with $A=E$,
	$\Psi=F_i^h$ and $B=B_{i,r}$, we have
	\[
	\max_\pm\|\Psi_h^{\pm1}-\id\|_{C^r}
	\le C_r B_{i,r}^{C_r}\max_\pm\|E^{\pm1}-\id\|_{C^r}
	\le C_r B_{i,r}^{C_r}e^{-2t_{i+1}}.
	\]
	
	By \eqref{denoms}, $\log P_{i-1}=o(t_i)$.
	Since $\log B_{i,r}=o(t_{i+1})$, it follows that
	\[
	\begin{aligned}
		\sum_{h=0}^{P_{i-1}-1}\max_\pm
		\|\Psi_h^{\pm1}-\id\|_{C^r}
		\le C_r P_{i-1} B_{i,r}^{C_r}e^{-2t_{i+1}}=\exp\bigl(-2t_{i+1}+o(t_{i+1})\bigr)=o(1).
	\end{aligned}
	\]
	In particular, this sum is at most $1$ for all
	sufficiently large $i$. Applying
	Lemma~\ref{lem:smallproducts} to
	$\Psi_0\cdots\Psi_{m-1}$, we have
	\[
	\max_{1\le m\le P_{i-1}}\max_\pm
	\|(F^mF_i^{-m})^{\pm1}-\id\|_{C^r}
	\le C_r\sum_{h=0}^{P_{i-1}-1}\max_\pm
	\|\Psi_h^{\pm1}-\id\|_{C^r}=o(1).
	\]
	
	Thus, the derivatives of $F^mF_i^{-m}$ and its
	inverse up to order $r$ are uniformly bounded.
	By Section~\ref{jet}, we have
	\[
	\max_{1\le m\le P_{i-1}}M_r(F^mF_i^{-m})=O_r(1).
	\]
	Since $F^m=(F^mF_i^{-m})F_i^m$, by
	Lemma~\ref{lem:short}, for $1\le m\le P_{i-1}$,
	we obtain
	\[
	M_r(F^m)\le M_r(F^mF_i^{-m})+M_r(F_i^m)
	\le C_r u^{82\Lambda}t_i.
	\]
	
	\smallskip
	\minorheading{An estimate for $F^n$ for all large $n$.}
	
	For each sufficiently large integer $n$, take
	\(
	i:=\min\{j\ge i_0:j\equiv9\pmod{10},\ n\le P_{j-1}\}.\)
	Then $i\to\infty$ as $n\to\infty$.
	Since $i-10\ge i_0$ and $i-10\equiv9\pmod{10}$,
	by the choice of $i$, we have
	\[
	Q_{i-11}<P_{i-11}<n\le P_{i-1}.
	\]
	Thus, $t_{i-11}<\log n$. Now, we estimate $t_i$
	in terms of $t_{i-11}$.
	
	Among the indices $i-10,\ldots,i$, only $i-9$ is
	a multiple of $10$. Thus, $m_{i-9}=84$ and $m_j=9$
	for the other ten indices. Since $u_j\le u_i=u$
	for $j\le i$, by \eqref{logden}, we have
	\[
	\frac{t_i}{t_{i-11}}
	=\prod_{j=i-10}^i\frac{t_j}{t_{j-1}}
	\le\prod_{j=i-10}^i u_j^{(m_j+1)\Lambda}
	\le u^{85\Lambda}(u^{10\Lambda})^{10}
	=u^{185\Lambda}.
	\]
	It follows that $t_i\le u^{185\Lambda}\log n$.
	Moreover, by Lemma~\ref{lem:denomgrowth},
	\[
	\log\log n\ge\log t_{i-11}\ge c i\log i.
	\]
	In particular, $u=i+10\le C\log\log n$.
	
	Taking $m=n$ in the estimate for $M_r(F^m)$,
	we have
	\[
	M_r(F^n)\le C_r u^{82\Lambda}t_i
	\le C_r u^{267\Lambda}\log n
	\le C_r\log n\,(\log\log n)^{267\Lambda}.
	\]
	By Section~\ref{jet}, we have
	\[
	\max_\pm\max_{1\le q\le r}
	\|D^q(F^{\pm n})\|_\infty\le e^{M_r(F^n)}.
	\]
	On $\A$, we only consider derivatives of
	positive order in \eqref{uppergrowth}.
	On $\D$, we also have $\|F^{\pm n}\|_{C^0}\le1$.
	Thus, we obtain
	\[
	\log^+\|F^{\pm n}\|_{C^r}
	\le M_r(F^n)+C_r
	\le C_r\log n\,(\log\log n)^{267\Lambda}.
	\]
	This proves \eqref{uppergrowth} with $C=267\Lambda$.
	
	\subsection{Zero entropy}\label{zeroentropy}
	
	By Section~\ref{rotation}, $F$ is a pseudo-rotation on $\D$ with the centre as the only periodic point.
	Thus, by Katok's theorem
	\cite[Corollary~4.4]{Kat80}, we have
	$h_{\rm top}(F)=0$.
	
	We can also prove this directly on both
	$\A$ and $\D$. Define
	\(
	L(N):=\max_{0\le j<N}\|DF^j\|_\infty.
	\)
	By \eqref{uppergrowth}, we have
	$\log L(N)=o(N)$.
	
	For each $\eps>0$, on both $\A$ and $\D$,
	we can choose an $\eps/(2L(N))$-net with at
	most $C_\eps L(N)^2$ points.
	Since this net is $(N,\eps)$-spanning, the
	least cardinality $r_N(\eps)$ of an
	$(N,\eps)$-spanning set satisfies
	\[
	r_N(\eps)\le C_\eps L(N)^2=\exp(o(N)).
	\]
	Hence, $h_{\rm top}(F)=0$ on both $\A$ and $\D$.
	
	By the variational principle, $F$ has zero
	metric entropy for every invariant Borel
	probability measure.
	
	\subsection{Sharp correlation estimates}\label{sharp-statements}
	
	We will choose the parameters in
	Proposition~\ref{finite}. In Section~\ref{timeinterval},
	we will prove that $F$ is mixing with respect
	to area for these parameters.
	This will complete the proofs of
	Theorems~\ref{main} and~\ref{jets}.
	
	For real functions $f,g\in L^2(\mu)$, write
	$\mu(f):=\int_\D f\,d\mu$.
	For $m\in\mathbb Z$, we define
	\[
	\Cov_m(f,g):=\mu(f(g\circ F^m))-\mu(f)\mu(g),
	\qquad
	\Var_\mu(f):=\Cov_0(f,f).
	\]
	
	Recall that $F$ is mixing with respect to area
	if and only if
	\[
	\lim_{n\to\infty}\Cov_n(f,g)=0
	\qquad\text{for all real }f,g\in L^2(\mu).
	\]
	
	For real Lipschitz functions $f,g$ on $\D$,
	we will also estimate how fast $\Cov_n(f,g)$
	converges to zero.
	Recall that $\Lambda>\max\{3,2B\}$, where $B$ is as
	in \eqref{arith}, and that $\lambda>20$ was chosen in
	Section~\ref{bands}. Let $s_0=\frac{33}{2}\Lambda$
	as in Lemma~\ref{lem:denomgrowth}. Define
	\[
	K:=\lambda s_0,\qquad
	b(n):=\frac{\log\log n}{\log\log\log n}
	\quad\text{for all sufficiently large }n.
	\]
	
	We have the following theorem and corollaries.
	
	\Needspace{12\baselineskip}
	\begin{theorem}\label{sharp}
		The map $F$ in Theorems~\ref{main} and~\ref{jets}
		can be chosen so that for all real Lipschitz
		functions $f,g$ on $\D$, we have
		\[
		\limsup_{n\to\infty}b(n)|\Cov_n(f,g)|
		\le K\sqrt{\Var_\mu(f)\Var_\mu(g)}.
		\]
		For each $a\in[0,1]$, there is a single sequence
		$n_k\to\infty$ such that for all such $f,g$,
		\[
		b(n_k)\Cov_{n_k}(f,g)\longrightarrow aK\Cov_0(f,g).
		\]
		In particular, for each such $f$, the set of limit points of $b(n)|\Cov_n(f,f)|$ is exactly
		$[0,K\Var_\mu(f)]$.
	\end{theorem}
	
	\begin{cor}\label{cor:lag}
		For each $a\in[0,1]$, let $(n_k)$ be the sequence
		in Theorem~\ref{sharp}. Then for every $m\in\mathbb Z$
		and all real Lipschitz functions $f,g$ on $\D$, we have
		\[
		b(n_k)\Cov_{n_k+m}(f,g)\longrightarrow aK\Cov_m(f,g).
		\]
		The same limit holds if we replace $b(n_k)$ by $b(n_k+m)$.
	\end{cor}
	
	\begin{cor}\label{cor:sum}
		For every nonconstant real Lipschitz function $f$ on
		$\D$ and every $0<p<\infty$, we have
		\[
		\sum_{n\ge1}|\Cov_n(f,f)|^p=\infty.
		\]
		In particular, the spectral measure of $f-\mu(f)$,
		with Fourier coefficients $\Cov_n(f,f)$, has no
		density in $L^{1+\eps}(\T)$ with respect to normalized
		Lebesgue measure for any $\eps>0$.
	\end{cor}
	
	We will prove Theorem~\ref{sharp} and
	Corollaries~\ref{cor:lag} and~\ref{cor:sum}
	in Section~\ref{rate}.
	
	\section{Area mixing and the size of correlations}\label{averages}

In Sections~\ref{assembly} and~\ref{directentropy},
we proved that for every admissible choice of the
parameters, $F$ is a smooth pseudo-rotation of $\D$.
In this section, we will choose the parameters such that
$F$ is mixing with respect to area.
For the same choice of the parameters, we will also
prove the results in Section~\ref{sharp-statements}.

First, we work on $\A$ with $d\mu=dx\,dy$.
Let $f,g$ be real $1/2$-H\"older functions on $\A$
with mean zero. Recall from Section~\ref{intro:method} that
\[
\corr_i(n)=\int_\A f(H_i(x,y))\,g(H_i(x+n\alpha,y))\,dx\,dy.
\]
For each fixed $n$, we have
\(
\corr(n)=\int_\A f\,(g\circ F^n)\,d\mu
=\lim_{j\to\infty}\corr_j(n).
\)
To prove mixing, it suffices to show that
for all sufficiently large $i$,
\[
\sup_{j\ge i}\ \sup_{U_i\le n<U_{i+1}}|\corr_j(n)|
\le\frac{C_{f,g}}{i}.
\]
Indeed, for each $n$ in this interval, we can let
$j\to\infty$ to obtain $|\corr(n)|\le C_{f,g}/i$.
Since these intervals cover all sufficiently large
integers, we have $\corr(n)\to0$.

The two points $(x,y)$ and $(x+n\alpha,y)$ in the
integral for $\corr_i(n)$ have the same height.
We first integrate $f(H_i(x,y))$ in $y$ and estimate
the resulting function of $x$ in $L^1(\T)$
(Sections~\ref{vertical}--\ref{contraction}).
Then, we consider the two points together and compare
$\corr_i(n)$ with $\corr_{i-1}(n)$
(Section~\ref{correlations}).
We prove mixing in Section~\ref{timeinterval} and
estimate the rate of decay of correlations in
Section~\ref{rate}.

\smallskip
\minorheading{The test functions.}

We need to choose the same parameters for all
the functions $f$ and $g$.
To do this, we first consider a class of
functions with uniformly bounded H\"older norms.

For $z=(x,y)$ and $z'=(x',y')$ in $\A$, define
\[
d(z,z'):=\ang{x-x'}+|y-y'|,\qquad
[f]_{1/2}:=\sup_{z\ne z'}
\frac{|f(z)-f(z')|}{d(z,z')^{1/2}}.
\]
We will prove the estimates uniformly for $f,g$ in
\[
\mathcal B:=\left\{f\in C^{0,1/2}(\A,\mathbb R):
\int_\A f\,d\mu=0,\quad
\|f\|_\infty\le1,\quad [f]_{1/2}\le1\right\}.
\]
We use the exponent $1/2$ because, by \eqref{Phi},
\[
|\Phi(x,y)-\Phi(x',y')|
\le |y-y'|^{1/2}+2\pi\ang{x-x'}.
\]
Thus, for every real Lipschitz function $f_0$ on $\D$,
$f_0\circ\Phi-\mu(f_0)$ is a constant multiple of
a function in $\mathcal B$.

At step $i$, we write $u=u_i=i+10$.
We use $O_{L^1_x}(a)$ for a function of $x$ whose
$L^1(\T)$ norm is at most $Ca$.

\subsection{An expectation estimate for vertical averages}\label{vertical}
In this subsection, we will use the random walks
in Section~\ref{ordinary} to estimate the vertical
integrals of $f\circ H_i$ in terms of $f\circ H_{i-1}$.

Fix $i>i_0$ and write $N=N_i$.
Recall that
\[
H_i=C_iK_iW_i,\qquad C_i=H_{i-1}D_i,\qquad
\Ie_i=[\lambda_i,1],\qquad L_i=1-\lambda_i.
\]
For $f\in\mathcal B$, we want to estimate
\[
\int_B f(H_i(x,y))\,dy
\qquad\text{for } B=\Ie_i
\quad\text{and}\quad B=\Ie_i\cap E_{i+1}.
\]

Fix the offsets and let $x\in\mathcal X_i$ as in
Section~\ref{segments}.
Let $Y$ be uniform on $\Ie_i$ and independent of
the random coefficients in the blocks.
By Lemma~\ref{paths}~(a), the angle of $K_i(x,Y)$
is close to $x$ and its height is close to the final
height of the random walk with high probability.
By Lemma~\ref{walk}~(i), this final height is uniform
on $\Ie_i$. Thus, we consider the average
\[
\av_i(f)(x):=\frac1{L_i}\int_{\Ie_i}f(C_i(x,y))\,dy
=\frac1{L_i}\int_{\Ie_i}f(H_{i-1}(x,y))\,dy,
\qquad x\in\T.
\]
The last equality holds since $D_i=\id$ on $\T\times\Ie_i$.
In particular, $\av_i(f)$ depends only on $H_{i-1}$.

We will choose the parameters at step $i$ such that
for all $f\in\mathcal B$ and both choices of $B$,
\begin{equation}\label{heights}
	\left\|\int_B f(H_i(x,y))\,dy-|B|\av_i(f)(x)\right\|_{L^1_x}
	\le Cu^{-3}.
\end{equation}
By subtraction, the same estimate holds for
$B=\Ie_i\cap\Ie_{i+1}$.

Now, we fix $f$ and estimate the expectation of
the left-hand side of \eqref{heights}.
In Section~\ref{net}, we will use this estimate
to choose the same parameters for all $f\in\mathcal B$.

\begin{lemma}\label{lem:height-expectation}
	Let $i$ be sufficiently large and fix $H_{i-1}$ and $D_i$.
	For every $f\in\mathcal B$ and
	$B\in\{\Ie_i,\Ie_i\cap E_{i+1}\}$, we have
	\[
	\mathbb E\left[
	\left\|\int_B f(H_i(x,y))\,dy-|B|\av_i(f)(x)\right\|_{L^1_x}
	\right]\le Cu^{-3}.
	\]
	Here, we take the expectation over the offsets and
	the random coefficients in the blocks at step $i$.
	The constant $C$ is independent of $i$, $f$ and $B$.
\end{lemma}

\begin{proof}
	First, we replace $H_i$ by $C_iK_i$ in \eqref{heights}.
	Since $|f|\le1$, the error in $L^1_x$ is at most
	$2\mu(\supp W_i)$.
	Then, in both integrals, we replace $C_i$ by
	$\widetilde C_i$ from Lemma~\ref{charts}~(ii).
	By Section~\ref{segments} and \eqref{cheap}, since $K_i$ preserves area and $|B|/L_i\le1$,
	the total error in $L^1_x$ is at most
	\[
	2\mu(\supp W_i)+4\mu\{\widetilde C_i\ne C_i\}
	=o(u^{-6}).
	\]

	Define $g:=f\circ\widetilde C_i$. By \eqref{cheap}, we have
	\(
	\|g\|_\infty\le1\), \([g]_{1/2}\le Q_i^{o(1)}\).
	For each $x\in\T$, define
	\[
	g_x(y):=g(x,y),\qquad
	\bar g_x:=\frac1{L_i}\int_{\Ie_i}g_x(y)\,dy,\qquad
	X(x):=\int_B\bigl(g(K_i(x,y))-\bar g_x\bigr)\,dy.
	\]
	It remains to prove that
	$\mathbb E\|X\|_{L^1_x}\le Cu^{-3}$.
	
	\smallskip
	\minorheading{An estimate for the second moment.}
	
	Fix the offsets and write $\mathbb E_c$ for the
	expectation over the coefficients in the blocks.
	Fix $x\in\mathcal X_i$ in column $l$.
	We will show that $\mathbb E_c|X(x)|^2\le Cu^{-6}$.
	
	Let $Y,Y'$ be independent and uniform on $\Ie_i$,
	and independent of the coefficients.
	Define
	\[
	Z(y):=g(K_i(x,y))-\bar g_x,\qquad
	w(y):=L_i\mathbf 1_B(y).
	\]
	We choose $Y,Y'$ on all of $\Ie_i$ as in
	Lemma~\ref{paths}~(c). The weight $w$ restricts
	the integrals to $B$. Since the density is $1/L_i$, we have
	\[
	\begin{aligned}
		\mathbb E_c|X(x)|^2
		=\mathbb E_c\left[\int_B\int_B Z(y)Z(y')\,dy\,dy'\right]=\mathbb E\bigl[w(Y)w(Y')Z(Y)Z(Y')\bigr].
	\end{aligned}
	\]
Here, $\mathbb E$ also includes the choice of
$Y$ and $Y'$.
For both points, we use the same random
product $\mathcal K$.
	
	We apply Lemma~\ref{paths}~(c) to $R^{-l}(x,Y)$ and
	$R^{-l}(x,Y')$. For the two walks, define
	\[
	\widehat Z_a:=g_x(\widehat y_{N,a})-\bar g_x,
	\qquad a=1,2.
	\]
	Except on an event of probability $O(u^{-6})$,
	the H\"older estimate for $g$ and \eqref{angletotal} give
	\[
	|Z(Y)-\widehat Z_1|+|Z(Y')-\widehat Z_2|
	\le C Q_i^{o(1)}(N_i\delta_i/e_i)^{1/2}=o(u^{-10}).
	\]
	This probability includes the choice of $Y$ and $Y'$.
	Since $|w|\le1$ and $|Z|,|\widehat Z_a|\le2$, we have
	\[
	\mathbb E_c|X(x)|^2
	=\mathbb E\bigl[w(Y)w(Y')\widehat Z_1\widehat Z_2\bigr]
	+O(u^{-6}).
	\]
	
	Let $P$ be the operator in Section~\ref{chain}.
	By Lemma~\ref{paths}~(c), given $Y,Y'$, the two
	walks use independent random variables. Thus, we have
	\[
	\mathbb E[\widehat Z_1\widehat Z_2\mid Y,Y']
	=\bigl((P^Ng_x)(Y)-\bar g_x\bigr)
	\bigl((P^Ng_x)(Y')-\bar g_x\bigr).
	\]
	Since $Y$ and $Y'$ are independent, it follows from 
	Lemma~\ref{walk}~(ii)  that
	\[
	\begin{aligned}
		\mathbb E\bigl[w(Y)w(Y')\widehat Z_1\widehat Z_2\bigr]
		=\left(\int_B\bigl((P^Ng_x)(y)-\bar g_x\bigr)\,dy\right)^2\le |B|\,\|P^Ng_x-\bar g_x\|_2^2\le Cu^{-6}.
	\end{aligned}
	\]
 Thus, we have
	\[
	\mathbb E_c|X(x)|\le
	\bigl(\mathbb E_c|X(x)|^2\bigr)^{1/2}\le Cu^{-3}.
	\]
	
	For $x\notin\mathcal X_i$, we use $|X(x)|\le2|B|\le2$.
	Integrating in $x$ and using \eqref{bad}, we obtain
	\[
	\mathbb E_c\|X\|_{L^1_x}
	\le Cu^{-3}+2(1-|\mathcal X_i|)
	\le (C+1)u^{-3}.
	\]
Averaging over the offsets and adding the two
errors estimated above, we obtain the desired bound.
\end{proof}

\subsection{Uniform estimates over the class of test functions}\label{net}

In Lemma~\ref{lem:height-expectation}, we fixed $f\in\mathcal B$
and estimated the expectation of the left-hand side of
\eqref{heights}. In this subsection, we will show how to choose the same
offsets and coefficients for all $f\in\mathcal B$.

\begin{lemma}\label{lem:height-uniform}
	Fix $H_{i-1}$ and $D_i$. Choose the offsets and the
	coefficients in the blocks as in Section~\ref{segments}.
	Then, with probability tending to one as $i\to\infty$,
	\eqref{heights} holds for all $f\in\mathcal B$ and both
	$B=\Ie_i$ and $B=\Ie_i\cap E_{i+1}$.
\end{lemma}

\begin{proof}
	\minorheading{A finite subset of $\mathcal B$.}
	
	First, we choose a finite set $\mathcal N_i\subset\mathcal B$
	such that
	\(
	\sup_{f\in\mathcal B}\min_{g\in\mathcal N_i}
	\|f-g\|_\infty\le u^{-4}.
	\)
	
	Choose $M\le Cu^{16}$ points $z_1,\ldots,z_M$
	in $\A$ such that for all $z\in\A$,
	\(
	\min_{1\le j\le M}d(z,z_j)\le\frac{u^{-8}}{16}.
	\)
	Divide $[-1,1]$ into at most $Cu^4$ disjoint intervals
	of length at most $u^{-4}/4$.
	For $f\in\mathcal B$, let $J_j(f)$ be the interval
	containing $f(z_j)$.
	We say that $f,g\in\mathcal B$ are in the same
	class if
	\(
	J_j(f)=J_j(g)\), \(1\le j\le M.
	\)
	We choose one function from each class and
	denote the set of these functions by $\mathcal N_i$.
	Thus, we have
	\[
	\#\mathcal N_i\le(Cu^4)^M,\qquad
	\log\#\mathcal N_i=O(u^{16}\log u).
	\]
	
	For each $f\in\mathcal B$, take $g\in\mathcal N_i$
	with $J_j(f)=J_j(g)$ for all $j$.
	If $d(z,z_j)\le u^{-8}/16$, then
	\[
	\begin{aligned}
		|f(z)-g(z)|
		&\le |f(z)-f(z_j)|+|f(z_j)-g(z_j)|+|g(z_j)-g(z)|\\
		&\le 2(u^{-8}/16)^{1/2}+u^{-4}/4<u^{-4}.
	\end{aligned}
	\]
	Thus, $\|f-g\|_\infty\le u^{-4}$.
	
	\smallskip
	\minorheading{An application of McDiarmid's inequality.}
	
	Let $X=\varphi(X_1,\ldots,X_m)$ be a bounded measurable
	function of independent random variables.
	Suppose that for each $1\le q\le m$, we have
	\[
	|\varphi(x_1,\ldots,x_m)-\varphi(y_1,\ldots,y_m)|
	\le b_q
	\quad\text{if }x_j=y_j\text{ for all }j\ne q.
	\]
	By McDiarmid's inequality \cite{McD},
	for every $t>0$, we have
	\[
	\mathbb P\{|X-\mathbb E X|>t\}
	\le 2\exp\left(-\frac{2t^2}{\sum_{q=1}^m b_q^2}\right).
	\]
	
	Fix $f\in\mathcal B$ and either choice of $B$. Define
	\[
	X_{f,B}:=\left\|\int_B f(H_i(x,y))\,dy
	-|B|\av_i(f)(x)\right\|_{L^1_x}.
	\]
Let $m:=\lfloor Q_i/B_i\rfloor-2$.
For $1\le q\le m$, let $X_q$ consist of
the offset of segment $q$ and all the random
coefficients used in its blocks.
By Section~\ref{segments}, $X_1,\ldots,X_m$
are independent and we can write
\[
X_{f,B}=\varphi(X_1,\ldots,X_m).
\]
	
	Let $S$ be the union of the columns in segment $q$.
	If we change only $X_q$, then $K_i$ changes only on $S$
	by Sections~\ref{targets} and~\ref{segments}.
	Thus, $H_i=C_iK_iW_i$ changes only on $W_i^{-1}(S)$,
	and $\av_i(f)$ does not change.
	Let $X_{f,B}'$ be the new value of $X_{f,B}$.
	Since $\|f\|_\infty\le1$ and $W_i$ preserves area, we have
	\[
	|X_{f,B}-X_{f,B}'|
	\le 2\mu(W_i^{-1}(S))=2B_i e_i\le\frac{2B_i}{Q_i}.
	\]
	Taking $b_q=2B_i/Q_i$ for every $q$, we have
	\[
	\sum_{q=1}^m b_q^2
	\le\frac{Q_i}{B_i}\left(\frac{2B_i}{Q_i}\right)^2
	=\frac{4B_i}{Q_i}.
	\]
	Thus, McDiarmid's inequality with $t=u^{-3}$ gives
	\[
	\mathbb P\{|X_{f,B}-\mathbb E X_{f,B}|>u^{-3}\}
	\le 2\exp\left(-\frac{u^{-6}Q_i}{2B_i}\right).
	\]
	
	\smallskip
	\minorheading{The estimate for all $f\in\mathcal B$.}
	
	By Lemma~\ref{lem:height-expectation},
	$\mathbb E X_{g,B}\le Cu^{-3}$ for each $g\in\mathcal N_i$.
	Summing over $\mathcal N_i$ and both choices of $B$, we have
	\[
	\begin{aligned}
		\mathbb P\left\{
		\max_{B\in\{\Ie_i,\Ie_i\cap E_{i+1}\}}
		\max_{g\in\mathcal N_i}X_{g,B}>(C+1)u^{-3}
		\right\}
		&\le 4\,\#\mathcal N_i
		\exp\left(-\frac{u^{-6}Q_i}{2B_i}\right)\\
		&\le 4\exp\left(Cu^{16}\log u
		-\frac{u^{-6}Q_i}{2B_i}\right)=o(1).
	\end{aligned}
	\]
	Here we used $u^{16}\log u=o(u^{-6}Q_i/B_i)$ by
	\eqref{blockbounds} and Lemma~\ref{lem:denomgrowth}.
	
	For any $f\in\mathcal B$, choose $g\in\mathcal N_i$
	with $\|f-g\|_\infty\le u^{-4}$. By definition,
	$\|\av_i(f)-\av_i(g)\|_\infty\le\|f-g\|_\infty$.
	Thus, outside the above event, we have
	\[
	X_{f,B}\le X_{g,B}+2|B|\|f-g\|_\infty
	\le(C+1)u^{-3}+2u^{-4}.
	\]
	This proves \eqref{heights} after increasing $C$.
\end{proof}

In Section~\ref{correlations}, we will choose the offsets
and coefficients such that both \eqref{heights} and the
correlation estimates hold.
	
\subsection{Averaging in the angular variable}\label{angular}

In Sections~\ref{vertical} and~\ref{net}, we estimated
the integral of $f\circ H_i$ over $\Ie_i$.
In this subsection, we consider $E_i$. If $10\nmid i$, then
$E_i=\varnothing$ and $D_i=\id$.

Suppose that $10\mid i$. By Section~\ref{segments},
$K_i=\id$ on $\T\times E_i$ and
$\mu(\supp W_i)=o(u^{-3})$.
Thus, it suffices to estimate the integral of
$f\circ H_{i-1}\circ D_i$ over $E_i$.
We will show that this integral is close in $L^1_x$
to a constant.

\begin{lemma}\label{lem:angular-averaging}
	Suppose that $10\mid i$ and fix $H_{i-1}$.
	Let $M=u^{40}$. Choose the coefficients
	$\zeta_1,\ldots,\zeta_M$ of $D_i$ independently and
	uniformly on $[0,1]$ as in Section~\ref{bands}.
	Then, with probability tending to one as $i\to\infty$,
	the following estimate holds uniformly for $f\in\mathcal B$.
	\begin{equation}\label{angle}
		\int_{E_i}f(H_{i-1}D_i(x,y))\,dy
		=\int_{\T\times E_i}f(H_{i-1}z)\,d\mu(z)
		+O_{L^1_x}(u^{-3}).
	\end{equation}
\end{lemma}

\begin{proof}
	
	Fix $f\in\mathcal B$. Recall in Section~\ref{bands},
	we divide $E_i$ into $M$ intervals $B_1,\ldots,B_M$
	of length $\lambda_i/M\le u^{-40}$. For $x\in\T$, define
	\[
	Z_j(x):=\int_{B_j}f(H_{i-1}(x+\zeta_j,y))\,dy,
	\qquad Z(x):=\sum_{j=1}^M Z_j(x).
	\]
	On each $B_j$, we have $\psi_i(y)=\zeta_j$ except on
	two intervals of total length at most $2u^{-20}|B_j|$.
	Since $\|f\|_\infty\le1$, we have
	\[
	\left|\int_{E_i}f(H_{i-1}D_i(x,y))\,dy-Z(x)\right|
	\le 4u^{-20}\sum_{j=1}^M|B_j|\le 4u^{-20}.
	\]
	
	For fixed $x$, each $x+\zeta_j$ is uniformly distributed
	on $\T$. Thus, we have
	\[
	\begin{aligned}
		\mathbb E Z(x)
		=\sum_{j=1}^M\int_{B_j}
		\mathbb E[f(H_{i-1}(x+\zeta_j,y))]\,dy=\sum_{j=1}^M\int_{B_j}\int_\T
		f(H_{i-1}(t,y))\,dt\,dy
		=\int_{\T\times E_i}f(H_{i-1}z)\,d\mu(z).
	\end{aligned}
	\]
	Since $Z_j(x)$ depends only on $\zeta_j$,
	the variables $Z_1(x),\ldots,Z_M(x)$ are independent.
	Also, $|Z_j(x)|\le |B_j|\le u^{-40}$. Hence, we have
	\[
	\Var(Z(x))=\sum_{j=1}^M\Var(Z_j(x))
	\le\sum_{j=1}^M\mathbb E|Z_j(x)|^2
	\le Mu^{-80}=u^{-40}.
	\]
	
	Let $X_f$ be the $L^1_x$ norm of the difference between
	the two integrals in \eqref{angle}.
	By the Cauchy--Schwarz inequality, we have
	\[
	\begin{aligned}
		\mathbb E X_f
		\le 4u^{-20}+\int_\T\mathbb E|Z(x)-\mathbb E Z(x)|\,dx\le 4u^{-20}+\int_\T\sqrt{\Var(Z(x))}\,dx
		\le 5u^{-20}.
	\end{aligned}
	\]

	If we change only $\zeta_j$, then $D_i$ changes only
	on $\T\times B_j$. Since $\|f\|_\infty\le1$, the change
	in $X_f$ is at most $2|B_j|$. As in Section~\ref{net},
	we apply McDiarmid's inequality with
	\[
	b_j=2|B_j|\le 2u^{-40},\qquad
	\sum_{j=1}^M b_j^2\le 4Mu^{-80}=4u^{-40}.
	\]
	Since $\mathbb E X_f\le u^{-3}$ for all large $i$,
	taking $t=u^{-3}$ and summing over $\mathcal N_i$ gives
	\[
	\mathbb P\left\{\max_{g\in\mathcal N_i}X_g>2u^{-3}\right\}
	\le 2\,\#\mathcal N_i\exp(-u^{34}/2)
	\le 2\exp(Cu^{16}\log u-u^{34}/2)=o(1).
	\]
	For each $f\in\mathcal B$, choose $g\in\mathcal N_i$
	with $\|f-g\|_\infty\le u^{-4}$. Outside the above event,
	\[
	X_f\le X_g+2|E_i|\|f-g\|_\infty
	\le 2u^{-3}+2u^{-4}.
	\]
	This proves \eqref{angle}.
\end{proof}
	
\subsection{Decay of the vertical averages}\label{contraction}

In this subsection, we combine \eqref{heights} and \eqref{angle} to show
that $\av_i(f)$ tends to zero in $L^1(\T)$ uniformly
for $f\in\mathcal B$. We will use this estimate in
Section~\ref{correlations} to compare $\corr_i(n)$
with $\corr_{i-1}(n)$.

\begin{lemma}\label{lem:average-decay}
	Suppose that for all sufficiently large $i$, we have
	\eqref{heights} for both choices of $B$ and
	\eqref{angle} whenever $10\mid i$, uniformly for
	$f\in\mathcal B$. Then
	\begin{equation}\label{means}
		\sup_{f\in\mathcal B}\|\av_i(f)\|_{L^1_x}=O(i^{-2}).
	\end{equation}
\end{lemma}

\begin{proof}
	
	Fix $f\in\mathcal B$ and take $i$ sufficiently large.
	By the definition of $\av_{i+1}(f)$ in
	Section~\ref{vertical}, we have
	\[
	L_{i+1}\av_{i+1}(f)(x)
	=\int_{\Ie_{i+1}}f(H_i(x,y))\,dy.
	\]
	
	If $10\nmid i$, then $\Ie_i=[0,1]$. Applying
	\eqref{heights} to $\Ie_i\cap\Ie_{i+1}=\Ie_{i+1}$,
	we have
	\[
	L_{i+1}\av_{i+1}(f)(x)
	=L_{i+1}\av_i(f)(x)+O_{L^1_x}(u^{-3}).
	\]
	Since $L_{i+1}\ge19/20$, we have
	$\av_{i+1}(f)=\av_i(f)+O_{L^1_x}(u^{-3})$.
	
	Now, suppose that $10\mid i$. Then $\lambda_i=\lambda/i$
	and $\Ie_{i-1}=\Ie_{i+1}=[0,1]$. Thus,
	\[
	\av_{i+1}(f)(x)
	=\int_{\Ie_i}f(H_i(x,y))\,dy
	+\int_{E_i}f(H_i(x,y))\,dy.
	\]
	By \eqref{heights} with $B=\Ie_i$, we have
	\(
	\int_{\Ie_i}f(H_i(x,y))\,dy
	=(1-\lambda_i)\av_i(f)(x)+O_{L^1_x}(u^{-3}).
	\)
	
	To estimate the integral over $E_i$, we first apply
	\eqref{heights} at step $i-1$ with
	$B=\Ie_{i-1}\cap E_i=E_i$. Since $u_{i-1}\sim u$,
	we obtain
	\[
	\int_{E_i}f(H_{i-1}(x,y))\,dy
	=\lambda_i\av_{i-1}(f)(x)+O_{L^1_x}(u^{-3}).
	\]
	Since $\Ie_{i-1}=[0,1]$ and $H_{i-2}$ preserves area, we have
	\[
	\int_\T\av_{i-1}(f)(x)\,dx
	=\int_\A f(H_{i-2}z)\,d\mu(z)
	=\int_\A f\,d\mu=0.
	\]
	Thus, integrating in $x$, we have
	\[
	\int_{\T\times E_i}f(H_{i-1}z)\,d\mu(z)
	=\lambda_i\int_\T\av_{i-1}(f)(x)\,dx+O(u^{-3})
	=O(u^{-3}).
	\]
	By \eqref{angle} at step $i$, it follows that
	\[
	\int_{E_i}f(H_{i-1}D_i(x,y))\,dy=O_{L^1_x}(u^{-3}).
	\]
	
	By Lemma~\ref{lem:Ki}~(ii), $K_i=\id$ on $\T\times E_i$.
	Hence, $H_i=H_{i-1}D_iK_iW_i=H_{i-1}D_i$ on
	$(\T\times E_i)\setminus\supp W_i$.
	Using $\|f\|_\infty\le1$ and the bound on
	$\mu(\supp W_i)$ in Section~\ref{segments}, we have
	\[
	\left\|\int_{E_i}f(H_i(x,y))\,dy\right\|_{L^1_x}
	\le\left\|\int_{E_i}f(H_{i-1}D_i(x,y))\,dy\right\|_{L^1_x}
	+2\mu(\supp W_i)=O(u^{-3}).
	\]
	Adding the estimates on $\Ie_i$ and $E_i$, we obtain
	\[
	\av_{i+1}(f)=(1-\lambda_i)\av_i(f)+O_{L^1_x}(u^{-3}).
	\]

	Let $a_i':=\sup_{f\in\mathcal B}\|\av_i(f)\|_{L^1_x}$.
	Since $\lambda_i=0$ when $10\nmid i$, in both cases
	we have
	\[
	a_{i+1}'\le(1-\lambda_i)a_i'+C_0u_i^{-3}.
	\]
	Fix $p$ so large that this holds for all $i\ge p$.
	By Section~\ref{bands}, $\sum_{k=p}^\infty\lambda_k=\infty$.
	Thus, after $i-p$ steps, the coefficient of $a_p'$ satisfies
	\[
	\prod_{k=p}^{i-1}(1-\lambda_k)
	\le\exp\left(-\sum_{k=p}^{i-1}\lambda_k\right)
	\longrightarrow0.
	\]
	
	To prove \eqref{means}, let $j$ be the unique multiple
	of $10$ in $[i,i+9]$. Applying the inequality for $a_{i+1}'$
	ten times and using $u_k=k+10$, we have
	\[
	a_{i+10}'\le\left(1-\frac{\lambda}{j}\right)a_i'
	+C_0\sum_{k=i}^{i+9}u_k^{-3}
	\le\left(1-\frac{\lambda}{i+10}\right)a_i'
	+\frac{10C_0}{(i+10)^3}.
	\]
	
	Since $\lambda>20$, we can choose $C$ so large that
	\[
	10C_0\le(\lambda-20)C,\qquad
	a_k'\le\frac{C}{k^2}\quad\text{for }p\le k<p+10.
	\]
	Suppose that $a_i'\le C/i^2$ for some $i\ge p$.
	Since
	\(
	\frac{10C_0}{(i+10)^3}
	\le\frac{(\lambda-20)C}{i^2(i+10)},
	\)
	we have
	\[
	\begin{aligned}
		a_{i+10}'
		\le\left(1-\frac{\lambda}{i+10}\right)\frac{C}{i^2}
		+\frac{10C_0}{(i+10)^3}\le\left(1-\frac{20}{i+10}\right)\frac{C}{i^2}
		\le\left(1-\frac{10}{i+10}\right)^2\frac{C}{i^2}
		=\frac{C}{(i+10)^2}.
	\end{aligned}
	\]
	Thus, by induction, $a_i'\le C/i^2$ for all $i\ge p$.
	This proves \eqref{means}.
\end{proof}
	
\subsection{A recurrence relation for the correlations}\label{correlations}

In this subsection, we compare $\corr_i(n)$ with $\corr_{i-1}(n)$
for $1\le n\le U_{i+1}$. We will choose the same parameters
for all these integers $n$ and all $f,g\in\mathcal B$.
And we will use this comparison in Section~\ref{timeinterval}
to prove that $F$ is mixing.

For each integer $n\ge1$, define
\[
\wt_i(n):=\max\left\{1-\frac{n}{U_i},0\right\}.
\]
This will be the coefficient of $\corr_{i-1}(n)$
in \eqref{rec}. We write $\bic_i(n)$ for the part
of $\corr_{i-1}(n)$ over $\T\times E_i$, that is,
\[
\bic_i(n):=\int_{\T\times E_i}
f(H_{i-1}z)\,g(H_{i-1}R^nz)\,d\mu(z).
\]

\begin{prop}\label{finite}
	We can choose the parameters such that for all sufficiently
	large $i$, the following estimates hold simultaneously.
	\begin{enumerate}[itemsep=2pt]
		\item For all $f\in\mathcal B$, \eqref{heights} holds
		for $B=\Ie_i$ and $B=\Ie_i\cap E_{i+1}$.
		
		\item If $10\mid i$, then \eqref{angle} holds for
		all $f\in\mathcal B$.
		
		\item For all $f,g\in\mathcal B$ and all integers
		$1\le n\le U_{i+1}$, we have
		\begin{equation}\label{rec}
			\corr_i(n)=\wt_i(n)\corr_{i-1}(n)
			+(1-\wt_i(n))\bic_i(n)+O(i^{-2}).
		\end{equation}
	\end{enumerate}
	The constants are independent of $i$, $f$, $g$ and $n$.
\end{prop}

\begin{proof}
	Take $i$ sufficiently large and fix $H_{i-1}$ and $D_i$.
	First, we estimate
	$\mathbb E\corr_i(n)$ for fixed $f,g\in\mathcal B$ and
	$1\le n\le U_{i+1}$. Here, $\mathbb E$ denotes expectation
	over the offsets and the coefficients in the blocks at
	step $i$. For fixed offsets, we write $\mathbb E_c$ for
	expectation over the coefficients alone.
	
	\smallskip
	\minorheading{The integral over $\T\times E_i$.}
	
	Recall that $H_i=C_iK_iW_i$ and $C_i=H_{i-1}D_i$.
	Let $V_i=K_i$ outside the blocks used for
	the random walks. In each such block, let
	$\mathcal K$ be the full product.
	On each column $\mathcal Q_{i,l}$ in this block,
	we define
	\[
	V_i:=R^l\mathcal K R^{-l}.
	\]
	Then $V_i$ preserves area, maps each column onto itself
	and fixes $\T\times E_i$ pointwise.
	
	 By Section~\ref{segments} and \eqref{bad}, since $V_i=K_i$ on $\mathcal X_i\times[0,1]$, we have
	\[
	\mu\{H_i\ne C_iV_i\}
	\le\mu(\supp W_i)+1-|\mathcal X_i|=O(u^{-20}).
	\]
	For a measurable set $D\subset\A$, define
	\[
	I(D):=\int_D f(C_iV_i z)\,g(C_iV_iR^nz)\,d\mu(z).
	\]
	Since $R^n$ preserves area and $|f|,|g|\le1$, we have
	$\corr_i(n)=I(\A)+O(u^{-20})$.
	The map $D_i$ preserves area, maps $\T\times E_i$
	onto itself and commutes with $R^n$. Thus, taking
	$w=D_i z$, we have
	\[
	I(\T\times E_i)
	=\int_{\T\times E_i}f(H_{i-1}w)\,g(H_{i-1}R^nw)\,d\mu(w)
	=\bic_i(n).
	\]
	
	Now, we consider $z\in\T\times\Ie_i$. If $z$ and $R^nz$
	lie in columns $l$ and $l+j$ of the same block used for
	a random walk, we use a change of variables when $j=n$
	and two random walks when $j\ne n$.
	
	\smallskip
	\minorheading{The case $j=n$ in the same block.}
	
	Fix the offsets. Let $\mathcal L$ be the set of indices
	$l$ such that $l$ and $l+n$ belong to the same block
	used for a random walk. Define
	\[
	\Omega_l:=\mathcal Q_{i,l}\cap(\T\times\Ie_i),
	\qquad \Omega:=\bigcup_{l\in\mathcal L}\Omega_l.
	\]
	For $l\in\mathcal L$ and $z\in\Omega_l$, write $z=R^l z_0$.
	Then $R^nz=R^{l+n}z_0$. The two points have the same
	relative angle and the same height. Since we use the
	same product $\mathcal K$ in both columns, we have
	\[
	V_iR^nz=R^{l+n}\mathcal K z_0=R^nV_i z.
	\]
	Since $V_i(\Omega_l)=\Omega_l$, taking $w=V_i z$ gives
	\begin{equation}\label{column-identity}
		I(\Omega_l)
		=\int_{\Omega_l}f(C_iw)\,g(C_iR^nw)\,d\mu(w).
	\end{equation}
	
	Now, suppose that $1\le n<U_i$. As in Section~\ref{segments},
	write $l=qB_i+k$ and consider
	\[
	1\le q\le\left\lfloor\frac{Q_i}{B_i}\right\rfloor-2,
	\qquad 2U_i\le k<B_i-2U_i.
	\]
	Since $U_i\le k<k+n<B_i-U_i$, both positions belong
	to blocks for every choice of the offset $a$.
	Let $r$ be the position of column $l$ in its block.
	Then $0\le r<U_i$ and $r\equiv k-a\pmod{U_i}$.
	Since $a$ is uniform on $\{0,\ldots,U_i-1\}$, so is $r$.
	Thus, as in Figure~\ref{blocks}, we have
	\[
	\mathbb P\{l\in\mathcal L\}
	=\mathbb P\{r+n<U_i\}=\frac{U_i-n}{U_i}=\wt_i(n).
	\]
	By Section~\ref{segments}, the area outside these columns
	is at most
	\[
	1-Q_i e_i+\left(3B_i+\frac{4U_iQ_i}{B_i}\right)e_i
	=O(u^{-20}).
	\]
	The right-hand side of \eqref{column-identity} is
	independent of the offsets and the coefficients.
	Summing over the columns and taking expectations, we obtain
	\begin{equation}\label{eq:same-block-contribution}
		\begin{aligned}
			\mathbb E I(\Omega)
			&=\wt_i(n)\int_{\T\times\Ie_i}
			f(C_i z)\,g(C_iR^nz)\,d\mu(z)+O(u^{-20})\\
			&=\wt_i(n)\bigl(\corr_{i-1}(n)-\bic_i(n)\bigr)
			+O(u^{-20}).
		\end{aligned}
	\end{equation}
	For $n\ge U_i$, we have $\mathcal L=\varnothing$ and
	$\wt_i(n)=0$, and \eqref{eq:same-block-contribution} also holds.
	
	\smallskip
	\minorheading{The remaining pairs of points.}
	
	Fix the offsets and write $x'=x+n\alpha$. Let $A$ be
	the set of $x\in\T$ such that $x,x'\in\mathcal X_i$
	and the column containing $x$ has index $l\notin\mathcal L$.
	By \eqref{bad}, we have
	\[
	\mu\bigl((\T\times\Ie_i)\setminus
	(\Omega\cup(A\times\Ie_i))\bigr)
	\le 2(1-|\mathcal X_i|)=O(u^{-20}).
	\]
	Fix $x\in A$. Let $l$ and $l+j$ be the indices of the
	columns containing $x$ and $x'$, respectively. Since
	$x,x'\in\mathcal X_i$, their relative angles satisfy
	\(
	s,s'\in[2\xi_i,1-2\xi_i].
	\)
	
	If the columns lie in different blocks, the coefficients
	in the two blocks are independent. In this case,
	Lemma~\ref{paths}~(b) requires no separation of the
	relative angles.
	
	Now, suppose that the columns lie in the same block.
	Then $|j|<U_i$. Since $l\notin\mathcal L$, we have $j\ne n$.
	This can happen only if $l+n\ge Q_i$, otherwise
	$R^n\mathcal Q_{i,l}=\mathcal Q_{i,l+n}$.
	We check that $|s'-s|\ge4S_i^{-2}$.
	By Section~\ref{stepmaps}, we have
	\[
	x\equiv x_{i,l}+e_i(s-1/2),\qquad
	x'\equiv x_{i,l+j}+e_i(s'-1/2)\pmod1.
	\]
	Since $x_{i,l+j}-x_{i,l}\equiv j\alpha\pmod1$, we obtain
	\[
	e_i(s'-s)\equiv(x'-x)-(x_{i,l+j}-x_{i,l})
	\equiv(n-j)\alpha\pmod1.
	\]
	By the choice of $S_i$ in Section~\ref{cells}, we have
	\[
	0<|n-j|<U_i+U_{i+1}\le 2P_i^{3/2}<S_i.
	\]
	Write $S_i=q_h$. By the best approximation property of
	continued fractions, for every integer $1\le m<S_i$, we have
	\begin{equation}\label{separation}
		\ang{m\alpha}\ge\ang{q_{h-1}\alpha}
		>\frac1{q_{h-1}+q_h}>\frac1{2S_i}.
	\end{equation}
	Taking $m=|n-j|$ and using $e_i\le1$, we have that for all sufficiently large $i$,
	\[
	|s'-s|\ge e_i|s'-s|\ge\ang{(n-j)\alpha}
	>\frac1{2S_i}\ge4S_i^{-2}.
	\]
	Thus, we can apply
	Lemma~\ref{paths}~(b) when the same product
	$\mathcal K$ acts on both points. This also applies
	to the return times $n=Q_i$ and $n=P_i$.
	
	\smallskip
	\minorheading{An estimate using two random walks.}
	
	Keep the offsets and $x\in A$ fixed. Write $N=N_i$.
	Since $x\in A$ does not depend on $y$,
	we still integrate over all of $\Ie_i$.
	Let $Y$ be uniform on $\Ie_i$ and independent of the
	block coefficients. Define
	\[
	Z:=(x,Y),\qquad R^nZ=(x',Y).
	\]
	In both cases above, we apply Lemma~\ref{paths}~(b) to
	\(
	R^{-l}Z\), \(R^{-(l+j)}R^nZ\).
	In particular, the two walks start at the same height
	$\widehat y_{0,1}=\widehat y_{0,2}=Y$.
	
	As in Section~\ref{vertical}, we first use $\widetilde C_i$
	from Lemma~\ref{charts}~(ii) in place of $C_i$. Define
	\[
	f_x(y):=f(\widetilde C_i(x,y)),\qquad
	g_{x'}(y):=g(\widetilde C_i(x',y)),
	\]
	and define
	\(
	X:=f(\widetilde C_iV_iZ)\,g(\widetilde C_iV_iR^nZ)\),
	\(\widehat X:=f_x(\widehat y_{N,1})\,g_{x'}(\widehat y_{N,2})\).
	By Lemma~\ref{paths}~(b), \eqref{cheap} and
	\eqref{angletotal}, except on an event of probability
	$O(u^{-6})$, we have
	\[
	|X-\widehat X|
	\le C Q_i^{o(1)}(N_i\delta_i/e_i)^{1/2}=o(u^{-10}).
	\]
	Here, the probability is taken over all the
	random variables in Lemma~\ref{paths}~(b),
	including the common initial height $Y$.
	We denote the corresponding expectation by
	$\mathbb E_{Y,c}$.
	Since $|X|,|\widehat X|\le1$, we obtain
	\[
	\mathbb E_{Y,c}X=\mathbb E_{Y,c}\widehat X+O(u^{-6}).
	\]
	
	Now, we compute $\mathbb E_{Y,c}\widehat X$.
	Here we include the exceptional event above.
	Given $Y$, by Lemma~\ref{paths}~(b), all the variables
	$U_{k,a}^S,U_{k,a}^T$, $0\le k<N$, $a=1,2$, are independent
	and uniform on $[-d_i,d_i]$.
	Thus, the two walks are independent given $Y$.
	With $P$ as in Section~\ref{chain}, we have
	\[
	\begin{aligned}
		\mathbb E_{Y,c}[\widehat X\mid Y]
		=\mathbb E_{Y,c}[f_x(\widehat y_{N,1})\mid Y]\,
		\mathbb E_{Y,c}[g_{x'}(\widehat y_{N,2})\mid Y]=(P^Nf_x)(Y)(P^Ng_{x'})(Y).
	\end{aligned}
	\]
	Since the initial height is the same for both walks,
	averaging over $Y$ gives
	\[
	\mathbb E_{Y,c}\widehat X
	=\frac1{L_i}\int_{\Ie_i}(P^Nf_x)(y)(P^Ng_{x'})(y)\,dy.
	\]
	
	Define
	\[
	\widetilde{\av}_i(f)(x):=\frac1{L_i}\int_{\Ie_i}f_x(y)\,dy,
	\qquad
	\widetilde{\av}_i(g)(x'):=\frac1{L_i}\int_{\Ie_i}g_{x'}(y)\,dy,
	\]
	and define
	\[
	F_x:=P^Nf_x-\widetilde{\av}_i(f)(x),\qquad
	G_{x'}:=P^Ng_{x'}-\widetilde{\av}_i(g)(x').
	\]
	By Lemma~\ref{walk}~(i) and~(ii), we have
	\[
	\int_{\Ie_i}F_x(y)\,dy=\int_{\Ie_i}G_{x'}(y)\,dy=0,
	\qquad \|F_x\|_2,\ \|G_{x'}\|_2\le Cu^{-3}.
	\]
	Since $L_i\ge19/20$, by the Cauchy--Schwarz inequality,
	\[
	\begin{aligned}
		\mathbb E_{Y,c}\widehat X
		=\widetilde{\av}_i(f)(x)\,\widetilde{\av}_i(g)(x')
		+\frac1{L_i}\int_{\Ie_i}F_x(y)G_{x'}(y)\,dy=\widetilde{\av}_i(f)(x)\,\widetilde{\av}_i(g)(x')
		+O(u^{-6}).
	\end{aligned}
	\]
	
	Since $Y$ has density $1/L_i$ on $\Ie_i$, we have
	\[
	\begin{aligned}
		\mathbb E_c\left[\int_{\Ie_i}
		f(\widetilde C_iV_i(x,y))\,g(\widetilde C_iV_i(x',y))\,dy\right]=L_i\mathbb E_{Y,c}X
		=L_i\widetilde{\av}_i(f)(x)\,\widetilde{\av}_i(g)(x')
		+O(u^{-6}).
	\end{aligned}
	\]
	The above estimate holds for each fixed $x\in A$.
	Now, we integrate it over $A$ and replace
	$\widetilde C_i$ by $C_i$ on both sides.
	On the left, since $V_i$ and $V_iR^n$
	preserve area, the error is at most
	$4\mu\{\widetilde C_i\ne C_i\}$. On the right, the same bound follows from
	\(
	L_i\|\widetilde{\av}_i(f)-\av_i(f)\|_{L^1_x}
	\le 2\mu\{\widetilde C_i\ne C_i\}
	\)
	and the corresponding estimate for $g$. Thus, by
	\eqref{cheap}, we have
	\[
	\mathbb E_c I(A\times\Ie_i)
	=L_i\int_A\av_i(f)(x)\,\av_i(g)(x+n\alpha)\,dx+O(u^{-6}).
	\]
	Since $|\av_i(g)|\le1$, the absolute value of the integral
	is at most $\|\av_i(f)\|_{L^1_x}$ for every choice of the offsets.
	
	Averaging over the offsets and adding the three integrals,
	we have
	\[
	\mathbb E\corr_i(n)
	=\bic_i(n)+\mathbb E I(\Omega)
	+\mathbb E I(A\times\Ie_i)+O(u^{-20}).
	\]
	Thus, by \eqref{eq:same-block-contribution}, we obtain
	\begin{equation}\label{eq:corr-mean}
		\mathbb E\corr_i(n)
		=\wt_i(n)\corr_{i-1}(n)+(1-\wt_i(n))\bic_i(n)
		+O\bigl(\|\av_i(f)\|_{L^1_x}+u^{-6}\bigr).
	\end{equation}
	
	\smallskip
	\minorheading{An estimate for $\corr_i(n)-\mathbb E\corr_i(n)$.}
	
	We apply McDiarmid's inequality to $\corr_i(n)$ with
	the original map $H_i=C_iK_iW_i$. As in Section~\ref{net},
	let $X_q$ consist of the offset and all the coefficients
	in segment $q$. Let $S$ be the union of its columns.
	If we change only $X_q$, the integrand can change only on
	\(
	W_i^{-1}(S)\cup R^{-n}\bigl(W_i^{-1}(S)\bigr).
	\)
	This set has area at most $2B_i e_i\le 2B_i/Q_i$.
	Since the integrand changes by at most $2$, we can take
	\[
	b_q=\frac{4B_i}{Q_i},\qquad
	\sum_q b_q^2\le\frac{Q_i}{B_i}
	\left(\frac{4B_i}{Q_i}\right)^2=\frac{16B_i}{Q_i}.
	\]
	Thus, taking $t=u^{-3}$, we have
	\[
	\mathbb P\{|\corr_i(n)-\mathbb E\corr_i(n)|>u^{-3}\}
	\le 2\exp\left(-\frac{u^{-6}Q_i}{8B_i}\right).
	\]
	
	\smallskip
	\minorheading{The choice of the parameters.}
	
	For $f,g\in\mathcal N_i$ and $1\le n\le U_{i+1}$,
	there are $M:=U_{i+1}(\#\mathcal N_i)^2$ choices of
	$(f,g,n)$. By Section~\ref{net}, \eqref{denoms} and
	\eqref{blockbounds}, we have
	\[
	\log M=O(u^{16}\log u+\log P_i)=o(u^{-6}Q_i/B_i).
	\]
	Here, we used $B_i=Q_i^{o(1)}$ and
	$\log P_i\le u^\Lambda t_i$. Summing over these choices,
	we have
	\[
	\mathbb P\left\{
	\max_{f,g\in\mathcal N_i}\max_{1\le n\le U_{i+1}}
	|\corr_i(n)-\mathbb E\corr_i(n)|>u^{-3}\right\}
	\le 2M\exp\left(-\frac{u^{-6}Q_i}{8B_i}\right)=o(1).
	\]
	
	With $H_{i-1}$ fixed, we first choose $D_i$ by
	Lemma~\ref{lem:angular-averaging} if $10\mid i$ and
	take $D_i=\id$ otherwise. By Lemma~\ref{lem:height-uniform},
	\eqref{heights} holds with probability $1-o(1)$.
	Thus, we can choose the offsets and coefficients such that
	\eqref{heights} holds and the above event does not occur.
	
For each $f,g\in\mathcal B$, choose
$f_0,g_0\in\mathcal N_i$ such that
\(
\|f-f_0\|_\infty\le u^{-4}\),
\(\|g-g_0\|_\infty\le u^{-4}\).
Since $|f|,|g_0|\le1$, for all $z,w\in\A$, we have
\[
|f(z)g(w)-f_0(z)g_0(w)|
\le\|f-f_0\|_\infty+\|g-g_0\|_\infty
\le2u^{-4}.
\]
Thus, for all $f,g\in\mathcal B$ and
$1\le n\le U_{i+1}$, we obtain
\begin{equation}\label{eq:corr-deviation}
	|\corr_i(n)-\mathbb E\corr_i(n)|
	\le u^{-3}+4u^{-4}=O(u^{-3}).
\end{equation}
	These choices do not require any estimate for
	$\|\av_i(f)\|_{L^1_x}$. Having chosen the parameters
	at all sufficiently large steps, we apply
	Lemma~\ref{lem:average-decay} to obtain \eqref{means}.
	Combining \eqref{means}, \eqref{eq:corr-mean} and
	\eqref{eq:corr-deviation} proves \eqref{rec}.
\end{proof}

\begin{remark}
	For $U_i\le n\le U_{i+1}$, we have $\wt_i(n)=0$.
	Thus, by \eqref{rec},
	\(
	\corr_i(n)=\bic_i(n)+O(i^{-2}).
	\)
	And since $|\bic_i(n)|\le |E_i|=\lambda_i$, we have
	\[
	\sup_{U_i\le n\le U_{i+1}}|\corr_i(n)|
	\le\lambda_i+O(i^{-2}).
	\]
	This explains why we require $\lambda_i\to0$
	in Section~\ref{bands}.
\end{remark}
	
\subsection{Mixing and an estimate for the correlations}\label{timeinterval}

In this subsection, we use \eqref{rec} to prove that $F$
is mixing with respect to area on both $\A$ and $\D$.
Then we will give a more precise estimate for $\corr(n)$.
And we will use it in Section~\ref{rate} to prove Theorem~\ref{sharp}.

\begin{proof}[Conclusion of the proof of Theorems~\ref{main} and~\ref{jets}]
	Choose the parameters as in Proposition~\ref{finite}.
	
\smallskip
\minorheading{An estimate for $\corr_M(n)$.}
	Fix $f,g\in\mathcal B$ and take $i$ sufficiently large.
	Fix an integer $n$ with $U_i\le n<U_{i+1}$.
	For every $j\ge i$, we have $n<U_{i+1}\le U_{j+1}$.
	Thus, for this fixed $n$, we apply \eqref{rec}
	at every step $j\ge i$.
	
	Since $\|f\|_\infty,\|g\|_\infty\le1$, we have
	\[
	|\bic_j(n)|\le\mu(\T\times E_j)=\lambda_j
	\le\frac{\lambda}{j}.
	\]
	At step $i$, we have $\wt_i(n)=0$. Thus, by \eqref{rec}, we have
	\(
	|\corr_i(n)|\le\lambda_i+\frac{C}{i^2}.
	\)
	For $j>i$, since $0\le\wt_j(n)\le1$, we have
	\[
	\begin{aligned}
		|\corr_j(n)|
		\le\wt_j(n)|\corr_{j-1}(n)|
		+(1-\wt_j(n))\lambda_j+\frac{C}{j^2}\le\max\{|\corr_{j-1}(n)|,\lambda_j\}
		+\frac{C}{j^2}.
	\end{aligned}
	\]
	Thus, by induction, for every $M\ge i$, we have
	\[
	|\corr_M(n)|
	\le\max_{i\le j\le M}\lambda_j+C\sum_{j=i}^M\frac1{j^2}
	\le\frac{\lambda}{i}+\frac{C}{i-1}
	\le\frac{C'}{i}.
	\]
	
	By Section~\ref{diff}, for each fixed $n$,
	$F_M^n\to F^n$ uniformly as $M\to\infty$.
	Thus, $\corr_M(n)\to\corr(n)$. It follows that
	\[
	\sup_{U_i\le n<U_{i+1}}|\corr(n)|
	\le\sup_{M\ge i}\ \sup_{U_i\le n<U_{i+1}}|\corr_M(n)|
	\le\frac{C'}{i}.
	\]
	Since these intervals cover all sufficiently large
	integers, we have $\corr(n)\to0$ as $n\to\infty$.
	
	\smallskip
	\minorheading{Mixing on $\A$ and $\D$.}
	
	For every real $1/2$-H\"older function $f$ on $\A$,
	$f-\int_\A f\,d\mu$ is a constant multiple of a
	function in $\mathcal B$. Thus, for all real
	$1/2$-H\"older functions $f,g$ on $\A$, we have
	\[
	\int_\A f\,(g\circ F^n)\,d\mu
	\longrightarrow
	\left(\int_\A f\,d\mu\right)\left(\int_\A g\,d\mu\right).
	\]
	
	For $f,g\in L^2(\A,\mu)$, choose Lipschitz functions
	$f_0,g_0$ close to $f,g$ in $L^2$. Since $F$ preserves
	area, the Cauchy--Schwarz inequality gives
	\[
	\left|\int_\A f\,(g\circ F^n)\,d\mu
	-\int_\A f_0\,(g_0\circ F^n)\,d\mu\right|
	\le\|f-f_0\|_2\|g\|_2+\|f_0\|_2\|g-g_0\|_2.
	\]
	This bound is independent of $n$. Since Lipschitz
	functions are dense in $L^2(\A,\mu)$, we can see that this proves
	mixing on $\A$.
	
	Let $F^{\D}$ denote the limit map on $\D$.
	By Lemma~\ref{lem:limitproperties}~(i), we have
	$\Phi F=F^{\D}\Phi$. Since $\Phi_*(dx\,dy)=\mu$,
	for $f,g\in L^2(\D,\mu)$, we have
	\[
	\begin{aligned}
		\int_\D f\,(g\circ(F^{\D})^n)\,d\mu
		=\int_\A(f\circ\Phi)\,((g\circ\Phi)\circ F^n)\,dx\,dy\longrightarrow
		\left(\int_\D f\,d\mu\right)\left(\int_\D g\,d\mu\right).
	\end{aligned}
	\]
	This proves mixing on $\D$. Together with the results
	of Sections~\ref{diff} and~\ref{rotation} and the estimate
	\eqref{uppergrowth} in Section~\ref{directentropy},
	this completes the proofs of Theorems~\ref{main} and~\ref{jets}.
\end{proof}

\smallskip
\minorheading{A more precise estimate for $\corr(n)$.}

Summing the errors in \eqref{rec} gives a bound
of $O(i^{-1})$. When $10\mid i$, we have
\(
|\bic_i(n)|\le\mu(\T\times E_i)=\frac{\lambda}{i}.
\)
Thus, to estimate the contribution of $\bic_i(n)$
to $\corr(n)$ in Section~\ref{rate}, we need
an error of order $o(i^{-1})$.

Fix $f,g\in\mathcal B$ and take $i$ sufficiently large.
Let $U_i\le n<U_{i+1}$.
Since $\wt_i(n)=0$, if we apply \eqref{rec} at steps $i$
and $i+1$, then we have
\[
\corr_i(n)=\bic_i(n)+O(i^{-2}),\qquad
\corr_{i+1}(n)=\wt_{i+1}(n)\bic_i(n)
+(1-\wt_{i+1}(n))\bic_{i+1}(n)+O(i^{-2}).
\]
Here, $1-\wt_{i+1}(n)=n/U_{i+1}$ can be close to $1$.
However, for $j\ge i+2$, by \eqref{blockbounds}, we have
\[
\frac{n}{U_j}\le\frac{U_{i+1}}{U_{i+2}}=o(i^{-2}).
\]
To estimate $\corr_j(n)-\corr_{j-1}(n)$ for these $j$,
we first estimate the area of the set on which
$K_jW_jR^n$ and $R^nK_jW_j$ differ.

\begin{lemma}\label{tailcomm}
	For $1\le n<U_j$, we have
	\[
	\mu\{K_jW_jR^n\ne R^nK_jW_j\}
	\le C\left(u_j^{-20}+\frac{n}{U_j}\right).
	\]
\end{lemma}

\begin{proof}
	By increasing $C$, we may assume that $j$ is sufficiently large.
	Let $z=(x,y)$ with $x\in\mathcal X_j$.
	By Section~\ref{segments}, $z$ lies in a column $l$
	of a block used for a random walk. Let $l_0$ be the
	first index of this block. Then
	\(
	l=l_0+r\), \( Z_j\le r<U_j-Z_j\).
	If $r+n<U_j-Z_j$, then $R^nz$ lies in column $l+n$
	of the same block. By Lemma~\ref{lem:Ki}~(i), we have
	$K_{j,l}=K_{j,l+n}=\mathcal K$. Thus,
	\[
	K_jR^nz=R^{l+n}\mathcal K R^{-l}z=R^nK_jz.
	\]
	
	In each block, at most $n$ of the indices $r$
	with $Z_j\le r<U_j-Z_j$ satisfy $r+n\ge U_j-Z_j$.
	There are at most $Q_j/U_j$ blocks and each column
	has area $e_j\le1/Q_j$.
	If $z\notin\supp W_j\cup R^{-n}(\supp W_j)$, then
	$W_j$ fixes both $z$ and $R^nz$.
	Thus, by \eqref{bad} and Section~\ref{segments}, we obtain
	\[
	\begin{aligned}
		\mu\{K_jW_jR^n\ne R^nK_jW_j\}
		\le 1-|\mathcal X_j|+\frac{Q_j}{U_j}\,n e_j
		+2\mu(\supp W_j)\le C\left(u_j^{-20}+\frac{n}{U_j}\right).
	\end{aligned}
	\]
\end{proof}

\smallskip
\minorheading{An estimate for $\corr(n)-\corr_{i+1}(n)$.}

Fix $j\ge i+2$. Recall that $C_j=H_{j-1}D_j$
and $H_j=C_jK_jW_j$. Since $D_j$ preserves area
and commutes with $R^n$, the changes of variables
$w=D_jv$ and $v=K_jW_jz$ give
\[
\begin{aligned}
	\corr_{j-1}(n)
	&=\int_\A f(H_{j-1}w)\,g(H_{j-1}R^nw)\,d\mu(w)=\int_\A f(C_jv)\,g(C_jR^nv)\,d\mu(v)\\
	&=\int_\A f(H_jz)\,g(C_jR^nK_jW_jz)\,d\mu(z).
\end{aligned}
\]
Thus, we have
\[
\corr_j(n)-\corr_{j-1}(n)
=\int_\A f(H_jz)
\bigl[g(C_jK_jW_jR^nz)-g(C_jR^nK_jW_jz)\bigr]\,d\mu(z).
\]
The integrand is zero if $K_jW_jR^nz=R^nK_jW_jz$.
By Lemma~\ref{tailcomm}, since $\|f\|_\infty,\|g\|_\infty\le1$, we have
\[
|\corr_j(n)-\corr_{j-1}(n)|
\le 2\mu\{K_jW_jR^n\ne R^nK_jW_j\}
\le C\left(u_j^{-20}+\frac{n}{U_j}\right).
\]

We estimate the two sums separately. Since $u_j=j+10$, we have
\[
\sum_{j=i+2}^\infty u_j^{-20}
\le\sum_{j=i+2}^\infty j^{-20}
\le\int_{i+1}^\infty t^{-20}\,dt
=\frac{1}{19(i+1)^{19}}.
\]
By \eqref{blockbounds}, $U_{j+1}\ge2U_j$ for all
sufficiently large $j$. Thus, $U_{i+2+k}\ge2^kU_{i+2}$
for every $k\ge0$. Since $n<U_{i+1}$, we have
\[
\sum_{j=i+2}^\infty\frac{n}{U_j}
\le\frac{U_{i+1}}{U_{i+2}}\sum_{k=0}^\infty 2^{-k}
=2\frac{U_{i+1}}{U_{i+2}}=o(i^{-2}).
\]

For each fixed $n$, letting $M\to\infty$ in
\(
\corr_M(n)-\corr_{i+1}(n)
=\sum_{j=i+2}^M\bigl(\corr_j(n)-\corr_{j-1}(n)\bigr),
\)
we obtain
\[
|\corr(n)-\corr_{i+1}(n)|
\le C\left(i^{-19}+\frac{U_{i+1}}{U_{i+2}}\right)
=o(i^{-2}).
\]
Combining this with the estimate for $\corr_{i+1}(n)$,
we have
\begin{equation}\label{finalwindow}
	\corr(n)=\wt_{i+1}(n)\bic_i(n)
	+(1-\wt_{i+1}(n))\bic_{i+1}(n)+O(i^{-2}).
\end{equation}
This estimate holds uniformly for $f,g\in\mathcal B$
and all integers $U_i\le n<U_{i+1}$.
	
\subsection{The possible limits of the normalized correlations}\label{rate}

In this subsection, we prove Theorem~\ref{sharp} and
Corollaries~\ref{cor:lag} and~\ref{cor:sum}.
First, we use \eqref{finalwindow} to bound $b(n)|\corr(n)|$.
Then we choose multiples of $P_i$ to obtain the limits
in Theorem~\ref{sharp}.

\begin{proof}[Proof of Theorem~\ref{sharp}]
	Let $f_0,g_0$ be real Lipschitz functions on $\D$.
	On $\A$, define
	\[
	f:=f_0\circ\Phi-\mu(f_0),\qquad
	g:=g_0\circ\Phi-\mu(g_0).
	\]
	As in Section~\ref{timeinterval}, we have
	\[
	\corr(n)=\Cov_n(f_0,g_0),\qquad
	\mu(fg)=\Cov_0(f_0,g_0),\qquad
	\|f\|_2^2=\Var_\mu(f_0),\quad
	\|g\|_2^2=\Var_\mu(g_0).
	\]
By \eqref{Phi} and $\Phi_*(dx\,dy)=\mu$, $f$ and $g$
are $1/2$-H\"older and have mean zero.
Thus, we can choose $C\ge1$ such that
$f/C,g/C\in\mathcal B$.

	\smallskip
	\minorheading{An estimate for $\bic_i(n)$.}
	
If $10\nmid i$, then $E_i=\varnothing$ and $\bic_i(n)=0$.
Now, suppose that $10\mid i$.
Since $fg$, $f^2$ and $g^2$ are also $1/2$-H\"older,
by increasing $C$ if necessary, we have
\(
\frac{h-\mu(h)}{C}\in\mathcal B\) for \(h\in\{fg,f^2,g^2\}\).

 Applying the estimate over $\T\times E_i$
	in the proof of Lemma~\ref{lem:average-decay} to $h-\mu(h)$,
	we obtain
	\begin{equation}\label{band-average}
		\int_{\T\times E_i}h(H_{i-1}z)\,d\mu(z)
		=\lambda_i\mu(h)+O_h(i^{-3}).
	\end{equation}
	Since $R^n$ preserves area and maps $\T\times E_i$ onto
	itself, the Cauchy--Schwarz inequality implies
	\[
	\begin{aligned}
		|\bic_i(n)|^2
		&\le\int_{\T\times E_i}f^2(H_{i-1}z)\,d\mu(z)
		\int_{\T\times E_i}g^2(H_{i-1}z)\,d\mu(z)\\
		&=\bigl(\lambda_i\|f\|_2^2+O_f(i^{-3})\bigr)
		\bigl(\lambda_i\|g\|_2^2+O_g(i^{-3})\bigr).
	\end{aligned}
	\]
	For nonzero $f$ and $g$, using
	$\lambda_i=\lambda/i$ gives
	\[
	|\bic_i(n)|\le\lambda_i\|f\|_2\|g\|_2+O_{f,g}(i^{-3}).
	\]
	
	\smallskip
	\minorheading{The upper bound.}
	
	Fix a sufficiently large $i$ and let $U_i\le n<U_{i+1}$.
	At most one of $E_i$ and $E_{i+1}$ is nonempty.
	Since $0\le\wt_{i+1}(n)\le1$, by \eqref{finalwindow}, we have
	\[
	|\corr(n)|\le\frac{\lambda}{i}\|f\|_2\|g\|_2+O_{f,g}(i^{-2}).
	\]
	Recall that $U_i=\lfloor P_{i-1}^{3/2}\rfloor$.
	By \eqref{denoms} and Lemma~\ref{lem:denomgrowth}, we have
	\[
	\log\log U_i=\log t_{i-1}+O(\log u)\sim s_0 i\log i.
	\]
	Since $\log\log U_{i+1}\sim s_0 i\log i$,
	uniformly for $U_i\le n<U_{i+1}$, we have
	\[
	\log\log n\sim s_0 i\log i,\qquad
	\log\log\log n\sim\log i,\qquad
	b(n)=\frac{\log\log n}{\log\log\log n}\sim s_0 i.
	\]
	Thus, with $K=\lambda s_0$ as in Section~\ref{sharp-statements}, we obtain
	\[
	\limsup_{n\to\infty}b(n)|\Cov_n(f_0,g_0)|
	\le\lambda s_0\|f\|_2\|g\|_2
	=K\sqrt{\Var_\mu(f_0)\Var_\mu(g_0)}.
	\]
	
	\smallskip
	\minorheading{An estimate for $\corr(n)$ when $\ang{n\alpha}\le2/Q_i$.}
	
	Suppose that $10\mid i$, $U_i\le n<U_{i+1}$ and
	$\ang{n\alpha}\le2/Q_i$. We compare $\bic_i(n)$ with
	the integral in \eqref{band-average} for $h=fg$.
	Since $D_i$ preserves area, maps $\T\times E_i$ onto
	itself and commutes with $R^n$, if we take $w=D_i z$, we have
	\[
	\begin{aligned}
		\bic_i(n)-\int_{\T\times E_i}(fg)(H_{i-1}w)\,d\mu(w)=\int_{\T\times E_i}f(C_i z)
		\bigl[g(C_iR^nz)-g(C_i z)\bigr]\,d\mu(z).
	\end{aligned}
	\]
	
	Let $S:=\{z\in\A:C_i z\ne\widetilde C_i z\}$.
	By \eqref{cheap}, we have
	\[
	\mu(S\cup R^{-n}S)\le2\mu(S)=o(i^{-3}),\qquad
	\|D\widetilde C_i\|_\infty\le Q_i^{o(1)}.
	\]
	On $S\cup R^{-n}S$, the absolute value of the integrand
	is at most $2\|f\|_\infty\|g\|_\infty$.
	For $z\notin S\cup R^{-n}S$,
	\[
	C_i z=\widetilde C_i z,\qquad
	C_iR^nz=\widetilde C_iR^nz.
	\]
	Since $d(R^nz,z)=\ang{n\alpha}\le2/Q_i$,
	by the $1/2$-H\"older continuity of $g$ and
	Lemma~\ref{lem:denomgrowth}, we have
	\[
	\begin{aligned}
		|g(C_iR^nz)-g(C_i z)|
		=|g(\widetilde C_iR^nz)-g(\widetilde C_i z)|\le C_g\left(\frac{2\|D\widetilde C_i\|_\infty}{Q_i}\right)^{1/2}
		\le C_g Q_i^{-1/2+o(1)}=o(i^{-3}).
	\end{aligned}
	\]
	Integrating over the two sets and using \eqref{band-average},
	we obtain
	\[
	\bic_i(n)=\int_{\T\times E_i}(fg)(H_{i-1}w)\,d\mu(w)
	+o(i^{-3})=\lambda_i\mu(fg)+O_{f,g}(i^{-3}).
	\]
	Since $E_{i+1}=\varnothing$, by \eqref{finalwindow}, we have
	\begin{equation}\label{limreturn}
		\corr(n)=\left(1-\frac{n}{U_{i+1}}\right)
		\lambda_i\mu(fg)+O_{f,g}(i^{-2}).
	\end{equation}
	The error is uniform for $U_i\le n<U_{i+1}$
	with $\ang{n\alpha}\le2/Q_i$.
	
	\smallskip
	\minorheading{The choice of the sequence $(n_k)$.}
	
	Let $i=10k$. By Lemma~\ref{lem:Ui} and \eqref{Pdenom},
	for all sufficiently large $k$, we have
	\[
	U_i<Q_i<P_i<U_{i+1}=\lfloor P_i^{3/2}\rfloor.
	\]
	Since $P_i$ is the denominator of a convergent of $\alpha$,
	we have $\ang{P_i\alpha}<1/P_i$. Thus, for every integer
	$m\ge1$ with $mP_i<U_{i+1}$, we have
	\[
	\ang{mP_i\alpha}\le m\ang{P_i\alpha}
	<\frac{U_{i+1}}{P_i^2}\le P_i^{-1/2}=o(Q_i^{-1}).
	\]
	The last equality follows from $\log P_i/\log Q_i\to\infty$
	in \eqref{Pdenom}. Hence, \eqref{limreturn} holds for
	all these multiples of $P_i$.
	
	Fix $a\in[0,1]$. Among the multiples of $P_i$ in
	$[U_i,U_{i+1})$, choose $n_k$ closest to $(1-a)U_{i+1}$.
	If there are two such multiples, take the smaller one.
	The first multiple in the interval is $P_i$ and the last
	is at least $U_{i+1}-P_i$. Thus, for all $a\in[0,1]$, we obtain
	\[
	\left|\frac{n_k}{U_{i+1}}-(1-a)\right|
	\le\frac{P_i}{U_{i+1}}\longrightarrow0.
	\]
	We have $n_k\ge P_i\to\infty$, and the choice of $n_k$
	is independent of $f_0$ and $g_0$.
	Since $b(n_k)\sim s_0i$ and $\lambda_i=\lambda/i$,
	by \eqref{limreturn}, we have
	\[
	b(n_k)\Cov_{n_k}(f_0,g_0)
	\longrightarrow a\lambda s_0\mu(fg)=aK\Cov_0(f_0,g_0).
	\]
	Taking $g_0=f_0$ and varying $a$ in $[0,1]$ gives every
	point of $[0,K\Var_\mu(f_0)]$ as a limit point of
	$b(n)|\Cov_n(f_0,f_0)|$. By the upper bound, there are
	no other limit points.
\end{proof}

\begin{proof}[Proof of Corollary~\ref{cor:lag}]
	Fix $a\in[0,1]$ and take the sequence $(n_k)$ above.
	For each fixed $m\in\mathbb Z$, $g\circ F^m$ is also Lipschitz.
	By Theorem~\ref{sharp} and the invariance of $\mu$, we have
	\[
	b(n_k)\Cov_{n_k+m}(f,g)
	=b(n_k)\Cov_{n_k}(f,g\circ F^m)
	\longrightarrow aK\Cov_0(f,g\circ F^m)=aK\Cov_m(f,g).
	\]
	Since the sequence $(n_k)$ in Theorem~\ref{sharp}
	does not depend on the choice of $f$ and $g$,
	we can use the same sequence for every $m\in\mathbb Z$. And we can replace $b(n_k)$
	by $b(n_k+m)$ since $b(n_k+m)/b(n_k)\to1$.
\end{proof}

\begin{proof}[Proof of Corollary~\ref{cor:sum}]
	Let $f$ be a nonconstant real Lipschitz function on $\D$.
	 Since every nonempty open subset of $\D$ has positive area, $\Var_\mu(f)>0$. For $10\mid i$, let
	\[
	M_i:=\left\lfloor\frac{U_{i+1}}{3P_i}\right\rfloor
	\sim\frac{P_i^{1/2}}{3}.
	\]
	For all sufficiently large $i$ and all $1\le m\le M_i$,
	as in the proof of Theorem~\ref{sharp}, we have
	\[
	U_i<mP_i\le\frac{U_{i+1}}3,\qquad
	\ang{mP_i\alpha}\le P_i^{-1/2}<\frac2{Q_i}.
	\]
	Thus, by \eqref{limreturn} with $n=mP_i$ and
	$f_0=g_0=f$, we have
	\[
	\Cov_{mP_i}(f,f)
	=\left(1-\frac{mP_i}{U_{i+1}}\right)
	\frac{\lambda}{i}\Var_\mu(f)+O_f(i^{-2})
	\ge\frac{\lambda}{2i}\Var_\mu(f).
	\]
	Since $P_i>Q_i$, Lemma~\ref{lem:denomgrowth} implies that
	$M_i/i^p\to\infty$ for every fixed $p>0$. Hence,
	\[
	\sum_{n=1}^{U_{i+1}}|\Cov_n(f,f)|^p
	\ge\sum_{m=1}^{M_i}|\Cov_{mP_i}(f,f)|^p
	\ge M_i\left(\frac{\lambda\Var_\mu(f)}{2i}\right)^p
	\longrightarrow\infty.
	\]
	
	By definition, the Fourier coefficients of the
	spectral measure of $f-\mu(f)$ are $\Cov_n(f,f)$,
	$n\in\mathbb Z$.
	Suppose that this measure has a density
	$h\in L^{1+\eps}(\T)$ for some $\eps>0$.
	Let $q:=\min\{2,1+\eps\}$. Then $1<q\le2$.
	Since $\T$ has measure one, we have $h\in L^q(\T)$.
	Thus, by the Hausdorff--Young inequality, we have
	\[
	\sum_{n\in\mathbb Z}|\Cov_n(f,f)|^{q/(q-1)}<\infty,
	\]
	which contradicts the above estimate.
\end{proof}

\begin{remark}
	For the same rotation number $\alpha$, we can also
	obtain slower decay of correlations.
	Fix $0<\sigma<1$ and $\lambda>0$. Take
	\[
	\lambda_i:=
	\begin{cases}
		\lambda i^{-\sigma},&10\mid i,\\
		0,&10\nmid i.
	\end{cases}
	\]
	Choose $i_0$ sufficiently large such that
	$\lambda_i<1/25$ for all $i\ge i_0$.
	
	For $10\mid i$, the derivative estimate for $D_i$
	in Section~\ref{bands} still holds since
	\[
	(u^{-20}|B_1|)^{-r}
	=\lambda^{-r}u^{60r}i^{\sigma r}
	\le\lambda^{-r}u^{61r}.
	\]
	Let $j$ be the unique multiple of $10$ in $[i,i+9]$.
	For any fixed $c>20$ and all sufficiently large $i$,
	we have
	\[
	1-\lambda_j\le1-\frac{\lambda}{(i+10)^\sigma}
	\le1-\frac{c}{i+10}.
	\]
	Thus, the same induction as in
	Lemma~\ref{lem:average-decay} gives \eqref{means},
	and \eqref{finalwindow} still holds with an error
	of $O(i^{-2})$.
	
	Since $b(n)^\sigma\sim s_0^\sigma i^\sigma$
	uniformly for $U_i\le n<U_{i+1}$, the same proof
	gives Theorem~\ref{sharp} with $b(n)$ and $K$
	replaced by $b(n)^\sigma$ and $\lambda s_0^\sigma$,
	respectively.
\end{remark}

\section{Which rotation numbers can occur?}\label{angles}

In Theorem~\ref{main}, we constructed a smooth mixing
pseudo-rotation of $\D$ for every $\alpha$ satisfying
\eqref{arith}. Now, we ask what conditions on $\alpha$
are necessary for mixing.

First, we will prove Theorem~\ref{rigid}. If \eqref{sorted}
fails, every smooth pseudo-rotation with rotation number
$\alpha$ is $C^\infty$-rigid and hence cannot be mixing.
Then, for a smooth mixing pseudo-rotation $F$, we give
lower bounds for the derivatives of $F^n$ when
$\ang{n\alpha}$ is small (Theorem~\ref{necessary}).
Finally, in Section~\ref{sizeproof}, we show that in every
nonempty open interval in $(0,1)$, the set of rotation
numbers satisfying \eqref{arith} has Hausdorff dimension
zero and packing dimension one.

\smallskip
\minorheading{An area estimate.}

We will use the following estimate in the proofs of
Theorems~\ref{rigid} and~\ref{necessary}.
Let $F$ be a pseudo-rotation of $\D$ with rotation number
$\alpha$. For every nonzero integer $n$ and every open
topological disc $D\subset\operatorname{int}\D$, we have
\begin{equation}\label{eq:disjointdisc}
	D\cap F^n(D)=\varnothing
	\quad\Longrightarrow\quad
	\mu(D)\le\ang{n\alpha}.
\end{equation}
Indeed, since $D\cap F^n(D)=\varnothing$ if and only if
$D\cap F^{-n}(D)=\varnothing$, applying
\cite[Lemma~2.1, p.~682]{AFLXZ} to both $F^n$
and $F^{-n}$ gives \eqref{eq:disjointdisc}.

\subsection{Rigidity and the Brjuno condition}
In this subsection, we will prove Theorem~\ref{rigid}
and show that \eqref{sorted} is strictly stronger
than the Brjuno condition.

Let $F$ be a smooth pseudo-rotation of $\D$ with rotation
number $\alpha$. Recall that $q_j$ are the denominators
of the convergents of $\alpha$. Write
\[
\mathfrak b_j:=\frac{\log q_{j+1}}{q_j},\qquad
N(x):=\#\{j:\mathfrak b_j\ge x\},\qquad x>0.
\]
To prove Theorem~\ref{rigid}, we assume that
\eqref{sorted} fails and choose a subsequence
of $(q_j)$ along which
\[
\max_{0\le m\le q_j}\log\|DF^m\|_\infty
=o(\log q_{j+1}).
\]
Since $\ang{q_j\alpha}<1/q_{j+1}$, we will use
\eqref{eq:disjointdisc} to prove that $F^{q_j}\to\id$
in $C^0$ along this subsequence. Then we estimate
the higher derivatives and use interpolation to
obtain convergence in $C^\infty$.

\begin{proof}[Proof of Theorem~\ref{rigid}]
	
	\minorheading{An estimate for $\|DF^m\|_\infty$.}
	
	For $m\ge0$, let $M(m):=\log\|DF^m\|_\infty$.
	Since $F$ is an area-preserving pseudo-rotation,
	it has no hyperbolic periodic points. If the origin were hyperbolic, it would be a saddle of index $-1$ for $F^2$. Since it is the only fixed point of $F^2$, this would contradict the Lefschetz fixed point formula on the closed disc. Thus, we can apply \cite[Theorem~A, p.~676]{AFLXZ} to $\{F\}$ as in \cite[Section~2.3, pp.~684--686]{AFLXZ}. More precisely, there are constants $H>1$ and $0<\theta<1$ with the following property. Let $(h_l)_{l\ge0}$ be a sequence of positive integers such that
	\[
	h_0\ge H,\qquad h_{l+1}\ge H^{h_l},\quad l\ge0.
	\]
	Then we have
	\[
	M(h_l)\le h_l\theta^l,\qquad l\ge0.
	\]
	
	\smallskip
	\minorheading{The choice of the denominators.}
	
	Let $\varphi=(1+\sqrt5)/2$. Since $q_j$ grows at least
	as fast as the Fibonacci numbers, $q_j\ge c\varphi^j$.
	Thus, as $x \to 0$, we have
	\[
	\#\{j:x\le\mathfrak b_j<q_j^{-1/2}\}
	\le\#\{j:q_j<x^{-2}\}=O(\log(1/x)).
	\]
	Since \eqref{sorted} fails, there are infinitely many
	$j$ with $\mathfrak b_j\ge q_j^{-1/2}$.
	After omitting finitely many terms, write these indices
	as $j_0<j_1<\cdots$ and define $D_l:=q_{j_l}$. Then
	\[
	D_{l+1}\ge q_{j_l+1},\qquad
	\log q_{j_l+1}=D_l\mathfrak b_{j_l}\ge\sqrt{D_l}.
	\]
	
	To apply the derivative estimate, take
	$h_l:=\lfloor D_l^{1/4}\rfloor$.
	For $D_0$ sufficiently large, we have $h_0\ge H$ and
	\[
	\log h_{l+1}\ge\tfrac14\sqrt{D_l}-\log 2
	\ge D_l^{1/4}\log H\ge h_l\log H.
	\]
	Thus, $M(h_l)\le h_l\theta^l$.
	For $0\le m\le D_l$, write $m=ah_l+b$ with $0\le b<h_l$.
	By the chain rule,
	\[
	M(m)\le aM(h_l)+bM(1)\le D_l\theta^l+D_l^{1/4}M(1).
	\]
	
	Fix $\theta<\eta<1$. We claim that
	$\mathfrak b_{j_l}\ge\eta^l$ for infinitely many $l$.
	Otherwise, for all sufficiently small $x>0$, we have
	\[
	N(x)\le C\log(1/x)+\#\{l\ge0:\eta^l\ge x\}
	\le C\log(1/x)+1+\frac{\log(1/x)}{\log(1/\eta)},
	\]
	which contradicts our assumption.
	
	From now on, we take these $l$ and write $j=j_l$.
	Then
	\(
	\log q_{j+1}\ge\max\{\sqrt{D_l},D_l\eta^l\}.
	\)
	Thus, for $M_l^*:=\max_{0\le m\le D_l}M(m)$, we have
	\[
	\frac{M_l^*+\log D_l}{\log q_{j+1}}
	\le\left(\frac{\theta}{\eta}\right)^l
	+\frac{D_l^{1/4}M(1)+\log D_l}{\sqrt{D_l}}
	\longrightarrow0.
	\]
	
	\smallskip
	\minorheading{Convergence in $C^0$.}
	
	We follow the proof of \cite[Corollary~B, p.~683]{AFLXZ}.
	Let $G:=F^{D_l}$ and $a:=\ang{D_l\alpha}<1/q_{j+1}$.
	For each $z\in\D$, define
	\[
	B_z:=B\bigl((1-2\sqrt a)z,2\sqrt a\bigr).
	\]
	For all large $l$, this open disc lies in
	$\operatorname{int}\D$.
	Since $\mu(B_z)=4a>a$, by \eqref{eq:disjointdisc},
	there is a point $w\in B_z$ such that $Gw\in B_z$.
	Both $w$ and $Gw$ are within $4\sqrt a$ of $z$. Hence, we have
	\[
	|Gz-z|\le\|DG\|_\infty|z-w|+|Gw-z|
	\le4(1+e^{M_l^*})\sqrt a.
	\]
	Since $M_l^*=o(\log q_{j+1})$, we obtain
	\[
	\|F^{D_l}-\id\|_{C^0}
	\le 4(1+e^{M_l^*})q_{j+1}^{-1/2}
	=q_{j+1}^{-1/2+o(1)}.
	\]
	
	\smallskip
	\minorheading{Convergence in $C^\infty$.}
	
	First, by induction on $r\ge1$, we prove that
	\begin{equation}\label{higherderivatives}
		\max_{0\le m\le D_l}\log^+\|F^m\|_{C^r}
		\le C_r(M_l^*+\log D_l)=o(\log q_{j+1}).
	\end{equation}
	Here $C_r$ may depend on $F$.
	For $r=1$, this follows from the definition of $M_l^*$.
	Suppose that $r\ge2$ and the estimate holds for $r-1$.
	By the chain rule,
	\[
	D^rF^{m+1}=(DF\circ F^m)D^rF^m+P_m,
	\qquad
	\|P_m\|_\infty\le C_r(1+\|F^m\|_{C^{r-1}})^r.
	\]
	Since $D^r\id=0$, for $1\le m\le D_l$, we have
	\[
	\begin{aligned}
		D^rF^m
		&=\sum_{h=0}^{m-1}(DF^{m-1-h}\circ F^{h+1})P_h,\\
		\|D^rF^m\|_\infty
		&\le D_l e^{M_l^*}\max_{0\le h<m}\|P_h\|_\infty
		\le\exp\bigl(C_r(M_l^*+\log D_l)\bigr).
	\end{aligned}
	\]
	The last inequality follows from the induction hypothesis.
	This proves \eqref{higherderivatives}.
	
	By the standard interpolation inequality on the
	closed disc, for every $u\in C^{2r}(\D,\mathbb R^2)$,
	we have
	\[
	\|u\|_{C^r}\le C_r\|u\|_{C^0}^{1/2}
	\|u\|_{C^{2r}}^{1/2}.
	\]
	Applying this inequality to $u=F^{D_l}-\id$ and
	using \eqref{higherderivatives} of order $2r$, we have
	\[
	\begin{aligned}
		\|F^{D_l}-\id\|_{C^r}
		\le C_r\|F^{D_l}-\id\|_{C^0}^{1/2}
		\|F^{D_l}-\id\|_{C^{2r}}^{1/2}\le q_{j+1}^{-1/4+o(1)}\longrightarrow0.
	\end{aligned}
	\]
	Since the choice of the subsequence is independent
	of $r$, we have $F^{D_l}\to\id$ in $C^\infty$
	along this subsequence.
	\end{proof}

\smallskip
\minorheading{Comparison with the Brjuno condition.}

Since mixing excludes $C^0$-rigidity, Theorem~\ref{rigid}
shows that the rotation number of every smooth mixing
pseudo-rotation satisfies \eqref{sorted}.
Now, we compare this condition with the Brjuno condition.

For $j\ge1$, define
\[
\mathfrak b_j^*:=\sup\{x>0:N(x)\ge j\},
\]
where the supremum is taken in $[0,+\infty]$.
If $\mathfrak b_n\to0$, then $\mathfrak b_j^*$ is the
$j$th largest term of $(\mathfrak b_n)$, counting repetitions.

\begin{lemma}\label{lem:rearranged}
	Condition \eqref{sorted} holds if and only if there are
	$C>0$ and $0<\rho<1$ such that
	\[
	\mathfrak b_j^*\le C\rho^j\qquad\text{for all }j\ge1.
	\]
	In this case, $\sum_n\mathfrak b_n^p<\infty$ for every $p>0$.
\end{lemma}

\begin{proof}
	Suppose that $N(x)\le A\log(1/x)$ for some $A>0$ and
	all sufficiently small $x>0$. Then $N(x)<\infty$ for
	every $x>0$, so $\mathfrak b_n\to0$.
	For all sufficiently large $j$, we have
	\[
	N(e^{-j/(2A)})\le j/2<j,\qquad
	\mathfrak b_j^*\le e^{-j/(2A)}.
	\]
	Thus, we can take $\rho=e^{-1/(2A)}$ and choose $C$
	large enough for the first finitely many terms.
	
	Conversely, if $\mathfrak b_j^*\le C\rho^j$, then
	$N(x)\ge j$ implies $x\le\mathfrak b_j^*\le C\rho^j$.
	Thus, we have
	\[
	N(x)\le\frac{\log(C/x)}{\log(1/\rho)}
	\qquad(0<x<C),
	\]
	which gives \eqref{sorted}. For every $p>0$, we obtain
	\[
	\sum_n\mathfrak b_n^p
	=\sum_{j\ge1}(\mathfrak b_j^*)^p
	\le C^p\sum_{j\ge1}\rho^{jp}<\infty.
	\]
\end{proof}

Taking $p=1$, we see that \eqref{sorted} implies the
Brjuno condition. We will show that the converse fails for Liouville numbers.
Recall that $\alpha$ is Liouville if and only if
$r_j=\log q_{j+1}/\log q_j$ is unbounded.

\smallskip
\minorheading{A Brjuno number for which \eqref{sorted} fails.}

We will construct a Liouville number $\alpha$
which is Brjuno but does not satisfy \eqref{sorted}.
To do this, we choose the continued fraction
coefficients of $\alpha$ such that
$\mathfrak b_j\sim e^{-\sqrt j}$. Let $x_j:=e^{-\sqrt j}$
and write $\alpha=[0;2,a_2,a_3,\ldots]$, so $q_0=1$ and $q_1=2$.
For $j\ge1$, choose $a_{j+1}$ to be the least positive
integer such that
\[
q_{j+1}=a_{j+1}q_j+q_{j-1}\ge e^{q_jx_j}.
\]
Since $q_j\ge c\varphi^j$ with $\varphi=(1+\sqrt5)/2$,
and $(\log x)/x$ is decreasing for $x>e$, we have
\[
\frac{\log q_j}{q_j}=O(j\varphi^{-j})=o(x_j).
\]
Thus, $e^{q_jx_j}>q_j$ for all large $j$.
By the choice of $a_{j+1}$,
\(
e^{q_jx_j}\le q_{j+1}<e^{q_jx_j}+q_j\le2e^{q_jx_j}.
\)
It follows that
\[
x_j\le\mathfrak b_j\le x_j+\frac{\log 2}{q_j},
\qquad
r_j=\frac{q_j\mathfrak b_j}{\log q_j}
\ge\frac{q_jx_j}{\log q_j}\longrightarrow\infty.
\]
Since $x_j=O(j^{-2})$, we have $\sum_j\mathfrak b_j<\infty$.
Thus, $\alpha$ is both Brjuno and Liouville.

On the other hand, $\mathfrak b_n\ge x_n\ge x_j$ for
$1\le n\le j$. Hence, we have
\[
\frac{N(x_j)}{\log(1/x_j)}\ge\frac{j}{\sqrt j}
=\sqrt j\longrightarrow\infty.
\]
Thus, \eqref{sorted} fails. By Theorem~\ref{rigid}, every
smooth pseudo-rotation with this rotation number is
$C^\infty$-rigid.

\smallskip
\minorheading{The rotation numbers in our construction.}

Suppose that $\alpha$ satisfies \eqref{arith}.
Since $r_{j_k}\to\infty$, $\alpha$ is Liouville.
For $j_k\le j<j_{k+1}$, since $r_h\ge1$ for $q_h>1$,
we have
\[
r_j\le\prod_{h=j_k}^{j_{k+1}-1}r_h
=\frac{\log q_{j_{k+1}}}{\log q_{j_k}}
=O(k^B)=O(j^B).
\]
As above, it follows that
\[
\mathfrak b_j=r_j\frac{\log q_j}{q_j}
=O(j^{B+1}\varphi^{-j}).
\]
Thus, $\alpha$ is Brjuno. In fact, the terms $\mathfrak b_j$
decay at least exponentially even in their original order.

\smallskip
\minorheading{Rigidity in Berger's AbC schemes.}

Now, we prove the assertion about Berger's AbC schemes
in the introduction. Fix a $C^r$ AbC scheme on the closed
disc, the closed annulus or the sphere, $0\le r\le\infty$.
We will choose a sequence allowed by the scheme whose
limit is $C^0$-rigid.

Let $R_t$ denote the rotation by $t$ turns.
Starting with $h_0=\id$ and $\theta_0=0$, write
\[
f_n:=h_n^{-1}R_{\theta_n}h_n,\qquad f_n^{d_n}=\id,
\]
where $d_n$ is the denominator of the rational number
$\theta_n$ in lowest terms.
By \cite[Definition~2.1(a)]{Berger}, at step $n$, we can
choose $h_{n+1}$ allowed by the scheme such that
\[
h_{n+1}^{-1}R_{\theta_n}h_{n+1}=f_n.
\]
Then, we can take any rational $\theta_{n+1}\ne\theta_n$
sufficiently close to $\theta_n$.
Since we only need to consider the finitely many iterates
$d_0,\ldots,d_n$, by continuity in the angle we can choose
$\theta_{n+1}$ such that
\[
d_{n+1}>d_n,\qquad
\max_{0\le j\le n}d_{C^0}(f_{n+1}^{d_j},f_n^{d_j})<2^{-n}.
\]
Here, $d_{C^0}$ denotes the uniform distance, and every open
interval contains rational numbers with arbitrarily large
denominators.

By \cite[Definition~2.1(b)]{Berger}, $f_n$ converges to
a map $f$. For each fixed $j$, $f_n^{d_j}\to f^{d_j}$
uniformly as $n\to\infty$. Since $f_j^{d_j}=\id$, we have
\[
d_{C^0}(f^{d_j},\id)
\le\sum_{n=j}^\infty d_{C^0}(f_{n+1}^{d_j},f_n^{d_j})
\le 2^{1-j}\longrightarrow0.
\]
Thus, $f$ is $C^0$-rigid. If $U$ and $V$ are nonempty
open sets with disjoint closures, then
$f^{d_j}(U)\cap V=\varnothing$ for all sufficiently large $j$.
It follows that $f$ is neither topologically mixing nor mixing
with respect to area. Since the scheme allows this
sequence, it cannot realize either property.
	
\subsection{A lower bound for the derivatives at return times}

In this subsection, we will prove Theorem~\ref{necessary}.
For large $n$ with $\ang{n\alpha}$ small, we will use
\eqref{eq:disjointdisc} and the mixing property of $F$
to give a lower bound for $\int_\D\|DF^n\|\,d\mu$.
Then we will combine this bound with \eqref{uppergrowth}
to prove Corollary~\ref{power}.

\begin{proof}[Proof of Theorem~\ref{necessary}]
	By Section~\ref{arithmetic-intro}, $\alpha$ is Liouville.
	Since mixing excludes $C^0$-rigidity, Theorem~\ref{rigid}
	gives \eqref{sorted}. It remains to prove \eqref{stretch}
	and \eqref{arithstretch}.
	
	Let $n\to\infty$ along any sequence such that
	$\ang{n\alpha}\to0$. Fix a unit vector $e=(e_1,e_2)$
	and write $e^\perp=(-e_2,e_1)$. Define
	\[
	G:=F^n,\qquad a:=\ang{n\alpha},\qquad
	X(z):=e\cdot z,\qquad Y(z):=e\cdot Gz.
	\]
	First, we estimate $\int_\D(Y-X)^2\,d\mu$ in terms of
	$\int_\D|\partial_{e^\perp}Y|\,d\mu$.
	
	For $-1<s<1$, let
	\(
	\Gamma_s:=\{z\in\D:X(z)=s\}.
	\)
	Then $\Gamma_s$ is a line segment perpendicular to $e$. For $-1<t<1$, define
	\[
	N(s,t):=\#\{z\in\Gamma_s:Y(z)=t\},\qquad
	U_{s,t}:=
	\begin{cases}
		\{z\in\operatorname{int}\D:X(z)<s,\ Y(z)>t\},&s<t,\\
		\{z\in\operatorname{int}\D:X(z)>s,\ Y(z)<t\},&s>t,\\
		\varnothing,&s=t.
	\end{cases}
	\]
	We will show that for each fixed $s$ and almost every $t$,
	\begin{equation}\label{eq:crossing}
		\mu(U_{s,t})\le a\left(1+\frac{N(s,t)}2\right).
	\end{equation}
	
	\smallskip
	\minorheading{The area of each connected component.}
	
	Suppose that $s<t$. For $z\in U_{s,t}$, we have
	\(
	X(z)<s<t<Y(z)=X(Gz).
	\)
	Thus, $U_{s,t}\cap G(U_{s,t})=\varnothing$.
	
	Let $V:=\{z\in\operatorname{int}\D:Y(z)>t\}$. Since $G$
	maps $V$ diffeomorphically onto the convex set
	$\{z\in\operatorname{int}\D:X(z)>t\}$, $V$ is simply
	connected. Let $U$ be a connected component
	of $U_{s,t}=V\cap\{X<s\}$. Any simple closed curve in $U$
	bounds a disc in both $V$ and $\{X<s\}$, and hence in $U$.
	Thus, $U$ is an open topological disc. By \eqref{eq:disjointdisc}, since $U\cap G(U)=\varnothing$, 
	we have $\mu(U)\le a$.
	
	\smallskip
	\minorheading{The number of connected components.}
	
	Fix $s$. By Sard's theorem, for almost every $t\in(s,1)$,
	$Y-t$ has only finitely many zeros on $\Gamma_s$
	and changes sign at each of them.
	Thus, $V\cap\Gamma_s$ consists of at most
	$1+N(s,t)/2$ intervals (Figure~\ref{chords}).
	
	If $V\subset\{X<s\}$, then $U_{s,t}=V$ is connected.
	Otherwise, fix $w\in V$ with $X(w)\ge s$. For each connected component $U$ of $U_{s,t}$,
	take $z\in U$. Since $V$ is path connected,
	there is a path in $V$ from $z$ to $w$.
	Since $X(z)<s\le X(w)$, this path meets $\Gamma_s$.
	We only consider the part of the path from $z$
	to its first intersection with $\Gamma_s$.
	
Suppose that the endpoints of two paths lie in
the same interval of $V\cap\Gamma_s$.
Then the line segment joining them lies in $V$.
Since this segment is compact and $V$ is open,
its $\eps$-neighbourhood lies in $V$ for some
$\eps>0$. The intersection of this neighbourhood
with $\{X<s\}$ is convex and meets both paths.
Thus, the starting points of the two paths belong
to the same connected component of $U_{s,t}$.
	
	Thus, $U_{s,t}$ has at most $1+N(s,t)/2$ components.
	Since each has area at most $a$, this proves
	\eqref{eq:crossing} for $s<t$. For $s>t$, we apply
	the same argument to $-X,-Y$ and $-s<-t$.
	
	\begin{figure}[htbp]
		\centering
		\begin{tikzpicture}[diagram]
			\begin{scope}[scale=2.14]
				\def\arcpath{plot[domain=-1:1,samples=101,variable=\u] ({.11+.43*cos(360*\u)},{.841665*\u})}
				\fill[ink!4] (0,0) circle (1);
				\fill[wave!11] \arcpath arc (57.316:-57.316:1)--cycle;
				\begin{scope}
					\clip (-1,-1) rectangle (0,1);
					\fill[amber!31] \arcpath arc (57.316:-57.316:1)--cycle;
				\end{scope}
				\draw (0,0) circle (1);
				\draw[wave,line width=.88pt] \arcpath;
				\draw[ink] (0,-1)--(0,1) node[above] {$\Gamma_s$};
				\foreach \a in {-1,1}{
					\draw[amber,line width=1.45pt] (0,.2451*\a)--(0,.59655*\a);
					\foreach \b in {.2451,.59655} \fill[ink] (0,\a*\b) circle (.93pt);
				}
				\node at (-.55,0) {$X<s$};
				\node[wave] at (.76,0) {$V$};
				\draw[guide] (.328,.702)--(.8,.96);
				\node[anchor=west,wave] at (.78,.96) {$Y=t$};
			\end{scope}
			\begin{scope}[shift={(6.6,-1.85)}]
				\fill[ink!3] (0,0) rectangle (4.18,4.18);
				\fill[amber!24] (.64,.64)--(.64,3.54)--(3.54,3.54)--cycle;
				\draw[guide,dashed] (.64,0)--(.64,.64) (3.54,0)--(3.54,3.54)
				(0,.64)--(.64,.64) (0,3.54)--(.64,3.54);
				\draw[flow] (0,0)--(4.54,0) node[right] {$s$};
				\draw[flow] (0,0)--(0,4.53) node[above] {$t$};
				\draw[wave] (0,0)--(4.18,4.18);
				\draw[amber,thick] (.64,.64)--(.64,3.54)--(3.54,3.54);
				\node[amber] at (1.52,2.74) {$s<t$};
				\node[below right,wave] at (2.53,2.44) {$s=t$};
				\foreach \x/\l in {.64/X,3.54/Y}{
					\node[below] at (\x,0) {$\l(z)$};
					\node[left] at (0,\x) {$\l(z)$};
				}
			\end{scope}
			\node at (0,-2.77) {Fix $s<t$};
			\node at (8.69,-2.77) {Fix $z$ with $X(z)<Y(z)$};
		\end{tikzpicture}
		\caption{\label{chords}On the left, $N(s,t)=4$ and
			$V\cap\Gamma_s$ consists of two intervals.
			The two shaded regions to the left of $\Gamma_s$
			are the connected components of $U_{s,t}$.
			On the right, the shaded triangle is given by
			$X(z)<s<t<Y(z)$.}
	\end{figure}
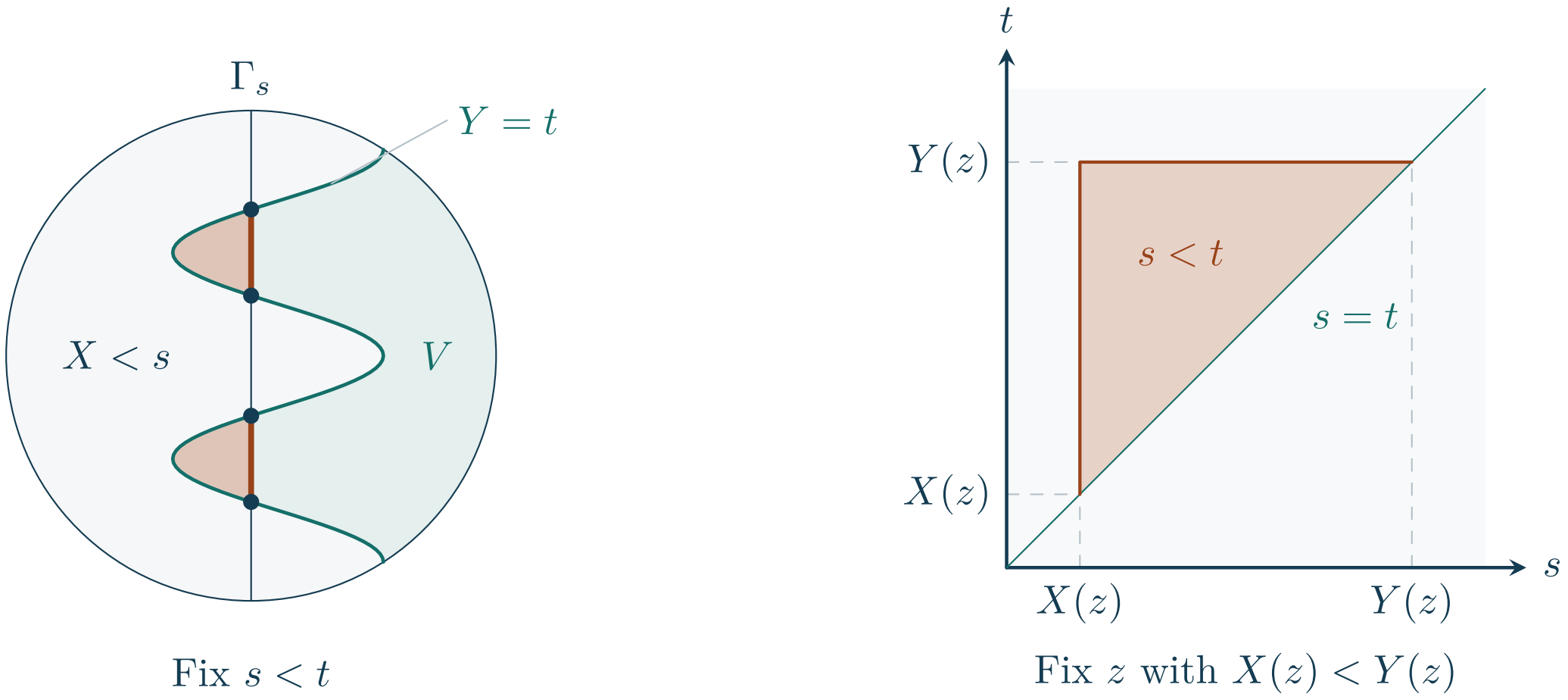
	
	\smallskip
	\minorheading{Integration with respect to $s$ and $t$.}
	
	For each fixed $s$, we denote arc length
	on $\Gamma_s$ by $d\ell$. Integrating \eqref{eq:crossing} in $t$
	and using the one-dimensional area formula, we have
	\[
	\int_{-1}^1\mu(U_{s,t})\,dt
	\le 2a+\frac a2\int_{-1}^1N(s,t)\,dt
	=2a+\frac a2\int_{\Gamma_s}|\partial_{e^\perp}Y|\,d\ell,
	\]
	
	Now, fix $z\in\operatorname{int}\D$. We have $z\in U_{s,t}$
	if and only if
	\[
	X(z)<s<t<Y(z)\qquad\text{or}\qquad Y(z)<t<s<X(z).
	\]
	If $X(z)\ne Y(z)$, these pairs $(s,t)$ form a triangle
	of area $(Y(z)-X(z))^2/2$ (Figure~\ref{chords}).
	If $X(z)=Y(z)$, there are no such pairs.
	Thus, by Fubini's theorem, we have
	\begin{equation}\label{triangle.estimate}
		\begin{aligned}
			\frac12\int_\D(Y-X)^2\,d\mu
			=\int_{-1}^1\int_{-1}^1\mu(U_{s,t})\,dt\,ds\le 4a+\frac a2\int_{-1}^1\int_{\Gamma_s}
			|\partial_{e^\perp}Y|\,d\ell\,ds.
		\end{aligned}
	\end{equation}
	Since $d\ell\,ds=dA=\pi\,d\mu$, where $dA$ is Euclidean
	area on $\D$, we obtain
	\begin{equation}\label{areaestimate}
		\frac12\int_\D(Y-X)^2\,d\mu
		\le 4a+\frac{\pi a}{2}\int_\D|\partial_{e^\perp}Y|\,d\mu.
	\end{equation}
	
	\smallskip
	\minorheading{Using the mixing property of $F$.}
	
	Since $F$ preserves area, and by rotational symmetry, we have
	\[
	\int_\D X\,d\mu=0,\qquad
	\int_\D Y^2\,d\mu=\int_\D X^2\,d\mu=\frac14.
	\]
	Write $z=(z_1,z_2)$. Since $F$ is mixing
	and each $z_j$ has mean zero, we have
	\[
	\left|\int_\D XY\,d\mu\right|
	=\left|\sum_{j,k=1}^2 e_je_k\int_\D z_j(Gz)_k\,d\mu(z)\right|
	\le\sum_{j,k=1}^2\left|\int_\D z_j(Gz)_k\,d\mu(z)\right|
	=o(1).
	\]
	The last bound is independent of $e$. Thus, uniformly for $|e|=1$, we have
	\begin{equation}\label{mixingestimate}
		\frac12\int_\D(Y-X)^2\,d\mu
		=\frac14-\int_\D XY\,d\mu=\frac14+o(1).
	\end{equation}
	Since $Y=e\cdot F^n$ and $a\to0$, by \eqref{areaestimate}
	and \eqref{mixingestimate}, we have
	\[
	a\min_{|e|=1}\int_\D
	|\partial_{e^\perp}(e\cdot F^n)|\,d\mu
	\ge\frac2\pi\left(\frac14-4a+o(1)\right)
	=\frac1{2\pi}-o(1).
	\]
	This proves \eqref{stretch}.
	
	\smallskip
	\minorheading{Averaging over the directions.}
	
	Let $\nu$ be normalized arc length on $S^1$.
	For a real $2\times2$ matrix $A$ with $\det A=1$,
	write its singular value decomposition as
	\[
	A=\sum_{j=1}^2s_j u_jv_j^{\mathsf T},\qquad
	s_1=\|A\|,\quad s_2=\|A\|^{-1}.
	\]
	Since $u_j$ and $v_j$ are unit vectors, we have
	\[
	\int_{S^1}|e\cdot u_j|^2\,d\nu(e)
	=\int_{S^1}|v_j\cdot e^\perp|^2\,d\nu(e)=\frac12.
	\]
	Thus, by the Cauchy--Schwarz inequality,
	\[
	\int_{S^1}|e\cdot Ae^\perp|\,d\nu(e)
	\le\sum_{j=1}^2s_j\int_{S^1}|e\cdot u_j|\,|v_j\cdot e^\perp|\,d\nu(e)
	\le\frac{\|A\|+\|A\|^{-1}}2.
	\]
	
	We apply this estimate to $A=DF^n(z)$. Since
	$\det DF^n(z)=1$, we have $\|DF^n(z)\|\ge1$.
	Since $\partial_{e^\perp}Y(z)=e\cdot DF^n(z)e^\perp$,
	averaging the uniform lower bound above over $e$ gives
	\[
	\begin{aligned}
		\frac1{2\pi}-o(1)
		\le a\int_\D\int_{S^1}
		|e\cdot DF^n(z)e^\perp|\,d\nu(e)\,d\mu(z)\le\frac a2\int_\D\|DF^n(z)\|\,d\mu(z)+\frac a2.
	\end{aligned}
	\]
	Thus, along the given sequence, we have
	\[
	\liminf_{n\to\infty}\ang{n\alpha}
	\int_\D\|DF^n\|\,d\mu\ge\frac1\pi.
	\]
	Taking $n=q_j$ and using $\ang{q_j\alpha}<1/q_{j+1}$
	gives \eqref{arithstretch}.
\end{proof}

\smallskip
\minorheading{Growth along the denominators.}

Since $\mu(\D)=1$, by \eqref{arithstretch}, for some $c>0$
and all sufficiently large $j$, we have
$\|DF^{q_j}\|_\infty\ge c q_{j+1}$. Thus,
\begin{equation}\label{growthratio}
	\frac{\log\|DF^{q_j}\|_\infty}{\log q_j}
	\ge r_j+\frac{\log c}{\log q_j}.
\end{equation}
Since $\alpha$ is Liouville, $(r_j)$ is unbounded.
For the maps in Theorem~\ref{main}, the right-hand side
tends to infinity along $j=j_k$ by \eqref{arith}.

\begin{cor}\label{power}
	Suppose that $(r_j)$ has a limit in $[1,\infty]$.
	There is a smooth area-mixing pseudo-rotation $F$ of $\D$
	with rotation number $\alpha$ such that
	\[
	\log\|DF^n\|_\infty
	=O\bigl(\log n\,(\log\log n)^C\bigr)
	\quad\text{for some }C>0
	\]
	if and only if
	\[
	r_j\to\infty\qquad\text{and}\qquad
	r_j=O(j^B)\quad\text{for some }B>0.
	\]
	In particular, if $(r_j)$ has a limit and grows at most
	polynomially, then $\alpha$ is the rotation number of a
	smooth mixing pseudo-rotation of $\D$ if and only if
	$\alpha$ is Liouville.
\end{cor}

\begin{proof}
	Suppose that $r_j\to\infty$ and $r_j=O(j^B)$.
	Take $j_k=k+k_0$ with $q_{j_1}>1$. Then
	\[
	r_{j_k}\to\infty,\qquad
	\frac{\log q_{j_{k+1}}}{\log q_{j_k}}=r_{j_k}=O(k^B).
	\]
	Thus, $\alpha$ satisfies \eqref{arith}. Theorem~\ref{main}
	and \eqref{uppergrowth} give the required map.
	
	Conversely, suppose that such a map $F$ exists.
	By Theorem~\ref{necessary}, $\alpha$ is Liouville.
	Since $(r_j)$ is unbounded and has a limit, $r_j\to\infty$.
	Define $y_j:=\log\log q_j$. By \eqref{growthratio} and the
	assumed upper bound at $n=q_j$, we have
	\[
	r_j\le\frac{\log\|DF^{q_j}\|_\infty-\log c}{\log q_j}
	=O(y_j^C).
	\]
	Since $y_{j+1}-y_j=\log r_j$, for all sufficiently large $j$, we have
	\[
	\sqrt{y_{j+1}}-\sqrt{y_j}
	=\frac{\log r_j}{\sqrt{y_{j+1}}+\sqrt{y_j}}
	=O\left(\frac{\log y_j}{\sqrt{y_j}}\right)=O(1).
	\]
	Summing over $j$, we obtain $\sqrt{y_j}=O(j)$ and hence
	$r_j=O(j^{2C})$.
	
	Finally, if $(r_j)$ has a limit and grows at most
	polynomially, then $\alpha$ is Liouville if and only if
	$r_j\to\infty$. The last assertion follows from the first
	part of the corollary and Theorem~\ref{necessary}.
\end{proof}
	
\subsection{The size of the set of admissible angles}\label{sizeproof}

In this subsection, we will study the set $\mathcal E$ of irrational
numbers in $(0,1)$ satisfying \eqref{arith}.

\begin{theorem}\label{size}
	For every nonempty open interval $I\subset(0,1)$, we have
	\[
	\dim_{\rm H}(\mathcal E\cap I)=0,\qquad
	\dim_{\rm P}(\mathcal E\cap I)=1.
	\]
	Moreover, $\mathcal E\cap I$ contains a compact set of
	packing dimension one.
\end{theorem}

In Corollary~\ref{power}, we assumed that $(r_j)$ has a limit.
We will show that \eqref{arith} can hold when
$r_j\to1$ outside a set of natural density zero.
We can also make $r_j$ grow arbitrarily slowly along the
subsequence in \eqref{arith}.

\begin{cor}\label{cor:size}
	For every sequence $L(j)\to\infty$ and every nonempty
	open interval $I\subset(0,1)$, there is a compact set
	$E\subset\mathcal E\cap I$ such that
	\[
	\dim_{\rm H}E=0,\qquad \dim_{\rm P}E=1.
	\]
	For each $\alpha\in E$, we have $r_j\le L(j)$ for all
	sufficiently large $j$, and there is a set
	$S_\alpha\subset\mathbb N$ such that
	\[
	\lim_{n\to\infty}\frac{\#(S_\alpha\cap[1,n])}{n}=0,
	\qquad
	\lim_{\substack{j\to\infty\\j\notin S_\alpha}}r_j=1.
	\]
\end{cor}

\begin{proof}[Proof of Theorem~\ref{size} and Corollary~\ref{cor:size}]
	
	\minorheading{The Hausdorff dimension.}
	
	Every $\alpha\in\mathcal E$ is Liouville. Fix $s>0$ and
	choose an integer $m>2/s$. For every integer $Q\ge1$,
	we have
	\[
	\mathcal E\subset
	\bigcup_{q\ge Q}\bigcup_{p=0}^q
	\left(\frac pq-q^{-m},\frac pq+q^{-m}\right).
	\]
	Since $ms>2$, we have
	$\sum_{q\ge Q}(q+1)(2q^{-m})^s\to0$ as $Q\to\infty$.
	As $s>0$ is arbitrary, $\dim_{\rm H}\mathcal E=0$.
	
	\smallskip
	\minorheading{The construction of $E$.}
	
	Fix $I$ and $L$ as in Corollary~\ref{cor:size}.
	At step $i$, we first choose the continued fraction
	coefficients from $\{1,\ldots,i\}$ in all possible ways.
	We will use these choices to prove that $\dim_{\rm P}E=1$.
	Then we choose one large coefficient to obtain \eqref{arith}.
	
	Fix the first $\ell$ continued fraction coefficients.
	Let $J$ be the closure of the set of irrational numbers
	in $(0,1)$ with these coefficients.
	If the last two convergents are $p^-/q^-$ and $p/q$,
	then $J$ is a closed interval with endpoints
	\(
	p/q\text{ and } (p+p^-)/(q+q^-).
	\)
	Thus, we have
	\[
	|J|=\left|\frac pq-\frac{p+p^-}{q+q^-}\right|
	=\frac1{q(q+q^-)}.
	\]
	As in the introduction, we omit any repeated $1$ in $(q_j)$.
	For $q_j>1$, we write $a_{j+1}$ for the next coefficient,
	then we have $q_{j+1}=a_{j+1}q_j+q_{j-1}$.
	
	Take any irrational number in $I$ and let $J$ be the
	interval determined by its first $\ell$ continued
	fraction coefficients.
	Since $|J|\le 1/q^2\to0$ as $\ell\to\infty$,
	we can choose $\ell$ sufficiently large such that
	$J\subset I$ and $q>1$.
	We start the construction with this interval $J$.
	Define
	\[
	X_i:=(i!)^2,\qquad
	\gamma_i:=\min\left\{i,\frac12
	\inf_{j\ge\lfloor i/2\rfloor}L(j)\right\}.
	\]
	Then $X_{i+1}=(i+1)^2X_i$ and $\gamma_i\to\infty$.
	Choose $i_0$ sufficiently large such that
	\[
	q<e^{X_{i_0}},\qquad
	\gamma_i\ge2\quad\text{for all }i\ge i_0.
	\]
	
	At step $i\ge i_0$, if $q_j<e^{X_i}$, we take
	the $i$ subintervals corresponding to
	$a_{j+1}=1,\ldots,i$.
	We repeat this procedure until we reach the
	first index $j_i$ such that
	\[
	q_{j_i-1}<e^{X_i}\le q_{j_i}.
	\]
	 Since $q_{j+2}\ge2q_j$,
	this takes finitely many steps. The index $j_i$ may vary
	with the coefficients. Since $q_{j_i}\le(i+1)q_{j_i-1}$,
	we have
	\[
	e^{X_i}\le q_{j_i}<(i+1)e^{X_i},\qquad
	X_i\le\log q_{j_i}\le X_i+\log(i+1).
	\]
	
Now, for each of these intervals, we take only
one subinterval by choosing
\(
a_{j_i+1}:=\lfloor q_{j_i}^{\gamma_i-1}\rfloor.
\)
Then we have
\[
q_{j_i+1}=a_{j_i+1}q_{j_i}+q_{j_i-1}
=q_{j_i}^{\gamma_i}+O(q_{j_i}).
\]
Since $\gamma_i\le i$, we have
\[
\log q_{j_i+1}=\gamma_i\log q_{j_i}+O(1)
=O(iX_i)=o(X_{i+1}).
\]
Thus, for $i_0$ sufficiently large, we have
$q_{j_i+1}<e^{X_{i+1}}$.
At step $i+1$, we repeat the same construction
in each of these subintervals.
	
Let $E$ be the set of irrational numbers in $J$
whose continued fraction coefficients are chosen
as above at every step.
Since we can continue the construction indefinitely,
we have $E\ne\varnothing$.

Now, we show that $E$ is compact.
Let $(\alpha_n)$ be a sequence in $E$.
Since we have only finitely many intervals at the
end of each step, by a diagonal argument, we can
choose a subsequence $(\alpha_{n_i})_{i\ge i_0}$
and an interval $I_i$ at the end of each step $i$
such that
\[
I_{i_0}\supset I_{i_0+1}\supset\cdots,\qquad
\alpha_{n_i}\in I_i.
\]
These intervals determine an infinite continued
fraction whose value $\alpha$ belongs to $E$.
Since $\alpha,\alpha_{n_i}\in I_i$ and
$q_{j_i+1}\ge q_{j_i}\ge e^{X_i}$, we have
\[
|\alpha_{n_i}-\alpha|
\le |I_i|\le\frac1{q_{j_i+1}^2}
\le e^{-2X_i}\longrightarrow0.
\]
Thus, $E$ is compact.
	
	\smallskip
	\minorheading{The arithmetic conditions.}
	
	Fix $\alpha\in E$. By the construction, we have
	\[
	r_{j_i}=\frac{\log q_{j_i+1}}{\log q_{j_i}}
	=\gamma_i+O(1/X_i)\longrightarrow\infty,\qquad
	\frac{\log q_{j_{i+1}}}{\log q_{j_i}}
	\le\frac{X_{i+1}+\log(i+2)}{X_i}=O(i^2).
	\]
	Taking $i=i_0+k-1$ for $k\ge1$ gives \eqref{arith} with
	$B=2$. Thus, $E\subset\mathcal E\cap I$.
	
	Set $S_\alpha:=\{j_i:i\ge i_0\}$. For $j_i<j<j_{i+1}$,
	we have $a_{j+1}\le i+1$, so $q_{j+1}\le(i+2)q_j$.
	Thus,
	\[
	0\le r_j-1\le\frac{\log(i+2)}{\log q_j}
	\le\frac{\log(i+2)}{X_i}\longrightarrow0.
	\]
	Also, $q_{j_{i+1}}\le(i+2)^{j_{i+1}-j_i-1}q_{j_i+1}$.
	Since $\log q_{j_i+1}=o(X_{i+1})$, we have
	\[
	j_{i+1}-j_i-1
	\ge\frac{X_{i+1}-\log q_{j_i+1}}{\log(i+2)}
	\longrightarrow\infty.
	\]
	It follows that $j_i/i\to\infty$. For $j_i\le n<j_{i+1}$,
	we have
	\[
	\frac{\#(S_\alpha\cap[1,n])}{n}
	=\frac{i-i_0+1}{n}\le\frac{i}{j_i}\longrightarrow0.
	\]
	
	Finally, $j_i\ge\lfloor i/2\rfloor$ for all large $i$.
	By the choice of $\gamma_i$, we have
	\[
	r_{j_i}=\gamma_i+O(1/X_i)
	\le\tfrac12 L(j_i)+O(1/X_i)\le L(j_i).
	\]
	Since $r_j\to1$ outside $S_\alpha$ and $L(j)\to\infty$,
	we have $r_j\le L(j)$ for all sufficiently large $j$.
	
	\smallskip
	\minorheading{The packing dimension.}
	
	For a nonempty bounded set $A\subset\mathbb R$, let
	$N_\delta(A)$ be the least number of closed intervals of
	length $\delta$ needed to cover $A$. Recall that the upper box dimension of $A$ is defined by
	\[
	\overline{\dim}_{\rm B}A
	:=\limsup_{\delta\downarrow0}
	\frac{\log N_\delta(A)}{\log(1/\delta)}.
	\]
	By Tricot's formula \cite{Tricot}, we have
	\[
	\dim_{\rm P}E
	=\inf_{E\subset\bigcup_{m\ge1}A_m}
	\sup_{m\ge1}\overline{\dim}_{\rm B}A_m,
	\]
	where the infimum is over all countable covers by nonempty
	bounded sets.
	
	For each such cover, the closed sets $E\cap\overline{A_m}$
	cover $E$. Since $E$ is compact, by Baire's theorem,
	some $\overline{A_m}$ contains a nonempty relatively open
	subset $U$ of $E$. A finite union of closed intervals
	covering $A_m$ also covers $\overline{A_m}$. Thus,
	\[
	N_\delta(U)\le N_\delta(\overline{A_m})=N_\delta(A_m),\qquad
	\overline{\dim}_{\rm B}U\le\overline{\dim}_{\rm B}A_m\le1.
	\]
	Thus, it suffices to prove that $\overline{\dim}_{\rm B}U=1$
	for every nonempty relatively open subset $U$ of $E$.
	
\smallskip
\minorheading{An estimate for the number of intervals.}

Fix such a set $U$ and take $\alpha\in U$.
For $i>i_0$, let $J_i$ be the interval containing $\alpha$
at the end of step $i-1$. The denominator of the last convergent
used to define $J_i$ is $q_{j_{i-1}+1}$. Since
$q_{j_{i-1}+1}\ge q_{j_{i-1}}\ge e^{X_{i-1}}$ and
$\log q_{j_{i-1}+1}=o(X_i)$, we have
\[
|J_i|\le e^{-2X_{i-1}}\longrightarrow0,\qquad
\log\frac1{|J_i|}
=2\log q_{j_{i-1}+1}+O(1)=o(X_i).
\]
Since $U$ is relatively open in $E$ and $\alpha\in J_i$,
we have $E\cap J_i\subset U$ for all sufficiently large $i$.

We estimate the number of intervals obtained from $J_i$ at step $i$
before we choose the large coefficient.
Starting with $J_i$, we repeat the following procedure.
For each interval $K$, let $q^-$ and $q$ be the denominators
of the last two convergents used to define $K$.
If $q\ge e^{X_i}$, we keep $K$ unchanged.
If $q<e^{X_i}$, we replace $K$ by the $i$ subintervals
$K(1),\ldots,K(i)$, where $K(a)$ is obtained by taking $a$
as the next coefficient.

Let $m_i=2\lceil X_i/\log 2\rceil$.
Since $q_{j+2}\ge q_{j+1}+q_j\ge 2q_j$, we have
\[
q_{j+m_i}\ge 2^{m_i/2}q_j\ge e^{X_i}.
\]
Thus, after $m_i$ repetitions, we have $q\ge e^{X_i}$
for every interval. We denote the set of these intervals
by $\mathcal J_i$. The interiors of these intervals are
pairwise disjoint.

Now, we estimate the total length of the intervals in $\mathcal J_i$.
If $q<e^{X_i}$, the next denominator for $K(a)$ is $aq+q^-$.
Hence, we have
\[
|K(a)|
=\frac{1}{(aq+q^-)((a+1)q+q^-)}
=\frac1q\left(\frac{1}{aq+q^-}-\frac{1}{(a+1)q+q^-}\right).
\]
Summing over $a$ and using $|K|=1/(q(q+q^-))$ and $q^-\le q$,
we obtain
\[
\begin{aligned}
	\sum_{a=1}^i |K(a)|
	=\frac1q\left(\frac{1}{q+q^-}-\frac{1}{(i+1)q+q^-}\right)=\left(1-\frac{q+q^-}{(i+1)q+q^-}\right)|K|
	\ge \left(1-\frac{2}{i+1}\right)|K|.
\end{aligned}
\]

Let $s_m$ be the sum of the lengths of all the intervals after
$m$ repetitions. Then
\[
s_0=|J_i|,\qquad
s_{m+1}\ge\left(1-\frac{2}{i+1}\right)s_m
\quad (0\le m<m_i).
\]
Since
\(
\log\frac1{|J_i|}=o(X_i)
\) and 
\(-m_i\log\left(1-\frac{2}{i+1}\right)
=O\left(\frac{X_i}{i}\right)=o(X_i)\),
we have
\[
\sum_{K\in\mathcal J_i}|K|
=s_{m_i}
\ge |J_i|\left(1-\frac{2}{i+1}\right)^{m_i}
=\exp(-o(X_i)).
\]

For each $K\in\mathcal J_i$, we have
$q^-<e^{X_i}\le q\le(i+1)e^{X_i}$. Hence,
\[
\frac{e^{-2X_i}}{2(i+1)^2}
\le |K|=\frac{1}{q(q+q^-)}
\le e^{-2X_i}.
\]
The upper bound on $|K|$ gives
\[
\#\mathcal J_i
\ge e^{2X_i}\sum_{K\in\mathcal J_i}|K|
\ge \exp(2X_i-o(X_i)).
\]

Now, we use the lower bound on $|K|$ to estimate the number
of intervals needed to cover $U$.
For each $K\in\mathcal J_i$, taking
$\lfloor q^{\gamma_i-1}\rfloor$ as the next coefficient and
continuing the construction gives an irrational number in
$E\cap K\subset E\cap J_i\subset U$.
Thus, every interval in $\mathcal J_i$ meets $U$.

Define
\(
\delta_i'=\frac{e^{-2X_i}}{4(i+1)^2}.
\)
Since $|K|\ge 2\delta_i'$ for every $K\in\mathcal J_i$,
an interval of length $\delta_i'$ meets at most two
intervals in $\mathcal J_i$. It follows that
\[
N_{\delta_i'}(U)\ge \frac12\#\mathcal J_i
\ge \frac12\exp(2X_i-o(X_i)).
\]
Since $U\subset(0,1)$, $\delta_i'\to0$ and
$-\log\delta_i'=2X_i+O(\log i)$, we have
\[
1\ge\overline{\dim}_{\rm B}U
\ge \limsup_{i\to\infty}
\frac{\log N_{\delta_i'}(U)}{-\log\delta_i'}
\ge \lim_{i\to\infty}
\frac{2X_i-o(X_i)}{2X_i+O(\log i)}
=1.
\]

Thus, every nonempty relatively open subset of $E$ has
upper box dimension one. Hence $\dim_{\rm P}E=1$.
This proves Corollary~\ref{cor:size}.
Taking $L(j)=j$ in Corollary~\ref{cor:size}, we have
\[
1=\dim_{\rm P}E\le\dim_{\rm P}(\mathcal E\cap I)\le 1.
\]
This completes the proof of Theorem~\ref{size}.
\end{proof}

	\section{The sphere and tori}\label{closed}
	
	We prove Theorems~\ref{sphere} and~\ref{torus} using the maps
	constructed in Sections~\ref{assembly}--\ref{averages}. Collapsing the
	boundary of the disc to a point gives the sphere. Identifying the
	two boundary circles of the cylinder gives $\T^2$. We then extend
	the resulting torus map to $\T^n$ for every $n\ge3$.
	
	\subsection{Collapsing the boundary of the disc}
	
	\begin{proof}[Proof of Theorem~\ref{sphere}]
		Let $N$ be the north pole of the unit sphere. We let $\omega$ be the round area form divided by $4\pi$,
		and let $\widehat{R}_t$ be rotation by $2\pi t$ around the vertical axis.
		This circle action is Hamiltonian, and its Hamiltonian is (up to sign)
		half the height.  We define
		\[
		P(z):=\bigl(2\sqrt{1-|z|^2}\,\Re z,\,2\sqrt{1-|z|^2}\,\Im z,\,2|z|^2-1\bigr).
		\]
		Then $P$ maps $\operatorname{int}\D$ diffeomorphically onto $S^2\setminus\{N\}$ and $P(\partial\D)=\{N\}$. In the coordinates
		$z=\sqrt y\,e^{2\pi ix}$, the longitude is $2\pi x$ and the height is $2y-1$. Hence, we have
		\[
		PR_t=\widehat R_tP\quad\text{and}\quad P_*\mu=\omega.
		\]
		\smallskip
		\minorheading{The maps on the sphere.}
		We define $\overline H_i$ and $G$ by
		\[
		\overline H_iP=PH_i,\qquad GP=PF,\qquad G_i:=\overline H_i\widehat R_\alpha\overline H_i^{-1}.
		\]
		Both $F$ and $F^{-1}$ preserve the boundary, so $G$ is a homeomorphism. By Section~\ref{diff}, each $H_i$ equals the
		identity near the centre and the boundary. Thus $\overline H_i$ is smooth and fixes the neighbourhoods of both poles. Since $P$ pulls the normalized area form back to the disc area form up to sign, the map $\overline H_i$ preserves $\omega$. We have $G_iP=PF_i$, and hence $G_i\to G$ smoothly on compact subsets of $S^2\setminus\{N\}$. 
		
		\smallskip
		\minorheading{Convergence at the north pole.}
		We need a fixed neighbourhood of $N$ on which to estimate $G_i-G$. Let $t=1-y$ and $w=\sqrt t\,e^{-2\pi ix}$. In sphere
		coordinates $(X,Y,Z)$, we have
		\[
		w=\frac{X-iY}{2\sqrt{(1+Z)/2}}.
		\]
		Therefore, $w$ is a smooth local coordinate at $N$.
		
		Fix an integer $r\ge0$ and choose an integer
		$m\ge1$ such that $2m+1>r$. In this proof, we write the lifts in $(x,t)$ coordinates as
		\[
		\begin{aligned}
			F_i(x,t)&=(x+\alpha+t^m a_i(x,t),\,t+t^{m+1}b_i(x,t)),\\
			F(x,t)&=(x+\alpha+t^m a(x,t),\,t+t^{m+1}b(x,t)).
		\end{aligned}
		\]
		Here $a_i$ and $b_i$ converge smoothly to $a$ and $b$, respectively, on a fixed collar.
		Indeed, by Section~\ref{diff} the maps converge smoothly on
		the closed cylinder and their derivatives of every order
		agree with those of $R$ at $t=0$. For a function $u$ whose
		first $m$ Taylor coefficients in $t$ vanish, we have
		\[
		\frac{u(x,t)}{t^m}=\frac1{(m-1)!}
		\int_0^1(1-s)^{m-1}\partial_t^m u(x,st)\,ds .
		\]
		We apply this formula at orders $m$ and $m+1$.
		
		For $w\ne0$,
		\[
		G_i(w)=e^{-2\pi i\alpha}w
		\sqrt{1+t^m b_i(x,t)}\,e^{-2\pi i t^m a_i(x,t)} .
		\]
		If we shrink the fixed collar a little, then the quantities inside the
		square roots in $G$ and in $G_i$ (for all sufficiently large $i$)
		are all at least $1/2$. By the same division formula, we have
		\[
		\sqrt{1+t^m b_i(x,t)}\,e^{-2\pi i t^m a_i(x,t)}
		=1+t^m c_i(x,t),\quad\text{and}\quad c_i\longrightarrow c\quad\text{in }C^\infty,
		\]
		where $c$ is obtained from $a$ and $b$.
		
		 Since $t=|w|^2$ and
		$D^jx=O_j(|w|^{-j})$ for $j\ge1$ in local angular coordinates,
		the chain rule gives, for $0\le j\le r$,
		\[
		\begin{aligned}
			|D^j(G_i-G)(w)|\le C_{m,r}\|c_i-c\|_{C^r}|w|^{2m+1-j},\\
			|D^j(G(w)-e^{-2\pi i\alpha}w)|\le C_{m,r}\|c\|_{C^r}|w|^{2m+1-j}.
		\end{aligned}
		\]
		By induction, using difference quotients, we can extend the second difference to $w=0$, and all its derivatives up to order $r$ vanish there.
		Using the first bound, we now get $C^r$ convergence at that point. This works for every $r$, and the same is true for the inverses. So $G$ is symplectic, and $G_i$ converges to $G$ in the $C^\infty$ sense.

		\smallskip
		\minorheading{The Hamiltonian property.}
		Each $G_i$ is Hamiltonian because it is obtained by conjugation. For large $i$, $G_i^{-1}G$ can be deformed to the identity through symplectic maps. To see this, use the Lagrangian neighborhood theorem \cite{Weinstein}: near the diagonal, the graph of $G_i^{-1}G$ is described by a small closed one-form. If we scale this form by $s \in [0,1]$, the resulting graphs stay transverse to both projections, so this gives a symplectic isotopy. Since $H^1(S^2;\mathbb{R}) = 0$, the velocity fields of this isotopy are Hamiltonian. Hence $G$ is Hamiltonian.
		
		Setting $h_i=\overline{H}_i^{-1}$ and $\alpha_i=\alpha$ gives the convergence described in \cite[Definition~5]{JS}. The circle action has no fixed points except at the poles, and $\overline{H}_i$ also meets the local identity condition from \cite[Remark~6]{JS}. 
		
		\smallskip
		\minorheading{The dynamics.}
		The only periodic points are $N$ and $P(0)$. In local coordinates, the derivative at $N$ is a rotation by $-\alpha$ turns, and the derivative at $P(0)$ is a rotation by $\alpha$ turns. Both are irrational elliptic points. Because $GP=PF$ and $P_*\mu=\omega$, it follows that $G$ is mixing with respect to $\omega$, and that $h_{\mathrm{top}}(G)\le h_{\mathrm{top}}(F)=0$.
		
		Every neighborhood of either pole has positive area. By mixing, the images of that neighborhood under all sufficiently large iterates meet a fixed open ball whose closure stays away from the pole. Hence both poles are Lyapunov unstable. Applying mixing to balls of radius $\eps$ around antipodal points gives, for all large $n$,
		\[
		\operatorname{diam}(S^2,d)-2\eps
		\le \max_{z\in S^2} d(G^n z,z) \le \operatorname{diam}(S^2,d).
		\]
		We let $\eps\downarrow 0$ then this proves the last assertion.
	\end{proof}
	
	\subsection{Identifying the two boundary circles}\label{sec:torusbase}
	
	\begin{proof}[Construction of the two-dimensional base for Theorem~\ref{torus}]
		Let $\pi:\A\to\T^2$ be the quotient map identifying $(x,0)$ with $(x,1)$. With $S_\alpha(x,y)=(x+\alpha,y)$ on $\T^2$, define
		\[
		h_i\pi=\pi H_i,\qquad T\pi=\pi F,\qquad T_i:=h_i S_\alpha h_i^{-1}.
		\]
		By Lemma~\ref{lem:boundary}(iii), the same lift $\widetilde H_i$
		is the identity near both boundary lines. Extending this lift by
		integer vertical translations gives a smooth lift of $h_i$ that
		commutes with all integer translations. Thus, $h_i$ is homotopic to
		the identity. Since $\pi$ sends cylinder area to $\mu_2$ and $H_i$
		preserves area, $h_i$ preserves $\mu_2$.
		
		We have $T_i\pi=\pi F_i$. The maps $F_i$ and their inverses converge
		smoothly on the closed cylinder by Section~\ref{diff}. By Lemmas~\ref{lem:boundary}~(ii) and
		\ref{lem:limitproperties}~(iv), for every
		integer $r\ge0$, we have
		\[
		D^r\widetilde F_i(x,y)
		=D^r\widetilde F(x,y)
		=D^r\widetilde R(x,y),
		\qquad x\in\mathbb R,\quad y=0,1.
		\]
		Thus, $T$ is a smooth diffeomorphism and $T_i\to T$ in $C^\infty$
		on $\T^2$. By Section~\ref{timeinterval}, since $T\pi=\pi F$, $T$ is mixing with respect to $\mu_2$, and it has zero topological entropy by
		Section~\ref{zeroentropy}.
		
		\smallskip
		\minorheading{The rotation set.}
		We extend the lift of $F$ from Section~\ref{rotation} by integer
		vertical translations and denote the resulting lift by $\widetilde T$.
		It preserves each strip between consecutive integer heights, so the
		vertical displacement of every iterate is at most one. Together with
		\eqref{eq:uniformrotation} we get
		\[
		\frac{\widetilde T^n\tilde z-\tilde z}{n}\longrightarrow(\alpha,0)
		\quad\text{uniformly for }\tilde z\in\mathbb R^2.
		\]
		Thus the rotation set of $\widetilde T$ is $\{(\alpha,0)\}$. 
	\end{proof}
	
\subsection{Mixing extensions to higher-dimensional tori}\label{sec:torusext}

First, we prove the fixed-angle extension principle stated in the
introduction. We then estimate the horizontal deviations of the base map.
Applying both results to the map on
$\T^2$ in Section~\ref{sec:torusbase} will prove Theorem~\ref{torus}.

To construct examples in higher dimensions,
the first author and Zhang \cite{WZ18} take the product
of a map on $\T^2$ and a translation.
For their real analytic examples, the first author and Yang \cite{WY21}
refer to a similar argument in \cite{WZ18}.
Such a product cannot be mixing since it has nonconstant eigenfunctions.
To obtain a mixing map, we let the translation
depend on $x\in\T^d$.

\smallskip
\minorheading{The lift of $T$ and the definition of $\phi$.}

Fix an integer $d\ge2$, an irrational number $\alpha$ and a map
$T\in\widetilde{\mathcal A}_{d,\alpha}\cap\operatorname{Mix}(\T^d)$.
Write $\mu=\mu_d$. Choose smooth volume-preserving diffeomorphisms
$h_i$ homotopic to the identity such that
\(
T_i:=h_i S_\alpha h_i^{-1}\to T
\)
in $C^\infty$.
For any lifts $\widetilde h_i$, we define
\[
\widetilde S_\alpha\widetilde x:=\widetilde x+\alpha e_1,\qquad
\widetilde T_i:=\widetilde h_i\widetilde S_\alpha\widetilde h_i^{-1}.
\]
Since $\widetilde h_i$ and $\widetilde T_i$ commute with integer
translations, the functions
\[
u_i(x):=\widetilde h_i\widetilde x-\widetilde x,\qquad
b_i(x):=\widetilde T_i\widetilde x-\widetilde x
\]
are well defined on $\T^d$ with values in $\mathbb R^d$.
By $\widetilde T_i\widetilde h_i=\widetilde h_i\widetilde S_\alpha$
and the invariance of $\mu$ under $h_i$ and $S_\alpha$, we have
\[
b_i\circ h_i=\alpha e_1+u_i\circ S_\alpha-u_i,\qquad
\int_{\T^d}b_i\,d\mu=\alpha e_1.
\]

And we have $Db_i=DT_i-I\to DT-I$ in $C^\infty$.
Since $v:=b_i-b_j$ has mean zero,
\[
v(x)=\int_{\T^d}(v(x)-v(y))\,d\mu(y),\qquad
\|v\|_\infty\le\operatorname{diam}(\T^d)\|Dv\|_\infty.
\]
Thus, $b_i$ converges in $C^\infty$ to a
function $b$.
Since $T_i\to T$, the map
\(
\widetilde T\widetilde x:=\widetilde x+b(x)
\)
is a lift of $T$. Moreover, we have
\[
\int_{\T^d}
(\widetilde T\widetilde x-\widetilde x)\,d\mu(x)
=\int_{\T^d}b\,d\mu
=\lim_{i\to\infty}\int_{\T^d}b_i\,d\mu
=\alpha e_1.
\]
Since any two lifts of $T$ differ by a constant
vector in $\mathbb Z^d$, $\widetilde T$ is the
unique lift of $T$ with mean displacement
$\alpha e_1$.

We define
\(
\phi(x):=\operatorname{pr}_1 b(x)-\alpha.
\)
Since $\int\phi\,d\mu=0$ and $T$ is ergodic, the mean ergodic
theorem implies
\begin{equation}\label{eq:torusbirkhoff}
	\phi_N(x):=\sum_{j=0}^{N-1}\phi(T^jx)
	=\operatorname{pr}_1(\widetilde T^N\widetilde x-\widetilde x)-N\alpha,
	\qquad \|\phi_N\|_{L^2(\mu)}=o(N).
\end{equation}

Consider the map $(x,z)\mapsto(Tx,z+t\phi(x))$ on $\T^d\times\T$.
Write $e(t):=\exp(2\pi i t)$ and define the unitary operators
$V_t$ on $L^2(\mu;\mathbb C)$ by
\[
V_t f:=e(t\phi)\,f\circ T,\qquad t\in\mathbb R.
\]
If $V_t f=\lambda f$ with $f\ne0$, then
\(
f(Tx)e(z+t\phi(x))=\lambda f(x)e(z).
\)
Thus, the map has a nonconstant eigenfunction $f(x)e(z)$ and
cannot be mixing.

\Needspace{8\baselineskip}
\begin{lemma}\label{lem:torusexception}
	The set $\mathcal B:=\{t\in\mathbb R:V_t\text{ has an eigenvalue}\}$
	is a countable union of closed sets of Lebesgue measure zero.
\end{lemma}

\begin{proof}
	We first identify $\mathcal B$ with the subgroup $\Sigma_\phi$ of
	Lema\'nczyk and Parreau \cite[\S1.3]{LPtorus}.
	If $V_tg=\lambda g$ and $\|g\|_2=1$, then $|g|\circ T=|g|$.
	By ergodicity, $|g|=1$ almost everywhere. Thus $t\in\mathcal B$
	if and only if we can write $e(t\phi)=\lambda g/(g\circ T)$
	with $|\lambda|=1$ and $g$ a measurable function of modulus one.

	We equip the closed unit ball $D$ of $L^2(\mu;\mathbb C)$ with the
	weak topology. Since $D$ is compact and metrizable, we can write
	$D\setminus\{0\}$ as the union of an increasing sequence of compact
	sets $K_j$. For each $j\ge1$, we set
	\[
	E_j:=\{(t,\lambda,g)\in[-j,j]\times\mathbb S^1\times K_j:
	V_tg=\lambda g\}.
	\]
	Since $\phi$ is bounded, $V_t$ depends continuously on $t$ in
	operator norm. Thus $E_j$ is closed in the compact product above.
	By normalizing the eigenfunctions, we see that $\mathcal B$ is
	the union of the compact projections of the sets $E_j$ onto
	the $t$-axis.

	We now show that $\mathcal B$ has measure zero. Otherwise,
	Steinhaus' theorem \cite{Steinhaus} gives a neighbourhood of zero
	in $\mathcal B-\mathcal B=\mathcal B$, so $\mathcal B=\mathbb R$.
	Thus, for each character $s\mapsto e(ts)$ of $\mathbb R$, the
	cocycle generated by $e(t\phi)$ is cohomologous to the homomorphism
	$n\mapsto\lambda_t^n$ for some $\lambda_t\in\mathbb S^1$.
	Since $T$ is mixing, $T\times T$ is ergodic. We can therefore apply
	Moore and Schmidt \cite[(7.3)--(7.4), Corollary~7.2]{MS80}
	with $G=\mathbb Z$ and $A=\mathbb R$ to obtain
	$\phi=c+u\circ T-u$ almost everywhere for some $c\in\mathbb R$
	and a measurable real-valued function $u$.
	See also Lema\'nczyk and Lesigne \cite[p.~69, after Corollary~9]{LL01}.
	Summing along orbits, we get
	\[
	\frac{\phi_N}{N}=c+\frac{u\circ T^N-u}{N}.
	\]
	Since $u\circ T^N$ and $u$ have the same distribution, the last
	term tends to zero in measure. By \eqref{eq:torusbirkhoff},
	we conclude that $c=0$. Using
	$(Tx)_1\equiv x_1+\alpha+\phi(x)\pmod 1$, we obtain
	\[
	g\circ T=e(\alpha)g,\qquad g(x):=e(x_1-u(x)).
	\]
	This contradicts weak mixing, since $e(\alpha)\ne1$.
\end{proof}

\begin{proof}[Proof of the fixed-angle extension principle]
	The case $n=d$ is immediate. Fix an integer $n>d$ and put $m=n-d$.
	For $\beta\in\mathbb R^m$, define
	\[
	G_\beta(x,z):=(Tx,z+\beta\phi(x)),\qquad
	(x,z)\in\T^d\times\T^m.
	\]
	This is a smooth diffeomorphism and it preserves
	$\nu:=\mu\otimes\mu_m=\mu_n$ since $T$ preserves $\mu$
	and translations preserve $\mu_m$.
	
	First, we show that
	$G_\beta\in\widetilde{\mathcal A}_{n,\alpha}$
	for every $\beta\in\mathbb R^m$.
	Let $a_i:=\operatorname{pr}_1u_i$ and
	$\phi^{[i]}:=\operatorname{pr}_1b_i-\alpha$.
	Taking the first coordinate in the formula for $b_i\circ h_i$,
	we have
	\(
	\phi^{[i]}\circ h_i=a_i\circ S_\alpha-a_i.
	\)
	Define $\widehat h_i(x,z):=(h_i x,z+\beta a_i(x))$.
	This map preserves volume. If we replace $\beta$ by $s\beta$,
	$0\le s\le1$, there is a homotopy from $h_i\times\id$ to
	$\widehat h_i$. Thus, $\widehat h_i$ is homotopic to the identity.
	Since $\phi^{[i]}\to\phi$ in $C^\infty$, the above identity gives
	\[
	\widehat h_i S_\alpha\widehat h_i^{-1}(x,z)
	=(T_i x,z+\beta\phi^{[i]}(x))
	\xrightarrow{C^\infty}G_\beta(x,z).
	\]
	Here, $S_\alpha(x,z)=(S_\alpha x,z)$ on $\T^n$.
	
	We next prove that $G_\beta$ is mixing for almost every
	$\beta\in\mathbb R^m$. We let $\mathbb R$ act on $\T^m$ by
	$S_s^\beta z=z+s\beta$, so that
	$G_\beta(x,z)=(Tx,S_{\phi(x)}^\beta z)$.
	The functions $e(k\cdot z)$, $0\ne k\in\mathbb Z^m$, form an
	orthonormal basis of the mean-zero subspace $L^2_0(\mu_m)$.
	Since
	\[
	e(k\cdot S_s^\beta z)=e(s\,k\cdot\beta)\,e(k\cdot z),
	\]
	we see that the maximal spectral type $\sigma_{S^\beta}$ on this
	subspace is concentrated on the frequencies $k\cdot\beta$ with
	$k\ne0$.

	For each $k\ne0$, we apply Lemma~\ref{lem:torusexception} and
	Fubini's theorem to the nonzero linear form $\beta\mapsto k\cdot\beta$.
	We obtain $k\cdot\beta\notin\mathcal B$ for almost every $\beta$.
	Since there are only countably many $k$ and $\mathcal B=\Sigma_\phi$,
	we have
	$\sigma_{S^\beta}(\Sigma_\phi)=0$ for almost every $\beta$.
	As $T$ is mixing, we conclude from the mixing criterion of
	Lema\'nczyk and Parreau \cite[Proposition~13]{LPtorus}
	that $G_\beta$ is mixing for all such $\beta$.

	Finally, we consider the rotation set and
	the topological entropy of $G_\beta$.
	For every $\beta$, the natural lift satisfies
	\[
	\widetilde G_\beta^N(\widetilde x,\widetilde z)
	=(\widetilde T^N\widetilde x,\widetilde z+\beta\phi_N(x)).
	\]
	 By \eqref{eq:torusbirkhoff}, we have
	\[
	\frac{\beta\phi_N(x)}{N}
	=\beta\left(
	\frac{\operatorname{pr}_1(\widetilde T^N\widetilde x
		-\widetilde x)}{N}-\alpha\right).
	\]
	Thus, by the definition of the rotation set,
	we have
	\[
	\rho(\widetilde G_\beta)
	=\{(v,\beta(v_1-\alpha)):v\in\rho(\widetilde T)\}.
	\]
	
	To compare the entropies, use the flat metrics on $\T^d$ and
	$\T^m$ and the maximum metric on their product.
	Since $\widetilde T-\id$ is periodic, $\widetilde T$ is
	uniformly continuous. Choose $0<\delta<1/2$ sufficiently small such that
	\[
	|u-v|<\delta\quad\Longrightarrow\quad
	|\widetilde T u-\widetilde T v|<1/2.
	\]
	Suppose $\dist(T^jx,T^jy)<\delta$ for $0\le j<N$.
	And choose lifts with $|\widetilde x-\widetilde y|<\delta$.
	By induction, for $0\le j<N$, we have
	\[
	|\widetilde T^j\widetilde x-\widetilde T^j\widetilde y|
	=\dist(T^jx,T^jy)<\delta.
	\]
	Indeed, the choice of $\delta$ gives a distance less than
	$1/2$ at the next step, so the two distances agree.
	Thus, by \eqref{eq:torusbirkhoff}, for $1\le j<N$, we have
	\[
	|\phi_j(x)-\phi_j(y)|
	\le |\widetilde T^j\widetilde x-\widetilde T^j\widetilde y|
	+|\widetilde x-\widetilde y|<2\delta.
	\]
	Hence the product of an $(N,\delta)$-spanning set for $T$
	and a fixed $\delta$-net in $\T^m$ is
	$(N,(1+2|\beta|)\delta)$-spanning for $G_\beta$.
	The size of the net is independent of $N$. Letting $N\to\infty$
	and then $\delta\downarrow0$ gives
	$h_{\rm top}(G_\beta)\le h_{\rm top}(T)$.
	The reverse inequality follows by projection onto $\T^d$.
\end{proof}

We now combine Lemma~\ref{lem:torusexception} with Schmidt's dispersion
criterion to estimate the horizontal deviations of $T$.

\begin{cor}\label{cor:torusescape}
	Suppose $d\ge2$, $\alpha$ is irrational and
	$T\in\widetilde{\mathcal A}_{d,\alpha}\cap\operatorname{Mix}(\T^d)$.
	Then for every $R>0$, the functions $\phi_N$ in
	\eqref{eq:torusbirkhoff} satisfy
	\[
	\lim_{N\to\infty}\sup_{a\in\mathbb R}
	\mu_d\{x\in\T^d:|\phi_N(x)-a|\le R\}=0.
	\]
\end{cor}

\begin{proof}
	By Lemma~\ref{lem:torusexception}, we can choose $t\notin\mathcal B$.
	Since $T$ is mixing and $\mathbb R$ has no nontrivial compact subgroup,
	Schmidt's dispersion criterion \cite[(1.4), Theorem~1.2]{Schmidt02}
	implies that failure of the estimate would give
	$\phi=c+u\circ T-u$ almost everywhere for some constant $c$
	and some measurable real-valued function $u$.
	But then
	\[
	V_t e(-tu)=e(tc)e(-tu),
	\]
	contrary to $t\notin\mathcal B$.
\end{proof}

As J\"ager \cite[Remark~2.2]{Jager09} observed, for irrational $\alpha$
weak mixing alone already rules out bounded horizontal deviations.
In the irrotational Bernoulli example of Koropecki and Tal \cite{KT14},
an invariant lift of a full-measure disc gives tight displacement laws
even though the lifted orbits are almost surely unbounded.

\Needspace{17\baselineskip}
\begin{proof}[Conclusion of the proof of Theorem~\ref{torus}]
	Let $T$ and $\widetilde T$ be as in
	Section~\ref{sec:torusbase}.
	Recall that
	\[
	\frac{\widetilde T^N\widetilde x-\widetilde x}{N}
	\longrightarrow\alpha e_1
	\qquad\text{uniformly for }\widetilde x\in\mathbb R^2.
	\]
	Since $T$ preserves $\mu_2$, we have
	\[
	\int_{\T^2}(\widetilde T\widetilde x-\widetilde x)
	\,d\mu_2(x)
	=\lim_{N\to\infty}\int_{\T^2}
	\frac{\widetilde T^N\widetilde x-\widetilde x}{N}
	\,d\mu_2(x)
	=\alpha e_1.
	\]
	By the uniqueness of the lift with mean
	displacement $\alpha e_1$, the lift
	$\widetilde T$ in Section~\ref{sec:torusbase}
	is the same as the one in \eqref{eq:torusbirkhoff}.
	Thus, by Corollary~\ref{cor:torusescape},
	we obtain the last assertion of
	Theorem~\ref{torus} for $n=2$.
	
For $n>2$, we apply the fixed-angle extension
principle with $d=2$ and choose
$\beta\in\mathbb R^{n-2}$ such that $G_\beta$
is mixing.
	Then
	\[
	G_\beta\in\widetilde{\mathcal A}_{n,\alpha},\qquad
	h_{\rm top}(G_\beta)=h_{\rm top}(T)=0,\qquad
	\rho(\widetilde G_\beta)=\{\alpha e_1\}.
	\]
	For every $N\ge1$, we have
	\[
	\operatorname{pr}_1\bigl(
	\widetilde G_\beta^N(\widetilde x,\widetilde z)
	-(\widetilde x,\widetilde z)\bigr)-N\alpha
	=\operatorname{pr}_1(\widetilde T^N\widetilde x
	-\widetilde x)-N\alpha
	=\phi_N(x).
	\]
	Since $\mu_n=\mu_2\otimes\mu_{n-2}$,
	the last assertion of Theorem~\ref{torus}
	follows from the case $n=2$.
	
Finally, we explain why Theorem~\ref{torus}
gives an affirmative answer to the question
of Fayad and Katok \cite[Problem~6.1]{FaKa}.
For every $n\ge2$, take $A\in\mathrm{SL}(n,\mathbb Z)$
such that $Ae_1=e_n$, $Ae_n=-e_1$ and
$Ae_j=e_j$ for $1<j<n$. Then
\[
AS_\alpha A^{-1}(x)=x+\alpha e_n.
\]
For each conjugacy $H$ in the approximation,
we have
\[
A(HS_\alpha H^{-1})A^{-1}
=(AHA^{-1})(AS_\alpha A^{-1})(AHA^{-1})^{-1}.
\]
Since $H$ preserves volume and is homotopic
to the identity, so is $AHA^{-1}$.
Moreover, since $A$ preserves $\mu_n$,
the limit after conjugation by $A$ is
still mixing.

\end{proof}


\begin{thebibliography}{99}
		\setlength{\itemsep}{3pt plus 0.5pt minus 0.5pt}
		\bibitem{AGZ}
		P. Albers, H. Geiges and K. Zehmisch,
		\emph{Pseudorotations of the 2-disc and Reeb flows on the 3-sphere},
		\href{https://doi.org/10.1017/etds.2021.15}{Ergodic Theory Dynam. Systems \textbf{42} (2022), 402--436}.
		\bibitem{AS}
		H. Alizadeh and E. Shelukhin,
		\emph{Invariant sets and spectral rigidity of Hamiltonian diffeomorphisms},
		\href{https://arxiv.org/abs/2610.12279}{arXiv:2610.12279} (2026).
		\bibitem{AK}
		D. V. Anosov and A. B. Katok,
		\emph{New examples in smooth ergodic theory. Ergodic diffeomorphisms},
		Trudy Moskov. Mat. Obshch. \textbf{23} (1970), 3--36 (Russian).
		\bibitem{ABB}
		A. Artiles, A. Best and M. Bordignon,
		\emph{Mixing of the BCZ map},
		\href{https://arxiv.org/abs/2610.07347}{arXiv:2610.07347} (2026).
		\bibitem{AC}
		J. S. Athreya and Y. Cheung,
		\emph{A Poincar\'e section for the horocycle flow on the space of lattices},
		\href{https://doi.org/10.1093/imrn/rnt003}{Int. Math. Res. Not. IMRN \textbf{2014}, no.~10, 2643--2690}.
		Numbering as in \href{https://arxiv.org/abs/1206.6597}{arXiv:1206.6597}.
		\bibitem{AFLXZ}
		A. Avila, B. Fayad, P. Le Calvez, D. Xu and Z. Zhang,
		\emph{On mixing diffeomorphisms of the disc},
		\href{https://doi.org/10.1007/s00222-019-00937-7}{Invent. Math. \textbf{220} (2020), 673--714}.
		First posted as \href{https://arxiv.org/abs/1509.06906}{arXiv:1509.06906} (2015).
		\bibitem{BKW}
		S. Banerjee, P. Kunde and D. Wei,
		\emph{Slow entropy for some Anosov--Katok diffeomorphisms},
		\href{https://doi.org/10.3934/dcds.2022147}{Discrete Contin. Dyn. Syst. \textbf{43} (2023), no.~1, 209--255}.
		Numbering as in \href{https://arxiv.org/abs/2109.08602v1}{arXiv:2109.08602v1}.
		\bibitem{BG}
		J. Barrow-Green, \emph{George Birkhoff's forgotten manuscript and his programme for dynamics},
		\href{https://doi.org/10.4171/ICM2022/119}{Proc. Int. Cong. Math. 2022, Vol.~7, 5748--5770}.
		\bibitem{BergerAnn}
		P. Berger, \emph{Analytic pseudo-rotations},
		\href{https://doi.org/10.4007/annals.2026.204.1.3}{Ann. of Math. (2) \textbf{204} (2026), no.~1, 221--263}.
		\bibitem{Berger}
		P. Berger, \emph{Analytic pseudo-rotations II: a principle for spheres, disks and annuli},
		Acta Math., to appear. Numbering as in \href{https://arxiv.org/abs/2402.15303v2}{arXiv:2402.15303v2} (2024).
		\bibitem{Birk27}
		G. D. Birkhoff, \emph{Dynamical Systems},
		Amer. Math. Soc. Colloq. Publ. \textbf{9}, American Mathematical Society, New York, 1927.
		\bibitem{Birk41}
		G. D. Birkhoff, \emph{Some unsolved problems of theoretical dynamics},
		\href{https://doi.org/10.1126/science.94.2452.598}{Science \textbf{94} (1941), no.~2452, 598--600}.
		\bibitem{Bramham}
		B. Bramham, \emph{Pseudo-rotations with sufficiently Liouvillean rotation number are $C^0$-rigid},
		\href{https://doi.org/10.1007/s00222-014-0525-0}{Invent. Math. \textbf{199} (2015), 561--580}.
		First posted as \href{https://arxiv.org/abs/1205.6243}{arXiv:1205.6243} (2012).
		
		\bibitem{BramAnn}
		B. Bramham, \emph{Periodic approximations of irrational pseudo-rotations using pseudoholomorphic curves},
		\href{https://doi.org/10.4007/annals.2015.181.3.4}{Ann. of Math. (2) \textbf{181} (2015), 1033--1086}.
		\bibitem{BZ}
		B. Bramham and Z. Zhang, \emph{On pseudo-rotations of the annulus with generic rotation number},
		\href{https://doi.org/10.3934/jmd.2025009}{J. Mod. Dyn. \textbf{21} (2025), 497--541}.
		\bibitem{CG}
		D. Cristofaro-Gardiner,
		\emph{Low-dimensional topology and symplectic dynamics},
		Current Developments in Mathematics
		\textbf{2024} (2024), no.~1, 47--119.
		\href{https://arxiv.org/abs/2510.07680}{arXiv:2510.07680}.
		\bibitem{CHHL}
		D. Cristofaro-Gardiner, U. Hryniewicz, M. Hutchings and H. Liu,
		\emph{Contact three-manifolds with exactly two simple Reeb orbits},
		\href{https://doi.org/10.2140/gt.2023.27.3801}{Geom. Topol. \textbf{27} (2023), 3801--3831}.
		\bibitem{Delaporte}
		Y. Delaporte, \emph{Analytic pseudo-rotations displaying ergodicity or emergence on the sphere and disk},
		\href{https://arxiv.org/abs/2507.13029v1}{arXiv:2507.13029v1} (2025).
		\bibitem{Denjoy}
		A. Denjoy, \emph{Sur les courbes d\'efinies par les \'equations diff\'erentielles \`a la surface du tore},
		\href{https://www.numdam.org/item/JMPA_1932_9_11__333_0/}{J. Math. Pures Appl. (9) \textbf{11} (1932), 333--375}.
		
		\bibitem{FaKa}
		B. Fayad and A. Katok, \emph{Constructions in elliptic dynamics},
		\href{https://doi.org/10.1017/S0143385703000798}{Ergodic Theory Dynam. Systems \textbf{24} (2004), 1477--1520}.
		\bibitem{FK}
		B. Fayad and R. Krikorian, \emph{Herman's last geometric theorem},
		\href{https://doi.org/10.24033/asens.2093}{Ann. Sci. \'Ec. Norm. Sup\'er. (4) \textbf{42} (2009), 193--219}.
		\bibitem{FKICM}
		B. Fayad and R. Krikorian, \emph{Some questions around quasi-periodic dynamics},
		\href{https://www.imj-prg.fr/wp-content/uploads/2020/prix/fayad2018.pdf}{Proceedings of the International Congress of Mathematicians, Rio de Janeiro, 2018, Vol.~3, 1927--1950}.
		\bibitem{FS}
		B. Fayad and M. Saprykina, \emph{Weak mixing disc and annulus diffeomorphisms with arbitrary Liouville rotation number on the boundary},
		\href{https://doi.org/10.1016/j.ansens.2005.03.004}{Ann. Sci. \'Ec. Norm. Sup\'er. (4) \textbf{38} (2005), 339--364}.
		
		\bibitem{FH}
		J. Franks and M. Handel, \emph{Entropy zero area preserving diffeomorphisms of $S^2$},
		\href{https://doi.org/10.2140/gt.2012.16.2187}{Geom. Topol. \textbf{16} (2012), no.~4, 2187--2284}.
		\bibitem{HP}
		A. Harris and G. P. Paternain,
		\emph{Dynamically convex Finsler metrics and $J$-holomorphic embedding of asymptotic cylinders},
		\href{https://doi.org/10.1007/s10455-008-9111-2}{Ann. Global Anal. Geom. \textbf{34} (2008), 115--134}.
		\bibitem{Herman98}
		M. Herman, \emph{Some open problems in dynamical systems},
		\href{https://doi.org/10.4171/DMS/1-2/76}{Doc. Math., Extra Vol. ICM 1998, II, 797--808}.
		\bibitem{Jager09}
		T. J\"ager, \emph{Linearization of conservative toral homeomorphisms},
		\href{https://doi.org/10.1007/s00222-008-0171-5}{Invent. Math. \textbf{176} (2009), 601--616}.
		\bibitem{JS}
		D. Joksimovi\'c and S. Seyfaddini,
		\emph{A H\"older-type inequality for the $C^0$ distance and Anosov--Katok pseudo-rotations},
		\href{https://doi.org/10.1093/imrn/rnad103}{Int. Math. Res. Not. IMRN \textbf{2024}, no.~8, 6303--6324}.
		Numbering as in \href{https://arxiv.org/abs/2207.11813v3}{arXiv:2207.11813v3}.
		
		\bibitem{Kat73}
		A. B. Katok, \emph{Ergodic perturbations of degenerate integrable Hamiltonian systems},
		\href{https://doi.org/10.1070/IM1973v007n03ABEH001958}{Math. USSR-Izv. \textbf{7} (1973), 535--571}.
		\bibitem{Kat80}
		A. Katok, \emph{Lyapunov exponents, entropy and periodic orbits for diffeomorphisms},
		\href{https://doi.org/10.1007/BF02684777}{Inst. Hautes \'Etudes Sci. Publ. Math. \textbf{51} (1980), 137--173}.
		\bibitem{Kat09}
		A. Katok, \emph{\href{https://akatok.s3.amazonaws.com/elliptic.pdf}{Open problems in elliptic dynamics}},
		Penn State working seminar \emph{Dynamics and its working tools}, September~1, 2009,
		notes by V. Climenhaga.
		\bibitem{KH}
		A. Katok and B. Hasselblatt,
		\emph{Introduction to the Modern Theory of Dynamical Systems},
		Cambridge University Press, 1995.
		\bibitem{Kochergin}
		A. V. Kochergin, \emph{On mixing in special flows over a shifting of segments and in smooth flows on surfaces},
		\href{https://doi.org/10.1070/SM1975v025n03ABEH002217}{Math. USSR-Sb. \textbf{25} (1975), 441--469}.
		\bibitem{KT14}
		A. Koropecki and F. A. Tal,
		\emph{Area-preserving irrotational diffeomorphisms of the torus with sublinear diffusion},
		\href{https://doi.org/10.1090/S0002-9939-2014-12062-4}{Proc. Amer. Math. Soc. \textbf{142} (2014), 3483--3490}.
		\bibitem{LCT18}
		P. Le Calvez and F. A. Tal, \emph{Forcing theory for transverse trajectories of surface homeomorphisms},
		\href{https://doi.org/10.1007/s00222-017-0773-x}{Invent. Math. \textbf{212} (2018), 619--729}.
		Numbering as in \href{https://arxiv.org/abs/1503.09127v3}{arXiv:1503.09127v3}.
		\bibitem{LCT22}
		P. Le Calvez and F. A. Tal, \emph{Topological horseshoes for surface homeomorphisms},
		\href{https://doi.org/10.1215/00127094-2022-0057}{Duke Math. J. \textbf{171} (2022), no.~12, 2519--2626}.
		Numbering as in \href{https://arxiv.org/abs/1803.04557v2}{arXiv:1803.04557v2}.
		\bibitem{LL01}
		M. Lema\'nczyk and E. Lesigne,
		\emph{Ergodicity of Rokhlin cocycles},
		\href{https://doi.org/10.1007/BF02788075}{J. Anal. Math. \textbf{85} (2001), 43--86}.
		\bibitem{LPtorus}
		M. Lema\'nczyk and F. Parreau,
		\emph{Lifting mixing properties by Rokhlin cocycles},
		\href{https://doi.org/10.1017/S0143385711000666}{Ergodic Theory Dynam. Systems \textbf{32} (2012), 763--784}.
		Numbering as in \href{https://arxiv.org/abs/1102.0848v1}{arXiv:1102.0848v1}.
		\bibitem{LRS}
		F. Le Roux and S. Seyfaddini,
		\emph{The Anosov--Katok method and pseudo-rotations in symplectic dynamics},
		in \emph{Symplectic Geometry: A Festschrift in Honour of Claude Viterbo's 60th Birthday},
		\href{https://doi.org/10.1007/978-3-031-19111-4_29}{Birkh\"auser, Cham, 2022, 863--901}.
		\bibitem{LWY}
		Z. Liu, J. Wang and P. Yu,
		\emph{Non-rigid disk pseudo-rotations in $C^1$ and $C^{1,\beta}$},
		\href{https://arxiv.org/abs/2610.09986}{arXiv:2610.09986} (2026).
		\bibitem{McD}
		C. McDiarmid, \emph{On the method of bounded differences},
		in Surveys in Combinatorics, 1989, London Math. Soc. Lecture Note Ser. \textbf{141},
		Cambridge University Press, 1989, 148--188.
		\bibitem{MS80}
		C. C. Moore and K. Schmidt,
		\emph{Coboundaries and homomorphisms for non-singular actions and a problem of H. Helson},
		\href{https://doi.org/10.1112/plms/s3-40.3.443}{Proc. London Math. Soc. (3) \textbf{40} (1980), no.~3, 443--475}.
		\bibitem{Moser}
		J. Moser, \emph{On the volume elements on a manifold},
		\href{https://doi.org/10.1090/S0002-9947-1965-0182927-5}{Trans. Amer. Math. Soc. \textbf{120} (1965), 286--294}.
		\bibitem{Ornstein}
		D. S. Ornstein, \emph{On the root problem in ergodic theory},
		in \emph{Proceedings of the Sixth Berkeley Symposium on Mathematical
			Statistics and Probability}, Vol.~II, Probability Theory,
		University of California Press, Berkeley, 1972, 347--356.
		\bibitem{Schmidt02}
		K. Schmidt, \emph{Dispersing cocycles and mixing flows under functions},
		\href{https://doi.org/10.4064/fm173-2-6}{Fund. Math. \textbf{173} (2002), 191--199}.
		\bibitem{Steinhaus}
		H. Steinhaus,
		\emph{Sur les distances des points dans les ensembles de mesure positive},
		\href{https://doi.org/10.4064/fm-1-1-93-104}{Fund. Math. \textbf{1} (1920), 93--104}.
		\bibitem{Tricot}
		C. Tricot, \emph{Two definitions of fractional dimension},
		\href{https://doi.org/10.1017/S0305004100059119}{Math. Proc. Cambridge Philos. Soc. \textbf{91} (1982), 57--74}.
		\bibitem{WY21}
		J. Wang and H. Yang,
		\emph{A question of Norton--Sullivan in the analytic case},
		\href{https://doi.org/10.1093/imrn/rnz231}{Int. Math. Res. Not. IMRN \textbf{2021}, no.~22, 17201--17219}.
		\bibitem{WYu}
		J. Wang and P. Yu,
		\emph{Rigidity and non-rigidity of disk pseudo-rotations below $C^2$},
		\href{https://arxiv.org/abs/2611.25362v2}{arXiv:2611.25362v2} (2026).
		\bibitem{WZ18}
		J. Wang and Z. Zhang,
		\emph{The rigidity of pseudo-rotations on the two-torus and a question of Norton--Sullivan},
		\href{https://doi.org/10.1007/s00039-018-0463-x}{Geom. Funct. Anal. \textbf{28} (2018), no.~5, 1487--1516}.
		\bibitem{Weinstein}
		A. Weinstein, \emph{Symplectic manifolds and their Lagrangian submanifolds},
		\href{https://doi.org/10.1016/0001-8708(71)90020-X}{Adv. Math. \textbf{6} (1971), 329--346}.
		\bibitem{Young}
		L.-S. Young, \emph{Entropy of continuous flows on compact $2$-manifolds},
		\href{https://doi.org/10.1016/0040-9383(77)90053-2}{Topology \textbf{16} (1977), 469--471}.
	\end{thebibliography}
\end{document}